\documentclass[11pt,a4paper]{amsart}
\usepackage[margin=1.13in,headheight=15pt]{geometry}
\usepackage[T1]{fontenc}
\usepackage{lmodern}
\usepackage{amsmath,amssymb,amsthm,mathtools,mathrsfs}
\usepackage{booktabs,longtable,tabularx,array,multirow,calc}
\usepackage{xcolor,hyperref,enumitem,microtype,etoolbox}
\hypersetup{colorlinks=true,linkcolor=blue!55!black,citecolor=black,urlcolor=blue!55!black,pdfauthor={Devendra Tiwari},pdftitle={Jacobian Quotients and Eisenstein-Type Congruences on Triangular Modular Curves}}
\renewcommand{\thepart}{\Roman{part}}
\setlist{itemsep=2pt,topsep=3pt}
\allowdisplaybreaks[2]
\newtheorem{theorem}{Theorem}[section]
\newtheorem{introtheorem}{Theorem}

\newtheorem{introproposition}{Proposition}

\newtheorem{proposition}[theorem]{Proposition}
\newtheorem{lemma}[theorem]{Lemma}
\newtheorem{corollary}[theorem]{Corollary}

\theoremstyle{plain}
\newtheorem*{unnumberedlemma}{Lemma}
\newtheorem*{unnumberedprop}{Proposition}
\theoremstyle{remark}
\newtheorem{remark}[theorem]{Remark}

\newcommand{\Q}{\mathbb Q}
\newcommand{\Z}{\mathbb Z}
\newcommand{\C}{\mathbb C}
\newcommand{\R}{\mathbb R}
\newcommand{\F}{\mathbb F}
\newcommand{\G}{\mathcal G}
\newcommand{\cH}{\mathcal H}
\newcommand{\J}{\operatorname{Jac}}
\newcommand{\Gal}{\operatorname{Gal}}

\newcommand{\End}{\operatorname{End}}
\newcommand{\tr}{\operatorname{tr}}
\newcommand{\im}{\operatorname{im}}
\newcommand{\PSL}{\operatorname{PSL}}
\newcommand{\PGL}{\operatorname{PGL}}
\newcommand{\SL}{\operatorname{SL}}
\newcommand{\Spec}{\operatorname{Spec}}

\newcommand{\PP}{\mathbb P}
\newcommand{\Jac}{\J}
\newcommand{\Pic}{\operatorname{Pic}}
\newcommand{\Div}{\operatorname{Div}}
\newcommand{\Res}{\operatorname{Res}}
\newcommand{\ol}{\overline}
\numberwithin{equation}{section}

\theoremstyle{definition}

\theoremstyle{remark}
\newcommand{\Fp}{\mathbb F_p}

\newcommand{\GG}{\operatorname{Gal}}
\newcommand{\Hom}{\operatorname{Hom}}

\newcommand{\ord}{\operatorname{ord}}
\newcommand{\AJ}{\operatorname{AJ}}

\newcommand{\DD}{\mathscr D}

\newcommand{\mf}{\mathfrak}
\title[Jacobian quotients and Eisenstein-type congruences]{Jacobian Quotients and Eisenstein-Type Congruences\\ on Triangular Modular Curves}
\author{Devendra Tiwari}
\address{Statistics and Mathematics Department, Indian Statistical Institute, Bangalore 560059, India}
\email{devendra9.dev@gmail.com}

\begin{document}
\begin{abstract}
We study cuspidal divisor classes in Jacobian quotients of
triangular modular curves defined by congruence subgroups of
hyperbolic triangle groups (including non-arithmetic groups). Let $p\geq5$ and let $\mathcal O$ be unramified over $\mathbb Z_p$ with residue field $\mathbf F_Q$.
Consider a compatible tower with full geometric image $\mathrm{PSL}_2(\mathbf F_Q)$ or
$\mathrm{PGL}_2(\mathbf F_Q)$ at the first level and two distinct marked parabolic values
with primitive monodromy. At principal and Cartan levels $p^n$, the difference of the
complete reduced fibres over these values has exact order $p^n$. We determine how its
cyclic subgroup intersects the images of lower-level Jacobians. At split Cartan-normalizer level $p^2$, assume in addition that there are three branch values
and that the geometric image is $\mathrm{PSL}_2(\mathcal O/p^2\mathcal O)$. The lower-level
transfer and transpose Borel incidence have saturated combined image on integral compact
homology. In the quotient Jacobian the cusp class has exact order $p$. The largest common ring quotient of the actions of
normalized geometric correspondences on the marked boundary and on this Jacobian quotient
is $\mathbb Z/Q^2\mathbb Z$.

The relative Betti extension has order $p$ and is nonsplit modulo
$Q^2$. In residue degree one it splits modulo $p$ over an explicit
suborder. The first obstruction to splitting gives a criterion for
geometric division in the subgroup annihilated by the augmentation ideal. At prime level we study integral multiples of projectors and
the intersection and polarization of exceptional Jacobian images.
For the marked nonsplit level-eleven curve we construct a
six-dimensional quotient retaining a cusp class of order eleven.
On a different marked curve of genus five, an explicit period enclosure together with two arithmetic reductions implies nontorsion for every nonzero degree-zero divisor supported on the five parabolic cusps.
\end{abstract}

\maketitle
\setcounter{tocdepth}{3}
\makeatletter
\@namedef{r@tocindent4}{0pt}
\@namedef{r@tocindent5}{0pt}
\makeatother
\newcommand{\contentspart}[1]{\par\refstepcounter{part}%
  \addcontentsline{toc}{part}{\protect\tocpart{Part}{\thepart}{#1}}}
\section{Introduction and main results}\label{sec:intro}

\subsection{Congruence covers and cuspidal divisors}
A rational function on the base of a triangular cover can give a torsion relation between two complete cusp fibres. It does not determine the exact order of that relation, or what is lost when one passes to an incidence quotient of the Jacobian. Differences of individual cusps pose a further question, even when the complete-fibre relation is understood.

Let $\Delta(a,b,c)$ be the orientation-preserving triangle group, where $1/a+1/b+1/c<1$ and $1/\infty=0$. An associated quaternionic order supplies the integral realization
for the construction of Clark and Voight \cite[\S5]{ClarkVoight}. At an admissible split place it gives a projective reduction of the
triangle group.
Such reduction is available also for non-arithmetic triangle
groups: arithmeticity of the real lattice is a separate condition.
If $G$ is the image, the kernel defines the principal congruence
subgroup and the inverse image of a subgroup of $G$ defines an
intermediate congruence subgroup. The compactified quotients of the
upper half-plane by these subgroups are the corresponding triangular
modular curves. In particular we use stabilizers
of lines and of pairs of lines. The compact triangle quotient is a
projective line, and these covers can branch only over its three
marked values. The specified reduction, together with the chosen
subgroup, is the extra datum beyond a three-point branched cover. A marked level includes the branch labels and the reduction giving the cover. We call the points above parabolic values cusps. A point above an elliptic value can be a puncture in a Belyi presentation of the same curve without being a cusp for the original uniformization.

The modular group $\Delta(2,3,\infty)$ is one instance of this construction. Takeuchi's classification describes the arithmetic triangle groups \cite{Takeuchi77}; modular embeddings of the kind studied by Cohen and Wolfart \cite{CW} also give access to triangle groups outside that classification. Clark and Voight \cite{ClarkVoight} use the associated quaternion algebras to construct congruence covers and determine their projective groups and fields of moduli under specified hypotheses. Takei \cite{Takei16} studies Galois groups of congruence covers for the groups of signature $(r,\infty,\infty)$; Duque-Rosero and Voight \cite{DuqueRoseroVoight} give a systematic treatment of prime-level curves of small genus. For Hecke triangle groups a complementary description uses quotient graphs, special polygons and dessins \cite{HeckeDessins}. The passage from a graph to a compact curve, by filling the faces, will matter in the integral homology calculation below.

The question here is what the congruence cover and its finite correspondences tell us about the cuspidal subgroup and the integral homology of its Jacobian. On a classical congruence modular curve the Manin--Drinfeld theorem makes every degree-zero cusp divisor torsion in the Jacobian \cite{Manin,Drinfeld}, and Mazur's Eisenstein ideal relates a boundary action to arithmetic Hecke operators \cite{Mazur}. For a congruence cover of a triangle group one can still forget level and form correspondences from its finite permutation representations. These operations suffice to ask which cusp classes are torsion, whether they come from lower levels, and how the action on their divisors is related to the action on a Jacobian quotient. There is no assumption of a prime-indexed arithmetic Hecke algebra. In this setting a relation on complete fibres, an integral relation between correspondences, and a statement about differences of individual cusps need separate proofs.

\subsection{Cuspidal torsion in congruence towers}
Suppose two marked parabolic values are $0$ and $1$. When each cusp over either value has width $p^n$, the base function gives
\[
 \operatorname{div}_{X_n}\bigl(T/(T-1)\bigr)=p^n(D_{n,0}-D_{n,1}),
\]
where $D_{n,0}$ and $D_{n,1}$ are the reduced fibres. The order of the divisor class therefore divides $p^n$. This divisibility does not say whether there is a function with a smaller multiple as its divisor, or whether the class is the pullback of a line bundle from a lower level. The following theorem answers both questions.

\begin{introtheorem}[Prime-power orders and non-descent; Theorem~\ref{thm:tower}]
Let $p\ge5$, let $\mathcal O/\Z_p$ be unramified of degree $f$, and put $Q=p^f$. Consider a compatible geometric projective level system over $\PP^1$ with values in $\PGL_2(\mathcal O)$, full $\PSL_2(\F_Q)$ or $\PGL_2(\F_Q)$ image at level one and two distinct marked parabolic values with primitive monodromy on the integral lattice. At principal level, or at ordered or unordered split or nonsplit Cartan level, set $d_n=D_{n,0}-D_{n,1}$ and $\delta_n=[d_n]$. Then $\ord(\delta_n)=p^n$. For the forgetful map $\pi_n:X_n\to X_{n-1}$, $n\ge2$, one has
\[
 \pi_n^*d_{n-1}=pd_n,\qquad \pi_{n*}d_n=(Q^j/p)d_{n-1},
 \quad j=3\ \text{at principal level},\quad j=2\ \text{at Cartan level}.
\]
Pullback on Jacobians is injective and the norm has connected kernel. For $1\le m<n$ the intersection of $\langle\delta_n\rangle$ with $\pi_{n:m}^*J(X_m)$ is $\langle p^{n-m}\delta_n\rangle$; the image of $\delta_n$ in the quotient has order $p^{n-m}$. If the marked tower and the two marked parabolic fibres are defined over a number field, these divisor classes are rational over that field.
\end{introtheorem}

Three calculations enter. The width formulas in \S\ref{widths-for-the-five-standard-levels} show that primitive parabolic inertia acts freely at the indicated principal and Cartan levels and has order $p^n$, even when the residue field has size greater than $p$. The Borel and unipotent levels also have width-one sheets and are not included in this order formula. Next, the powers of one primitive parabolic give a nonzero root vector in each successive reduction kernel. Conjugates under the full residual group span the additive kernel $\mathfrak{sl}_2(\F_Q)$ over $\F_p$. This explains why the theorem needs fullness at level one and why a cyclic subgroup of order $p$ cannot simply be replaced by a root group of size $Q$. At admissible triangle congruence levels the work of Clark--Voight and Takei supplies input about the residual image; the precise hypotheses and the limitations at ramified primes are discussed in \S\ref{cuspidal-inertia-and-prime-power-torsion}.

Finally, shortening the principal relation would give a cyclic intermediate cover unramified outside the two parabolic values. This is the mechanism of Darmon--Merel's complete-fibre argument \cite[Proposition 6.5]{DarmonMerel}. Proposition~\ref{prop:complete-fibre} identifies the possible cyclic quotient for general fibre multiplicities. For the groups in Theorem A there is no nontrivial such quotient of $p$-power order. To rule out descent, one uses a different invariant: the action of the last congruence kernel on the fibre of the line bundle of the reduced divisor. A lower-level pullback would admit a linearization with trivial inertia weights. Two linearizations differ by a character, but conjugate parabolic points impose incompatible values on that character. For injectivity, a trivialized pullback gives a character of the subgroup defining the lower quotient. It kills the inertia conjugates spanning the last kernel and factors trivially through the lower stabilizer. Carlucci's calculations of cuspidal divisor class groups \cite{Carlucci} concern classical nonsplit Cartan curves; the assertion here concerns a specified class and its position throughout a triangular tower.

\subsection{Integral incidence and Jacobian quotients}
At split Cartan-normalizer level (unordered complementary pairs) there is another natural image, from incidence with lines. A complementary pair contains two lines, so there is a correspondence $M_i$ from the unordered pair curve $Y_i$ to the Borel line curve $B_i$ at level $p^i$. Write $M_i^t$ for its transpose, $\pi:Y_2\to Y_1$ for pair reduction and $b:B_2\to B_1$ for line reduction. Put
\[
 \mathcal A=\pi^*J(Y_1)+\im M_2^t,\qquad A=J(Y_2)/\mathcal A.
\]
The question is whether the class that survives forgetting level
still survives after incidence is removed. Put
$\Lambda_2=H_1(Y_2,\Z)$ and let $S$ be the sum of the two images
on integral homology. The rational maps determine $S\otimes\Q$.
The period lattice of $\mathcal A$ in $\Lambda_2$ is
\[
 N=(S\otimes\Q)\cap\Lambda_2,\qquad H_1(A,\Z)=\Lambda_2/N .
\]
Thus saturation asks whether $S=N$. By Theorem A the image
of $\delta_2$ in $A$ is killed by $p$. To show that it has
order $p$, one must still detect the nonzero reduction modulo $p$ of its period numerator in $\Lambda_2/N$.
Theorem~\ref{thm:E5} proves both assertions.

\begin{introtheorem}[Saturation and survival at level $p^2$; Theorem~\ref{thm:E5}]
Assume $p\ge5$, $\mathcal O/\Z_p$ unramified of degree $f$, $Q=p^f$, exactly three branch values, two marked primitive projective unipotent meridians and full geometric image $\PSL_2(\mathcal O/p^2\mathcal O)$. Use the unordered complementary-pair and line covers. The third inertia may have a $p$-part. The kernel of the sum of old transfer and transpose incidence on integral compact homology is the primitive diagonal from the lower Borel curve, induced on Jacobians by $(-M_1^t,b^*)$. The image on homology is saturated at every prime. The induced map
\[
 \bigl(J(Y_1)\times J(B_2)\bigr)/\im(-M_1^t,b^*)\longrightarrow\mathcal A
\]
is an isomorphism. Moreover $\langle\delta_2\rangle\cap\mathcal A=\langle p\delta_2\rangle$ on geometric points, so $\delta=\delta_2\bmod\mathcal A$ has exact order $p$.
\end{introtheorem}

The rational kernel comes from counting flags. Transpose incidence applied to a transferred lower line equals old transfer applied to lower incidence. On the complementary part of the upper Borel Jacobian the Gram identity is scalar and nonzero, so this overlap accounts for the whole rational kernel. At $p$ the lower Gram scalar $Q-1$ gives a left inverse to the diagonal. To show that the image is saturated, one must still prove that reduction introduces no additional compact homology kernel.

For this step the inverse image of an arc joining the parabolic values gives a compact cellular presentation: edges are sheets, vertices are inertia orbits, and the third inertia determines the face relations. The exact sequence of these complexes identifies the possible extra kernel with face classes that map to zero in a module of vertex relations. When the third inertia has a $p$-part there is a cyclic cohomology term; both it and the classes coming from invariants in the edge quotient are accounted for by the two parabolic vertex calculations. The same sequence gives a separate test for the cusp numerator. For relative lifts $\gamma_i$ of the reduced-fibre differences $d_i$ on $Y_i$, with $\pi^!$ the homological transfer, this numerator is the class of $p\gamma_2-\pi^!\gamma_1$. A functional on selected parabolic orbits detects its reduction after the face relations are imposed. Thus the proof both identifies the quotient lattice and proves that the particular numerator remains nonzero in it. The two marked examples at level $121$ illustrate the theorem; their finite calculations are not needed in its proof.

In the classical setting, the correspondences of Chen, de Smit--Edixhoven and Chen--Salari Sharif \cite{Chen,Edixhoven,ChenSharif} relate Cartan and Borel factors and provide models for the incidence maps. Jaswal's work on classical nonsplit curves of levels $25$ and $121$ uses correspondences in the deformation fibres \cite{Jaswal25,Jaswal121}; his signed-line construction retains a square class of vectors on a single line \cite{Jaswal357}. Chen \cite{ChenPower} gives a prime-power relation of induced representations for Cartan normalizers and the corresponding isogeny comparison; Chen, de Smit and Grabitz \cite{ChenDeSmitGrabitz} treat level $p^2$. Here the module describes two independently lifted complementary lines. We ask for the index of the actual integral image of old transfer and transpose incidence in its saturation, and for the order of the specified cusp in the quotient. The rational isogeny comparisons alone answer neither question.

\subsection{Congruence between boundary and quotient actions}
How much of the scalar on the marked divisor can be recovered
from the action on $A$? The geometric double cosets of the
upper pair stabilizer give correspondences with coefficient one
on the associated orbits of pairs of sheets. These are the
normalized orbital correspondences; we take their integral span. Under the hypotheses of Theorem B every such
correspondence preserves $\mathcal A$. The uniform widths over
the two marked values make its action on $d_2$ multiplication
by the valency, the common column sum of its incidence matrix.

Write $\epsilon(t)$ for the boundary scalar and $\rho(t)$
for the induced endomorphism of $A$. Two correspondences with the same
operator on $A$ can differ in boundary scalar by a value of
$\epsilon$ on $\ker\rho$. Since $\rho(t)\delta=\epsilon(t)\delta$
and $\delta$ has order $p$, all such differences are divisible
by $p$. We will determine their exact ideal in $\Z$.
Use $\mathscr T$ for the joint image in $\Z\times\End(A)$,
$\mathscr R=\rho(\mathscr T)$ (the compact image order), and
$J_\partial=\rho(\ker\epsilon)$ in this image. Thus computing the common quotient
$\mathscr R/J_\partial\simeq\Z/\epsilon(\ker\rho)$ amounts to
determining the possible boundary values of operators acting
as zero on $A$.

\begin{introtheorem}[Exact correspondence congruence; Theorem~\ref{thm:boundary-congruence-square}]
Under the hypotheses of Theorem B, for the full normalized geometric orbital order, one has
\[
 \epsilon(\ker\rho)=Q^2\Z,\qquad
 \mathscr R/J_\partial\simeq\Z/Q^2\Z,\qquad
 \mathscr T=\Z\times_{\Z/Q^2\Z}\mathscr R.
\]
The same identities hold for the joint and compact images of
each unital integral suborder containing
$P_{\rm old}=\pi^*\pi_*$. This includes the descended order
when the marked forgetful map and the indicated cycles descend.
\end{introtheorem}

The upper cusp difference has order $p^2$, its image $\delta$ has order $p$, and the common quotient has order $Q^2=p^{2f}$. In the marked examples at $p=11$ and $f=1$, these orders are $121$, $11$ and $121$, respectively. To prove the last equality, one must start with an integral correspondence that vanishes on $A$ and recover a constraint on its columns on the \emph{unramified} fibre. The rational permutation quotient by old pairs and upper line incidence contains only representations nontrivial on the last congruence kernel: that kernel is transitive on the lifts of each lower pair. Lemma~\ref{lem:genuine-occurrence} proves that every such irreducible occurs in the compact homology of the regular cover. Its proof bounds the inertia-invariant dimensions by counting orbits of additive characters of the last kernel; in residue degree one the $p$th powers of the primitive meridians sharpen the bound. Taking invariants with regular compact homology is then faithful on maps into the indicated rational quotient (Lemma~\ref{lem:sheet-compact-square}). This is a characteristic-zero comparison, separate from the saturation calculation.

Thus each column of an annihilating correspondence belongs to the sum of the rational images of transfer and transpose incidence. On lifts $(a,b)$ of distinct residual lines $\{i,j\}$, it has the form $c_{ij}+u_i(a)+u_j(b)$, with each $u_i$ independent of the partner line. Requiring $u_i$ to vanish at one reference lift makes all these coefficients integral. Each $c_{ij}$ has $Q^2$ occurrences, and each value of $u_i$ has $Q$ partners with $Q$ lifts each. The column sum is therefore divisible by $Q^2$. The relation $P_{\rm old}$, which sums all lifts of the same lower pair, has valency exactly $Q^2$ and vanishes on $A$.

We call $J_\partial$ an Eisenstein-type correspondence ideal relative to this boundary and this normalized order. In Mazur's prime-level setting the Eisenstein ideal is defined by arithmetic Hecke relations \cite[II, \S9]{Mazur}. Here the congruence compares boundary valency with the compact action of integral correspondences at one level. The refined quotients of Lecouturier and Merel \cite{LMrefined} also involve arithmetic operators, on a refinement of the modular symbols. Theorem C does not identify congruent Hecke eigenforms, nor does its modulus compute the conormal module $J_\partial/J_\partial^2$. The modulus is for the normalized orbital order; the theorem makes no assertion about all integral endomorphisms of the quotient.

\subsection{Relative extensions and evaluation}
The boundary of a curve can also be studied in relative homology. If $X$ is a compact curve with cusp set $\Sigma$, the Betti realization of the cuspidal $1$-motive $[\Div^0(\Sigma)\xrightarrow{\mathrm{AJ}}J(X)]$ is
\[
 0\longrightarrow H_1(X,\Z)\longrightarrow H_1(X,\Sigma;\Z)
 \xrightarrow{\partial}\Div^0(\Sigma)\longrightarrow0.
\]
For a degree-zero divisor $d$, subtract from a relative class with boundary $d$ the absolute real class having the same holomorphic periods. The result is the unique real relative class with that boundary and zero holomorphic periods. Proposition~\ref{prop:reallift} identifies its rationality with torsion of $[d]$. This description is compatible with correspondences and can be used without choosing a particular rational absolute period representative. It is the aspect of Eisenstein cycles and mixed modular symbols \cite{BMsymbols,BMcycles,Lecouturier} that enters here.

To pass from the congruence of the two actions to an extension,
restrict the boundary to $\Z d_2$ and push out the absolute part
along $H_1(Y_2,\Z)\to L_A=H_1(A,\Z)$.
In the resulting relative lattice
$\mathcal H_A$, write $\gamma=(1,w)$ for a lift of the
boundary generator, with $w=v/p$ representing $\delta$ and
$v\in L_A\setminus pL_A$.
For an operator $t\in\mathscr T$, the discrepancy between its
action on this lift and multiplication by $\epsilon(t)$ is
\[
                    (\rho(t)-\epsilon(t)1)w\in L_A .
\]
Replacing the lift adds an integral period $\ell$ to $w$.
Splitting modulo $p$ asks whether one $\ell$ makes these
discrepancies divisible by $p$ for every operator in the
chosen order. In that case $(w+\ell)/p$ represents a point
in the geometric kernel of the corresponding augmentation ideal
whose $p$-multiple is $\delta$.

Two correspondences are used at residue degree one. On the lifts of a fixed residual pair, $S_{\rm row}$ sums each of the two operations that vary one lifted line and retain the other. In coherent projective coordinates $(a,b)$, the matrix of $B_{\rm mix}$ between such lifts has entry $\eta(a'-a)\eta(b'-b)$, with $\eta$ the quadratic character extended by zero; the matrix is zero between different residual pairs. The two factors cancel the common change of quadratic sign under a projective change of frame. This defines an integral unordered-pair correspondence.

\begin{introtheorem}[Order of the extension and splitting on a suborder; Theorems~\ref{thm:relative-depth} and~\ref{thm:prime-field-relative-split}]
Under the hypotheses of Theorem B the relative $\mathscr T$-module
extension of $\Z$ by $L_A$ has exact additive order $p$ and is
nonsplit modulo $Q^2$. For $f=1$ we prove here that its reduction
modulo $p$ splits over the joint suborder generated by
$1,P_{\rm old},S_{\rm row},B_{\rm mix}$. These statements concern
Betti correspondence modules. The first splitting test for any
of the indicated orders is geometric division of $\delta$ inside
its compact augmentation kernel.
\end{introtheorem}

Multiplication by $p$ makes the cocycle a coboundary. The action of $P_{\rm old}$, with boundary scalar $Q^2$ and compact action zero, gives a nonzero off-diagonal term modulo $Q^2$ that no change of lift removes. The splitting modulo $p$ on the smaller order therefore needs a separate argument. Proposition~\ref{prop:reduced-lifts} gives the needed relation: in residue degree one twice the class of the difference of the reduced fibres in $A[p]$ is the reduced lift of a difference between the two mixed cusps at lower level. In both cyclic-inertia cases this relation replaces the full fibres by endpoints of a path on the \emph{ordered} lower pair curve. Lifting that path with an indicator of one lift of the first line gives a cycle modulo $p$: at a moving residual line the $p$th power of inertia visits all $p$ lifts, and at a fixed line its contributions sum to zero. Acting by $S_{\rm row}$ on this closed chain supplies a preimage of $\bar v$ under $\bar s$, for $s=\rho(S_{\rm row})$. Proposition~\ref{prop:row-square} supplies $s^2=ps$, and the identity $(s-2p)(s+p)=-2p^2$ turns this preimage into a lift satisfying the required congruence modulo $p^2$. The mixed quadratic-character operator kills the one-coordinate chain, so the same correction works for both operators. This is the additional simultaneous condition, beyond finding a row preimage. In particular $s/p$ is a rational projector that is not integral on $L_A\otimes\Z_p$.

There is also an invariant of the extension before reduction. Set $I=\ker\epsilon$ and $L_A^+=L_A+\Z w$; the latter is the period lattice of $A/\langle\delta\rangle$. The map $\rho$ identifies $I/I^2$ with $J_\partial/J_\partial^2$.

\begin{introproposition}[Evaluation across the cuspidal isogeny; Proposition~\ref{prop:first-evaluation}]
For the orders of Theorem C the map $\Phi:I/I^2\longrightarrow L_A/J_\partial L_A$, given by $[a]\longmapsto a\gamma\bmod J_\partial L_A$, is independent of the integral lift $\gamma$. Its image is $J_\partial L_A^+/J_\partial L_A$, is killed by $p$, and has order
\[
 |\im\Phi|=\frac{p[L_A:J_\partial L_A]}{[L_A^+:J_\partial L_A^+]} .
\]
\end{introproposition}

Indeed evaluation of $a=(0,j)$ is $jw$ modulo $J_\partial L_A$. The image records how the coinvariants change when one adjoins a period for the marked point. It does not compute the whole conormal or force nonsplitting modulo $p$. The relative evaluation is analogous to evaluation on a modular symbol in \cite{LMrefined}; higher Eisenstein elements in \cite{LecHigher} use additional Hecke relations. Theorem~\ref{thm:relative-depth} and the intrinsic obstruction in
Subsection~\ref{subsec:finite-first-test} give the test for each order separately. Splitting over the determinant-invariant order in residue degree one is proved in
\cite[Theorem~4.1]{TiwPeriod}. Arithmetic descent of a division point is a separate question.

\subsection{Individual cusp classes and integral Cartan correspondences}
Complete fibres behave differently from individual cusps. The base function preceding Theorem A only compares two base values; it says nothing about a difference between two cusps over \emph{one} value. Burrin \cite{Burrin} connects rationality of Rademacher symbols with the Manin--Drinfeld property for a Fuchsian group. Banerjee and Merel \cite{BMHeis} exhibit cuspidal nontorsion on the Heisenberg covering of the Fermat curve. In the triangular setting one can ask for more than one nontorsion class: a full cuspidal lattice can have a Galois action that makes it enough to test a single difference.

The following statement uses the period enclosure of Theorem~\ref{thm:individual-period}.
\begin{introtheorem}[The five parabolic cusps; Theorem~\ref{thm:fivecusps}]
Let $K=\Q(\sqrt5)$, $\alpha=(\sqrt5-1)/2$, and let $Z$ be the genus-five nonsplit Cartan-normalizer curve for $\Delta(2,5,\infty)$ at the marked prime $(11,\alpha-3)$, with the arithmetic marking of \S\ref{sec:C1C2}. If $\Sigma$ consists of its five parabolic cusps and $L=K(\zeta_{11}+\zeta_{11}^{-1})$, then
\[
 \mathrm{AJ}:\Div^0(\Sigma)\hookrightarrow J(Z)(L)
\]
has free image of rank four. Every nonzero degree-zero cusp divisor in this lattice has nontorsion class.
\end{introtheorem}

The cusps form a regular orbit under $\Gal(L/K)\simeq C_5$, and the rational augmentation representation of this orbit is irreducible. It therefore suffices to prove nontorsion of a single nonzero image of a cusp difference. The proof tests $D=x_1-x_2$ for two specified cusps. The integral character correspondence $E_{\rm char}$ sends $[D]$ to $660[D]$ in a descended principal-series abelian surface. The compact three-branch character calculation gives the dimension of this surface, and the arithmetic marking identifies the same factor at the two good reductions. The cusp orbit gives trace zero; Frobenius on the surface over residue fields of sizes $9$ and $31$ shows that if $660[D]$ is torsion, its order divides $341$. In particular the order of $[D]$ would divide $225\,060$.

For the other half of the proof let $\eta_D$ be the normalized differential of the third kind, and use the punctured lift of the primitive cycle $\gamma$ specified in \S\ref{subsec:individual}. This lift is a cycle in the complement of the cusps representing the given compact homology class. If $n[D]=0$, then $n(2\pi i)^{-1}\int_\gamma\eta_D$ is integral. The numerical input from Theorem~\ref{thm:individual-period} is the following enclosure:
\[
 -0.04867286\ \le (2\pi i)^{-1}\int_\gamma\eta_D\ \le -0.04867269 .
\]
Multiplying by $225\,060$ gives an interval containing no integer. The enclosure alone does not prove that this period is irrational. Under the torsion hypothesis, however, the arithmetic bound forces its denominator to divide $225\,060$, which the scaled interval excludes. Conversely, the reductions alone do not prove nontorsion. Together they give a nonzero rational Abel--Jacobi map on the irreducible augmentation representation and hence injectivity on the lattice.

The multiplier $660$ suffices for this proof, but a smaller integral multiple of the same projector exists. More generally, the normalized double-coset order at a nonsplit prime level has a natural sum over all rational lines of their root groups. Let $e_{\rm pr}$ be the projector on the nontrivial principal-series summand of the sheet module, including the exceptional principal-series constituents when present.

\begin{introproposition}[Integral principal-series projector; Theorems~\ref{thm:detector-general} and~\ref{thm:detector-optimal}]
In the prime-level setting of \S\ref{compact-occurrence-and-integral-orbital-correspondences}, with residue characteristic $p\ge5$, geometric group $\PSL_2(\F_Q)$ or $\PGL_2(\F_Q)$ and nonsplit normalizer quotient, one half the sum of the root-group operators is an integral normalized orbital cycle. If $Q\equiv3\pmod4$, its action on the Jacobian is $Qe_{\rm pr}$. If in addition $e_{\rm pr}\ne0$ on sheets and every nontrivial sheet constituent occurs in compact homology, $Q$ is the least positive integer $c$ for which $ce_{\rm pr}$ is realized by an integral combination of normalized orbitals.
\end{introproposition}

The half-sum is integral because off the diagonal the root-group counts are even. Character averages give its action on the principal-series summand and, when $Q\equiv1\pmod4$, an additional Steinberg term. Under the occurrence hypothesis, compact homology detects the sheet action up to the constant block; comparing diagonal and off-diagonal integral entries gives the least positive integral multiplier of the projector. The occurrence estimates use invariants under the actual cyclic parabolic inertia, not under the full root group. On the marked genus-five curve the explicit orbital calculation of \S\ref{sec:C3} gives a descended multiple with scalar $11$ and sharpens the conditional torsion bound to $3751$ (Corollary~\ref{cor:C3-bound}). Neither this sharper bound nor the general optimality theorem is needed for Theorem E.

The free cusp lattice coexists on the quadratic pullback of $Z$ with the order-$11$ complete-fibre class. The involution interchanges the two parabolic fibres. Antisymmetrizing an absolute period representative gives an annihilator in the involution algebra independent of the chosen lift; the quotient is isogenous to the dimension-$13$ Prym (Corollary~\ref{cor:involution-annihilator}). The exceptional norm maps in Subsection~\ref{subsec:anti-invariant-periods} give a six-dimensional quotient of the same prime-level Jacobian retaining the order-$11$ class. A support is a set of factors whose sum contains a representative of the period coset. A least support must be contained in every support. Its existence requires a further integral argument, treated in \cite[Theorem~1.6]{TiwPeriod}.

\subsection{Hypergeometric realizations and the exceptional level-eleven factors}
Darmon \cite{D00} uses rigid local systems and hypergeometric abelian varieties to study generalized Fermat equations. The models of Tautz, Top and Verberkmoes (TTV) \cite{TTVorig}, Archinard's construction \cite{Archinard}, and the Frey models assembled by Chen and Koutsianas \cite{CKsurvey} supply concrete settings for the level constructions. For a broader account of the modular approach to generalized Fermat equations and its arithmetic background, see the proceedings volume \cite{BennettEtAl26}. For the integral rank-two monodromy and marked covers at the primes above $11$, see \cite[Proposition~1.2 and Theorem~1.4]{TTVms} and \cite[\S5, especially Proposition~5.3]{DGms}. The minus TTV system is related to a faithful Hecke system by $s=4T(1-T)$; the distinguished real constituent of the Darmon--Gassner family realizes the index-two triangle subgroup $\Delta(r,r,\infty)$ and has only one parabolic base value. The latter does not satisfy the two-parabolic hypothesis. The level-$11$ Jacobians below are Jacobians of \emph{fixed covers} of the parameter line, not fibres of the varying Frey Jacobian.

Let $K,\alpha$ and $\mathfrak p=(11,\alpha-3)$ be as above and $K'=K(\sqrt{-11})$. The split Cartan-normalizer cover $Y_s/K$ of genus $21$ parametrizes unordered pairs of distinct lines in the $\mathfrak p$-torsion of the family
\begin{equation}\label{eq:frey}
 C_5^-(T):\quad Y^2=X^5-5X^3+5X+2-4T,
 \qquad T\in\PP^1\setminus\{0,1,\infty\}.
\end{equation}
The two nonconjugate exceptional $A_5$ subgroups of the geometric group give conjugate degree-six maps $f_i:(Y_s)_{K'}\to W_i$ with $g(W_i)=4$. Put $J_s=J(Y_s)$, $J_i=J(W_i)$, $j_i=f_i^*$, and let $D_t$ be the reduced fibre over $T=t$ for $t=0,1$.

\begin{introproposition}[Intersection and polarization; Theorems~\ref{thm:intersection} and~\ref{thm:pol}]
Over $\bar K$ the two images satisfy
\[
 j_1J_1\cap j_2J_2=\langle[D_0-D_1]\rangle\simeq\Z/11\Z.
\]
Their eight-dimensional sum $B$ descends to $K$. The conjugate factors give it as the quotient of $\Res_{K'/K}J_1$ by a subgroup of order $11$ with the quadratic sign of $K'/K$, not the action on $\mu_{11}$. The restricted polarization has type $(1^4,3,33^3)$ and $B$ admits a Rosati-symmetric $\Z[\sqrt3]$-action.
\end{introproposition}

The unique cusps on the $W_i$ above the marked values pull back to the reduced fibres of $Y_s$. To determine the entire intersection, the norm identities first bound it by the incidence calculation of Lemma~\ref{lem:n}; the invariant Picard calculation then leaves precisely the cuspidal subgroup. Although this subgroup is constant in $J_s$, the kernel of addition on the two conjugate factors has the sign action. Relative to the product principal polarization, the pullback of the restricted polarization along the addition map has diagonal blocks $[6]$ and off-diagonal blocks $n,n^t$, with $nn^t=[3]$. Quotienting by the isotropic cyclic cuspidal subgroup changes the polarization at $11$ and leaves its $3$-primary part unchanged. These fixed-level results use the exceptional subgroups and their geometry, rather than Theorem B.

\subsection{Organization and reading of the article}
There are two routes through the paper. For the general tower theorem and the prime-square results, Sections~\ref{cuspidal-inertia-and-prime-power-torsion} and~\ref{sec:incidence-general} suffice once their hypotheses on the marked system are given. The arithmetic Frey realizations in Sections~\ref{sec:frey-families}--\ref{sec:covers} supply particular marked examples, not hypotheses of the general proofs. The saturation argument uses the cusp orders from the tower theorem and does not depend on the computations at $121$. The congruence theorem uses a separate characteristic-zero occurrence argument at level $p^2$, and the relative splitting uses the prime-field calculation of reduced cusp lifts.

For the marked arithmetic results on exceptional intersections and polarizations, the marked covers of \S\ref{sec:covers}, the cusp relations of \S\ref{sec:cusps}, and the incidence and norm identities suffice before Sections~\ref{sec:intersection}--\ref{sec:pol}; no tower computation enters. The individual cusp theorem uses the period and marking of \S\ref{sec:individual-periods}, the arithmetic calculation in \S\ref{sec:C1C2} and its appendix, and the analytic supplement. The general prime-level orbital theory in \S\ref{compact-occurrence-and-integral-orbital-correspondences} is independent of that period calculation. The quadratic comparison in \S\ref{sec:quadratic-comparison} brings the fixed-level cuspidal results together.

\par\medskip
\begingroup
\makeatletter
% Permit page breaks between contents entries, rather than between whole parts.
\patchcmd{\@tocline}{\par\nobreak}{\par\penalty0}{}{\PackageWarning{contents}{Page-break patch not applied}}
\renewcommand{\l@section}{\@tocline{1}{2pt}{1pc}{}{\bfseries}}
\renewcommand{\l@subsection}{\@tocline{2}{0pt}{2pc}{4pc}{}}
\renewcommand{\l@subsubsection}{\@tocline{3}{0pt}{3pc}{5pc}{}}
\makeatother
\setcounter{tocdepth}{1}
\small\tableofcontents
\setcounter{tocdepth}{3}
\endgroup
\medskip
\section{Frey Jacobians and cyclic covers}\label{sec:frey-families}
The cyclic cover below compares the Frey families through their
quotients and their character spaces. A rank-two system from the
real multiplication (RM) gives, after choosing its integral lattice and
a coefficient place, the marked level covers used in
Section~\ref{sec:covers}. A fibre of the Frey family supplies the
torsion on which the level is imposed. The Jacobian considered
below is that of the resulting cover of the parameter line.
The general tower and prime-square theorems start with a marked
system satisfying their stated image and inertia hypotheses.

\subsection{Dickson polynomials and the cyclic curve}
For an odd prime $r$ write $d=(r-1)/2$ and define the Dickson polynomials by
\[
D_0(X,Z)=2,\quad D_1(X,Z)=X,\quad D_n(X,Z)=XD_{n-1}(X,Z)-ZD_{n-2}(X,Z).
\]
They satisfy
\[
D_r(u+Z/u,Z)=u^r+(Z/u)^r,\qquad D_r(kX,k^2Z)=k^rD_r(X,Z).
\]
Thus $D_r(X):=D_r(X,1)=2T_r(X/2)$; in particular
\[
D_5(X,Z)=X^5-5ZX^3+5Z^2X,\quad
D_7(X,Z)=X^7-7ZX^5+14Z^2X^3-7Z^3X.
\]
These identities and the common polynomial family are known, including in the conductor literature \cite{BCDF1,CVconductor}.

Consider the generalized Legendre curve
\begin{equation}\label{eq:glc}
\G_T:\quad w^{2r}=x(1-x)^{2r-1}(1-Tx),\qquad T\notin\{0,1,\infty\}.
\end{equation}
Its four total branch exponents are coprime to $2r$, so $g(\G_T)=2r-1$. The substitutions
\[
u=\frac{w}{1-x},\qquad v=2Tx-1-u^{2r}
\]
identify its smooth projective model with
\begin{equation}\label{eq:hmodel}
\cH_T:\quad v^2=u^{4r}+(2-4T)u^{2r}+1,\qquad
x=\frac{v+1+u^{2r}}{2T},\quad w=u(1-x).
\end{equation}
The equations are mutually inverse function-field substitutions, not only a matching of periods.

\begin{proposition}[The two degree-four quotients]\label{prop:quot}
There are degree-four maps of smooth projective curves over $\Q(T)$,
\[
q_-:(u,v)\mapsto\left(u^2+u^{-2},\frac v{u^r}\right),\qquad
q_+:(u,v)\mapsto\left(u^2+u^{-2},\frac{(u+u^{-1})v}{u^r}\right),
\]
with respective genus-$d$ targets
\begin{align*}
C_r^-(T):&\quad Y^2=D_r(X)+2-4T,\\
C_r^+(T):&\quad Y^2=(X+2)(D_r(X)+2-4T).
\end{align*}
\end{proposition}
\begin{proof}
Since $D_r(u^2+u^{-2})=u^{2r}+u^{-2r}$, both equations follow from \eqref{eq:hmodel}. On $\cH_T$ put
\[
\iota(u,v)=(u^{-1},v/u^{2r}),\quad a_-(u,v)=(-u,-v),\quad a_+(u,v)=(-u,v).
\]
The appropriate $a_\pm$ and $\iota$ generate a Klein four group that fixes $(X,Y_\pm)$. Conversely $u^4-Xu^2+1=0$, and $v$ is recovered from $u,Y_\pm$, so the extension has degree exactly four. The target degrees in $X$ give genus $d$. For the two successive quotients see \cite{CK,GP}.
\end{proof}

\subsection{Primitive and old cyclic characters}
Let $J_{\mathcal H}=\J(\cH_T)$ and $\rho(u,v)=(\zeta_{2r}u,v)$. On $\omega_e=u^{e-1}du/v$, $1\le e\le2r-1$,
\[
\rho^*\omega_e=\zeta_{2r}^{e}\omega_e,\qquad \iota^*\omega_e=-\omega_{2r-e}.
\]
Direct pullback gives
\begin{align}
q_-^*(X^j\,dX/Y)&=2(u^2+u^{-2})^j(u^{r+1}-u^{r-3})\,du/v,\label{eq:pullminus}\\
q_+^*(X^j\,dX/Y)&=2(u^2+u^{-2})^j(u^r-u^{r-2})\,du/v.\label{eq:pullplus}
\end{align}
The minus quotient uses the odd primitive characters of exact order $2r$ (excluding $e=r$); the plus quotient uses the even nonzero characters of exact order $r$. The remaining order-two character gives an elliptic factor. The quotient differential subspaces need not individually be invariant under $\rho$; RM descends through symmetric deck correspondences.

The rational central idempotents
\[
e_2=\frac1r\sum_{j=0}^{r-1}\rho^{2j},\quad e_r=\frac{1+\rho^r}{2},\quad e_{2r}=1-e_2-e_r
\]
select exact character orders $2,r,2r$. The quotient projectors satisfy
\begin{equation}\label{eq:projectors}
\frac14q_-^*q_{-*}=e_{2r}\frac{1+\iota}{2},\qquad
\frac14q_+^*q_{+*}=e_r\frac{1+\iota}{2}.
\end{equation}
The image of the order-$2$ projection is an elliptic factor $J(E_T)$ of the cyclic-cover Jacobian, where $E_T: v^2=u_0^4+(2-4T)u_0^2+1$ with $u_0=u^r$. Writing $A_\pm=\J(C_r^\pm)$ and $B_\pm$ for the complementary factors, one obtains
\[
J_{\mathcal H}\sim_{\Q(T)}\J(E_T)\times A_-\times B_-\times A_+\times B_+,\qquad
\im(e_{2r})\sim A_-\times B_-.
\]
Over $\Q(\zeta_r)(T)$, $B_\pm\sim A_\pm$, separately. The elliptic curve $E_T$ here is distinct from the fixed genus-one Hecke Borel curve denoted $E$ below. Neither comparison identifies $A_-$ with $A_+$. The rational projectors need not give an integral direct sum at primes dividing $2r$; $q_{\pm*}q_\pm^*=[4]$ controls only the corresponding quotient image at primes away from $2$.

\begin{table}[ht]\centering\small
\caption{Dimensions of the common generalized Legendre factors.}
\begin{tabular}{@{}rrrrrr@{}}\toprule
$r$ & $g(\G_T)$ & $g(C_r^\pm)$ & primitive order-$2r$ & order-$r$ & order-$2$\\\midrule
3&5&1&2&2&1\\5&9&2&4&4&1\\7&13&3&6&6&1\\11&21&5&10&10&1\\\bottomrule
\end{tabular}
\end{table}

To compare the two projectors, it is helpful to distinguish the eigenspaces of the first involution from the orbits of characters under the second. On $\omega_e$ the involution $a_-$ acts by $(-1)^{e-1}$, while $a_+$ acts by $(-1)^e$. The inversion $\iota$ then pairs $e$ with $2r-e$, and its action on the remaining odd index $r$ is $-1$. Thus both quotients admit an action of the same abstract field $K_r=\Q(\zeta_r+\zeta_r^{-1})$ by symmetric rotation correspondences, but their quotient Jacobians occupy different rational subspaces of the cyclic homology. The order-$r$ characters occur in the quotient by $\rho^r$; the exact order-$2r$ characters do not. The term \emph{old} here refers only to the cyclic-cover character decomposition, not to an old subspace in the theory of modular forms. In genus two the common cyclic Jacobian has dimension nine: the primitive and order-five parts have dimension four each, and each genus-two factor requires the further inversion quotient.

\subsection{Specialization and the five Frey models}
Throughout these comparisons we use smooth specializations, with $abc\ne0$ for the indicated Fermat triples and all displayed denominators and twist parameters nonzero. Exceptional fibres are not included in these isomorphisms.
\smallskip\noindent\emph{The two models of signature $(\ell,\ell,r)$.}
For $C:Y^2=F(X)$ write $C^{[e]}:W^2=eF(X)$. Let $a^\ell+b^\ell=c^r\ne0$ and $T_0=a^\ell/c^r$. Then the minus and plus Frey equations in Chen--Koutsianas's Tables 1.1--1.2 are, respectively,
\[
Y^2=D_r(X,c^2)-2(a^\ell-b^\ell),\quad
Y^2=(X+2c)\{D_r(X,c^2)-2(a^\ell-b^\ell)\}.
\]
The exact field-$\Q$ comparison is
\begin{equation}\label{eq:twisttables}
C_r^-(a,b,c)\simeq_\Q C_r^-(T_0)^{[c]},\qquad
C_r^+(a,b,c)\simeq_\Q C_r^+(T_0),
\end{equation}
with the indicated coordinate scales and transported RM labels: the substitutions are $X=cX_0$ and $Y=c^dY_0$ for the twisted minus equation, and $X=cX_0$ and $Y=c^{d+1}Y_0$ for the plus equation. The first relation induces a scalar quadratic character $\chi_c$ on residual representations at $\lambda\mid\ell$. For these Frey constructions see \cite{CKsurvey,CK}.

\smallskip\noindent\emph{Kraus's model and the rational three-point model.}
Chen--Koutsianas \cite[Table~1.3]{CKsurvey} give the Kraus family for signature $(r,r,\ell)$:
\[
C_r(a,b):Y^2=D_r(X,-ab)+b^r-a^r,\quad S=a^r+b^r\ne0.
\]
For $\eta^2=-ab$, $T_\eta=\frac12-(b^r-a^r)/(4\eta^r)$ one has
\[
C_r(a,b)\simeq_{\Q(\eta)} C_r^-(T_\eta)^{[\eta]},
\]
and the twist becomes trivial after adjoining a square root of the twist parameter (which may already lie in the field). Over the rational parameter line the family of Billerey, Chen, Dieulefait and Freitas (BCDF) \cite{BCDF1} is
\begin{equation}\label{eq:BCDFfamily}
q=t(1-t),\qquad C'_{r,B}(t):Y^2=D_r(X,-q)+q^d(2t-1).
\end{equation}
With $t_0=a^r/S$ and $k=(ab)^d/S$, the exact identity
\[
F_B(-kU,t_0)=(-k)^r\{D_r(U,-ab)+b^r-a^r\}
\]
gives $C'_{r,B}(t_0)\simeq_\Q C_r(a,b)^{[-k]}$, with $X=-kU$ and the corresponding $d$-th power scale on the ordinate. This is compatible with BCDF's geometric RM descent \cite{BCDF1}.

\begin{remark}[The sign in Table 1.4]\label{rem:sign}
The polynomial in Table 1.4 of Chen--Koutsianas is
\[
F_S(X,t)=D_r(X,-q)-q^d(2t-1)=F_B(X,1-t).
\]
At fixed $t$, $F_B(-X,t)=-F_S(X,t)$, so one additionally needs $X\mapsto-X$ and a $[-1]$ quadratic twist. The comparison of the Darmon quotient with the BCDF model uses the BCDF sign and the RM-embedding exchange described below. An arithmetic character cannot be discarded when passing from one convention to the other.
\end{remark}

\smallskip\noindent\emph{Signature $(2,r,\ell)$.}
Chen--Koutsianas \cite[Table~1.5]{CKsurvey} give $C_{2,r}(a,b):Y^2=D_r(X,-b)+2a$ with $a^2+b^r=c^\ell$. After adjoining $\eta^2=-b$ it becomes a twisted minus quotient. Its rational three-point model is
\[
H_{2,r}(t):Y^2=D_r(X,t(t-1))+2t^{d+1}(t-1)^d.
\]
For $t_0=a^2/(a^2+b^r)$ and $\nu=(-1)^dab^d/(a^2+b^r)$,
\[
H_{2,r}(t_0)\simeq_\Q C_{2,r}(a,b)^{[\nu]}.
\]
For general coefficients $Aa^2+Bb^r=Cc^\ell$, the model is
\[
Y^2=D_r(X,-ABb)+2A^{d+1}B^da,
\]
subject to its stated primitivity and modularity hypotheses \cite{ChV,CKV}. The geometric quotient formula does not establish modularity in general for $r=5$.

\smallskip\noindent\emph{The common two-parameter family.}
All the odd-degree models occur in
\begin{equation}\label{eq:twoparam}
\mathcal C(z,s):\qquad Y^2=D_r(X,z)+s,\qquad \Delta_0=s^2-4z^r.
\end{equation}
For the conductors of this family see \cite{CVconductor}. The plus model in Table~1.2 of Chen and Koutsianas \cite{CKsurvey} is an even-degree variant, not literally a member of \eqref{eq:twoparam}. If $\eta^2=z\ne0$,
\[
\mathcal C(z,s)\simeq C_r^-\left(\frac{2-s/\eta^r}{4}\right)^{[\eta]}
\]
over the specified extension. On $zs\Delta_0\ne0$, set
\begin{equation}\label{eq:tau}
\tau=\frac{s^2}{\Delta_0},\qquad \nu=\frac{2sz^d}{\Delta_0};\qquad
\tau(\tau-1)=\nu^2z,\quad 2\tau^{d+1}(\tau-1)^d=\nu^rs.
\end{equation}
Then $H_{2,r}(\tau)\simeq_{\Q(z,s)}\mathcal C(z,s)^{[\nu]}$, by a rational change of coordinates for the twisted family. On rational specializations in this open locus the change is defined over $\Q$. For the minus $C_r^-(T)$ let $s_T=4T(1-T)$; then
\begin{equation}\label{eq:hecke-tau}
\tau=1-\frac1{s_T},\qquad \nu=\frac{2T-1}{s_T},\qquad
H_{2,r}(\tau)\simeq C_r^-(T)^{[\nu]}.
\end{equation}
The variable quadratic twist changes the linear representation by a parameter-dependent quadratic character and leaves its projectivization unchanged.

The following table collects the comparisons on the locus where all the indicated models and changes of coordinates are defined. Its field column concerns the comparison of curves, not the assertion that the real multiplication is defined over that field.
\begin{table}[ht]\centering\small
\begin{tabularx}{\linewidth}{@{}l l X X@{}}\toprule
Table & Signature & Comparison & Field and twist\\\midrule
1.1 & $(\ell,\ell,r)$ & $C_r^-(T_0)$ & $\Q$, twist by $c$\\
1.2 & $(\ell,\ell,r)$ & $C_r^+(T_0)$ & $\Q$, no twist\\
1.3 & $(r,r,\ell)$ & Kraus model and $C_r^-(T_\eta)$ & $\Q(\eta)$, $\eta^2=-ab$, twist by $\eta$\\
1.4 & $(r,r,\ell)$ & $C'_{r,B}(1-t)$; at $t_0$ the BCDF model is a twist of the Kraus model & $\Q$ for parameter reversal and the Kraus twist $[-k]$; at fixed $t$ the sign comparison uses $[-1]$\\
1.5 & $(2,r,\ell)$ & $H_{2,r}(t_0)$ from $C_{2,r}(a,b)$ & $\Q$, twist by $\nu$ in the direction of $H_{2,r}$\\\bottomrule
\end{tabularx}
\caption{The five Frey models of Chen--Koutsianas. The parameters in each row are those defined for its signature.}
\end{table}

For Chen--Koutsianas \cite[Table~1.5]{CKsurvey}, the relation with the minus factor can be read from \eqref{eq:twoparam} after adjoining $\eta^2=-b$: its parameter is $(1-a/\eta^r)/2$ and its twist is $[\eta]$. This comparison of curves over an extension does not by itself give the arithmetic RM action on the model over the rational line. For descent for the specified family and its general-coefficient version see \cite{CKV}. A parameter permutation moves the marked generators; a scalar twist multiplies the linear representation by a character. Only the latter disappears automatically on passage to projective space.

\section{Hypergeometric monodromy and triangle groups}\label{sec:monodromy}
The cyclic character decomposition gives rank-two systems. We now distinguish the real projective groups from the integral representations that define the level covers. The distinction is needed for the marked arithmetic reductions in Section~\ref{sec:covers}: equality of real projective monodromy does not by itself identify the integral lattice or the arithmetic model.

\subsection{Rank-two systems and arithmetic normalization}
For the generalized Legendre curve $w^N=x^i(1-x)^j(1-Tx)^k$, the parameters in Euler's integral are $(k/N,1-i/N;2-(i+j)/N)$, accompanied by deck-character conjugation \cite{DFLST,GP}. Put $a_m=1/2-m/r$ for $1\le m\le d$. In the table, $k$ indexes the plus systems and ranges from $1$ to $d$. The relevant projective systems are:
\begin{table}[ht]\centering\small
\caption{Hypergeometric representatives, with exponent differences read up to sign and integer shift.}
\begin{tabularx}{\textwidth}{@{}l l X@{}}\toprule
System & ${}_2F_1(a,b;c)$ & Differences at $(0,1,\infty)$\\\midrule
Minus $m$ & $(a_m,1-a_m;1;T)$ & $(0,0,2m/r)$\\
Descended minus $m$ & $(\frac14-\frac m{2r},\frac14+\frac m{2r};1;s)$ & $(0,1/2,m/r)$\\
Plus $k$ & $(k/r,1-k/r;1;T)$ & $(0,0,1-2k/r)$\\
BCDF $m$ & $(a_m,a_m;1-m/r;t)$ & $(m/r,m/r,0)$\\\bottomrule
\end{tabularx}
\end{table}

The motivic objects $H_2^\pm$ of Golfieri Madriaga--Pacetti are already realized by Euler curves, and their appendix identifies the appropriate plus/minus hyperelliptic factors with twists \cite{GP}. The general arithmetic normalization of rank-two hypergeometric motives uses additional Jacobi/Kummer factors and coefficient-field descent \cite{GPRV}; equality of projective Gauss equations does not justify equality of Tate lattices or arithmetic traces. In the indexing below the discrete indices are $m=1$ for the minus system and $k=d$ for the plus system. The plus and minus systems use different characters, and changing the coefficient embedding can change discreteness.

\begin{table}[ht]\centering\small
\caption{Parameters at the indicated real embeddings.}
\begin{tabularx}{\textwidth}{@{}r l l l X@{}}\toprule
$r$ & minus $a_m$ (in increasing $m$) & plus $k/r$ & Hecke $(a,b;1)$ & BCDF $(a,b;c)$\\\midrule
3&$1/6$&$1/3$&$(1/12,5/12;1)$&$(1/6,1/6;2/3)$\\
5&$3/10,1/10$&$2/5$&$(3/20,7/20;1)$&$(3/10,3/10;4/5)$\\
7&$5/14,3/14,1/14$&$3/7$&$(5/28,9/28;1)$&$(5/14,5/14;6/7)$\\
11&$9/22,7/22,5/22,3/22,1/22$&$5/11$&$(9/44,13/44;1)$&$(9/22,9/22;10/11)$\\\bottomrule
\end{tabularx}
\end{table}

The comparable $H^-_{3,d}$ motives and $(2,p,r)$ motives in \cite{GP} have the appropriate rigid projective classes after choosing an embedding and a cusp coordinate. This identification does not by itself give the motives the same arithmetic normalization as those of the twisted Frey Jacobians. This distinction remains central in the finite-level discussion.

\subsection{The real projective images}

The local determinant-one normalization uses
\begin{equation}\label{eq:UV}
U=\begin{pmatrix}1&1\\0&1\end{pmatrix},\quad
V_c=\begin{pmatrix}1&0\\-c&1\end{pmatrix},\quad
W_c=(UV_c)^{-1}.
\end{equation}
The traces are $\tr(UV_c)=2-c$ and $\tr[U,V_c]=2+c^2$. Here $c^-_m=2+2\cos(2\pi m/r)$ and $c_k^+=2-2\cos(2\pi k/r)$. The relevant trace field is $K_r=\Q(\zeta_r+\zeta_r^{-1})$ and $\lambda_r=2\cos(\pi/r)\in K_r$ has its distinguished positive value.

\begin{proposition}[Projective images for four primes]\label{prop:images}
For $r=3,5,7,11$ the minus constituent $m=1$ has image $\Delta(2,r,\infty)$ but is nonfaithful on the original $(\infty,\infty,r)$ source; the plus constituent $k=d$ faithfully uniformizes $\Delta(r,\infty,\infty)$; and the distinguished BCDF constituent faithfully uniformizes $\Delta(r,r,\infty)$, an index-two Hecke subgroup. The remaining real constituents of these specified systems are nondiscrete. A Kraus-ratio finite-index pullback preserves discreteness or nondiscreteness.
\end{proposition}
\begin{proof}
For minus $m=1$, $c_1^-=\lambda_r^2$. A diagonal conjugation of $U,V_{\lambda_r^2}$ yields the translation $T_\lambda=\bigl(\begin{smallmatrix}1&\lambda_r\\0&1\end{smallmatrix}\bigr)$ and $ST_\lambda S^{-1}$, where $S=\bigl(\begin{smallmatrix}0&-1\\1&0\end{smallmatrix}\bigr)$. Their projective product is $(T_\lambda S)^2$; as $T_\lambda S$ has odd order $r$, its square generates the same finite cyclic group and the actual image contains the full Hecke group. The Gauss quadratic transformation
\begin{equation}\label{eq:quadHG}
{}_2F_1(a,1-a;1;T)
={}_2F_1\left(\frac a2,\frac{1-a}{2};1;4T(1-T)\right)
\end{equation}
holds near $T=0$ and identifies the descended faithful Hecke Schwarz structure. For plus $k=d$ the angles $(0,0,\pi/r)$ give a faithful positive $\Delta(r,\infty,\infty)$ realization. The BCDF family's index-two orbifold cover is described below. The trace polynomials in \eqref{eq:witness}, used at the indices in Table~\ref{tab:traces}, take values in $(-2,2)$ and have a real conjugate outside $[-2,2]$. A finite-order elliptic element would have trace a sum of inverse roots of unity, whose real conjugates are all in $[-2,2]$. Hence these words are infinite-order elliptic, ruling out discreteness. For the BCDF family the same conclusion follows by finite index in the conjugate Hecke images: a finite extension of a discrete subgroup of $\PSL_2(\R)$ is discrete. Finite-index pullback preserves this argument. Appendix~\ref{app:intervals} gives rational intervals for the trace test.
\end{proof}

The trace polynomials used in the proof are
\begin{align}\label{eq:witness}
F_1(c)&=\tr(U^2V_c)=2-2c,\nonumber\\
F_2(c)&=\tr(U^2V_cUV_c)=2c^2-6c+2,\\
F_3(c)&=\tr(U^2V_cUV_cUV_c)=-2c^3+10c^2-12c+2.\nonumber
\end{align}
\begin{table}[ht]\centering\small
\caption{Trace polynomials for the nondistinguished real embeddings.}\label{tab:traces}
\begin{tabular}{@{}rll@{}}\toprule
$r$ & minus: $m\mapsto F_j$ & plus: $k\mapsto F_j$\\\midrule
3&none&none\\
5&$2\mapsto F_1$&$1\mapsto F_1$\\
7&$2,3\mapsto F_1$&$1\mapsto F_1,\ 2\mapsto F_2$\\
11&$2\mapsto F_2;\ 3,4,5\mapsto F_1$&$1,2\mapsto F_1;\ 3\mapsto F_2;\ 4\mapsto F_3$\\\bottomrule
\end{tabular}
\end{table}

\subsection{The two quadratic changes of parameter}
For the minus family the descended Hecke system is related to the Hecke parameter by
\begin{equation}\label{eq:sT}
s_T=4T(1-T).
\end{equation}
The map on coarse parameter lines is ramified at $T=\infty$ over the Hecke point of order $r$. Since $r$ is odd, the source orbifold of signature $(\infty,\infty,r)$ does not cover the target orbifold with these stabilizers. The calculation with the two parabolics identifies the full Hecke image but not a faithful representation of the source. In contrast the BCDF coordinate $t$ satisfies
\begin{equation}\label{eq:sD}
s_D=\frac1{4t(1-t)}.
\end{equation}
The two order-$r$ points $t=0,1$ are unramified over one Hecke order-$r$ point, $t=1/2$ removes the order-two stabilizer, and $t=\infty$ has doubled cusp width. Hence this is an index-two orbifold inclusion
\[
\Delta(r,r,\infty)\subset\Delta(2,r,\infty).
\]
For a positive product-one lift choose
\begin{equation}\label{eq:endmatrix}
A=\begin{pmatrix}0&-1\\1&-\lambda_r\end{pmatrix},\quad
P=T_{\lambda_r}^{2}=\begin{pmatrix}1&2\lambda_r\\0&1\end{pmatrix},\quad
B=A^{-1}P^{-1}.
\end{equation}
The traces $(\tr A,\tr B,\tr P)=(-\lambda_r,\lambda_r,2)$ and $ABP=I$ retain the ordered peripheral marking. The cusp at infinity in the latter comparison refers to the BCDF parameter $t$, not to the Hecke parameter $s_D$. In both formulas the parabolic value on the Hecke line is zero and the point of order $r$ is at infinity.

\subsection{The Kraus ratio and the quadratic signature}
After the substitution $u=a/b$, the established BCDF parameter relation may be taken as $t=u^r/(1+u^r)$. The degree-$r$ covering kills the two finite stabilizers over $t=0,1$ and has $r$ cusp preimages. Its natural image is the kernel of
\[
C_r*C_r\longrightarrow C_r,\qquad A\longmapsto1,\ B\longmapsto-1,
\]
a torsion-free index-$r$ subgroup with signature $(0;\infty^r)$. For $r>3$ it is not a triangle group in this natural marking. The pullback of a BCDF level cover is thereby specified as a finite cover of the ratio line.

For Table 1.5, fixing a nonzero $b$ over $\C$ gives a scaled minus-family slice. This does not remove the arithmetic RM descent or modularity qualifications in \cite{CKV,CVconductor}. An isomorphism of complex one-parameter slices is weaker than an identification of arithmetic torsion-level covers attached to Frey specializations.

\subsection{Trace fields and split quaternion algebras}
For $r=3$ the groups are arithmetic, with $\Delta(2,3,\infty)=\PSL_2(\Z)$. For $r=5,7,11$, their invariant trace fields have degree greater than one and the cusped groups are nonarithmetic. The matrices in \eqref{eq:UV} exhibit a split invariant quaternion algebra $M_2(K_r)$; a unipotent prevents a division quaternion algebra. This does not make the coefficient-conjugate groups discrete. Cohen--Wolfart modular embeddings use precisely the real variation, including nondiscrete conjugates.

\subsection{The Cohen--Wolfart comparison in genus two}
A modular embedding of a Fuchsian group with trace field $K_r$ consists of an equivariant map from its uniformizing upper half-plane to the product of the upper half-planes for the real embeddings of $K_r$, with the uniformizing map as distinguished component. In the Hecke construction of Cohen--Wolfart \cite[\S6.1]{CW}, the other components come from conjugate period maps; their projective group need not be discrete. At $r=5$ the two Gauss systems in their Hecke example have parameters $(3/20,13/20;4/5)$ and $(1/20,11/20;3/5)$. The change $z=(1-s)^{-1}$ and gauge $u(s)=(1-s)^{-a}y(z)$ transform them into
\[
 (3/20,7/20;1),\qquad (1/20,9/20;1).
\]
These are the two descended TTV equations. Pulling them back by \eqref{eq:sT} recovers the corresponding TTV projective period maps. This comparison is with the Hecke example, not with the different $(5,\infty,\infty)$ example in \cite{CW}. A scalar gauge relating differential equations is not in general an identification of arithmetic representations.

The relation can be made algebraic for the specified Hecke family. Let
\begin{equation}\label{eq:CWcurve}
 X_z:\ y^{20}=x^7(1-x)^{17}(1-zx)^3 .
\end{equation}
The branch exponents $(7,17,3,13)$ are units modulo $20$. The genus is $19$ and the factors of exact character orders $2,4,5,10,20$ have dimensions $1,2,4,4,8$. We denote the last factor by $A_{20}$, with polarization restricted from $J(X_z)$. The dimension and isogeny with the fourth power of a surface are in Cohen--W\"ustholz \cite[pp.~98--99]{CWe}. This eight-dimensional factor and the abelian variety in Theorem~\ref{thm:intersection} belong to different Jacobians.

For clarity we recall the algebraic comparison of \cite{TTVms}. Work on the smooth base
\[
 \mathcal B=\Spec\Q[b,b^{-1},(b^{20}-1)^{-1}],
 \qquad z=b^{20},\quad T=\tfrac12(1-b^{-10}).
\]
In particular $z=(1-4T(1-T))^{-1}$. There is a composition of ramified double covers
\[
 X_z \xrightarrow{\pi} D_z \xrightarrow{q} C_5^-(T),\qquad
 D_z:\ W^2=Z(Z^{10}+2Z^5+z).
\]
For the first map put
\begin{align*}
 Z&=\frac{y^{14}}{x^5(1-x)^{12}(1-zx)^2},&
 U_0&=\frac{y^{10}}{x^3(1-x)^8(1-zx)^2},\\
 L_0&=\frac{y^5}{x(1-x)^4(1-zx)},&
 W&=\frac{Z^3(U_0+x)}{L_0}.
\end{align*}
The equation gives $Z^5U_0=1$ and $x^2-(1+zU_0^2)x+U_0^2=0$. Recovery of $y$ after adjoining $x$ gives the degree-two map. Put $Z=b^2v$ and $W=b^{11}w$ to obtain $w^2=v(v^{10}+(2-4T)v^5+1)$; the second map is $(v,w)\mapsto(v+v^{-1},w/v^3)$. The genera are $19,5,2$, and the degrees of the ramification divisors are $20,4$. The Jacobian pullbacks of these ramified double covers are embeddings. Consequently $i=(q\pi)^*$ embeds $A=J(C_5^-(T))$ on a saturated Betti lattice. Its holomorphic forms belong to the primitive characters of order $20$, so its image lies in $A_{20}$. Norm--pullback gives $i^\vee\lambda_{J(X_z)}i=4\lambda_A$, with restricted type $(4,4)$.

\begin{theorem}[Integral fourfold comparison, {\cite{TTVms}}]\label{thm:cw}
Over $\mathcal B_{\Q(\zeta_{20})}$, let $\rho$ be the Jacobian pullback by $y\mapsto\zeta_{20}y$ on \eqref{eq:CWcurve}. Then the map
\[
 A^4\longrightarrow A_{20},\qquad (a_j)_{j=0}^3\longmapsto\sum_{j=0}^3\rho^ji(a_j)
\]
is an isomorphism. Relative to the product principal polarization of $A^4$, the pulled-back restriction from $J(X_z)$ has matrix, with $\varphi=(1+\sqrt5)/2$ in the indicated TTV labelling,
\[
 \begin{pmatrix}
 4&0&2\varphi&0\\ 0&4&0&2\varphi\\ 2\varphi&0&4&0\\ 0&2\varphi&0&4
 \end{pmatrix},
 \qquad \operatorname{type}=(2,2,2,2,2,2,10,10).
\]
\end{theorem}
The full proof is given in \cite[\S4.5]{TTVms}. It uses the primitive character supports for the four translates, the norm correspondences giving the cross terms, and the intrinsic polarization degree of the primitive factor. The comparison of the last degree with the pulled-back degree gives integral index one. For the cyclic homology and related polarized dihedral factors see also \cite{WXY,LRR}. The decomposition is not orthogonal. Nor does the isomorphism assert an integral product of the primitive and old parts of $J(X_z)$.

The distinguished $r=5$ Darmon--Gassner constituent lies over the Hecke parameter \eqref{eq:sD}; the period comparison there uses the index-two orbifold inclusion. Curve-level comparisons with the normalized BCDF model after base extension are compatible with the quadratic transformations on the common period systems. The precise relation of the Darmon quotient to a twisted BCDF Jacobian, including RM labels and polarizations, is separate.

On the genus-five model put $\eta_k=v^k\,dv/w$ for $0\leq k\leq4$. Pullback from $C_5^-(T)$ gives
\[
 q^*(dX/Y)=\eta_3-\eta_1,\qquad q^*(X\,dX/Y)=\eta_4-\eta_0 .
\]
For the order-ten operation induced by $\rho^2$ the five forms have characters $7,1,5,9,3$, respectively. The four used by the two pullbacks lift to primitive order-$20$ characters; the unused label $5$ lifts to order four. The symmetric operation $\rho^{16}+\rho^4$ gives the TTV generator $\alpha$ on the embedded surface. The two mixed terms in Theorem~\ref{thm:cw} come from translation exponent differences $\pm2$. With the norm adjoint of $i$ one has $i^\dagger i=[4]$, $i^\dagger\rho^2i=2\varphi$, and zero at exponent differences one and three. The canonical form on the containing Jacobian is therefore not the product form on the four copies of $A$.

The primitive and old parts are rationally orthogonal, since their different sets of characters are closed under inversion. On the product the determinant over $K$ of the displayed four-by-four matrix is $(16-4\varphi^2)^2$, of norm $6400$. The rational homology of each TTV surface has rank two over $K$, so the polarization degree on the product is $6400^2$. In \cite{TTVms} comparison with the intrinsic primitive degree gives integral index one. This is an addition map of degree one, unlike Theorem~\ref{thm:intersection}; the finite index of the sum of primitive and old lattices in the full cyclic Jacobian is a separate issue.

\subsection{The Darmon quotient and the Kraus correspondence}
Write $J_D=J^-_{5,5}(3)$ and take the sign of $C'_{5,B}(t)$ in \eqref{eq:BCDFfamily}. In the notation of \cite[Theorem~3.2, Corollary~3.3 and Remark~3.4]{DGms}, put
\[
 b_D=-(5+\sqrt5)/2,\qquad A'=\J(C'_{5,B}(t))^{[b_D(1-t)]}.
\]
There are homomorphisms $\Psi:J_D\to A'$ and $\Xi:A'\to J_D$ over $K(t)$ with $\Xi\Psi=[20]$ and $\Psi\Xi=[20]$. More precisely $\Psi=[2]V'$ for an isomorphism $V':J_D\xrightarrow{\sim}A'$ defined over $K(t)$. Thus $\deg\Psi=16$, $\ker\Psi=J_D[2]$, and $\Psi$ gives integral comparisons away from $2$, including at $5$. The map $V'$ gives integral comparisons at every coefficient prime. Both maps exchange the real multiplication through the nontrivial automorphism of $K$; comparisons at a coefficient prime $\mathfrak l$ of the source use the conjugate prime on the BCDF side and retain the twist character.

Here the principal polarization $\lambda_{\mathrm{tr}}=(V')^\vee\lambda_{A'}V'$ on $J_D$ is a transported form. In these terms
\[
 \Psi^\vee\lambda_{A'}\Psi=4\lambda_{\mathrm{tr}},
 \qquad \lambda_q=\lambda_{\mathrm{tr}}\circ i_D(2-\alpha),
\]
where $i_D$ is the action on the Darmon quotient and $\lambda_q$ is its natural quotient polarization of type $(1,5)$. The degree calculation in \cite{DGms} uses the complementary elliptic factor with restricted polarization $[5]$: the resulting adjoint identity has degree $25$ on the target, and the quotient polarization is not replaced by a principal form in computing the degree. Neither the reverse identities alone nor the scale $4$ for the embedded TTV surface gives this conclusion.

The two normalizations in the last formula can be described using the genus-three curve in the construction of $J_D$. Let $J_{\rm aux}$ be its Jacobian, $\pi:J_{\rm aux}\to J_D$ the quotient by the old elliptic subvariety, and set $\mathsf a=\pi\lambda_{J_{\rm aux}}^{-1}\pi^\vee:J_D^\vee\to J_D$. The old elliptic factor is obtained by the injective pullback of a degree-five curve map, and its restriction is multiplication by five on the elliptic principal form. Thus the complementary embedding of $J_D^\vee$ meets it in the order-$25$ kernel of that restriction; $\mathsf a$ has degree $25$ and type $(1,5)$. In the coordinates before the scalar twists, \cite{DGms} writes the forward map as twice a homomorphism $V$ and obtains
\[
 V\mathsf a V^\vee\lambda_{\rm pre}=3+\alpha_{\rm pre} ,
\]
where $\lambda_{\rm pre}$ is the target genus-two Jacobian form and $\alpha_{\rm pre}$ is its symmetric real multiplication generator in the pre-twist coordinates. The endomorphism on the right has degree $N_{K/\Q}(3+\alpha)^2=25$, so $V$ has degree one. The same identity with $5\mathsf a^{-1}$ gives the relation with $2-\alpha$ for the natural quotient form. The final twist and the exchange of the RM embeddings are required to read this comparison on the BCDF side. This argument explains why the integral conclusion is stronger than the one obtainable from the two composites $[20]$ alone.

\section{Arithmetic level covers}\label{sec:covers}
The reduction of the integral lattice defines the level structures. We first fix their markings, then describe the intermediate quotients at the prime above $11$.

\subsection{Reduction of the real multiplication lattice}
Let $L$ be the rank-two RM geometric Betti lattice localized at a coefficient prime $\mathfrak l$ of $K_r$. For the minus matrices \eqref{eq:UV}, $U-I=E_{12}$ and $V_c-I=-cE_{21}$ with $c=c^-_m$ a unit at the split primes used in the minus comparison. The generated algebra is therefore $M_2(\mathcal O_{K_r,\mathfrak l})$. The corresponding plus, Hecke and BCDF constructions yield the same result locally at the primes considered here away from $2r$. A stable rank-two lattice for the full matrix order is locally homothetic to the standard free lattice over the discrete valuation ring.

This supplies the local identification between geometric RM torsion and standard triangle reduction. It does not determine a global free basis, a Pochhammer intersection form, or an integral splitting at primes dividing $2r$. Matching the ordered positive generators is additionally required to identify the Clark--Voight level rather than a curve with merely the same passport (the ordered cycle partitions of the branch permutations).

\subsection{Level terminology and markings}
Clark--Voight congruence kernels and Borel preimages are constructed from the invariant order of a faithful, positive triangle representation \cite{ClarkVoight}. At the split coefficient primes in the comparisons below, the local homothety identifies its projective reduction with the geometric RM reduction. Riemann existence then identifies the ordered marked complex covers. A different identification of trace-field generators can permute coefficient primes, and central signs affect linear branch orders. For the $r=5$ Darmon--Gassner family, a prime-label exchange is essential \cite{DGms}.

\paragraph{General congruence levels.}
For a hyperbolic triangle group $\Delta$ with invariant trace field $E_\Delta$, at an admissible split matrix order and level ideal $\mathfrak N$ the quaternionic construction gives a projective reduction $\rho_{\mathfrak N}$ into $\PGL_2(\mathcal O_{E_\Delta}/\mathfrak N)$. Write $G_{\mathfrak N}$ for its actual image. We call its kernel the principal projective congruence subgroup; at admissible odd prime levels this agrees with the principal level in the corresponding quaternionic construction. The preimages of the upper triangular and upper unipotent projective groups (intersected with $G_{\mathfrak N}$) define Borel and unipotent levels. At admissible prime levels these are the $X_0$ and $X_1$ constructions of Duque-Rosero and Voight \cite[\S3, (3.15)--(3.19)]{DuqueRoseroVoight}, extending the congruence theory of Clark--Voight \cite[\S5]{ClarkVoight}. In particular the existence of these congruence covers is not restricted to arithmetic triangle groups. The finite quotient construction is distinct from the arithmetic moduli identification of a particular Frey torsion system. At composite levels one must retain the actual image and projective scalar convention; a product of local full images cannot simply be assumed. We use the marked line and pair systems below, not an assertion that all these levels possess canonical Frey moduli interpretations.

\subsection{Three Borel covers at level 11}
The group $G=\PSL_2(\F_{11})$ has order $660$ and its line action has degree $12$. The three marked cases in \cite{TTVms,DGms} are as follows.
\begin{table}[ht]\centering\small
\caption{Three level-11 Borel covers; the genus in the last column is that of the projective regular cover, not a linear regular cover.}
\begin{tabular}{@{}l l l r r@{}}\toprule
Cover & Projective inertia & Borel passport & $g_B$ & $g_{\rm reg}$\\\midrule
Hecke & $(11,2,5)$ & $(11\,1;2^6;5^2 1^2)$&1&70\\
Minus TTV & $(11,11,5)$ & $(11\,1;11\,1;5^2 1^2)$&3&205\\
BCDF & $(5,5,11)$ & $(5^2 1^2;5^2 1^2;11\,1)$&2&169\\\bottomrule
\end{tabular}
\end{table}
The minus cover is the normalized quadratic Hecke pullback \eqref{eq:sT}. Only the two coefficient-prime covers of the distinguished Darmon--Gassner constituent are the specified positive-marked $\Delta(5,5,\infty)$ congruence levels \cite{TTVms,DGms}. The other five real images of the three Darmon--Gassner families are nondiscrete in characteristic zero despite having finite residual images.

For the covers with branch order $5$, that order is prime to $11$ and the split torus fixes two lines. The other ten lines fall into two cycles of length five. A unipotent of order $11$ fixes one line and cycles the other eleven. A projective involution in $G$ is nonsplit and has six orbits of size two. These three elementary permutation types account for the Borel partitions in the table. On the regular cover a generator of order $m$ has $660/m$ cycles of length $m$; on the Borel quotient one must use the line action instead. In particular the genus formula
\[
 2g-2=-2d_0+\sum_{a\in\{0,1,\infty\}}(d_0-c_a)
\]
uses $d_0$ equal to the degree of the cover and $c_a$ equal to the number of cycles on that cover. A common group image is not enough to determine the genus without the choice of subgroup and the local branch data.

The field labels in the Darmon--Gassner comparison are important even when the cycle types agree. The real embedding at which the projective monodromy is discrete fixes the identification of the triangle trace field with the coefficient field of the Darmon representation. The chosen generators of the two integral orders are related by the conjugation described in \cite{DGms}; hence the two residue comparisons exchange primes. The comparison of marked \emph{projective} covers does not assert that lifts with different central signs on the peripheral generators are the same linear cover. We use the minus TTV prime $(11,\alpha-3)$ for the Cartan calculation below, independently of this exchange in the Darmon--Gassner comparison.

\subsection{The genus-five Borel curve at level 13}
Set $\lambda=2\cos(\pi/7)$, $K_7=\Q(\lambda)$ and $\mathfrak l=(13,\lambda-3)$. In \eqref{eq:endmatrix}, reduction $\lambda\mapsto3$ gives the ordered triple
\[
 \left(\begin{pmatrix}0&12\\1&10\end{pmatrix},
 \begin{pmatrix}10&6\\12&6\end{pmatrix},
 \begin{pmatrix}1&6\\0&1\end{pmatrix}\right).
\]
The unipotent and its conjugate by the order-two generator of the Hecke reduction generate $\SL_2(\F_{13})$, and the index-two triangle subgroup has the same projective image $\PSL_2(\F_{13})$ since that group has no index-two subgroup. The marked comparison gives a degree-$14$ Borel cover with partition $(7^2;7^2;13\,1)$ and genus five. The minus family gives a different normalized pullback of a Hecke level; see \cite{Takei16} for the corresponding genus calculation. The degree-$14$ cover is defined over $K_7$ by the scheme parametrizing lines in the $\mathfrak l$-torsion of the BCDF genus-three Jacobian. Its geometric Borel stabilizer is self-normalizing, so marked isomorphisms between models over $K_7$ descend uniquely. The quadratic constants $K_7(\sqrt{13})$ for the arithmetic projective splitting field, obtained from the square class of the determinant, concern the regular deck-group marking, not the field needed for the degree-$14$ cover.

\subsection{Congruence in the triangle group and in the modular group}
A subgroup obtained by reducing an order attached to a triangle group is congruence in that setting, but need not be congruence for a classical modular-group realization. In the realization over the classical $\Gamma(2)$ parameter the level-$11$ Borel cases have generalized level $110$, with the classical noncongruence obstruction described in \cite{TTVms,DGms}. The cover parametrizing lines in the selected torsion of a Frey family also differs from William Y.~Chen's construction, in which one chooses a surjection of the fundamental group of a punctured elliptic curve onto a finite group and takes the appropriate target equivalence \cite{WYChen18,WYChen25}. The elliptic moduli problem and the Frey parameter line do not become identical on identifying their abstract fundamental groups.

\subsection{The marked Cartan covers at 11}
The $\mathfrak p$-torsion of $\Jac(C_T^-)$ supplies a rank-two local system over $\F_{11}$. Positive geometric generators at $T=0,1$ are represented by
\begin{equation}\label{eq:monodromy}
 A=\begin{pmatrix}1&1\\0&1\end{pmatrix},\qquad
 A'=\begin{pmatrix}1&0\\6&1\end{pmatrix};
 \qquad C=(AA')^{-1}.
\end{equation}
Their projective image is $G=\PSL_2(\F_{11})$ of order $660$. The determinant is the mod-$11$ cyclotomic character by the RM Weil pairing, and $K\cap\Q(\zeta_{11})=\Q$. The generic arithmetic projective image is $P=\PGL_2(\F_{11})$, and the quadratic field of constants of the projective regular cover is $K'$. These identifications and the coefficient-prime marking are inherited from the integral-monodromy and arithmetic-cover construction of \cite{TTVms}; the elements of $G$ are geometric monodromies, while the nontrivial determinant square class acts on the marking over $K$. The conjugate coefficient prime is $(11,\alpha-7)$.

Write $\mathscr L=\PP^1(\F_{11})$, a set of $12$ lines. The line, split-pair and nonsplit-pair constructions give the finite étale covers over $U=\PP^1_K\setminus\{0,1,\infty\}$; we denote their compactifications by $Y_B,Y_s,Y_{ns}$. For a nonsplit pair the involution on the coefficient lines is $\ell\mapsto\operatorname{Frob}_{11}\ell$ after extending coefficients to $\F_{121}$, not arithmetic Frobenius on the base. The first three curves in Table~\ref{tab:curves} are defined over $K$.
\begin{table}[ht]
\centering\small
\begin{tabularx}{\linewidth}{@{}lrrX@{}}
\toprule
Curve & degree & genus & Geometric interpretation \\
\midrule
$Y_B$ & $12$ & $3$ & Individual lines of $\mathscr L$ (Borel level)\\
$Y_s$ & $66$ & $21$ & Unordered pairs of distinct lines (split normalizer)\\
$Y_{ns}$ & $55$ & $18$ & Conjugate nonrational pairs in $\PP^1(\F_{121})$ (nonsplit normalizer)\\
$W_1,W_2$ & $11$ each & $4$ each & Quotients by the two exceptional $A_5$ subgroups, over $K'$\\
\bottomrule
\end{tabularx}
\caption{Curves parametrizing level structures of the varying genus-two Jacobian. Degrees refer to the $T$-line.}
\label{tab:curves}
\end{table}
The ordered branch partitions are
\begin{align*}
 Y_B &: (11\,1;\ 11\,1;\ 5^2 1^2),\\
 Y_s &: (11^6;\ 11^6;\ 5^{13}1),\\
 Y_{ns} &: (11^5;\ 11^5;\ 5^{11}),\\
 W_i &: (11;\ 11;\ 5^2 1).
\end{align*}
Riemann--Hurwitz gives precisely the genera in Table~\ref{tab:curves}. The parabolic cusps lie above $T=0,1$; points over the elliptic value $T=\infty$ are not parabolic cusps for this uniformization.

\subsection{The two exceptional subgroups}
Let $H\subset G$ be the stabilizer of the split pair $\{0,\infty\}$; it has order $10$. There are two specified overgroups $U_1,U_2\simeq A_5$, each of order $60$, with
\[
 U_1\cap U_2=H,\qquad \langle U_1,U_2\rangle=G.
\]
In projective coordinates, with $(a,b,c,d)$ denoting $\left(\begin{smallmatrix}a&b\\c&d\end{smallmatrix}\right)$ modulo scalars, we may take
\begin{align*}
 H&=\langle(1,0,0,3),(0,1,2,0)\rangle,\\
 U_1&=\langle H,(1,1,1,2)\rangle,\quad
 U_2=\langle H,(1,1,1,6)\rangle.
\end{align*}
The matrix actions and the branch partitions can be recovered by acting on the cosets of these subgroups, as in Appendix~\ref{app:integral}. The two subgroups are not $G$-conjugate, but $\operatorname{diag}(1,2)\in P$ exchanges them. Thus the two degree-six quotient maps $Y_{s,K'}\to W_i$ are Galois conjugate, while their targets need not be separately $K$-defined with these markings.

The determinant square class is a constant character on the projective frame torsor. Since the geometric $G$ is transitive on each of the line and pair sets, their quotients are geometrically connected over $K$, even though the full splitting field has constant field $K'$. For the two degree-six maps, an element of $P$ fixing the split pair can still exchange the two overgroups. Thus these maps have a conjugate marking over $K'$, rather than giving two separately marked quotients over $K$.

For a geometric homogeneous cover $G/H_1$ the deck group over the fixed base is $N_G(H_1)/H_1$. For the line and the two pair types the stabilizers are their own normalizers. A line stabilizer determines its unique fixed line. In either dihedral pair stabilizer the cyclic rotation subgroup is characteristic, and its eigenlines recover the pair. This determines the automorphisms over the base; it does not determine the automorphism groups of the abstract compact curves.

\subsection{The involution and its Hecke quotients}
The families over $T$ and $1-T$ are related by $(X,Y)\mapsto(-X,iY)$. Its square and Galois ambiguity are scalar on projective torsion. It thus defines an involution over $K$ of each of the three level curves, covering $T\mapsto1-T$. Denote the quotients of $Y_B,Y_s,Y_{ns}$ by $E,Z_s,Z_{ns}$ respectively. The map to the Hecke parameter is $s=4T(1-T)$; write $\beta$ for the map from each quotient to the $s$-line. On projective coordinates the swapping involution can be represented by $J_0=\left(\begin{smallmatrix}0&2\\1&0\end{smallmatrix}\right)$, which exchanges $A$ and $A'$; the Hecke triple is $(A,J_0,(AJ_0)^{-1})$. The square of the last element is the projective class of $C$. The branch partitions for the quotients are:
\begin{table}[ht]\centering\small
\begin{tabular}{@{}llr@{}}\toprule
Quotient & Ordered partition over $(0,1,\infty)$ & Genus\\\midrule
$E$ & $(11\,1;2^6;5^2 1^2)$ & $1$\\
$Z_s$ & $(11^6;1^6 2^{30};1\,5^{13})$ & $6$\\
$Z_{ns}$ & $(11^5;1^7 2^{24};5^{11})$ & $5$\\\bottomrule
\end{tabular}
\caption{Borel and Cartan quotients over the Hecke parameter.}
\label{tab:hecke}
\end{table}
The fields of the normalized double covers are described by
\begin{equation}\label{eq:squarelift}
 w^2=1-\beta,\qquad T=\tfrac12(1-w).
\end{equation}
A point above $s=1$ is ramified in this double cover exactly when its index over $s=1$ is odd; the same parity criterion applies to the poles above $s=\infty$. Consequently the branch points of $Y_s\to Z_s$ are the six points of index one above $1$ and the fourteen points above $\infty$. For $Y_{ns}\to Z_{ns}$ the respective numbers are seven and eleven. For $Y_B\to E$ only the four points above $\infty$ are ramified. None of these double covers is ramified above the parabolic cusp $s=0$. 

Let $P$ be a $K$-point of one of these quotients and choose a local parameter $t$ at $P$. Write $1-\beta=t^m u$, with $m\in\Z$ and $u$ a local unit. If $m$ is odd, the normalization has a unique point above $P$, rational over $K$. If $m$ is even, the fibre is \'etale and has a $K$-point if and only if $u(P)\in K^{\times 2}$. Indeed, rescaling $w$ by $t^{-\lfloor m/2\rfloor}$ gives the local equation $z^2=t^{m-2\lfloor m/2\rfloor}u$. For even $m$ the square class of $u(P)$ is independent of $t$. In particular, for $\beta(P)\ne 1,\infty$ the test is simply $1-\beta(P)\in K^{\times 2}$.

\section{Cuspidal \texorpdfstring{$1$}{1}-motives and zero-period Eisenstein-type cycles}
\label{sec:motives}
The relative sequence below will be restricted to the distinguished boundary generator in Section~\ref{sec:incidence-general}. Its period representatives will also be used for the quotient by the involution in Section~\ref{sec:quadratic-comparison}.

Let $X$ be a smooth projective curve over a number field $k$ and let $S$ be a finite Galois-stable set of marked \emph{parabolic} cusps. The geometric degree-zero cusp-divisor lattice is
\[
\DD_S=\ker\bigl(\Z[S(\bar k)]\xrightarrow{\deg}\Z\bigr).
\]
The associated cuspidal $1$-motive and its Betti relative sequence are
\begin{equation}\label{eq:motivic}
[\DD_S\xrightarrow{\AJ}J(X)],\qquad
0\longrightarrow H_1(X,\Z)\longrightarrow H_1(X,S;\Z)
\xrightarrow{\partial}\DD_S\longrightarrow0.
\end{equation}
Pullback and norm along finite correspondences preserving the boundary include ramification multiplicities and residue-field degrees and commute with Abel--Jacobi. The base correspondence can be nonzero on relative homology even when it vanishes on the Jacobian. The dual generalized-Jacobian picture and richer mixed modular-symbol constructions are studied in \cite{Lecouturier,BMcycles}. A Belyi branch point which is not a parabolic cusp belongs to a different relative boundary problem.

\begin{proposition}[Canonical real lift and torsion criterion]\label{prop:reallift}
For any $D\in\DD_S$, there exists a unique $E_D\in H_1(X,S;\R)$ with
\[
\partial E_D=D,\qquad \int_{E_D}\omega=0\quad
(\omega\in H^0(X,\Omega_X^1)).
\]
One has $E_D\in H_1(X,S;\Q)$ if and only if $[D]\in J(X)$ is torsion. If $[D]$ has exact order $N$, the least positive integer clearing the denominator of $E_D$ is $N$.
\end{proposition}
\begin{proof}
Choose an integral relative class $\gamma$ with boundary $D$. Integration identifies $H_1(X,\R)$ with the complex dual of $H^0(X,\Omega_X^1)$ as real vector spaces. There is therefore a unique absolute real class $w_\gamma$ with the same holomorphic integrals as $\gamma$; put $E_D=\gamma-w_\gamma$. Translating $\gamma$ by an integral absolute cycle changes $w_\gamma$ by that same cycle. The image of $w_\gamma$ in the real torus $H_1(X,\R)/H_1(X,\Z)$ is the Abel--Jacobi image of $D$. It is torsion of exact order $N$ precisely when $Nw_\gamma$ is integral for the least positive $N$. The same condition and denominator hold for $E_D$.
\end{proof}

Write $\Lambda=H_1(X,\Z)$ and $V=\Lambda\otimes\Q$.
For torsion $[D]$ the representatives $w_\gamma$ comprise
$w_\gamma+\Lambda$ in $V$. The zero-period lift $E_D$ is
canonical. For a rational idempotent $e$ induced by a rational
endomorphism, the connected quotient removing $(1-e)V$ has
lattice $e\Lambda$ in $eV$, whereas the embedded factor has
lattice $\Lambda\cap eV$. Indeed projection identifies
$\Lambda/(\Lambda\cap(1-e)V)$ with $e\Lambda$, and the lattice
of a connected subvariety is saturated. The order in the quotient
is the least $m>0$ with $me w_\gamma\in e\Lambda$.
Existence of a lift supported on $eV$ instead asks whether
$(1-e)w_\gamma\in(1-e)\Lambda$.
For an involution $\iota$ preserving the lattice, the ambiguity of $(1-\iota)w_\gamma$ is precisely
$(1-\iota)\Lambda$.
\begin{remark}
This description of the Abel--Jacobi map relates cusp torsion to the denominators of relative periods and permits comparison under finite correspondences. The phrase ``Eisenstein-type cycle'' refers to this zero-period relative class; it must not be confused with the existence of a classical Hecke Eisenstein ideal. The joint boundary and compact actions on the prime-square quotient $1$-motive will be made explicit in Section~\ref{subsec:relative-depth}.
\end{remark}

\contentspart{Fixed-level Jacobian geometry and integral gluing}
\section{Borel--Cartan and antipodal correspondences}\label{sec:incidence}
The level covers are related by correspondences induced from their permutation actions. We first describe them on unramified fibres, then compute their action on cusp divisors.

\subsection{Line--pair incidence}
The flag relation between a line $\ell\in\mathscr L$ and a split pair $e=\{\ell_1,\ell_2\}$ produces a finite correspondence over $K$. It extends by normalizing the compact function fields. Write
\[
 M:\Jac(Y_s)\longrightarrow\Jac(Y_B),\qquad
 M^t:\Jac(Y_B)\longrightarrow\Jac(Y_s)
\]
for the induced push--pull maps, transposed with respect to the canonical Jacobian polarizations.

\begin{proposition}\label{prop:incidence}
There is an exact identity $MM^t=[10]$ on $\Jac(Y_B)$. Consequently $M$ is surjective, $V:=\im(M^t)$ has dimension $3$, and $D:=\Jac(Y_s)/V$ has dimension $18$. The rational endomorphism $1-M^tM/10$ projects onto a complementary isogeny factor.
\end{proposition}
\begin{proof}
Let $M_0$ be the $12\times66$ zero--one incidence matrix. There are eleven pairs containing any fixed line, and exactly one pair containing two distinct lines. Therefore
\[
 M_0M_0^{\mathsf T}=10I_{12}+\boldsymbol1_{12\times12}.
\]
On Jacobians the all-ones correspondence factors through $\Jac(\PP^1_T)=0$. The relation holds on the compact curves by moving divisor representatives off the branch locus. This gives $MM^t=[10]$ and the assertions on dimensions and rational projectors.
\end{proof}

This identity illustrates the distinction between a sheet calculation and its induced action on a compact Jacobian: the all-ones term disappears on absolute homology, but not in general on the relative boundary. At prime square we shall use the analogous incidence maps together with transfer from the lower level.

\subsection{The antipodal correspondence}
A nonsplit Cartan-normalizer structure determines an antipodal involution of the twelve rational lines, partitioning them into six pairs. This is the unoriented-necklace correspondence from the classical modular-curve comparison, interpreted here on the triangular level structures. This defines a $K$-correspondence
\[
 R:\Jac(Y_s)\longrightarrow\Jac(Y_{ns})
\]
with transpose $R^t$. The finite relation satisfies $RM^t=0$ on Jacobians. The $55$-sheet matrix, described in Appendix~\ref{app:integral}, has characteristic polynomial
\begin{equation}\label{eq:rrpoly}
 \chi_{R_0R_0^{\mathsf T}}(X)
 =(X-30)(X-8)^{20}(X-2)^{10}(X^2-10X+5)^{12}.
\end{equation}
The $30$-eigenspace is the constant-sheet subspace, which vanishes in the Jacobian action. Since the other factors do not vanish at zero, the operator $RR^t$ is an isogeny. More precisely, the polynomial
\[
 h(X)=(X-8)(X-2)(X^2-10X+5),\qquad h(0)=80,
\]
supplies a quasi-inverse up to multiplication by $80$ after factoring the constant correspondence through the base.
\begin{proposition}[The Cartan isogeny]\label{prop:cartan}
The product of correspondences gives a $K$-isogeny
\[
 (M,R):\Jac(Y_s)\longrightarrow\Jac(Y_B)\times\Jac(Y_{ns}),
\]
whose kernel is annihilated by $80$. The correspondence $R$ factors through $D$, yielding a $K$-isogeny $D\to\Jac(Y_{ns})$ with kernel annihilated by $80$. Thus the specified maps are isomorphisms on prime-to-$10$ Tate modules, including at $11$.
\end{proposition}
\begin{proof}
Let $L=(M,R)$ and $T_R=RR^t$. The cross terms of $LL^t$ vanish by the antipodal--line counting identity. Its diagonal blocks are $[10]$ and $T_R$, both isogenies. Since $21=3+18$, $L$ is an isogeny. To keep track of its kernel, write $Xb(X)=80-h(X)$. The integer polynomial $b$ yields
\[
 T_R b(T_R)=b(T_R) T_R=[80].
\]
Together with $8[10]=[80]$ this gives a right quasi-inverse $L^t\operatorname{diag}(8,b(T_R))$ with product $[80]$. It is also a left quasi-inverse, since a homomorphism from a connected abelian variety to the finite kernel of $L$ is zero. In particular on $J_s$ we have
\[
 8M^tM+R^t b(T_R)R=[80].
\]
The first term has image in $V$. Passing to $D$ now gives the same bound on the kernel of the induced $R$, and also proves its surjectivity. At a prime different from $2$ and $5$ the quasi-inverses divide by units. This is an integral assertion about the two specified isogenies, without an integral direct-product claim at $2$ or $5$.
\end{proof}
\begin{remark}
For the classical modular curves, see Chen \cite{Chen} and the joint work of de Smit and Edixhoven \cite{Edixhoven}. Explicit necklace maps and related correspondences are given in \cite{Rebolledo,ChenSharif}. The fixed-level group action does not, by itself, supply a classical commuting prime-indexed Hecke algebra. Indeed the off-diagonal Borel self-correspondence acts as $-1$ on $\Jac(Y_B)$.
\end{remark}

In the classical necklace argument a point on the nonsplit normalizer level determines a cycle on the projective-line labels, considered without orientation. Only its antipodal relation is needed here. A line belongs to exactly one antipodal pair for each nonsplit configuration. Thus the incidence of a single line with the two types of pairs gives a constant sum on the nonsplit fibre. Similarly the off-diagonal Borel relation on a line is the sum of the other eleven lines. On the Jacobian their sum over the full fibre is zero as an operator, leaving the negative identity. At a branch value one cannot use these unramified counts as a formula on reduced points: the push--pull multiplicities matter. We compute them next at the parabolic values.

\subsection{Descent to the quadratic Hecke quotients}\label{subsec:hecke-incidence}
Write $q_d:Y_d\to Z_d$ for the degree-two maps of Section~\ref{sec:covers}, where $Z_B=E$, and write $\iota_d$ for the involutions. The line--pair and antipodal relations are invariant under projective changes of basis. On the common open $s$-line they give the normalized relations defining $M_H:J(Z_s)\to J(E)$ and $R_H:J(Z_s)\to J(Z_{ns})$. In particular the maps commute with the simultaneous involutions on their sources and targets. This is descent of each relation on the sheets, not the pushforward of its entire degree-two pullback (which would multiply the relation by two). Moving divisors away from ramification gives
\[
 Rq_s^*=q_{ns}^*R_H,\qquad q_{ns*}R=R_Hq_{s*},
\]
and the analogous identities for $M$ and the transposes. The double covers are unramified above $s=0$, so these identities also hold on the marked cusp lifts, with the appropriate finite-correspondence multiplicities at the branch values.

The sheet identities in the preceding subsections apply to the same relations on the $s$-line. Their full-fibre terms vanish on the compact Jacobians. Thus $(M_H,R_H)$ gives a $K$-isogeny $J(Z_s)\sim J(E)\times J(Z_{ns})$, with a quasi-inverse up to $80$ as in Proposition~\ref{prop:cartan}. Restricting to the anti-invariant factors gives the corresponding isogeny of the split Prym with the product of the Borel and nonsplit Pryms, of dimensions $15=2+13$. This is an isogeny decomposition; it does not give an integral direct product at $2$.
\section{Cuspidal divisors and relative homology}\label{sec:cusps}
The incidence correspondences have a different action on reduced cusp fibres and on the full pullbacks of branch points. The distinction is needed in computing their action on relative homology.

Let $D_{s,t}$ (resp. $D_{ns,t}$) denote the reduced sum of geometric points above $T=t$, for $t=0,1$. Their degrees are $6$ (resp. $5$), and each sum is a divisor over $K$. Set
\[
 \delta_s=[D_{s,0}-D_{s,1}],\qquad
 \delta_{ns}=[D_{ns,0}-D_{ns,1}].
\]
The base function $T/(T-1)$ has divisor
\begin{equation}\label{eq:cuspdiv}
 \operatorname{div}\!\left(\frac{T}{T-1}\right)
 =11(D_{d,0}-D_{d,1}),\qquad d=s,ns.
\end{equation}

\begin{proposition}[Exact cusp classes]\label{prop:cusps}
Both $\delta_s$ and $\delta_{ns}$ have exact order $11$ in their respective $K$-rational Jacobians. They lie in the Prym subvarieties associated with the double covers $Y_s\to Z_s$ and $Y_{ns}\to Z_{ns}$, of dimensions $15$ and $13$. The correspondences satisfy
\[
 M\delta_s=0,\qquad
 R\delta_s=6\delta_{ns},\qquad
 R^t\delta_{ns}=5\delta_s.
\]
\end{proposition}
\begin{proof}
The annihilator $11$ follows from \eqref{eq:cuspdiv}. For the split cover, let $P_{it}$ be the unique point of $W_i$ above $t$. The quotient ramification above these points is $11/11=1$, so
\begin{equation}\label{eq:cusppull}
 f_i^*P_{it}=D_{s,t},\qquad f_{i*}D_{s,t}=6P_{it}.
\end{equation}
The class $c_i=[P_{i0}-P_{i1}]$ is annihilated by $11$ and is nonzero: on a genus-four curve, two distinct points cannot be linearly equivalent, since that would give a degree-one rational function. Hence $c_i$ has exact order $11$, and $f_i^*c_i=\delta_s$ proves the assertion for the split curve, since $f_{i*}f_i^*=[6]$ is invertible on $11$-torsion.

For the nonsplit curve, suppose $D_{ns,0}-D_{ns,1}$ were principal over $\ol K$. Equation \eqref{eq:cuspdiv} would make $T/(T-1)$ an eleventh power in $\ol K(Y_{ns})$. Adjoining its root would produce a nontrivial cyclic degree-$11$ Galois intermediate extension of the geometric projective Galois closure over $\ol K(T)$. But that closure has simple group $\PSL_2(\F_{11})$, with no such quotient. Thus $\delta_{ns}\ne0$.

For incidence, write $a_t,b_t$ for the width-one and width-eleven cusps of $Y_B$, and $e_t$ for the split cusp whose pairs contain the fixed line. The remaining five split cusps $v_{kt}$ correspond to the nonzero differences up to sign. The flag projection to $Y_s$ has relative index one here. The two flags at $e_t$ give $a_t+b_t$, and those at each $v_{kt}$ give $2b_t$. Thus $M(D_{s,t})=a_t+11b_t=\pi_B^*(t)$, where $\pi_B:Y_B\to\PP^1_T$ is the level map. Their difference is principal, so $M\delta_s=0$. Each nonsplit necklace determines six antipodal split pairs, whereas each split pair lies in five such necklaces. The two reduced cusp fibres have only length-$11$ orbits, and the relative ramification is one. Consequently $R(D_{s,t})=6D_{ns,t}$ and $R^t(D_{ns,t})=5D_{s,t}$. Finally $T\mapsto1-T$ exchanges the two reduced fibres, so their difference has trivial norm to the respective Hecke quotient. These norm kernels are connected because the double covers are ramified; their identity components are the asserted Pryms.
\end{proof}

The Borel complement retains the split class integrally. Because $MM^t=[10]$, the intersection $V\cap\ker M$ is annihilated by $10$, where $V=\im M^t$. Since $M\delta_s=0$ and $\delta_s$ has order $11$, its image in $D=J_s/V$ has order $11$. In fact $10-M^tM$ has connected image inside $\ker M$ and sends $\delta_s$ to $10\delta_s$, so the class lies in $\ker(M)^0$. Its image under the induced $D\to J(Y_{ns})$ is $6\delta_{ns}$.

The distinction between a cusp divisor and an individual cusp is relevant to descent. In coordinates with the parabolic $x\mapsto x+1$, the split orbits consist of the pairs containing the fixed line and the affine pairs indexed by their difference up to sign. A nonsplit pair is of the form $\{a+bi,a-bi\}$ with $i^2=-1$; the five inertia orbits are indexed by $b$ up to sign. The arithmetic affine multiplier is cyclotomic, so in both cases it acts transitively on the five indices. Thus at each parabolic value the split reduced divisor consists of a rational point and a residue orbit of degree five; the nonsplit divisor is a single degree-five orbit. Both are divisors over $K$.

\subsection{Boundary incidence and relative periods}
For the cusp set $S_X$ of a marked curve write $\mathcal D_X=\DD_{S_X}$, using the common $1$-motive and relative sequence \eqref{eq:motivic}.
The basic absolute and boundary ranks in this example are
\begin{center}\small
\begin{tabular}{@{}lrrrrr@{}}
\toprule
$X$ & $Y_B$ & $Y_s$ & $Y_{ns}$ & $W_i$ & Hecke $E$\\
\midrule
$\operatorname{rank}H_1(X,\Z)$ & 6 & 42 & 36 & 8 & 2\\
$\operatorname{rank}\mathcal D_X$ & 3 & 11 & 9 & 1 & 1\\
\bottomrule
\end{tabular}
\end{center}
The transpose on the geometric divisors sends $a_t$ to $11e_t$ and $b_t$ to $e_t+2\sum_k v_{kt}$. The factor $11$ at $a_t$ is the ramification index of the flag projection. On these lattices one sees the full identity $MM^t=10+\pi_B^*\pi_{B*}$. The all-ones term acts through a nonzero relative boundary on the base.

The image of the incidence map on geometric cusp divisors over each parabolic value has generators $(1,1)$ and $(0,2)$ in the basis $a_t,b_t$. Its two coefficients thus have even sum. Requiring total degree zero across the two fibres leaves one parity obstruction, so the geometric boundary cokernel is $\Z/2$. Over $K$ the affine multiplier at each parabolic cusp acts on the difference classes through the surjective cyclotomic character modulo sign. Consequently the other five split cusps form one residue orbit, while $e_t,a_t,b_t$ are rational. On invariant divisors the second generator is now $(0,10)$, the image of the sum of the five points. The two coordinate differences modulo $10$ have even total on the degree-zero target, and every such pair lifts. The invariant-lattice cokernel is therefore $\Z/10\oplus\Z/5$. These are statements about cusp divisors, not cokernels on Jacobians.

\begin{proposition}[The denominator of the cusp periods]\label{prop:winding}
Fix an embedding $K\hookrightarrow\C$ and an integral relative cycle $\gamma_d\in H_1(Y_d,S_d;\Z)$ with boundary $D_{d,0}-D_{d,1}$, for $d=s,ns$. The holomorphic period functional of this relative cycle has a rational absolute representative $v_{\gamma_d}\in H_1(Y_d,\Q)$ whose least positive integral denominator is $11$. The induced rational classes modulo integral periods are compatible with $R$ and $R^t$ by the multipliers $6$ and $5$.
\end{proposition}
\begin{proof}
Proposition~\ref{prop:reallift} identifies the denominator of the absolute representative with the order of the Abel--Jacobi image; Proposition~\ref{prop:cusps} gives order $11$. Changing the relative lift translates its absolute representative by integral homology. Functoriality of trace and pullback of differentials, with the divisor actions of Proposition~\ref{prop:cusps}, proves the asserted compatibility.
\end{proof}
\begin{remark}
This is a rational \emph{absolute homology representative of the periods of a chosen relative cusp chain}, not the classical winding element or a canonical Hecke eigenvector and not an identity with a central $L$-value. The two-cusp difference on the genus-one Hecke curve $E$ is not the boundary considered in Proposition~\ref{prop:winding}. No torsion assertion about that two-cusp difference is needed here.
\end{remark}

The boundary dependence of the period representative can be made explicit on the split side. Since $M(D_{s,0}-D_{s,1})=\pi_B^*((0)-(1))$ as a divisor, its image in the relative boundary group is nonzero. Its Abel--Jacobi image is zero because this full fibre difference comes from a rational function. Consequently an integral relative lift on $Y_s$ maps to a relative chain on $Y_B$ with that nonzero boundary, whose absolute period representative is nevertheless integral. The transpose identity on relative homology is compatible with this distinction. It cannot be read as multiplication by ten on relative chains just because it is multiplication by ten on the Jacobian.

In the nonsplit direction $R$ sends the selected boundary to six times the selected nonsplit boundary already in the divisor lattice, and $R^t$ sends it back with multiplier five. On the period lattices modulo integral homology the composite is multiplication by $30$ on the cyclic line of order $11$. Thus the torsion statement and the rational period statement are two views of the same integrality condition. The period representative itself depends on the relative lift, whereas its class modulo the integral lattice is canonical for the boundary.

\section{The two exceptional factors and their intersection}\label{sec:intersection}
We now use the two exceptional quotient maps to determine the intersection of their images in the split Cartan Jacobian.

Over $K'$, write $J_i=\Jac(W_i)$ and $J_s=\Jac(Y_s)$, and define
\[
 j_i=f_i^*:J_i\longrightarrow J_s,
 \qquad n=f_{1*}f_2^*:J_2\longrightarrow J_1.
\]
Norm and pullback are adjoint for the canonical principal polarizations, and
\[
 f_{i*}f_i^*=[6].
\]
Each $j_i$ is injective: if a degree-zero line bundle on $W_i$ pulls back trivially, pull it further to the full connected $G$-cover. The $U_i\simeq A_5$-action on a trivialization is through a character, which must be trivial, as $A_5$ has no nontrivial characters. Descent of the invariant trivialization makes the original line bundle trivial.

\begin{lemma}[The eleven-point incidence identity]\label{lem:n}
For $n=f_{1*}f_2^*$ and its principal-polarization adjoint $n^t=f_{2*}f_1^*$,
\begin{equation}\label{eq:normn}
 nn^t=[3]_{J_1},\qquad n^tn=[3]_{J_2}.
\end{equation}
Moreover $n(c_2)=6c_1$ and $n^t(c_1)=6c_2$.
\end{lemma}
\begin{proof}
Let $N$ count the common split-pair sheets above each ordered pair of the two $11$-sheet $A_5$ quotients. The two exceptional coset actions give a zero--one $11\times11$ matrix whose row and column sums are six and whose distinct rows meet in three places. Thus
\[
 NN^{\mathsf T}=N^{\mathsf T}N=3I_{11}+3\boldsymbol1_{11\times11}.
\]
The all-ones correspondence factors through $\PP^1_T$ and acts trivially on Jacobians, yielding \eqref{eq:normn}. The assertions on cusp classes follow from \eqref{eq:cusppull}: $n(c_2)=f_{1*}(\delta_s)=6c_1$ and similarly for the transpose.
\end{proof}

\begin{theorem}[Cuspidal intersection and descent]\label{thm:intersection}
Let $D_t$ be the reduced fibre of $Y_s$ over $T=t$ for $t=0,1$. The class $\delta_s=[D_0-D_1]$ belongs to $J_s(K)$ and has exact order $11$. The two pullbacks $j_i$ are embeddings, and over $\ol K$ one has
\[
 j_1J_1\cap j_2J_2=\langle\delta_s\rangle.
\]
Their addition map $\phi:J_1\times J_2\to B_{K'}=j_1J_1+j_2J_2$ has degree $11$. The eight-dimensional abelian variety $B$ descends to $K$ and is the quotient of $\Res_{K'/K}J_1$ by an order-$11$ subgroup with the sign character of $K'/K$. The common subgroup inside $J_s$, in contrast, is constant over $K$. The map $J_s\to\Res_{K'/K}J_1$ given by the two conjugate norms is surjective.
\end{theorem}

\begin{proof}[Proof of Theorem~\ref{thm:intersection}]
The class $\delta_s$ belongs to both images $j_iJ_i$ by \eqref{eq:cusppull}; hence the intersection contains a subgroup of order $11$. If $x=j_1a=j_2b$ lies in the geometric intersection, apply the two norms and Lemma~\ref{lem:n}:
\[
 6a=nb,\qquad 6b=n^ta
 \quad\Longrightarrow\quad36a=3a,
\]
so $33a=0$ and $33x=0$. Thus the intersection has only $3$- and $11$-primary torsion.

Let $\Omega$ be the connected geometric $G$-Galois cover. Its map to $Y_s$ has degree $10$, prime to $33$, so its pullback is injective on the torsion under consideration. The pullback of $x$ to $\Pic^0(\Omega)$ is invariant under both $U_1$ and $U_2$ and hence under $G$. To determine the relevant invariant torsion, use the equivariant Picard description of \cite{Dolgachev}: compare $G$-invariant line bundles with $G$-linearized line bundles. The obstruction to linearization lies in $H^2(G,\ol K^\times)$; at $\ell=3,11$ it vanishes on $\ell$-primary classes, since a Sylow $\ell$-subgroup is cyclic and restriction--corestriction has prime-to-$\ell$ composite degree. Since $G$ has no nontrivial characters, the linearization, when it exists, is unique.

By multiplicative Hilbert~90 a linearized line bundle has an invariant rational section. Such a section identifies its class with an invariant divisor modulo divisors of invariant rational functions. The geometric regular cover has branch inertia orders $(11,11,5)$ over the three marked points of $\PP^1_T$. If $h$ denotes an ordinary fibre and $e_0,e_1,e_\infty$ the reduced branch fibres, the resulting presentation is
\[
 \big\langle h,e_0,e_1,e_\infty\mid
 11e_0=h,\ 11e_1=h,\ 5e_\infty=h\big\rangle
 \simeq\Z\oplus\Z/11.
\]
Consequently its degree-zero torsion has no $3$-part and at most one cyclic $11$-part. The known class $\delta_s$ attains this bound, establishing the full geometric intersection. The addition map therefore has kernel $\langle(c_1,-c_2)\rangle$, which has order $11$, and the sum has dimension $4+4=8$.

The two marked quotient maps are conjugate under $\Gal(K'/K)$, so their sum and its image are $K$-defined. The common image class $\delta_s$ is fixed by $\Gal(K'/K)$. In contrast, conjugation swaps the two product factors and carries $(c_1,-c_2)$ to its negative. Thus the descended kernel has the sign character, proving the descent statement. The addition map to $J_s$ has finite kernel. Its dual is therefore surjective and, under the canonical principal polarizations, is the pair of norms.
\end{proof}

In the invariant Picard presentation, each point of the base corresponds to an orbit upstairs. Away from the three branch values these are ordinary fibres. Invariant functions are rational functions on the $T$-line, so they give precisely the principal degree-zero relations on that line with the three ramification multiplicities. Separating $e_0-e_1$ from the remaining presentation leaves the relation $11e_1=5e_\infty$, which is primitive. This explains why only one line of order $11$ can survive among the possible $3$- and $11$-primary torsion.

With $\epsilon$ the sign character of $K'/K$, the addition map has the arithmetic presentation
\[
 0\longrightarrow(\Z/11)(\epsilon)\longrightarrow
 \Res_{K'/K}J_1\xrightarrow{\phi_K}B\longrightarrow 0 .
\]
The action on this finite étale kernel is the quadratic sign of $K'/K$, not the cyclotomic action on $\mu_{11}$. Over $K'$ the kernel is generated by $(c_1,-c_2)$. The ambient common image $\delta_s$ is instead fixed; it is the class of two reduced fibres of a $K$-morphism. These statements do not require an independently chosen $K$-model of either $W_i$.

\begin{corollary}[The arithmetic quotient in the Frey comparison]\label{cor:Q}
The map
\[
 \Jac(Y_s)\longrightarrow\Res_{K'/K}J_1,
\]
induced by the two conjugate norms is surjective as a homomorphism of abelian varieties. The image has dimension eight. Its kernel contains $\im(M^t)$, so it factors through $D$ of dimension eighteen.
\end{corollary}
\begin{proof}
The two pullback images have finite intersection by Theorem~\ref{thm:intersection}, so their sum has dimension eight. Dualizing the addition map and the inclusion into $J_s$ gives surjectivity of the product of norms; descent gives the claimed surjectivity over $K$. The composite of the Borel transpose with either norm is the all-ones correspondence. Indeed $U_i$ acts transitively on the twelve lines, since a line stabilizer in $G$ has order $55$ and has intersection with $U_i$ of order at most $5$. The six pairs above an $A_5$-sheet therefore use each line once. It factors through the base and vanishes on Jacobians.
\end{proof}
\begin{remark}
Surjectivity of an abelian-variety morphism is \emph{not} surjectivity on $K$-rational points. In particular Corollary~\ref{cor:Q} neither computes $\operatorname{rank}J_1(K')$ nor shows that it vanishes.
\end{remark}

For the norm quotient, both the field of definition and the integral kernel of addition enter. The product over $K'$ is principally polarized by the two individual canonical forms, which are exchanged by conjugation. This product polarization descends to $\Res_{K'/K}J_1$. On the geometric product the mixed correspondence satisfies $n^*\lambda_1=3\lambda_2$ and $n^t n=[3]$. Hence $\deg n=3^4$ and its geometric kernel is killed by $3$. Also $n$ identifies the indicated cusp lines, with multiplier $6$ on the chosen generators. Thus the same norm computations distinguish two different integral effects: the $3$-primary pairing contributed by $n$, and the $11$-primary addition kernel identified by descent. We now calculate their effect on the restricted polarization.

\section{The induced polarization and integral gluing}\label{sec:pol}
Write $\mathscr P=J_1\times J_2$ over $K'$ with product principal polarization $\lambda_0=\lambda_1\oplus\lambda_2$. Let $i:B\hookrightarrow J_s$ be the inclusion and $\lambda_B=i^\vee\lambda_s i$. The pair of norms restricted to $B$ is $\lambda_0^{-1}\phi^\vee\lambda_B$, since the addition into $J_s$ is $i\phi$. The pullback $\lambda_H=\phi^\vee\lambda_B\phi$ has symmetric endomorphism, relative to $\lambda_0$,
\begin{equation}\label{eq:H}
 H=\lambda_0^{-1}\lambda_H=
 \begin{pmatrix}[6]&n\\ n^t&[6]\end{pmatrix}.
\end{equation}
The off-diagonal blocks are adjoint to one another. Both enter with a plus sign because $\phi$ is addition, regardless of the minus sign in the kernel generator. Put
\[
 S=H-6I=\begin{pmatrix}0&n\\n^t&0\end{pmatrix}.
\]
Lemma~\ref{lem:n} gives
\begin{equation}\label{eq:inverse}
 S^2=[3],\qquad H(6I-S)=(6I-S)H=[33].
\end{equation}
In particular the polarization kernel on $\mathscr P$ is killed by $33$, and $\deg\lambda_H=\det H=33^8$ on the rank-sixteen Tate space.

\begin{proposition}[Local polarization calculation]\label{prop:local}
The kernel of $\lambda_H$ has geometric primary parts
\[
 \ker\lambda_H[3^\infty]\simeq(\Z/3)^8,
 \qquad\ker\lambda_H[11^\infty]\simeq(\Z/11)^8.
\]
The kernel of $\lambda_B$ has primary parts
\[
 \ker\lambda_B[3^\infty]\simeq(\Z/3)^8,
 \qquad\ker\lambda_B[11^\infty]\simeq(\Z/11)^6.
\]
No other prime divides either polarization degree.
\end{proposition}
\begin{proof}
At $3$, the identity $n^tn=[3]$ and adjointness give $\deg(n)=3^4$ and a cokernel killed by $3$. Thus $n$ has four unit Smith entries and four of $3$-adic valuation one on its rank-eight Tate module. Reducing $H$ modulo $3$ gives rank eight, and \eqref{eq:inverse} prevents higher powers of $3$ in the elementary divisors. Thus $\ker\lambda_H[3^\infty]\simeq(\Z/3)^8$. Since $\ker\phi$ has order $11$, passage to the quotient $B$ changes no $3$-primary information.

At $11$, multiplication by $6$ is invertible. A block Schur-complement change transforms $H$ into a direct sum of blocks $[6]$ and $[33/6]$. Its $11$-primary kernel is therefore an eight-dimensional $\F_{11}$-space with nondegenerate alternating polarization pairing. The complementary block is obtained by paired row and column operations on the alternating form. The cyclic kernel $C_0=\ker\phi$ is an isotropic line in this space, because $\lambda_H$ comes by pullback from $B$. If $\Lambda$ is the product lattice and $\Lambda_B$ its index-$11$ overlattice, then $\Lambda_B/\Lambda=C_0$. Dualizing with respect to this form gives the discriminant group
\[
 D_B=C_0^\perp/C_0.
\]
The symplectic dimension at $11$ drops from eight to six: precisely one hyperbolic pair disappears. This identifies the group, not merely its order. Finally \eqref{eq:inverse} rules out primes other than $3$ and $11$.
\end{proof}

For clarity the local divisor lists are recorded separately; each elementary divisor occurs twice in the polarization kernel.
\begin{center}\small
\begin{tabular}{@{}lll@{}}\toprule
Prime & On the product, local type & After quotient by the cusp line\\\midrule
$3$ & $(1^4,3^4)$ & $(1^4,3^4)$\\
$11$ & $(1^4,11^4)$ & $(1^5,11^3)$\\
Other primes & $(1^8)$ & $(1^8)$\\\bottomrule
\end{tabular}
\end{center}
Both lists have length eight. Since divisibility is componentwise in the ordered local lists, the prime-$11$ factors multiply the final three prime-$3$ factors in the quotient. This is the distinction between the group order and the actual alternating-form invariant. For instance a factor $121$ in a single divisor could contribute the same power of $11$ as two factors $11$, but the exponent calculation excludes it.

\begin{theorem}[Restricted polarization]\label{thm:pol}
Let $\lambda_B$ be the restriction to $B$ of the canonical principal polarization of $J_s$. Then
\[
 \operatorname{type}(\lambda_B)=(1,1,1,1,3,33,33,33),
 \qquad \deg\lambda_B=3^8\,11^6.
\]
On $J_1\times J_2$ the pullback $\phi^*\lambda_B$ has type $(1^4,33^4)$ (exponents denote repetitions). There is a Rosati-symmetric $K$-endomorphism $S_B$ satisfying $S_B^2=[3]$ and $S_B(\delta_s)=6\delta_s$. In particular $\Z[\sqrt3]$ acts on $B$.
\end{theorem}

\begin{proof}[Proof of Theorem~\ref{thm:pol}]
Proposition~\ref{prop:local} gives the polarization type $(1^4,33^4)$ on $\mathscr P$, and $(1^4,3,33^3)$ on $B$, with repetitions indicated by exponents. Consequently
\[
 \deg\lambda_B=(3^4\,11^3)^2=3^8\,11^6
 =\frac{33^8}{11^2},
\]
which is also the general isogeny-pullback degree formula because $\deg\phi=11$.

The exchange-invariant endomorphism $S$ in \eqref{eq:inverse} preserves the anti-diagonal kernel: Lemma~\ref{lem:n} shows
\[
 S(c_1,-c_2)=(-6c_1,6c_2)=-6(c_1,-c_2).
\]
It descends to $S_B\in\End_K(B)$ and satisfies $S_B^2=[3]$. It is Rosati symmetric because $S$ is symmetric for $\lambda_0$ and commutes with $H$. Moreover $S_B(\delta_s)=6\delta_s$; the residues $6$ and $-6$ are the two roots of $3$ modulo $11$. Since $X^2-3$ is irreducible over $\Q$, $\Z[\sqrt3]\hookrightarrow\End_K(B)$.
\end{proof}

In particular, with the indicated repeated factors, the geometric polarization kernel on $B$ is
\[
 \ker(\lambda_B)(\ol K)\simeq(\Z/3)^2\oplus(\Z/33)^6 .
\]
These points are not asserted to be rational. Each single embedded $J_i$ has restriction $6\lambda_i$ of type $(6,6,6,6)$. Those restrictions do not predict the mixed pairing or the type on the sum.

The operator also has an expression in the containing Jacobian. The sum $j_1f_{1*}+j_2f_{2*}$ is defined over $K$ and preserves $B$. Its restriction to $B$, minus multiplication by six, is $S_B$: apply the two norms to $j_1a+j_2b$ and use $f_{i*}j_i=[6]$. Thus this integral action does not require dividing an isogeny projector. The common cusp image selects the root $6$ of $x^2-3$ modulo $11$; the order-$11$ kernel of addition in the product selects $-6$. This concerns the correspondence field $\Q(\sqrt3)$ on the fixed eight-dimensional abelian variety $B$ and does not change the real multiplication of the Frey family.

\subsection{The two local correspondence branches at eleven}
For the fixed-level polarization there is a further local distinction. In $\mathcal R=\Z[S_B]\simeq\Z[\sqrt3]$, the two primes above $11$ are
\[
\mf m_+=(11,S_B-6),\qquad \mf m_-=(11,S_B+6).
\]
The distinguished cusp class $\delta_s$ belongs to the plus branch, on which the restricted polarization is $11$-adically perfect. The entire $11$-primary polarization kernel lies on the minus branch. Thus cusp torsion and the discriminant of the polarization are different subgroups.

Indeed the two distinct roots of $X^2-3$ lift to $\Z_{11}$, splitting the $11$-adic module into the two eigensummands. On the product the operator $H=6I+S$ is a unit on the branch reducing to $S=6$ and has valuation one on the branch reducing to $S=-6$. The kernel of addition lies on the latter branch, and the quotient does not alter the former. The descended cusp image belongs to the former branch by Theorem~\ref{thm:pol}.

\subsection{The boundary and compact correspondence orders}\label{subsec:boundary-order}
Put \(d_s=D_{s,0}-D_{s,1}\). Restrict to the cusp \(1\)-motive \(M_\delta=[\Z d_s\longrightarrow B]\), sending \(d_s\) to \(\delta_s\). The correspondence \(j_1f_{1*}+j_2f_{2*}-[6]\) induces \(\widetilde S=(6,S_B)\) on \(M_\delta\). Indeed each \(j_if_{i*}\) sends \(d_s\) to \(6d_s\) as a divisor: the degree-six maps have relative index one at these cusps, and all six preimages remain in the selected fibre. The relation \(S_B^2=3\) on \(B\) is not a relation on the entire \(1\)-motive: \(\widetilde S^2-3\) has boundary value \(33\).

Within the specified compact order \(\mathcal R=\Z[S_B]\), the compatible pairs and the order generated by the correspondence are, respectively,
\begin{equation}\label{eq:boundary-order}
\begin{aligned}
\mathcal A_{\mathrm{pair}}
  &=\{(b,h)\in\Z\times\mathcal R:\ b\equiv h(6)\pmod {11}\},\\
\Z[\widetilde S]
  &\simeq\Z[X]/((X-6)(X^2-3))
   \simeq\Z\times_{\Z/33}\mathcal R.
\end{aligned}
\end{equation}
The first congruence is equivalent to \(b\delta_s=h(S_B)\delta_s\), since \(\delta_s\) has exact order \(11\). For the second isomorphism, choose a polynomial lift of \(h\): its value at \(6\) can be changed by exactly the multiples of \(33\) while keeping its residue modulo \(X^2-3\). The joint kernel is the ideal generated by \((X-6)(X^2-3)\). The extra congruence at \(3\) is thus a property of the singly generated order, not a condition imposed by the point. Both orders complete at \(11\) to the triples \((b,u_+,u_-)\in\Z_{11}^3\) with \(b\equiv u_+\bmod11\).

The same congruence is visible on the relative integral lattice. In the rational Betti splitting given by the zero-period lift, write its integral generator, after passage to \(\Z_{11}\) and subtraction of absolute integral vectors, as \((1,v/11)\) with \(v\) in the plus absolute lattice and \(v\ne0\bmod11\). This follows from the period representative of the order-\(11\) cusp point and the fact that it belongs to the plus eigensummand. For the root \(\rho\) of \(X^2-3\) congruent to \(6\), \((\rho-6)(\rho+6)=-33\), so \(\widetilde S-6\) sends the generator to \((\rho-6)v/11\equiv8v\bmod11\). Modulo \(11\) it kills the plus absolute lattice, so its square kills the relative lift as well. This calculation concerns one boundary line and its integral correspondence action. It does not give a congruence between two systems of Hecke eigenvalues. Its common quotient and first-order nonsplitting serve as a fixed-level comparison for the distinct prime-square congruence and evaluation theorems in Sections~\ref{subsec:congruence-square}--\ref{subsec:first-evaluation}. Neither of the two orders in~\eqref{eq:boundary-order} is asserted to be the full Jacobian endomorphism ring.

\contentspart{Cuspidal torsion and Eisenstein-type congruences}
\section{Cuspidal inertia and prime-power torsion}\label{cuspidal-inertia-and-prime-power-torsion}

\label{sec:general-towers}\label{sec:general}

The tower and prime-square arguments use level reduction and the line--pair incidence of Section~\ref{sec:incidence} under independent hypotheses on the marked system. We first determine cusp widths and exact orders. At prime square we then study the integral image of both maps on compact homology.

Throughout, \(p\) is a rational residue characteristic, \(k=\mathbf F_Q\) with \(Q=p^f\) is the actual residue field of the chosen local coefficient ring, and \(f\) is the residue degree. At good unramified coefficient primes, the reductions of a faithfully uniformized triangle group are governed by Clark--Voight \cite{ClarkVoight}, with their errata and admissibility hypotheses. Takei \cite{Takei16} and Duque-Rosero and Voight \cite{DuqueRoseroVoight} give the relevant principal and Borel precedents. We use the actual marked local system, not an inference about the arithmetic image of a specialized Frey Jacobian. The width calculation below is local and makes no general assertion of full image at ramified primes. In the classical nonsplit Cartan setting, Carlucci \cite{Carlucci} calculates prime-power cuspidal divisor class groups using modular units; the tower results here concern exact geometric non-descent of a marked fibre difference in triangular covers, not a calculation of the entire cusp group.

For a triangle signature $(a,b,c)$ set $\lambda^{\rm CV}_j=2\cos(2\pi/j)$ and $\lambda^{\rm CV}_\infty=2$. We use the trace fields
\[
 F=\mathbf Q(\lambda^{\rm CV}_{2a},\lambda^{\rm CV}_{2b},\lambda^{\rm CV}_{2c}),\qquad
 E=\mathbf Q(\lambda^{\rm CV}_a,\lambda^{\rm CV}_b,\lambda^{\rm CV}_c,\lambda^{\rm CV}_{2a}\lambda^{\rm CV}_{2b}\lambda^{\rm CV}_{2c}).
\]
In the odd-prime range, the reduction theorem \cite[Theorem~9.1 and erratum~(8)]{ClarkVoight} assumes that \(p\) does not divide a finite triangle order and that the signature obtained by replacing each \(\infty\) by \(p\) is hyperbolic. At a prime of \(E\) in this range the geometric projective reduction is PSL or PGL according as the prime splits completely in \(F\) or not; the residue field is that of \(E\). The finite orders are preserved and a parabolic reduces to order \(p\). The trace-field test is separate from the field of definition of any cusp. The invariant quaternion algebra in the cusped cases is split (the normalized parabolic gives a nonzero nilpotent), but this alone does not guarantee a good integral order. Ramification of \(p\) in \(E\), ramification in \(F/E\), and bad reduction of a curve are different issues.

For ideals prime to \(6\) and to the finite triangle orders, the corrected simultaneous reduction theorem supplies the product of the local special-linear groups, projected \emph{factor by factor} \cite[Theorem~C, Proposition~9.7 and errata~(1)--(2)]{ClarkVoight}. In this product of projective groups the exact image is the preimage of the subgroup generated by the determinant-square vectors of the marked generators. With two parabolics all signs are trivial; with one parabolic the other two generators have the same sign vector. In the latter case all PGL factors have the same determinant sign and cannot vary independently. Projecting factor by factor also differs from dividing a product of linear groups by a single simultaneous sign.

For the Borel and unipotent conventions we use \cite[Definition~3.11, Theorem~3.12 and \S\S4,~6]{DuqueRoseroVoight}: their admissibility excludes the primes of the reduced discriminant of the invariant order and the relative discriminant and requires the indicated finite orders in the reduction. In applying these conventions to a cusped signature one uses the actual \emph{finite} reduced orders; an infinite order is not an order in the finite group.

\subsection{Local inertia and orbit convention}\label{local-inertia-and-orbit-convention}

Let \(\mathcal O\) be the completed discrete valuation ring at \(\mathfrak p\), \(\pi\) its uniformizer, \(R_n=\mathcal O/\pi^n\), and \(e_0=v_\pi(p)\). Start with the geometric image \(G_n\) of a compatible integral projective representation. A cusp on the quotient by \(H_n\le G_n\) is an orbit of \(I=\langle u\rangle\) on \(G_n/H_n\), where \(u\) is the image of a \textbf{single} marked positive parabolic generator. Its width is its orbit length \[
       w(gH_n)=[I:I\cap gH_ng^{-1}].
\] Equivalently cusps over that base value are indexed by \(I\backslash G_n/H_n\). This statement does not require full image, or even a split matrix realization. For any other cyclic inertia one can recover the cycle lengths from the fixed counts \(|C_{G_n}(h)|\,|\mathrm{Cl}_{G_n}(h)\cap H_n|/|H_n|\) for the powers \(h\) of its generator. Elliptic ramification is not a new parabolic cusp.

A primitive parabolic in a split integral rank-two lattice means that, after scalar normalization to trace \(2\), the square-zero part is nonzero \textbf{modulo \(\pi\)}. In a basis over this ring it is then \(u(b)=\begin{psmallmatrix}1&b\\0&1\end{psmallmatrix}\) with \(b\) a unit: take a vector \(v\) whose image under the square-zero part is primitive and use the basis \((Nv,v)\). For Clark--Voight at good primes (prime to the finite orders, under their admissibility hypotheses), the up-to-sign trace is \(2\) at a cusp and the residue element has order \(p\) by \cite[Theorem 9.1 and erratum (8)]{ClarkVoight}. Equivalently the parabolic lift with trace \(2\) is integral in the local splitting (divide the representative in Clark--Voight, (5.15) by its unit scalar \(2\), with a sign if needed). For an independently marked Frey system one must check this on the \textbf{actual} lattice. Taking a power of a primitive generator in a base change multiplies its off-diagonal parameter by the local base ramification index; a power divisible by \(p\) can lose primitivity.

For a nonzero but possibly imprimitive integral unipotent, divide its square-zero part by its common uniformizer power to put it in the same form, now with \(s_0=v_\pi(b)\ge0\). Since \(u(b)^j=u(jb)\), its projective order is \begin{equation}
w=p^{\max(0,\lceil(n-s_0)/e_0\rceil)}.                    \label{eq:T-1}
\end{equation} Thus \(w=p^n\) at unramified, primitive level \(\pi^n\), whereas the entire translation group \(U(R_n)\) has order \(Q^n\). At a ramified coefficient prime even a unit \(b\) need not give a jump in width at each successive level.

\subsection{Widths for the five standard levels}\label{widths-for-the-five-standard-levels}

The table assumes \(p\) odd and \(G_n=\operatorname{PSL}_2(R_n)\) or \(\operatorname{PGL}_2(R_n)\), with \(\epsilon=[G_n:\operatorname{PSL}_2(R_n)]\in\{1,2\}\). Put \(h(d)=p^{\max(0,\lceil(n-s_0-d)/e_0\rceil)}\), and use \(d=n\) for the zero coordinate. In the primitive unramified case, \(h(d)=p^{\max(0,n-d)}\) and \(w=h(0)\).

\begingroup\small\setlength{\tabcolsep}{4pt}
\begin{longtable}[]{@{}
  >{\raggedright\arraybackslash}p{(\columnwidth - 4\tabcolsep) * \real{0.3333}}
  >{\raggedright\arraybackslash}p{(\columnwidth - 4\tabcolsep) * \real{0.3333}}
  >{\raggedright\arraybackslash}p{(\columnwidth - 4\tabcolsep) * \real{0.3333}}@{}}
\toprule\noalign{}
\begin{minipage}[b]{\linewidth}\raggedright
Level and stabilizer
\end{minipage} & \begin{minipage}[b]{\linewidth}\raggedright
Sheet set and degree
\end{minipage} & \begin{minipage}[b]{\linewidth}\raggedright
Widths at one marked parabolic value
\end{minipage} \\
\midrule\noalign{}
\endhead
\bottomrule\noalign{}
\endlastfoot
Principal, \(H=1\) & \(G_n\); degree \(\epsilon Q^{3n-2}(Q^2-1)/2\) & All \(w\); number \(\lvert G_n\rvert/w\). \\
\(\Gamma_0\), full line stabilizer intersected with \(G_n\) & Free direct-summand lines of \(R_n^2\); degree \(Q^{n-1}(Q+1)\) & Points \([x:1]\) have width \(w\); there are \(Q^n/w\) such orbits. For \([1:y]\), \(y\in\pi R_n\), width \(h(2d)\) for \(d=v_\pi(y)\); divide the number of such sheets by \(h(2d)\) for the orbit count. This includes \([1:0]\) of width one; many additional lines can be fixed at higher powers. \\
\(\Gamma_1\), image of \(U(R_n)\) & Primitive vectors \((x,y)\) up to sign for PSL; two such copies for PGL. Degree \(\epsilon Q^{2n-2}(Q^2-1)/2\) & Width \(h(d)\) for \(d=v_\pi(y)\). For \(d=0\) there are \(Q^n\,\lvert R_n^\times\rvert\) vectors; for \(1\le d\le n\) there are \(\lvert R_n^\times\rvert\,b_d\) vectors. Multiply by \(\epsilon/2\) and divide each stratum by its width to count cusps. \\
Split Cartan normalizer & Unordered complementary pairs of \(R_n\)-lines; degree \(Q^{2n-1}(Q+1)/2\) & All \(w\); number degree divided by \(w\). \\
Nonsplit Cartan normalizer & Unordered pairs exchanged by the involution of the quadratic unramified algebra over \(R_n\), with nonrational residual lines; degree \(Q^{2n-1}(Q-1)/2\) & All \(w\); number degree divided by \(w\). \\
\end{longtable}
\endgroup

Here \(b_d=(Q-1)Q^{n-d-1}\) for \(d<n\) and \(b_n=1\). The number of \(\Gamma_0\) sheets in the \(y\)-stratum of the second chart is \(b_d\). For the \textbf{Cartan itself} retain the order on the two lines: both the degrees and counts double, with the same widths. These are intersection subgroups inside \(G_n\). In particular the Borel used for PGL is the full projective line stabilizer. The PGL \(\Gamma_1\) convention agrees with \cite{DuqueRoseroVoight} at prime level; it is not a claim that an arithmetic family with arbitrary determinant automatically gives a vector-up-to-sign moduli problem without specifying a frame/determinant convention.

\textbf{Proof and orbit descriptions.} In the affine chart the action is addition by \(b\). In the other line chart it is \(y\mapsto y/(1+by)\); a power \(j\) fixes the point if and only if \(jb\,y^2=0\). This proves the \(\Gamma_0\) table. In \(\Gamma_1\), \(y\) stays fixed and \(x\) is translated by integral multiples of \(by\). Passage to sign does not shorten an odd-order orbit; the two PGL copies are preserved by the unipotent. To see these copies, normalize a representing matrix to one of two fixed unit determinants, one in each square class, then use its primitive first column modulo sign. In PSL the determinant can be made one. These give the stated widths and counts.

For unordered split pairs with both lines affine, write them as \(\{x,x+d\}\) with \(d\in R_n^\times\) and identify \((x,d)\) with \((x+d,-d)\). The orbits are described by \(x\) modulo the additive group generated by \(b\), with this exchange rule. For a mixed pair \([x:1],[1:y]\), orbit labels are the residue class of \(x\) modulo that additive group and \(y/(1-xy)\). The latter coordinate results from translation by \(-x\). Two lines in the second chart cannot be complementary. On the nonsplit side write \(R'_n=R_n[\omega]\), with \(\omega^2\) a nonsquare unit and involution \(\omega\mapsto-\omega\). Every pair is \(\{x+y\omega,x-y\omega\}\) with \(x\in R_n\), \(y\in R_n^\times/\{\pm1\}\); translation changes only \(x\). These descriptions give the full-width action and both degrees. Transitivity holds already in PSL: for the split pair the stabilizer in PGL has arbitrary determinant square class by diagonal scaling, and for the nonsplit pair the torus has this property by surjectivity of the norm of the unramified quadratic algebra. The norm is surjective on residue units and on successive principal units (by the trace), hence at finite level.

A basis-independent check of freeness is useful: if a nonidentity power \(u(jb)\) preserves a free line, divide its square-zero part by its exact common uniformizer power. The reduction of the line must be an eigenline of a nonzero rank-one nilpotent, which has only one eigenline even after the unramified quadratic extension. Two complementary lines therefore cannot both be preserved, and an odd-order element cannot exchange them. The relative width is the same for the ordered and unordered models.

For a proper geometric image one uses its actual orbit of sheets and the double cosets, not the full-set degrees. The pointwise width formulas, in a valid split integral model, still hold for those sheets. Outside the good range \eqref{eq:T-1} is a width computation \textbf{if} that normalized integral unipotent and action have been established; it is not a statement about the image. For example the constant-coefficient \(\operatorname{PSL}_2(\mathbf Z_p)\) in \(\operatorname{PSL}_2(\mathcal O)\) with \(\mathcal O/\mathbf Z_p\) totally ramified of index greater than one surjects modulo \(\pi\), but misses the new \(\pi\)-direction modulo \(\pi^2\). Residual surjectivity by itself does not imply full image at a ramified prime.

\begin{remark}[Ramified coefficient primes]
The local width formula does not entail full geometric image at ramified primes. For the matrices in \cite[\S1]{Takei16},
\[
 A=\begin{pmatrix}0&1\\-1&2\end{pmatrix},\qquad
 B=\begin{pmatrix}1&2+\lambda^{\rm CV}_{2r}\\0&1\end{pmatrix},
\]
the use of \cite[Corollary~2.4]{Takei16} in Takei's Lemma~2.10 and Theorem~2.11 requires \(2+\lambda^{\rm CV}_{2r}\not\equiv0\bmod\pi\). In particular it applies at good odd primes \(p\nmid r\) in our range \(p\ge5\); it does not justify an unrestricted reading of the printed image statement. When \(r=p^s\), the root \(-\zeta_{2r}\) reduces to \(1\) at the cyclotomic prime. The second displayed generator reduces to the identity and the first to a nontrivial unipotent, giving projective image \(C_p\), not \(\operatorname{PSL}_2(\mathbf F_p)\). Indeed \(2+\lambda^{\rm CV}_{2r}=(1+\zeta_{2r})(1+\zeta_{2r}^{-1})\) has valuation two in the full cyclotomic field and valuation one in its real subfield. Here \(e_0=\varphi(p^s)/2\); the two principal-level parabolic orders are \(p^{\lceil n/e_0\rceil}\) and \(p^{\max(0,\lceil(n-1)/e_0\rceil)}\). If the prime-to-\(p\) part of \(r\) is greater than one, the entry is nonzero by reduction of that part of the root of unity; this does not guarantee preservation of the original elliptic order or fullness at ramified prime powers.
\end{remark}

\subsection{Complete-fibre character criteria}\label{complete-fibre-character-criteria}

\begin{proposition}[Exact order of a divided fibre difference]\label{prop:complete-fibre}

Work geometrically in characteristic zero. Let $\Omega\to\mathbf P^1$ be a connected regular cover with group $G$ and $X=\Omega/H\xrightarrow{f}\mathbf P^1$. For distinct values $a,b$ let $m$ be the gcd of all the multiplicities in $f^*a$ and $f^*b$. Set $D=(f^*a-f^*b)/m$. Let
\[
d=\left|G/\langle [G,G],H,I_c\ (c\notin\{a,b\})\rangle^{\rm normal}\right|.
\]
Here $I_c$ is one inertia subgroup at every other branch value of the regular cover. Then $d\mid m$ and $[D]$ has exact order $m/d$ in $J(X)$. In particular the order is $m$ if $G$ is perfect, or more generally if there is no nontrivial quotient of the displayed kind of order dividing $m$.

\end{proposition}

\begin{proof}
Indeed, take \(z_{a,b}\) with divisor \((a)-(b)\) on the base. Its pullback has divisor \(mD\). If \([D]\) has order \(s\mid m\), choose \(v\) with divisor \(sD\). After absorbing a constant in the algebraically closed field, \(v^{m/s}=f^*z_{a,b}\). Its root field has degree \(m/s\): the valuation of \(z_{a,b}\) at \(a\) is one. This is a cyclic subextension of the regular cover, contained in the \(H\)-fixed field and unramified outside \(a,b\). In the other direction, for a cyclic subextension of degree \(j\) the Kummer function has valuations divisible by \(j\) away from \(a,b\). Modulo \(j\)th powers it is a power of \(z_{a,b}\), with exponent prime to \(j\), since \(\operatorname{Pic}^0(\mathbf P^1)=0\) and constants have \(j\)th roots. The subextension is therefore the field obtained by adjoining \(z_{a,b}^{1/j}\). Its root has divisor \((m/j)D\) on \(X\). The indicated abelian quotient is already cyclic, since killing all other inertia leaves the two opposite generators of the twice-punctured sphere. Its fixed field is the largest such subextension. Its inertia at \(a,b\) has order \(d\), so \(d\) divides all the multiplicities in \(X\). Taking \(j=d\) and comparing with \(m/s\) gives equality. This proof only needs the absence of a \textbf{cyclic} subextension of the specified kind; the subgroup \(H\) does not have to be normal.

\end{proof}

The rational base matters. On a positive-genus base \(mD=f^*(a-b)\) need not be principal; if \([a-b]\) is nontorsion, applying the norm rules out torsion of \([D]\), even with perfect deck group. Such examples over \(\mathbf C\) can be made on a genus-two base with a nontorsion difference by sending the two first handle generators (one in each handle pair) to generators of \(A_5\), their partners to \(1\), and the two meridians to inverse nontrivial elements. The fundamental group relation holds and Riemann existence gives the regular cover. On \(\mathbf P^1\) no such obstruction occurs. For a number-field model with \(a,b\) rational, \(D\) is a rational \emph{divisor}, not necessarily a sum of rational points, and retains the exact geometric order as a rational class.

The cyclic-subextension argument at \(m=p\) and \(G=\operatorname{PSL}_2(\mathbf F_p)\) is already in \cite[Proposition 6.5]{DarmonMerel}, for complete cusp fibres of a nonsplit level over a classical genus-zero Borel curve. The general form here allows mixed widths, composite gcd, and nonperfect groups with irrelevant abelian quotients. A determinant sign in PGL, for instance, does not affect a gcd that is a power of an odd prime.

The preceding criterion extends to several fibres (compare \cite[Proposition 6.5]{DarmonMerel}).

\begin{proposition}[Weighted complete fibres]\label{prop:weighted-fibres}

Work over an algebraically closed field of characteristic zero with $\Omega\to X=\Omega/H\xrightarrow{f}\mathbf P^1$ as above; the finite geometric group need not be projective linear. Let $a_i$ range over a nonempty selected set of branch values, and let $m_i$ be the gcd of the multiplicities of $f^*a_i$. Use
\[
\mathscr L=\bigl\{(c_i):c_i\in(1/m_i)\mathbf Z,\ \sum_i c_i=0\bigr\},
 \qquad
 \mathscr L_0=\mathscr L\cap\mathbf Z^{\{i\}}.
\]
Then the kernel of $\mathscr L/\mathscr L_0\to J(X)$, given by $(c_i)\mapsto[\sum_i c_i f^*a_i]$, is canonically isomorphic (with a fixed convention for the action on functions) to the characters of $G$ trivial on $H$ and on all inertia outside the selected values. This is an integral statement about weighted complete fibres.

\end{proposition}

\begin{proof}
Indeed the pullback of a principal divisor in this lattice to \(\Omega\) is \(G\)-invariant, so a defining function on \(X\) pulls back to a semi-invariant function with a constant character. Inertia outside the selected set fixes its nonzero value there. The function is already \(H\)-invariant, and a trivial character makes it a base function, giving exactly \(\mathscr L_0\). Conversely for such a character of order \(d\), take a nonzero eigenfunction in the function field of \(\Omega\) by the normal basis theorem. Its \(d\)th power lies in the base field, and the function itself is in the \(H\)-fixed field. Outside the selected values the associated cyclic subcover is unramified, so the base valuations of its \(d\)th power are divisible by \(d\). Subtract these integer valuations by a base function, using one selected point to balance the degree on \(\mathbf P^1\). The resulting eigenfunction gives precisely a principal weighted complete-fibre divisor of degree zero on \(X\); integrality is equivalent to the stated divisibilities by \(m_i\). This proves surjectivity and the kernel formula. The perfect-group case has zero character kernel; as in the two-fibre criterion it gives no information about differences of points within a fibre.
\end{proof}

\subsection{Torsion growth and non-descent}\label{torsion-growth-and-non-descent}

\begin{lemma}[Equivariant line-bundle descent]\label{lem:linear}
Let a finite group $H$ act on a smooth connected proper curve $Z$ in characteristic zero. An $H$-linearized line bundle on $Z$ descends with its linearization to $Z/H$ if and only if every point stabilizer acts trivially on its fibre. Any two linearizations on the same underlying line bundle differ by a character of $H$.
\end{lemma}
\begin{proof}
The necessity is immediate for pullbacks. Locally at a point of the quotient, completion and averaging an equivariant generator over its inertia group show that, when the fibre action is trivial, the invariant direct image is locally free of rank one and pulls back to the original bundle. The difference between two linearizations acts by global invertible functions on the proper connected curve, hence by constants satisfying the character relation.
\end{proof}

\begin{theorem}[Prime-power cusp growth and non-descent]\label{thm:tower-general}\label{thm:tower}

Suppose $p\ge5$, $\mathcal O/\mathbf Z_p$ is unramified of degree $f$, and the compatible \textbf{geometric} projective image at level one is full PSL or PGL. Assume the base is $\mathbf P^1$ with two distinct marked parabolic values, the local monodromy at both is primitive on the chosen integral lattice, and the projective representation takes values compatibly in $\operatorname{PGL}_2(\mathcal O)$. For principal, ordered or unordered split Cartan, and ordered or unordered nonsplit Cartan levels, write $X_n$ for the corresponding smooth compact quotient, $D_{n,a},D_{n,b}$ for its reduced parabolic fibres, $d_n=D_{n,a}-D_{n,b}$, $\delta_n=[d_n]$, and $\pi_n:X_n\to X_{n-1}$ for $n\ge2$. Then
\begin{equation}
\begin{gathered}
\operatorname{ord}(\delta_n)=p^n,\qquad \pi_n^*\delta_{n-1}=p\delta_n,\qquad \pi_{n*}\delta_n=(Q^j/p)\delta_{n-1},\\
 j=3\text{ for principal levels},\quad j=2\text{ for Cartan levels.}
\end{gathered}        \label{eq:T-2}
\end{equation}
The two transition identities apply for $n\ge2$ and hold on divisors. In the split-pair prime-field case, they specialize to
\begin{equation}\label{eq:oldnorm}
\pi_n^*d_{n-1}=pd_n,\quad \pi_{n*}d_n=pd_{n-1},\qquad d_i=D_{i,a}-D_{i,b}.
\end{equation} Pullback on Jacobians is injective and the norm kernel is connected. For $1\le m<n$,
\begin{equation}
\langle\delta_n\rangle\cap\pi_{n:m}^*J(X_m)
       =\langle p^{n-m}\delta_n\rangle.                         \label{eq:T-3}
\end{equation}
In particular the quotient class has exact order $p^{n-m}$. If the tower and both marked fibres descend to a number field, the specified generators are rational over that field. This concerns forgetting level alone, with no Borel correspondence divided out.

\end{theorem}

\begin{proof}

\textbf{Image and order.} For admissible Clark--Voight levels the local image is known \cite{ClarkVoight}; the following lifting argument is useful for a matched integral family. The reduction kernel from level $n$ to $n-1$ is the additive $\mathfrak{sl}_2(k)$ at odd $p$, via $1+p^{n-1}N$ in projective representatives. The power $u(b)^{p^{n-1}}$ is a nonzero element along its upper-root direction. The $\mathbf F_p$-span of its conjugates is the whole kernel: a diagonal matrix of determinant one scales the direction by squares, squares span $k$ additively (differences of two squares give every element), the Weyl element gives the lower direction, and a lower unipotent conjugate supplies the diagonal. This proves full image inductively, with the determinant class determined at level one. In contrast, the powers of a single root element only give its $\mathbf Z_p$-multiples; assuming generation over the entire residue field from that observation would not prove fullness.

$\operatorname{SL}_2(R_n)$ is generated by elementary matrices by local row reduction. Its diagonal $\operatorname{diag}(2,2^{-1})$ makes the upper and lower root elements commutators because $4-1$ and $4^{-1}-1$ are units. Thus PSL is perfect, and PGL has only the determinant-square abelian quotient of order two. By the width calculation all these fibres have width $p^n$. Apply Proposition \ref{prop:complete-fibre} with $m=p^n$. At a level step the relative cusp index is $p$ and the degree is $Q^j$, so there are $Q^j/p$ geometric preimages of each cusp; this proves \eqref{eq:T-2}. For reference, the norm in \eqref{eq:T-2} has order $p^{\max(0,n-jf)}$ (order one denotes zero). The $\mathbf Z_p$ split case has multiplier $p$, not zero in general for $n\ge3$.

\textbf{Non-descent.} Use the compatible regular covers $\Omega_n$. Pulling back $D_{n,a}-D_{n,b}$ to $\Omega_n$ still gives the difference of \emph{reduced} fibres by freeness of cusp inertia. Its line bundle has the natural linearization of the invariant divisor. At a point over $a$ the element $h=u(b)^{p^{n-1}}$ of relative inertia acts on the line-bundle fibre by a primitive $p$th root $\xi$ (the divisor coefficient is one). Take $g$ lifting the diagonal element $\operatorname{diag}(2,2^{-1})$ in the same basis. The weight of $ghg^{-1}=h^4$ at the translated cusp is also $\xi$. If the line bundle pulled back from the lower regular curve, one could make both weights trivial by multiplying its linearization by a character of the last reduction kernel. By Lemma~\ref{lem:linear}, a pullback has a linearization trivial on point stabilizers and two linearizations of one bundle differ by a character. This would give $\chi(h)=\chi(h)^4=\xi^{-1}$, impossible at $p\ge5$. A pullback from $X_{n-1}$ would pull back from $\Omega_{n-1}$ in the regular square. Thus $\delta_n$ is not old; its $p$-multiple is old by \eqref{eq:T-2}.

\textbf{Injectivity and older levels.} Let $\widetilde H_{n-1}$ be the inverse image of the lower stabilizer in $G_n$. A line bundle trivialized by pullback to $X_n$ gives, on the trivial bundle upstairs on $\Omega_n$, a character of $\widetilde H_{n-1}$ trivial on $H_n$ and on all point inertia for the map to $X_{n-1}$. In particular it kills the conjugates of $h$ in the last kernel. These span the kernel by the image argument above. Standard stabilizers reduce surjectively (trivially for the principal level, or by lifting diagonal or quadratic-algebra units and the exchanging element). Hence $\widetilde H_{n-1}=H_n\cdot\ker(G_n\to G_{n-1})$, and the character is trivial. The invariant trivialization descends, so the original line bundle was trivial. Duality gives the connected norm kernel. Iterating the one-step cyclic intersection using this injectivity proves \eqref{eq:T-3}.

\end{proof}

In the principal and Cartan cases the canonical real zero-period lift of the reduced-fibre difference has exact denominator \(p^n\), by the Abel--Jacobi criterion for zero-period relative lifts; equivalently it is \(p^{-n}\) times the transfer of a path from \(b\) to \(a\) on the base. The traced holomorphic differentials on the base vanish. With the two marked values normalized to $0,1$ one has
\begin{equation}\label{eq:Fn}
\operatorname{div}_{X_n}(T/(T-1))=p^n d_n.
\end{equation} For \(\Gamma_0\) and the stated \(\Gamma_1\), each parabolic has width-one sheets and hence the gcd of the \textbf{full} fibres is one. This argument finds no nontrivial full-fibre class there, and stripping off the width-one points changes the divisor and the proof. It also says nothing about individual differences in one fibre. The individual-cusp problem requires additional arithmetic or period information.

For composite good ideals, in the factorwise projective principal or Cartan construction the cusp width is the lcm of the local widths (all are full in these actions). Suppose the simultaneous geometric image contains the product of the projective special-linear factors, as in the simultaneous reduction theorem above. Fullness of the individual projections is not a substitute for this hypothesis. The degree-zero reduced two-fibre difference then has that exact order: the product of the projective special-linear factors is perfect and any remaining determinant quotient is a \(2\)-group. In particular repeated places over one rational prime contribute the largest of their powers, not their product. This paragraph makes no assertion about old-space intersections at composite ideals.

\begin{remark}[Prime-field specialization]
For the marked prime-field applications in the following section, opposite primitive unipotents with unit parameters generate the elementary upper and lower root subgroups by their powers. If the whole geometric image is contained in the determinant-one projective group, the image is therefore full at every level. This argument is specific to residue degree one; in the general theorem the full residual image is an explicit hypothesis. In the split-normalizer case $\deg(X_n/\mathbf P^1)=p^{2n-1}(p+1)/2$ and $\deg(X_n/X_{n-1})=p^2$. The norm in \eqref{eq:oldnorm} has order $p^{n-2}$ for $n\ge2$, so the class of the complete reduced-fibre difference is not generally in the norm kernel at higher levels.
\end{remark}

\subsection{Triangular signatures and arithmetic realizations}\label{triangular-signatures-and-arithmetic-realizations}

\begingroup\small\setlength{\tabcolsep}{4pt}
\begin{longtable}[]{@{}
  >{\raggedright\arraybackslash}p{(\columnwidth - 4\tabcolsep) * \real{0.3333}}
  >{\raggedright\arraybackslash}p{(\columnwidth - 4\tabcolsep) * \real{0.3333}}
  >{\raggedright\arraybackslash}p{(\columnwidth - 4\tabcolsep) * \real{0.3333}}@{}}
\toprule\noalign{}
\begin{minipage}[b]{\linewidth}\raggedright
Faithful signature, in Clark--Voight conventions
\end{minipage} & \begin{minipage}[b]{\linewidth}\raggedright
Trace fields and images at good places
\end{minipage} & \begin{minipage}[b]{\linewidth}\raggedright
Cuspidal consequence
\end{minipage} \\
\midrule\noalign{}
\endhead
\bottomrule\noalign{}
\endlastfoot
\((r,\infty,\infty)\) & \(E=F=\mathbf Q(\lambda^{\rm CV}_{2r})\), so full geometric PSL in the good range. For odd \(r\), \(f\) is the least \(j\) with \(p^j\equiv\pm1\bmod r\). Takei's explicitly integral parabolics have a unit entry and translation parameter \(2+\lambda^{\rm CV}_{2r}\), the latter a unit away from \(r\) by Takei's journal Lemma~2.8. The marked Frey comparison identifies the faithful plus \(r=5\) application at its specified prime. & Two parabolic fibres, so \eqref{eq:T-2}--\eqref{eq:T-3} apply geometrically at every good prime to the principal and both Cartan levels. This does not identify every such cover with a marked Frey scheme. \\
\((r,r,\infty)\) & \(E=\mathbf Q(\lambda^{\rm CV}_r)\) and \(F=\mathbf Q(\lambda^{\rm CV}_{2r})\), equal for odd \(r\). The comparison in \cite{DGms} identifies the integral projective lattices at the primes over \(11\), where \(\alpha=(\sqrt5-1)/2\). Under the marked field identification \(\lambda^{\rm CV}_5\mapsto-1-\alpha\), the prime \((11,\alpha-3)\) corresponds to \((11,\lambda^{\rm CV}_5-7)\). Its cusp in the Hecke inclusion has translation \(2\lambda^{\rm CV}_{2r}\) in the standard Hecke coordinate; at good places the cusp is primitive in the Clark--Voight order. & One parabolic base value. No two-parabolic class. On the \textbf{principal} cover the two elliptic fibres have uniform width \(r\); for odd \(r\) their divided difference has exact order \(r\) by Proposition~\ref{prop:complete-fibre}. It is supported at elliptic branch points and is not cuspidal. \\
\((q,r,\infty)\) & \(E=\mathbf Q(\lambda^{\rm CV}_q,\lambda^{\rm CV}_r,\lambda^{\rm CV}_{2q}\lambda^{\rm CV}_{2r})\), \(F=\mathbf Q(\lambda^{\rm CV}_{2q},\lambda^{\rm CV}_{2r})\). For both finite orders odd they agree. Otherwise use the Clark--Voight splitting test, not just \(f\); as one moves among primes the geometric local quotient can be PGL. & One parabolic base value; cusp versus elliptic gcd is one at good places. For the principal cover, the gcd of the \textbf{two elliptic fibres} is \(\gcd(q,r)\); the exact order is \(\gcd(q,r)\) in PSL and \(\gcd(q,r)/2\) in PGL. In the latter case both elliptic generators have nonsquare sign and even order, so the determinant quotient of order two is precisely the cyclic subextension unramified away from those two values. The one-cusp Hecke signature \((2,5,\infty)\) requires the distinct single-fibre analysis below. \\
\end{longtable}
\endgroup

\textbf{Scope of the Darmon--Gassner comparison.} In \cite[Proposition~5.3 and its proof]{DGms}, the marked lifts coincide projectively under the completed local splitting, not just modulo \(11\). Its order calculation is \(R[A,P]_{\mathfrak p_i}=M_2(R_{\mathfrak p_i})\), and the alternative invariant-order representatives differ by units. Reducing that same comparison modulo \(11^n\) gives the geometric projective cover identification at each power with the indicated prime exchange. Arithmetic descent of a particular marked tower cannot be inferred just from this complex identification. Cusp widths alone do not decide the individual difference on this cover with one parabolic value. For its arithmetic determination by the marked elliptic norm see Section~\ref{sec:classification}.

\textbf{The TTV family at split and inert primes.} The integral RM lattice calculation in \cite{TTVms} proves for the minus \(r=5\) family the projective lifts \(u(1),\ell(-(2+\alpha))\) on a homothetic \(\mathcal O_K^2\), \(K=\mathbf Q(\sqrt5)\) and \(\alpha^2+\alpha-1=0\). This is the \(T\)-line system, the normalized quadratic pullback by \(s=4T(1-T)\), not the faithful \(\Delta(5,\infty,\infty)\) representation. At split \(p\ge7\) the opposite root matrices already generate by powers at level one. At inert \(p\ge7\), they have distinct fixed lines and order \(p\), excluding a Borel, Cartan normalizers and the finite exceptional groups in Dickson's classification. The only proper subfield would be \(\mathbf F_p\), but the invariant \(\operatorname{tr}(u(1)\ell(-(2+\alpha)))^2/\det=1-\alpha\) is not in that field. Thus the geometric image is PSL at level one, over \(\mathbf F_{p^2}\) in the inert case; the lifting argument gives all powers. This uses the integral marking and does not infer an arithmetic image of a specialized Jacobian.

The split and nonsplit pair schemes of the RM torsion are defined over \(K\) and both marked base values and reduced fibre divisors are defined over $K$. In particular at the inert prime above \(7\) one obtains \eqref{eq:T-2}--\eqref{eq:T-3} with \(Q=49\) over this scheme; the level-one split and nonsplit cusp counts per parabolic fibre are \(175\) and \(168\), with width \(7\), and the Borel has one fixed line and seven \(7\)-cycles. These are evaluations of the width formulas. On the linear coefficient representation, the determinant is cyclotomic before passing to the projective determinant square class (the self-adjoint RM and Weil pairing identify the alternating coefficient pairing with cyclotomic similitude). At inert \(p\) the prime-field determinant units are squares in \(\mathbf F_{p^2}\) and hence in \(\mathcal O^\times\); arithmetic and geometric projective images coincide. At split \(p\ge7\) the arithmetic image is PGL and the projective frame constants are \(K(\sqrt{(-1)^{(p-1)/2}p})\); the cyclotomic character gives this sign and \(K\cap\mathbf Q(\zeta_p)=\mathbf Q\). Neither statement says that all individual cusps are rational. This also illustrates why geometric PGL in the Clark--Voight splitting test and arithmetic PGL of a Frey local system must be kept separate.

\section{Arithmetic realizations in three Frey families}
\label{sec:applications}
For the two $r=5$ families the integral comparison specifies the lattice and coefficient embedding. For the minus $r=7$ family we state the additional hypotheses required. The statements concern \emph{actual Frey torsion}, not arbitrary rigid local systems with the same complex monodromy.
\begin{table}[htbp]
\centering\small
\caption{Marked applications of Theorem~\ref{thm:tower}; the abstract $p$ is the auxiliary residue characteristic.}
\begin{tabularx}{\textwidth}{@{}p{.19\textwidth}p{.34\textwidth}X@{}}
\toprule
Family & Field and coefficient prime & Geometric meaning of the marked level tower\\
\midrule
Minus $r=5$ & $K=\Q(\sqrt5)$, $\mf p=(11,\alpha-3)$, $\alpha=(\sqrt5-1)/2$ & Split Cartan levels of $\Delta(2,5,\infty)$, normalized pullbacks by $s=4T(1-T)$.\\
Plus $r=5$ & Same field; prime $(11,\alpha-3)$ for the separately defined plus RM action & Faithful split Cartan levels of $\Delta(5,\infty,\infty)$, with an independently marked real constituent.\\
Minus $r=7$ (conditional) & $K_7=\Q(2\cos(\pi/7))$, $\mf l=(13,\lambda_7-3)$ & Normalized Hecke pullbacks of $\Delta(2,7,\infty)$ levels, conditional on the marked integral comparison.\\
\bottomrule
\end{tabularx}
\end{table}

For the minus $r=5$ family,
\begin{equation}\label{eq:minus5}
y^2=x^5-5x^3+5x+2-4T,
\qquad A_0=u(1),\qquad A_1=\ell(-(2+\alpha)),
\end{equation}
where $u(z)=\begin{psmallmatrix}1&z\\0&1\end{psmallmatrix}$ and $\ell(z)=\begin{psmallmatrix}1&0\\z&1\end{psmallmatrix}$. The two off-diagonal coefficients are units at $\mf p$, and the integral TTV comparison supplies the integral RM marking \cite{TTVms}. For the plus $r=5$ model $y^2=(x+2)(x^5-5x^3+5x+2-4T)$, the integral coefficient comparison identifies the corresponding coefficient $c_+=2-\alpha$ and obtains opposite primitive unipotents in the marked $\mf p$-adic lattice. The commutator invariant distinguishes the two markings; equality of the abstract projective groups does not identify the arithmetic curves.

For the minus $r=7$ family, the proposed comparison uses $\lambda_7=2\cos(\pi/7)$ and the degree-one prime $(13,\lambda_7-3)$. The proposed normalized cusp coefficient $c_-=\lambda_7^2$ reduces to $9\pmod{13}$, a unit. This example is conditional on identifying the actual marked integral Dickson-family RM system with the indicated Hecke pullback, with primitive parabolics and full residual geometric image. The all-power arithmetic image and determinant-square constant field $K_7(\sqrt{13})$ also require the corresponding determinant calculation. The two $r=5$ cases have the determinant-square constant field $K(\sqrt{-11})$; see Sections~\ref{sec:monodromy} and \ref{sec:covers}. The $r=7$ comparison is not supplied by \cite{TTVms} and is not used in the general theorem.

The faithful $(r,r,\infty)$ Darmon--Gassner constituent has only one parabolic base value $t=\infty$ \cite{DGms}. Thus a reduced-fibre difference over \emph{two distinct} parabolic values cannot be made there. A replacement must compare cusps or cuspidal constituents in the single parabolic fibre, requiring a separate torsion calculation. For the marked level-eleven Borel cover the elliptic norm gives such a calculation in Section~\ref{sec:classification}. The general single-fibre problem remains open.

\section{The marked prime-square example}
\label{sec:p2}

Sections~12--14 treat the two TTV families at level $121$. Section~\ref{sec:incidence-general} proves the general result independently.
Put $p=11$ and use the minus $r=5$ marking from \eqref{eq:minus5}. The Hensel root of $\alpha^2+\alpha-1$ congruent to $3\pmod{11}$ is $\alpha\equiv36\pmod{121}$. Accordingly the marked matrices modulo $121$ are
\[
A_0=\begin{pmatrix}1&1\\0&1\end{pmatrix},\quad
A_1=\begin{pmatrix}1&0\\83&1\end{pmatrix},\quad
A_\infty=\begin{pmatrix}1&120\\38&84\end{pmatrix},\quad
A_0A_1A_\infty=I.
\]
The projective image is $\PSL_2(\Z/121)$, of order $878460$, with reduction kernel $\mathfrak{sl}_2(\mathbf F_{11})$ of order $11^3$. The level-$11$ and level-$121$ split-pair covers have degree $66$ and $7986$ over $\PP^1_T$ and genera $21$ and $3129$, respectively. Their passports are
\begin{equation}\label{eq:passports}
\begin{array}{c|ccc}
&0&1&\infty\\\hline
Y_1&11^6&11^6&1\,5^{13}\\
Y_2&121^{66}&121^{66}&1\,5^{1597}.
\end{array}
\end{equation}
At the cusp values $0$ and $1$, every upper split-pair inertia orbit has width $121$ and the relative index is $11$. The level-$121$ divisor relation, from $T/(T-1)$, gives $121d_2\sim0$; the perfectness and inertia arguments above show
\[
\ord(\delta_2)=121,\qquad\pi^*\delta_1=11\delta_2,
\quad\pi_*\delta_2=0,
\quad\delta_2\notin\pi^*J(Y_1).
\]
This gives the prime-square specialization. Its proof is stronger than rational isogeny comparison: the obstruction is geometric and excludes membership in the old Jacobian even over $\bar K$.

\section{The Borel-incidence refinement at level \texorpdfstring{$121$}{121}}
\label{sec:tower-incidence}
\subsection{The incidence maps and their operator identities}
At level $p^n$, let $X_{B,n}$ be the Borel line cover, and let $M_n:J(Y_n)\to J(X_{B,n})$ be the correspondence given by choosing a member of a complementary pair. Write $M_n^t$ for the adjoint with respect to the principal Jacobian polarizations. For $n=2$ put $b:X_{B,2}\to X_{B,1}$, reduction of lines, and $\pi=\pi_2$.

\begin{proposition}[Incidence identities]\label{prop:gram}
On $J(X_{B,2})$ and the indicated Jacobians,
\begin{align}\label{eq:gram}
M_2M_2^t&=[121]-b^*b_*,\\
\label{eq:comp1}M_2^t b^*&=\pi^*M_1^t,\\
\label{eq:comp2}M_2\pi^*&=11b^*M_1,
\end{align}
and $M_2\delta_2=0$ in $J(X_{B,2})$.
\end{proposition}
\begin{proof}
On the finite line sheets each line has $121$ complementary partners; two different lines have one common complementary pair if their reductions are distinct and none otherwise. The sheet Gram operator is $121I+\mathbf1-b^*b_*$; the whole-fibre correspondence $\mathbf1$ acts trivially on Jacobians because the base is $\PP^1$. Counting flags before and after reduction gives \eqref{eq:comp1}--\eqref{eq:comp2}. Finally, on the reduced cusp fibres, the line--pair correspondence sends $d_2$ to the divisor of $T/(T-1)$ pulled back to the Borel cover; this is principal. The whole-fibre term remains nonzero as an operator on the relative cusp lattice, so these Jacobian identities do not give the corresponding identities on relative homology.
\end{proof}

The upper Borel curve has degree $132$ and genus $41$; its branch cycles at $0,1,\infty$ are $1^{11}121$, $1^{11}121$, $1^2 5^{26}$. The level-one Borel curve has genus $3$. The Gram operator acts by $110$ on the old Borel factor and by $121$ on the Borel norm-kernel factor. Both scalars are divisible by $11$; neither the rational decomposition nor the identity $M_2\delta_2=0$ decides whether $\delta_2$ lies in the incidence image.

\subsection{The theorem and its homological meaning}
\begin{theorem}[Cuspidal survival beyond old and Borel incidence]\label{thm:E3}
Let $K=\Q(\sqrt5)$, $\mf p=(11,\alpha-3)$ and let $Y_1,Y_2$ be the marked minus TTV split Cartan curves at levels $11,121$. Put
\[
\mathcal A=\pi^*J(Y_1)+\im(M_2^t)\subseteq J(Y_2),\qquad
A=J(Y_2)/\mathcal A.
\]
Then, over $\bar K$,
\begin{equation}\label{eq:E3}
\langle\delta_2\rangle\cap\mathcal A=\langle11\delta_2\rangle.
\end{equation}
The image of $\delta_2$ in $A(K)$ generates a constant cyclic subgroup of exact order $11$. The image sum $\mathcal A$ has dimension $59$ and $A$ has dimension $3070$. On $11$-adic integral homology the sum of the old and upper Borel-incidence image lattices is saturated.
\end{theorem}

The proof is an integral calculation in compact homology. The saturation assertion is needed because $H_1(A,\Z_{11})=L/N$, where $N$ is the saturated intersection of the rational period subspace of $\mathcal A$ with the ambient integral period lattice. A rank calculation over $\Q$ alone would not decide the torsion class.

\subsection{Membership in the quotient lattice}
Fix a complex embedding and set
\[
L=H_1(Y_2,\Z_{11}),\qquad
S=\pi^!H_1(Y_1,\Z_{11})+(M_2^t)_*H_1(X_{B,2},\Z_{11}),
\]
\[
N=L\cap(S\otimes_{\Z_{11}}\Q_{11}).
\]
The lattice $N=H_1(\mathcal A,\Z_{11})$ is saturated. Let $\gamma_2$ be an integral relative chain with boundary $d_2$, and let $\sigma$ denote the oriented path from $1$ to $0$ on the base. Write $f_i:Y_i\to\PP^1_T$ for the level maps. Define the integral absolute class
\begin{equation}\label{eq:v}
 v=121\gamma_2-f_2^!\sigma\in H_1(Y_2,\Z).
\end{equation}
The transferred base path has boundary $121d_2$ and zero holomorphic periods, so the class represented by $v/121$ is the rational absolute period representative of $\delta_2$. Therefore
\begin{equation}\label{eq:membership}
 \delta_2\text{ survives in }A
 \quad\Longleftrightarrow\quad v\notin N+121L.
\end{equation}
Once the rank calculation gives $S=N$, one can test membership in $S+121L$ directly. Before saturation is known, a cochain vanishing on $S$ need not vanish on $N$. In general, if $121N\subseteq S$, multiplying by $121$ gives a sufficient test for survival, namely $121v\notin S+11^4L$.

\subsection{Compact graph cochains and the exact certificate}
The proof uses the cellular graph obtained by taking the inverse image of a path joining $1$ to $0$ on the base. Its edges are finite pair sheets, vertices are cycles of the two parabolic permutations, and compactification is enforced by the polygonal face relations at $\infty$. If $a_0,a_1$ act on the edge set, a face cycle of $a_1a_0$ contributes the relation
\begin{equation}\label{eq:faces}
R_C=\sum_{e\in C}(e-a_0e).
\end{equation}
A primal spanning tree and a disjoint dual spanning tree give a free integral basis of compact absolute homology using only unit pivots. The lower-level transfer sums over the upper edges reducing to a given lower edge; the incidence transpose sums the two line contributions for each pair. These are the push--pull homology maps of the algebraic correspondences.

\begin{proposition}[Exact integral certificate]\label{prop:certificate}
For the marked matrices at level $121$ the compact homology ranks of $(Y_1,Y_2,X_{B,1},X_{B,2})$ are $(42,6258,6,82)$. The combined map
\[
H_1(Y_1,\Z_{11})\oplus H_1(X_{B,2},\Z_{11})\longrightarrow L
\]
has rational rank $118$ and rank $118$ modulo $11$; hence $S=N$. There is a closed cochain $c$ modulo $121$ which is zero on both transfer images and for which
\begin{equation}\label{eq:ev}
 c(v)\equiv55\pmod{121}.
\end{equation}
\end{proposition}
\begin{proof}[Proof of sufficiency of the finite checks]
The source has $42+82=124$ dimensions. From $M_2^t b^*=\pi^*M_1^t$ the common image has at least the $6$-dimensional subspace coming from $H_1(X_{B,1},\Q)$, so the rational rank is at most $118$. A calculation using the first $211$ upper compact coordinates exhibits $118$ independent rows modulo $11$, proving rational rank exactly $118$ and a unit maximal minor. Since the rational span has rank $118$, the image is already saturated over $\Z_{11}$.

The explicit cochain is checked to be closed against every face relation \eqref{eq:faces}. Its pullback to each source graph is a vertex coboundary modulo $121$, so it annihilates both image homology lattices. Finally the transfer of the oriented base arc is the sum of the oriented upper edges. Hence the cochain $c$ evaluates on \eqref{eq:v} as $c(v)\equiv-\sum_e c(e)\equiv55\pmod {121}$. It therefore annihilates $S+121L=N+121L$ but not $v$, proving \eqref{eq:membership}. The order in the quotient divides $11$ because $11\delta_2$ is old, and is nonzero by the detected evaluation. This gives \eqref{eq:E3}. The dimension claim follows from $\dim\mathcal A=118/2=59$ and $g(Y_2)=3129$.
\end{proof}

\begin{remark}[Computational verification]
Appendix~C gives the computational details for the minus family. The graph transfers above induce the stated Jacobian correspondences.
\end{remark}

\section{The plus TTV family at level 121}
\label{sec:E4}
\subsection{The two projective monodromy groups}
The minus $r=5$ example of Theorem~\ref{thm:E3} is a normalized pullback of the Hecke $\Delta(2,5,\infty)$ level system. The separately marked plus family is
\[
 C_5^+(T):\quad y^2=(x+2)(x^5-5x^3+5x+2-4T),
\]
whose distinguished real image is faithfully $\Delta(5,\infty,\infty)$. This plus family is distinct from the plus constituent studied in \cite{DGms}. In its specified RM action, the coefficient $c_+=2-\alpha$ gives the lower-left parameter $-c_+=-(2-\alpha)\equiv34\pmod{121}$ at the labelled prime $\mf p=(11,\alpha-3)$, and hence the positively marked matrices
\[
 A_0^+=u(1)=\begin{pmatrix}1&1\\0&1\end{pmatrix},\qquad
 A_1^+=\ell(34)=\begin{pmatrix}1&0\\34&1\end{pmatrix}
 \pmod{121}.
\]
The minus marking has $A_1^-=\ell(83)$; their residual commutator-trace invariants minus $2$ are $1$ for plus and $3$ for minus. Their passports agree but their ordered marked projective representations are not simultaneously conjugate. The plus identification uses its own real multiplication operator and local lattice, not a relabelling of the minus geometric model \cite{TTVms}; see Sections~\ref{sec:monodromy} and \ref{sec:covers}.

\begin{theorem}[Cuspidal survival for the plus family]\label{thm:plus}
Let $Y_i^+,B_i^+$ be the plus split-pair and Borel-line covers at levels $11^i$, let $\delta_2^+$ be the reduced cusp-fibre difference, and put
\[
 \mathcal A^+=\pi_+^*J(Y_1^+)+\im(M_2^{+,t}),\qquad A^+=J(Y_2^+)/\mathcal A^+.
\]
Then $\langle\delta_2^+\rangle\cap\mathcal A^+(\bar K)=\langle11\delta_2^+\rangle$. Its image generates a constant cyclic subgroup of exact order $11$ over $K=\Q(\sqrt5)$. The combined old and incidence homology image is saturated at $11$, of rank $118$, and $\dim A^+=3070$.
\end{theorem}
For the plus family the combined map has rank $118$ modulo $11$. Adjoining the column of $z=11\gamma_2-\pi^!\gamma_1$ raises the rank to $119$, with the paths chosen as in \eqref{eq:zprime} below. The cochain calculation uses the numerator $v_2$ defined for this marking as in \eqref{eq:v}. Since $v_2=\pi^!v_1+11z$, a cochain $c$ annihilating both images modulo $121$ satisfies $c(v_2)\equiv11c(z)\pmod{121}$. The chosen cochain gives $c(z)\equiv5\pmod{11}$ and hence $c(v_2)\equiv55\pmod{121}$. The minus calculation gives the same residue for its chosen cochain. In each case it is the nonvanishing of the projected cusp class that is independent of the choice.

\subsection{The homological criterion}
Work at prime-square level with residue field $\F_p$, $p\ge5$. Write $B_i$ for the Borel line curve at level $p^i$. As above, let $\mathcal A=\pi^*J(Y_1)+\im(M_2^t)$ and $A=J(Y_2)/\mathcal A$. Set
\[
 L=H_1(Y_2,\Z_p),\qquad
 S=\pi^!H_1(Y_1,\Z_p)+(M_2^t)_*H_1(B_2,\Z_p),\qquad
 N=L\cap(S\otimes\Q_p).
\]
The rational image rank is
\begin{equation}\label{eq:rankgeneral}
 r=2g(Y_1)+2g(B_2)-2g(B_1),
\end{equation}
by the identity $M_2^tb^*=\pi^*M_1^t$ and the injectivity of the transpose incidence on the appropriate rational Borel factors. In particular the common lower Borel factor gives the \emph{only} rational dependency among the two source lattices. The integral issue is whether their sum already equals $N$.

Write $f_i:Y_i\to\PP^1_T$ for the level maps and $\sigma$ for the oriented base path from $1$ to $0$. Choose integral relative classes $\gamma_i$ with $\partial\gamma_i=d_i$, and put
\begin{equation}\label{eq:zprime}
 z=p\gamma_2-\pi^!\gamma_1\in H_1(Y_2,\Z),\qquad
 v_i=p^i\gamma_i-f_i^!\sigma,
\end{equation}
so that $v_2=\pi^!v_1+pz$. The projected cuspidal point is represented by $z/p$ in the quotient's real period space. The compact-homology construction gives the integral criterion
\begin{equation}\label{eq:E4rank}
 \begin{aligned}
 S=N\ &\Longleftrightarrow\ \operatorname{rank}_{\Fp}\bar F=r,\\
 \delta_2\ne0\text{ in }A
 &\Longleftrightarrow\ \operatorname{rank}_{\Fp}(\bar F\mid\bar z)=r+1
 \quad\text{if }S=N,
 \end{aligned}
\end{equation}
where $F$ is the combined old and incidence transfer on absolute homology. If $S$ is not saturated, one must first account for the saturation defect before using the rank test for survival. For the two $r=5$ markings the source ranks are $(42,82)$, the common Borel rank is $6$, and both tests give $118,119$. We now prove saturation for the combined map.

\section{Integral saturation at prime-square level}\label{integral-saturation-at-prime-square-level}
\addtocontents{toc}{\protect\setcounter{tocdepth}{2}}

\label{sec:incidence-general}\label{sec:E5}

This section proves Theorems B--D in three steps: determine the integral image of old transfer and incidence; compare the induced endomorphisms of the quotient with the scalars on the boundary; and test whether the relative extension splits. The second and third steps ask different questions even though they use the same quotient.

Let \(p\ge5\), let \(\mathcal O/\mathbf Z_p\) be unramified of degree \(f\), and put \(k=\mathbf F_Q\), \(Q=p^f\), and \(R_i=\mathcal O/p^i\mathcal O\). Work geometrically in characteristic zero. The marked system is a projective representation of the fundamental group of \(\mathbf P^1\setminus\{0,1,\infty\}\), with full image \(G_2=\mathrm{PSL}_2(R_2)\) at level \(p^2\) and compatible reduction at level \(p\). The first two meridians \(a_0,a_1\) are primitive projective unipotents: in an integral chart, each is represented at level two by translation by a unit. Use \(t=a_1a_0\) for the inverse third meridian up to conjugacy. In particular \(a_0\) and \(a_1\) generate the image. The parabolic inertia is \textbf{cyclic}, of order \(p^i\) at level \(p^i\); it is not the whole additive root group when \(f>1\).

Let \(B_i\) and \(Y_i\) be the smooth compactifications of the covers of lines and of unordered complementary pairs of free lines. Write \(b:B_2\to B_1\), \(\pi:Y_2\to Y_1\), and \(M_i:J(Y_i)\to J(B_i)\) for the correspondence that chooses a member of a pair; \(M_i^t\) is its transpose. The full projective group acts transitively on both sheet sets (choose a basis with the prescribed line or pair and scale one vector to fix its determinant), so all four curves are connected. The notation \(M_i\) will also denote the induced map on compact homology and \(I_i=(M_i^t)_*\), \(I=I_2\). Set \[
\begin{aligned}
 F_H(x,y)&=\pi^!x+Iy, & D_H(u)&=(-I_1u,b^!u),\\
 L&=H_1(Y_2,\mathbf Z_p), & S&=\operatorname{im}F_H,\qquad
 N=L\cap(S\otimes_{\mathbf Z_p}\mathbf Q_p).
\end{aligned}
\] Let \(d_i\) be the reduced fibre over \(0\) minus the reduced fibre over \(1\) on \(Y_i\), \(\delta_i=[d_i]\), and put \(\mathcal A=\pi^*J(Y_1)+\operatorname{im}M_2^t\).

\begin{theorem}[Integral saturation and cuspidal survival]\label{thm:incidence-general}\label{thm:E5}

Under these hypotheses:
\begin{enumerate}
\item The rational kernel of $F_H$ is $\operatorname{im}(D_H\otimes\mathbf Q_p)$, and the integral kernel is the primitive, split sublattice $\operatorname{im}D_H$. The rank of $S$ is $2\bigl(g(Y_1)+g(B_2)-g(B_1)\bigr)$.
\item The compact image is saturated: $S=N$.
\item In the geometric Jacobian,
   \begin{equation}\label{eq:E5main}
\langle\delta_2\rangle\cap\mathcal A=\langle p\delta_2\rangle .
\end{equation}
   The point $\delta_2$ has exact order $p^2$ on $J(Y_2)$, and its image has exact order $p$ on $J(Y_2)/\mathcal A$.
\item The integral Betti image is saturated at every prime, and the induced morphism
\[
 \bigl(J(Y_1)\times J(B_2)\bigr)/\operatorname{im}(-M_1^t,b^*)\longrightarrow\mathcal A
\]
is an isomorphism of abelian varieties.

\end{enumerate}
\end{theorem}

The full-image condition is a hypothesis on the marked system. Nothing in the proof infers it from a triangle signature or from arithmetic information about a specialization. When the level system and the two marked fibres are defined over a number field, the divisor classes, correspondences and quotient have their indicated arithmetic models, and the image of the marked rational class generates a constant order-\(p\) subgroup on that quotient. Geometric individual cusp points need not be rational.

\subsection{The rational kernel and its integral lattice}\label{the-rational-compact-kernel-and-its-primitive-integral-form}

Put \(P=\pi^!\) and \(B=b^!\) on compact homology. The degrees of \(\pi\) and \(b\) are \(Q^2\) and \(Q\). There are two independent residue-lift coordinates for a pair, and one for a line. The correspondence identities on compact homology, with the same identities on the Jacobians, are \begin{equation}
\begin{gathered}
 \pi_*P=Q^2,\qquad b_*B=Q,\qquad IB=PI_1,\qquad
 \pi_* I=Q I_1 b_*,\\
 M_2I=Q^2\,1-Bb_*,\qquad M_1I_1=(Q-1)\,1.                \label{eq:I-1}
\end{gathered}
\end{equation} For the equality \(IB=PI_1\), an upper pair is counted once if one of its two residual lines is the chosen lower line, and zero otherwise. Pushing a pair incident to one fixed upper line down to level one gives \(Q\) choices above its lower partner, proving the next identity. On upper line sheets \(M_2I\) gives diagonal entry \(Q^2\), off-diagonal entry one for lines of distinct residues, and zero for distinct lines of the same residue. Its matrix is \(Q^2\,1+\mathbf J-Bb_*\), where \(\mathbf J\) is the full-fibre correspondence. At level one the analogous matrix is \((Q-1)\,1+\mathbf J\): a line has \(Q\) partners and any two different lines determine one pair. These sheet counts are equalities of horizontal correspondences over the unbranched base, hence of their compactified correspondences with the indicated multiplicities. The \(\mathbf J\) terms disappear on compact \(H_1\), because they factor through the projective line. They are not to be removed on chains or relative cusp divisors.

Over \(\mathbf Q_p\), write \(y=B u+y_0\) with \(u=b_*y/Q\) and \(b_*y_0=0\). If \(F_H(x,y)=0\), then \[
             P(x+I_1u)+I y_0=0.
\] Applying \(\pi_*\) and using \eqref{eq:I-1} gives \(x+I_1u=0\). Now \(I y_0=0\) implies \(Q^2y_0=M_2I y_0=0\), so \(y_0=0\). The converse follows from \(IB=PI_1\). Thus the only rational relation is the lower Borel diagonal.

There is a direct integral splitting at \(p\): \begin{equation}
(x,y)\longmapsto -(Q-1)^{-1}M_1x                  \label{eq:I-2}
\end{equation} is a left inverse for \(D_H\) over \(\mathbf Z_p\). This uses the compact version of the last equality in \eqref{eq:I-1}, and \(Q-1\) is a unit. In particular, if \(x,y\) are integral and \(F_H(x,y)=0\), the rational parameter \(u\) above is integral. The source modulo \(D_H\) is free, and it injects into \(L\) with image \(S\). In particular its map modulo \(p\) has kernel \((L/S)[p]=(N/S)[p]\) by the integral exact sequence. This is the group one must compute; exactness of the edge modules alone would not suffice.

\subsection{The compact reduction test}\label{the-compact-reduction-test}

\subsubsection{Chain maps and the two parabolic vertices}\label{chain-maps-and-the-two-parabolic-vertices}

Use left permutation actions on the free sheet modules, first over \(\mathbf Z_p\), then over \(k\) by extension of the mod-\(p\) coefficients. The \(k\)-modules are \(V_0\) on lower lines, \(V_1\) on lower pairs and upper lines, and \(V_2\) on upper pairs. A chain is recorded by its coefficients on basis sheets. On edges the maps are \begin{equation}
\begin{aligned}
 D(h)&=\bigl((-h_i-h_j)_{\{i,j\}},(h_{\bar x})_x\bigr),\\
 F(u,w)_{\{x,y\}}&=u_{\{\bar x,\bar y\}}+w_x+w_y .
 \end{aligned}                                                  \label{eq:DF}
\end{equation} In particular \(D\) is injective and \(FD=0\). To see exactness at \(V_1\), vary one upper line through all lifts of its reduction, keeping a complementary partner fixed. A kernel vector has \(w_x\) constant in each residue fibre, and \(u\) is then its negative pair sum. This proof works over both coefficient rings. It also shows that the integral edge cokernel is free: if \(Fv\) is divisible by \(p\), reduce \(v\), subtract an integral lift from the diagonal kernel, and divide by \(p\). Write \(J_e=\operatorname{im}F\) and \(W=V_2/J_e\) over \(k\).

The compact preimage of an arc from \(0\) to \(1\), with the discs over the third branch value filled in, gives \begin{equation}
\mathcal C(V):\quad V^t \xrightarrow{\,1-a_0\,} V
     \xrightarrow{\,x\mapsto(-[x]_0,[x]_1)\,} V_{a_0}\oplus V_{a_1}.
                                                               \label{eq:compactcomplex}
\end{equation} The degrees here are \(2,1,0\), \(V_{a_j}\) denotes coinvariants, and faces are represented by \(t\)-orbit sums. The face boundary runs through each edge and back along its \(a_0\)-translate in the chosen conventions. Algebraically \(a_0v=a_1^{-1}v\) for \(v\in V^t\), giving zero at the two vertex blocks. An orbit sum is used even when its length is divisible by \(p\). Transfer on edges sums lifts; at a vertex, a flag orbit contributes its length divided by the source orbit length, the relative ramification index. Consequently \eqref{eq:DF}, applied to invariants and coinvariants, gives the compact maps for the correspondences and reductions. In particular its induced maps on \(H_1\) are \(D_H,F_H\), with the displayed orientation. Relative chains for the path from $1$ to $0$ have the opposite edge sign in this complex to their Appendix~\ref{app:reproducibility} coordinates. Reversing the edge bases and the face generators preserves the face submodule.

At either parabolic, choose its fixed residual line \(\infty\) and normalize it to translation by \(1\) at level two. The lower Borel vertices are the fixed line and the moving orbits \(k/\mathbf F_p\). There are \(Q\) fixed upper lines \([1:p y]\), \(y\in k\); all other upper line orbits have length \(p^2\). Both parabolic pair actions are free as actions of their cyclic inertia groups, so the pair orbit lengths are \(p\) and \(p^2\). For either parabolic the local diagonal map \begin{equation}
D_{a_j}:(V_0)_{a_j}\longrightarrow (V_1)_{a_j}
                                                               \label{eq:I-5}
\end{equation} is injective over \(k\). Its upper fixed-line coordinates read the lower fixed-line coefficient, repeated at all \(Q\) lifts. In the lower pair summand the orbit pairing \(\infty\) with each moving-line orbit reads the negative of that moving-line coefficient. The fixed line contributes \(-p=0\) in that lower pair row, since its incidence contains each member of the orbit. Thus every lower coordinate is read even when there are several moving-line orbits.

\subsubsection{Identifying the saturation defect}\label{identifying-the-saturation-defect}

For the compact chain map \(\mathcal C(F)\) let \(\mathcal D,\mathcal J,\mathcal E\) be its kernel, image and cokernel complexes, and set \[
        \mathcal T=\ker\bigl(H_0(\mathcal D)\longrightarrow H_0(\mathcal C(V_1))\bigr).
\] The subspace \(\mathcal D_1\) is \(D(V_0)\). By \eqref{eq:I-5} the cycles inside this edge subspace are precisely the diagonal lower Borel cycles, so the image of \(H_1(\mathcal D)\) in the source compact homology is \(D_H H_1(B_1,k)\). This statement is about the image of that group; it does not assert an isomorphism of the two kernel complexes. The top class of the target \(\mathcal C(V_2)\) lifts from the lower pair curve under old transfer: the sum of all lower sheets gives the sum of all upper sheets. Its image in \(H_2(\mathcal E)\) is therefore zero.

Apply the two homology sequences of \(0\to\mathcal D\to\mathcal C(V_1)\to\mathcal J\to0\) and \(0\to\mathcal J\to\mathcal C(V_2)\to\mathcal E\to0\). They give \begin{equation}
0\longrightarrow \ker(F_H\text{ over }k)/D_H H_1(B_1,k)
 \longrightarrow H_2(\mathcal E)\xrightarrow{\eta}\mathcal T
 \longrightarrow H_1(Y_2,k)/\operatorname{im}(F_H\text{ over }k).
                                                               \label{eq:E5exact}
\end{equation} It is exact through \(\mathcal T\). Indeed the map from \(H_2(\mathcal E)\) to \(H_1(\mathcal J)\) is injective by the top-class observation. Its image is the kernel of the map to target homology, and the connecting map out of \(H_1(\mathcal J)\) to \(\mathcal T\) has kernel the image of source homology. Explicitly, represent a two-cycle of \(\mathcal E\) by \(v\in V_2^t\), choose \(x\in V_1\) with \(Fx=(1-a_0)v\), and set \(\eta([v])=[\partial_1 x]\). Changing this choice by a diagonal edge changes the answer by a boundary in \(\mathcal D\). 

In these terms $\eta$ tests whether the face boundary
$(1-a_0)v$ has a closed source lift. Its preimage $x$ has
boundary in $\mathcal D_0$. If that boundary class is zero,
one can subtract an edge of $\mathcal D_1$ with the same
boundary and obtain a source cycle. This accounts for the
extra compact relations measured by $\ker\eta$.

The next map starts with a class of source
vertex relations in $\mathcal T$. Lift it to a source chain
and apply $F$. The resulting target chain is closed, and
defines a class modulo the image of source homology.
By exactness it vanishes there precisely when the vertex
relation is in $\operatorname{im}\eta$. We will use this
second test for the cusp numerator.

By the primitive-kernel argument, the left term of \eqref{eq:E5exact} is \((N/S)[p]\otimes_{\mathbf F_p} k\). Compact homology of each curve is the scalar extension of the reduction of its integral homology. Therefore \begin{equation}
S=N\quad\Longleftrightarrow\quad \ker\eta=0.     \label{eq:I-7}
\end{equation} Since \(N/S\) is a finite \(\mathbf Z_p\)-module, it vanishes if its \(p\)-torsion vanishes. Also \(\mathcal T/\operatorname{im}\eta\) injects into the last term of \eqref{eq:E5exact}: this is the distinct test for the cusp boundary.

At each parabolic the local vertex kernel consists exactly of the lower pair and upper fixed-line vertices. Old transfer has multiplicity \(p\), and incidence from a fixed upper line has multiplicity \(p^2\); both vanish modulo \(p\). An upper moving-line orbit is read with coefficient one by any mixed upper pair orbit pairing it with a fixed upper line, with no contribution from other moving-line orbits. Thus each local kernel has dimension \(Q(Q+1)/(2p)+Q\). The lower Borel graph is connected with \(2(1+Q/p)\) vertices, so its diagonal boundaries have dimension \(1+2Q/p\) by \eqref{eq:I-5}. The two source-degree maps are onto on the vertex kernel. Hence \(\dim_k\mathcal T=Q(Q-1)/p+2Q-3\), which gives \(3p-4\) when \(f=1\). The connecting map in \eqref{eq:E5exact}, not this dimension count, is what decides saturation.

\subsection{\texorpdfstring{Third inertia of order prime to \(p\)}{Third inertia of order prime to p}}\label{prime-to-p-third-inertia-the-first-vertex-detects-every-face-class}

At the first parabolic vertex, variation in the coefficients of the fixed upper lines will detect the part of the face classes that lifts to invariants in the edge module. Here is the comparison of compact faces and the edge quotient, also needed in the other case. Write \(C=\langle t\rangle\) and \[
 \theta:\mathcal E_2=V_2^t/F(V_1^t)\longrightarrow W^t.
\] Since \(\mathcal E_1=W\) and the boundary is \(1-a_0\), the cycles in degree two are exactly \(\theta^{-1}(W^{G_2})\): being fixed by \(t\) and \(a_0\) is equivalent to being fixed by their generated group. There are no degree-three chains. The invariants sequence for \(0\to V_0\xrightarrow{D}V_1\to J_e\to0\) gives \begin{equation}
\begin{aligned}
 \ker\theta&=J_e^t/F(V_1^t)
       \simeq K_C:=\ker\bigl(H^1(C,V_0)\to H^1(C,V_1)\bigr),\\
 0&\longrightarrow K_C\longrightarrow H_2(\mathcal E)
       \xrightarrow{\theta} W^{G_2}\cap\operatorname{im}\theta
       \longrightarrow0.                                      \label{eq:thetaker}
\end{aligned}
\end{equation} If \(\lvert C\rvert\) is prime to \(p\), taking \(C\)-invariants is exact, so \(K_C=0\) and all of \(W^{G_2}\) lifts. In general only the liftable part enters. No exactness of \(p\)-group invariants is used.

We compute the invariant space of the edge quotient explicitly.

Let \(\mathscr X_i\) be the affine \(k\)-torsor of upper lines over a residual line \(i\), \(A_i=k^{\mathscr X_i}/k1\), and \(C_i=k^{\mathbf P^1(k)\setminus\{i\}}/k1\). Quotienting pair functions by lower-pair constants and then by individual line functions gives \begin{equation}
0\longrightarrow\bigoplus_i A_i\otimes C_i
 \longrightarrow W
 \longrightarrow\bigoplus_{\{i,j\}} A_i\otimes A_j
 \longrightarrow0.                                            \label{eq:rowmixed}
\end{equation} Indeed on each distinct residual pair the quotient by the two one-variable spaces is \(A_i\otimes A_j\). Across that pair's one-variable terms the only remaining quotient, for each \(i\), is the uniform partner coefficient, giving \(C_i\). These arguments use all pairs of distinct residues but no compact cells.

Let \(K_2=\ker(G_2\to\mathrm{PSL}_2(k))=(\mathfrak{sl}_2(k),+)\). Its translations on \(\mathscr X_i\) use \(\lambda_\infty(X)=f_X\) and \(\lambda_j(X)=e+2hj-f_Xj^2\) for \(X=\left(\begin{smallmatrix}h&e\\ f_X&-h\end{smallmatrix}\right)\). For distinct \(i,j\) the joint translation map is onto \(k^2\). The translation invariants of \(k^k/k1\) are precisely the classes of additive maps \(k\to k\): all finite differences must be constant, and subtracting the value at zero makes the representative additive. They have basis \(x,x^p,\ldots,x^{p^{f-1}}\) over \(k\).

It follows that a possible \(K_2\)-invariant mixed term in \eqref{eq:rowmixed} is represented by an additive bilinear form on each pair of fibres. None lifts to a \(K_2\)-invariant in \(W\). To check this, fix \(i=\infty\) and take \(X\in\ker\lambda_i\). In row \(i\) the variation of the mixed forms must be constant as a function of the partner \(j\), as other rows cannot change row \(i\) and translation in the \(i\)-fibre is zero. With \(h=0\) and \(e\) arbitrary this forces the bilinear forms for every finite \(j\) to be the same form \(B\) (compare \(B(-,e)\) for each \(e\)). With \(e=0\) the second argument now ranges as \(2hj\); comparison with \(j=0\) forces \(B=0\). Conjugating proves this in every row.

The residual group is transitive on rows. At \(i=\infty\) its stabilizer translates the finite partner coordinate \(j\) by all of \(k\) and fixes the additive fibre classes under these translations. Its diagonal acts reciprocally on the fibre coordinate \(y\) and partner \(j\), with factors \(a^{-2},a^2\). The invariant tensors are therefore spanned by \((yj)^{p^d}\), \(0\le d<f\): the diagonal condition on \(y^{p^u}j^{p^v}\) is \((Q-1)/2\mid p^u-p^v\), which forces \(u=v\) for \(p\ge5\). Thus \begin{equation}
\dim_k W^{G_2}=f,\qquad
       \text{row at infinity: }L(yj),\quad
       L\in\operatorname{Hom}_{\mathbf F_p}(k,k).               \label{eq:Winvar}
\end{equation} Over \(\mathbf F_p\) one can take \(L(x)=\operatorname{Tr}_{k/\mathbf F_p}(c x)\), \(c\in k\). For residue degree one this gives the single row direction. It uses the full residual Borel in finding invariants, not the cyclic parabolic group in the compactification.

For a liftable invariant we can compute these coefficients at the first vertex without choosing an averaging operator. Normalize \(a_0\) to translation by \(1\), as in the compact reduction test. Write the affine upper lifts as \(\widetilde i+p y_i\) using any representatives \(\widetilde i\) for \(i\in k\). A representative \(v_L\) of the invariant has value \(L(yj)\) on a mixed pair over \(\{\infty,j\}\) and \(L((y_i-y_j)/(j-i))\) over a finite pair \(\{i,j\}\). The second formula transports the infinity row using the chart \(-1/(z-\widetilde i)\) and sums the rows at \(i,j\). Changing the origins adds lower pair constants. For \(\kappa_i=(\widetilde i+1-\widetilde{i+1})/p\) in \(k\), the sum of \(\kappa_i\) over \textbf{each} moving-line orbit \(i+\mathbf F_p\) is \(1\). This follows by telescoping around the orbit, accumulating \(p\) before division by \(p\).

A source preimage of \((1-a_0)v_L\) under \(F\) has upper line part \(L(y)\) on the \(Q\) fixed upper lines and zero elsewhere. Its lower pair part is zero on mixed pairs and has value \(L((\kappa_{i-1}-\kappa_{j-1})/(j-i))\) on a finite pair. This is obtained by applying \(a_0^{-1}\) to its sheet in the coefficient convention of \eqref{eq:DF}. On a lower finite pair orbit both carries sum to \(1\) and the difference \(j-i\) stays constant, so the lower pair part vanishes in the first vertex coinvariants. If a face representative \(v\in V_2^t\) projects to this invariant, then \(v-v_L=Fx_0\) for some \(x_0\); the change in the source preimage is \((1-a_0)x_0\) modulo \(D(V_0)\). The former has zero first vertex. The diagonal ambiguity adds the same coefficient to all the fixed upper lines.

Thus the map $\mathcal T\to k^{k}/k1$ that records the coefficients of the fixed upper lines at the first vertex modulo constants gives
\begin{equation}\label{eq:faceproject}
\eta([v])\longmapsto -L(y)\pmod{k1}.
\end{equation}
Here the sign uses orientation \eqref{eq:compactcomplex}. This is nonzero for every nonzero \(L\), and the lower pair part of its first projection is zero modulo diagonal boundaries. These statements hold for the liftable subspace even when averaging is unavailable.

When \(p\nmid\lvert C\rvert\), \eqref{eq:thetaker} and this calculation show \(\eta\) is injective on the entire \(f\)-dimensional face space. By \eqref{eq:E5exact} and \eqref{eq:I-7}, the mod-\(p\) compact kernel is the reduction of the primitive diagonal, and \(S=N\) in this case.

\subsection{\texorpdfstring{Third inertia of order divisible by \(p\)}{Third inertia of order divisible by p}}\label{third-inertia-with-a-p-part-the-second-vertex-detects-the-cyclic-term}

When the third inertia has a $p$-part, taking its invariants need not be exact. The additional term $K_C$ is tested at the second parabolic vertex, with the liftability restrictions described below.

\subsubsection{Which cyclic classes are possible}\label{which-cyclic-classes-are-possible}

Put \(m=\lvert C\rvert\), \(n=\lvert\bar t\rvert\) in the residual group. The reduction kernel is additive of exponent \(p\), so \(m=n\) or \(pn\). Every nontrivial residual element of \(p\)-divisible order is projectively unipotent of order \(p\). We compute \(K_C\) with the standard cyclic formula \begin{equation}
H^1(C,V)=\ker(1+t+\cdots+t^{m-1})/(t-1)V.
                                                               \label{eq:I-9}
\end{equation} On a permutation orbit of length \(l\), the norm sends a vector to \(m/l\) times its coefficient sum times the orbit sum. Hence its cohomology contributes one orbit-augmentation coordinate if \(p\mid m/l\), and zero otherwise. The identification is with a subspace of coinvariants, not with an average of invariant vectors.

\textbf{Case \(p\nmid n\), \(p\mid m\).} In the two lower permutation modules all orbit lengths divide \(n\) and \(m=pn\). Thus \(H^1(C,-)\) on these modules is exactly the coinvariant space for the prime-to-\(p\) residual action. The lower line-to-pair incidence is injective on sheets: if \(h_i+h_j=0\) for all pairs, three distinct lines give \(2h_i=0\), so \(h=0\). It remains injective on coinvariants of the order-\(n\) group by averaging. This is the first component of \(D\), so \(K_C=0\). The first-vertex test therefore already proves injectivity of \(\eta\) on the liftable invariant subspace in this case. It is not necessary to assert that the whole invariant space lifts.

\textbf{Case \(n=p\).} The lower line action has one fixed line and \(Q/p\) moving orbits of length \(p\); all lower pair orbits have length \(p\). If \(m=p\), only the fixed-line coordinate contributes to \(H^1(C,V_0)\). If \(m=p^2\), all lower line orbit coordinates contribute. Each moving-line coordinate is read with coefficient one in the lower pair orbit obtained by pairing it with the fixed line, on which the fixed line contributes \(p=0\). No other moving orbit contributes to that mixed orbit. Therefore \(K_C\) is supported on the fixed-line coordinate in either case. In particular the augmentation \begin{equation}
K_C\ \longrightarrow\ H^1(C,k)=k
                                                               \label{eq:I-10}
\end{equation} is injective, and \(\dim_k K_C\le1\). The computation allows an arbitrary number of moving-line orbits. Using a separate mixed orbit for each moving orbit gives the bound for \(C\) itself, even when it is a proper subgroup of the root group.

In fact the existence of the possible line is decided by the lift of the fixed residual line. Choose a determinant-one representative of \(t\) with reduction \(u(\beta)\), \(\beta\ne0\), fixing \(\infty\). Write its matrix, after choosing the sign if necessary, as \[
 A=\begin{pmatrix}1+p\alpha&\widetilde\beta+p\beta_1\\
                   p c&1+p\lambda\end{pmatrix}.
\] It acts on the \(Q\) lifts \([1:p y]\) of the fixed line by \(y\mapsto y+c\) in \(k\). In the first component of \(D\), the lower pair image of the fixed-line coordinate sums to zero on every relevant orbit. Its second component is the sum of the upper line lifts. If \(c=0\), every upper line lift is fixed and contributes coefficient one to its own cyclic coordinate, so this image is nonzero. If \(c\ne0\), the orbits have length \(p\) and the sum of their coefficients is \(p=0\) in each orbit. Thus \(K_C\) is zero precisely in the former case and is the fixed-line coordinate in the latter. Equivalently, for \(n=p\), it is nonzero if and only if \((\operatorname{tr} A)^2-4\ne0\) in \(R_2\): determinant one gives \(\alpha+\lambda=\beta c\) in \(k\), so the discriminant is \(4p\beta c\). This criterion is independent of the choice of sign of \(A\). Also, in the unramified ring for \(p\ge5\), \(n=p\) forces \(m=p^2\). Indeed \(A=u(\widetilde\beta)(1+pX)\) and in the \(p\)-th power the first-order terms are the sum of conjugates of \(X\) by the powers of \(u(\beta)\), a polynomial of degree at most two in the exponent. The sums of \(1,j,j^2\) over \(\mathbf F_p\) are zero, leaving \(A^p=u(p\widetilde\beta)\) projectively nontrivial. The orbit argument did not require this refinement.

The cyclic line can occur under the abstract hypotheses. At residue degree one take \(a_0=u(1)\), \(a_1=\ell(-4+p)\) in \(\mathrm{PSL}_2(\mathbf Z/p^2)\), with \(u,\ell\) the upper and lower elementary unipotents. Powers give both elementary root groups over \(\mathbf Z/p^2\), so the image is full. The trace of \(t\) is \(-2+p\), with discriminant \(-4p\ne0\) at that level. This symbolic example illustrates why one cannot omit the cyclic test in the prime-field theorem.

\subsubsection{The cyclic line and compact boundaries}\label{why-the-cyclic-line-is-not-a-compact-boundary}

Let \(v\in J_e^t\) represent a class of \(K_C\), and lift it to \(x_0\in V_1\). There is a unique \(h\in V_0\) with \(D h=(t-1)x_0\). Its cocycle class is the one in \eqref{eq:I-9}; replacing the lift changes it by a coboundary. A source preimage of the face boundary is \begin{equation}
x=(1-a_0)x_0=(1-a_1^{-1})x_0-a_1^{-1}D h.                    \label{eq:I-11}
\end{equation} At the first vertex \(x\) has zero coinvariant. At the second it has coinvariant \(-D_{a_1}[h]_1\). Thus with \eqref{eq:compactcomplex}, \begin{equation}
\eta([v])=[(0,-D_{a_1}[h]_1)].
                                                               \label{eq:I-12}
\end{equation} Both source degrees of a diagonal lower vertex are zero modulo \(p\): they are \((-Q,Q)\) times its coefficient sum. Hence this is a class in \(\mathcal T\). This check does not rely on counting the invariant lifts of \(W^{G_2}\).

The image in \eqref{eq:I-12} depends exactly on \(\varepsilon(h)\), the coefficient sum on lower lines. The connected lower Borel graph has vertex-boundary image the total-degree-zero subspace, so on the second vertex alone diagonal changes of augmentation zero are boundaries. Conversely, if \((0,-D_{a_1}[h]_1)\) is a boundary in \(\mathcal D\), it is the boundary of \(D u\) for some \(u\in V_0\). Its first vertex, by \eqref{eq:I-5}, forces \([u]_0=0\), so \(\varepsilon(u)=0\). The second vertex forces \([u]_1=-[h]_1\), so \(\varepsilon(u)=-\varepsilon(h)\). In particular \(\varepsilon(h)=0\). This proves that the diagonal class supported at the second vertex induces an injection of the augmentation line into \(\mathcal T\). On \(K_C\), \eqref{eq:I-10} now proves injectivity of \(\eta\). When the line occurs, its image is exactly this diagonal vertex line (up to the harmless orientation sign).

If \(\theta([v])\ne0\) in \eqref{eq:thetaker}, the calculation at the first vertex gives unequal coefficients on the fixed upper lines, whereas \eqref{eq:I-12} has zero first projection. Therefore \(\ker\eta=0\) on all of \(H_2(\mathcal E)\), for any upper third order. The dimension of \(H_2(\mathcal E)\) is at most \(f+1\). The mod-\(p\) compact kernel is exactly the lower diagonal, and \eqref{eq:I-7} proves \(S=N\) also when \(p\mid m\).

\textbf{Full image at \(f>1\).} In the stipulated three-meridian situation the residual \(a_0,a_1\) have different fixed lines, or they could not generate \(\mathrm{PSL}_2(k)\). In a projective chart their trace-two representatives are \(u(1),\ell(\mu)\) with \(\mu\in k^\times\). The trace of their product is \(2+\mu\). If the residual third generator is projectively unipotent, the product has repeated eigenvalue and \(\mu=-4\) (the option \(\mu=0\) is excluded). The two matrices would then generate a subgroup of \(\mathrm{PSL}_2(\mathbf F_p)\) in this chart. That is impossible when \(f>1\) and the residual image is full. Thus under the higher-degree hypotheses \(K_C=0\) even if \(p\mid m\). There can still be an upper \(p\)-part over a semisimple residue, and \eqref{eq:thetaker} still restricts to the invariants that lift. The second-vertex proof handles the possible cyclic case without needing this simplification, in particular at \(f=1\).

\subsection{The cusp class in the quotient Jacobian}\label{the-cusp-survives-in-the-quotient-jacobian}

\subsubsection{The boundary calculation and the exact period class}\label{the-boundary-calculation-and-the-exact-period-class}

We use the width argument of Theorem~\ref{thm:tower-general} at the two levels in question. The two primitive parabolic widths on the pair curves are \(p^i\): a nonidentity element of the cyclic inertia cannot exchange an unordered pair, and its order-\(p\) subgroup cannot preserve two complementary lines. At level one this follows from the unique fixed line of a nontrivial unipotent; at level two the order-\(p\) element \(1+pN\) has a nonzero nilpotent residual \(N\), which has only one eigenline. Thus \begin{equation}
\operatorname{div}_{Y_i}\bigl(T/(T-1)\bigr)=p^i d_i,\qquad
 \pi^*d_1=p d_2.
                                                               \label{eq:I-13}
\end{equation} The class of \(d_i\) has exact order \(p^i\). Indeed, if \(p^{i-1}d_i\) were principal, one could extract a \(p\)-th root of \(T/(T-1)\) in the function field of \(Y_i\) (rescaling by a constant over the geometric field). Its simple zero on the base yields a cyclic subextension of degree \(p\) in the regular cover. This contradicts perfection of \(\mathrm{PSL}_2(R_i)\): elementary matrices generate \(\mathrm{SL}_2(R_i)\) by elimination over the local ring, and they are commutators with \(\operatorname{diag}(2,2^{-1})\), using the units \(4-1\) and \(4^{-1}-1\). This is the complete-fibre criterion of Proposition \ref{prop:complete-fibre}; compare \cite[Proposition 6.5]{DarmonMerel}. At no point does it use torsion of a difference of two individual cusp points.

At the first vertex pick any distinct finite residual lines \(i,j\). For a vertex relation \(v\), define \(\Phi(v)\) on its lower pair component to be the coefficient on the orbit of \(\{i,j\}\), minus the coefficients on the orbits of \(\{\infty,i\}\) and \(\{\infty,j\}\); count a mixed orbit twice if the two coincide. This is a three-orbit functional. It kills diagonal boundaries: a moving line contributes through its endpoint in each corresponding mixed orbit, the finite pair has both endpoint contributions, and a fixed line contributes \(p=0\) to a mixed orbit. In particular the rule descends to \(\mathcal T\). The face analyses in \S\S\ref{prime-to-p-third-inertia-the-first-vertex-detects-every-face-class}--\ref{third-inertia-with-a-p-part-the-second-vertex-detects-the-cyclic-term} show \(\Phi\eta=0\): the vector of lower pair coefficients at the first vertex above an additive direction is zero modulo the diagonal, and a cyclic direction has zero first projection altogether.

The source vertex vector \(\xi=(-d_1,0)\) lies in \(\mathcal D_0\) by the ramification multiplier \(p\) of old transfer at these vertices. It has both source degrees zero, so defines a class in \(\mathcal T\). Each of the three terms defining \(\Phi\) reads coefficient \(-1\), so \(\Phi(\xi)=1\). Hence \(\xi\notin\operatorname{im}\eta\). By \eqref{eq:E5exact}, its image in \(H_1(Y_2,k)/\operatorname{im}F_H\) is nonzero. If \(\gamma_i\) are integral relative chains of boundary \(d_i\), the last arrow of \eqref{eq:E5exact} maps \(\xi\) to \(-\pi^!\gamma_1\bmod p\). This is the reduction of the absolute cycle \begin{equation}
z=p\gamma_2-\pi^!\gamma_1 ,
                                                               \label{eq:I-14}
\end{equation} since \(\partial\pi^!\gamma_1=p d_2\). Changing the chosen paths changes \(z\) by an element of \(pL+\pi^!H_1(Y_1,\mathbf Z_p)\). The calculation gives \(z\notin S+pL\), and the independent saturation proof makes this \textbf{\(z\notin N+pL\)}.

For the period interpretation, let \(f_i:Y_i\to\mathbf P^1\) and let \(\sigma\) be the base path from \(1\) to \(0\). The relative chain \(E_i=p^{-i}f_i^!\sigma\) has boundary \(d_i\) and zero holomorphic periods: integration over transfer is integration of the trace of the differential on the base, which extends holomorphically across branch points and vanishes on \(\mathbf P^1\). Thus \(\gamma_i-E_i\) is an absolute rational cycle representing \(\delta_i\) in its period torus. Transitivity of transfer gives \(pE_2=\pi^!E_1\), hence \begin{equation}
\gamma_2-E_2-\frac1p\,\pi^!(\gamma_1-E_1)=\frac{z}{p}.   \label{eq:I-15}
\end{equation} The point in \(J(Y_2)/\mathcal A\) is therefore represented by \(z/p\) in the quotient period torus. The \(p\)-adic completion of the actual quotient homology lattice is \(L/N\): for a complex subtorus the lattice is the intersection of its tangent period space with the ambient integral lattice. Completion detects order-\(p\) points in this torus exactly via the reduction \((L/N)/p(L/N)\). Equation \eqref{eq:I-14} has nonzero reduction there, proving that the order downstairs is exactly \(p\). Together with \eqref{eq:I-13} and exact order \(p^2\) upstairs, this gives \(\langle\delta_2\rangle\cap\mathcal A=\langle p\delta_2\rangle\). On the one-dimensional cuspidal divisor lattice \(\mathbf Z d_2\), the kernel of the class map is \(p^2\mathbf Z d_2\) upstairs and \(p\mathbf Z d_2\) after projection. Equivalently, the absolute representative \eqref{eq:I-15} has exact period denominator \(p\) in the quotient lattice.

\subsubsection{Integral and prime-field consequences}\label{integral-and-prime-field-consequences}

The prime \(p\) is the only place where the compact image needed the face argument. For any prime \(\ell\ne p\), \(Q\) is a unit in \(\mathbf Z_\ell\): the identities \(\pi_*P=Q^2\), \(b_*B=Q\) split both reduction images. In that decomposition, \(I\) sends \(\ker b_*\) into \(\ker\pi_*\). It is a split inclusion there by \(M_2I=Q^2\,1\) on \(\ker b_*\) and \(b_*M_2=M_1\pi_*\), the transpose of \(IB=PI_1\). Consequently the combined compact image is saturated over \(\mathbf Z_\ell\) as well. The integral Betti lattice has no saturation defect at any prime. The diagonal \(D_H\) is also primitive over every \(\mathbf Z_\ell\), using \(b_*/Q\) on the second component when \(\ell\ne p\). In characteristic zero the corresponding diagonal embeds \(J(B_1)\) into the product, and the induced isogeny \[
 \big(J(Y_1)\times J(B_2)\big)\big/\{(-M_1^t u,b^*u):u\in J(B_1)\}
   \ \longrightarrow\ \mathcal A
\] is an isomorphism: the map on its integral homology onto the period lattice of \(\mathcal A\) has index one. No polarization comparison is implied.

For \(f=1\), the \(f\)-dimensional additive space becomes the single row \(yj\) and the compact relation space has the bound \(1+\dim K_C\le2\); \(\dim\mathcal T=3p-4\). One can also use the total lower-pair augmentation at the first vertex: it kills the diagonal and the coefficients of the face boundary at the first vertex, and its value at $\xi$ is
\begin{equation}\label{eq:ell0}
\ell_0(\xi)=-(p+1)/2\ne0\quad\text{in }\mathbf F_p.
\end{equation} This recovers the prime-field saturation and survival theorem. At \(f>1\) that total augmentation is \(-Q(Q+1)/(2p)=0\) in \(k\), which explains why the three-orbit functional is needed.

The theorem concerns the \(p^2\)-to-\(p\) step with two primitive parabolics and full geometric image. This theorem makes no assertion for higher steps with added Borel incidence, ramified coefficient rings, arbitrary additional branches or the one-parabolic case. The exact subgroup generated by reduced lifts of all lower cusp divisors at arbitrary residue degree remains to be determined.

\subsection{Correspondences on the boundary and the quotient}\label{subsec:joint-square}

The preceding argument concerns reduction modulo $p$ on compact homology. To compare correspondence actions, we now work in characteristic zero and identify which rational sheet constituents occur in compact homology.
We keep the hypotheses and notation of Theorem~\ref{thm:E5}. In this and the following subsections, put $A=J(Y_2)/\mathcal A$, $L_A=H_1(A,\Z)$ and $\delta=[d_2]_A$, of exact order $p$. We use $L_{A,p}=L_A\otimes\Z_p$ for its local lattice. Write $G=\PSL_2(\mathcal O/p^2)$, $k=\F_Q$, $Q=p^f$, and $K_0=\ker(G\to\PSL_2(k))$ (the same last congruence kernel denoted $K_2$ above, not a coefficient field). Let $V$ be the rational permutation module on upper unordered complementary pairs and $U$ the sum of the lower-pair pullback and upper-line incidence images on sheets. These maps are the sheet analogues of the two maps defining $\mathcal A$.

The distinction between the two integral questions is visible
on the marked class. Survival of $\delta$ in $A$ tests the
boundary character modulo $p$. The stronger modulus $Q^2$
comes from the column sums of normalized correspondences
acting as zero on $A$. The relative extension asks whether
one lift of the boundary generator respects all these actions
simultaneously.
A normalized orbital cycle has coefficient one on its orbital in the sheet matrix. Equivariant integral matrices are precisely integral combinations of these cycles; the projections from the normalization of each component give its action on the compactified curves. Push--pull through the regular cover, without normalization, can multiply an orbital by the order of a stabilizer intersection. At prime square every normalized geometric orbital preserves $\mathcal A$, as proved below. For the arithmetic action we take the combinations that descend for the marked tower. Let $\mathscr T\subset\Z\times\End(A)$ be the joint image of the chosen correspondences on $\Z d_2$ and $A$, with projections $\epsilon$ and $\rho$, and $\mathscr R=\rho(\mathscr T)$. In fact every orbital acts on the boundary line by its valency: its two projections commute with the base maps, have equal degrees, and the full pullback of either marked branch point is $p^2$ times the reduced fibre. Applying the correspondence to the full fibre and dividing by $p^2$ on the divisor lattice proves the assertion with the ramification multiplicities included. Define
\[
 I_\partial=\ker\epsilon,\qquad J_\partial=\rho(I_\partial),\qquad
 C(\mathscr T)=\mathscr T/(\ker\epsilon+\ker\rho).
\]
The identity belongs to the order. Both projections are onto their indicated images, and elementary algebra gives
\begin{equation}\label{eq:joint-fibre-product}
 C(\mathscr T)\simeq\Z/\epsilon(\ker\rho)\simeq\mathscr R/J_\partial,
 \qquad \mathscr T=\Z\times_{C(\mathscr T)}\mathscr R.
\end{equation}
Indeed, two lifts of a common value differ by a sum of the two kernels; adjusting one lift by the appropriate kernel gives the specified pair. These are two-sided ideals, even when the compact algebra is not commutative. We call $J_\partial$ an Eisenstein-type correspondence ideal, relative to this marked boundary, quotient and normalized order. Its definition does not presuppose an integral character on the compact order, much less a prime-indexed Hecke action.

Let $P_{\rm old}=\pi^*\pi_*$ be the relation ``same lower pair'', including the diagonal once. This is the sum of its normalized orbitals, of valency $Q^2$ (two independently lifted lines); its image on $J(Y_2)$ lies in the old Jacobian, and $\rho(P_{\rm old})=0$ on $A$. Its boundary valency also follows by multiplying the two transition factors $p,Q^2/p$. It descends whenever the marked forgetful map does. In the joint order it is $(Q^2,0)$. Since $\rho(t)\delta=\epsilon(t)\delta$, the exact order $p$ of $\delta$ gives the preliminary bounds
\[
 Q^2\Z\subseteq\epsilon(\ker\rho)\subseteq p\Z.
\]
To determine the modulus we first compare the compact homology of the quotient with the permutation module of the cover.

\subsection{\texorpdfstring{Occurrence in compact homology at level \(p^2\)}{Occurrence in compact homology at level p squared}}\label{subsec:occurrence-square}
\begin{lemma}[Representations nontrivial on the last congruence kernel]\label{lem:genuine-occurrence}
Every irreducible complex representation $W$ of $G$ nontrivial on $K_0$ occurs in $H_1(\Omega_2,\C)$, where $\Omega_2$ is the compact regular cover. This holds at every unramified residue degree under the three-branch and two primitive-parabolic hypotheses of Theorem~\ref{thm:E5}.
\end{lemma}
\begin{proof}
Identify $K_0$ with the additive group $\mathfrak{sl}_2(k)$ by $1+pX$. Its characters are labelled by $Z\in\mathfrak{sl}_2(k)$ via the nondegenerate matrix trace, followed by the field trace and a fixed nontrivial additive character of $\F_p$. The weights of $W$ form a single nonzero adjoint orbit with equal-dimensional weight spaces: the sum over any orbit is $G$-stable. For an element permuting these spaces, a fixed vector on a cycle is determined by its component in one space.

A nonidentity residual projective element fixes only weights in a one-dimensional trace-zero centralizer. In a nilpotent orbit the fraction in a given nilpotent line is $h=1/(Q+1)$, since the kernel lines are equidistributed. A semisimple orbit has size $Q(Q\pm1)$ by the torus-centralizer count and meets a line in at most two points by the determinant; its fixed fraction is also at most $h$ for $Q\ge5$. The third residual meridian is not the identity, since otherwise the two residual parabolics would generate a cyclic group. Counting its moving weight cycles by length at least two gives a fixed-space fraction at most $(1+h)/2$, whether or not its order has a $p$-part.

For $f>1$, each of the first two parabolics has moving weight cycles of length $p$, so its fixed-space fraction is at most $1/p+(1-1/p)h$. The sum of the three fixed-space fractions is bounded by
\[
 \frac12+\frac2p+\frac{5/2-2/p}{Q+1}<1.
\]
The maximum in this range is $51/52$ at $(p,Q)=(5,25)$ (the expression decreases with $Q$ and, at fixed $Q$, with $p$).

For $f=1$ we use also the $p$th power of a primitive parabolic, a nonzero upper nilpotent direction $e$ in $K_0$ in an adapted chart. Only weights with $\tr(Ze)=0$ can contribute to its fixed spaces; equivalently $Z$ is upper triangular. On a nilpotent orbit these weights have fraction at most $h$; on a nonsplit semisimple orbit there are none. On a split semisimple orbit their fraction is $2/(p+1)$ (one of the two eigenlines must be prescribed), and none of these commutes with the residual unipotent, so their cycles have length $p$. Hence for either parabolic the fixed fraction is at most $h$. The sum over the three branches is at most
\[
 \frac12+\frac{5}{2(p+1)}\le\frac{11}{12}<1.
\]
The prime-field argument must not be used for $f>1$: a single cyclic inertia then gives a field-trace equation, not the same equation over $k$.

For a nontrivial irreducible $W$, equivariant Euler characteristic of the compact three-branch cover gives multiplicity $\dim W-\sum_{j=0}^2\dim W^{I_j}$, with $I_j$ the three cyclic inertia groups. The degree-zero and degree-two homology terms are trivial representations and do not contribute. The strict inequalities prove the lemma, including occurrence of the dual of each such irreducible.
\end{proof}

\begin{lemma}[Detection on the compact quotient]\label{lem:sheet-compact-square}
For a rational orbital endomorphism $t$ of $V$, preservation of $\mathcal A$ (up to clearing denominators) is equivalent to $tU\subset U$. For such operators, vanishing on $A$ is equivalent to $tV\subset U$.
\end{lemma}
\begin{proof}
Over characteristic zero the functor on sheet modules is
\[
 V'\longmapsto (H_1(\Omega_2,\Q)\otimes V')^G.
\]
Transfer identifies quotient homology with invariants: in the coset-indexed invariant tensor the identity-coset component is the transfer to the regular curve. The old transfer and normalized transpose incidence maps have the stated sheet matrices, as can also be seen by summing lifts of a cycle avoiding the branch set and then filling the punctures. Averaging makes the functor exact. Its application to $V/U$ therefore gives the compact homology of $A$ over $\Q$.

The last kernel acts transitively on the $Q^2$ lifts of a given lower pair: the two independent off-diagonal entries in a chart at $0,\infty$ translate its two lift coordinates. All its invariants in $V$ are thus old. Consequently every irreducible constituent of $V/U$ is nontrivial on the last congruence kernel. By Lemma~\ref{lem:genuine-occurrence}, the invariant-tensor functor detects every nonzero $G$-map into $V/U$ (the dual of each target constituent occurs). Applying this to the composite with $V\to V/U$, first on $U$, then on $V$, gives the two equivalences. The abelian-subvariety and endomorphism assertions follow from their rational Betti realizations, since homomorphisms of abelian varieties are torsion-free. This argument asserts rational detection into the specified quotient, not integral faithfulness after reduction.
\end{proof}

This comparison is over characteristic zero; the integral saturation theorem preceding it is logically separate. Rational Cartan correspondences for classical modular curves \cite{ChenSharif} and arithmetic Ihara-type results under residual image hypotheses \cite{ManningShotton} do not by themselves establish saturation of the sum of the transfer and transpose incidence images at every prime or determine the marked cusp class at the residue characteristic.

\subsection{\texorpdfstring{The exact correspondence congruence at level \(p^2\)}{The exact correspondence congruence at level p squared}}\label{subsec:congruence-square}

The proof of optimality has two parts: columns of a correspondence vanishing on the quotient have sums divisible by $Q^2$, and the old transfer correspondence attains that valency.

\phantomsection\label{lem:orbital-stability}
\begin{unnumberedlemma}[Stability of $\mathcal A$ under geometric correspondences at level $p^2$]
Under the hypotheses of Theorem~\ref{thm:E5} every normalized
geometric orbital preserves $\mathcal A$. Let $r_1$ count the
geometric orbitals on the lower unordered-pair sheets. The kernel
from the integral sheet order to its action on $A$ has rank
$r_1+2$. For the order of full projective linear orbitals the
rank is $r_1^{\PGL}+1$, where the lower count is taken for that
group. This describes the arithmetic order when that action on
orbitals has been established for the marked model.
\end{unnumberedlemma}
\begin{proof}
Continue with $V,U,G,K_0$ of the sheet comparison and put
$k=\F_Q$. Extend scalars to a characteristic-zero splitting field.
Under $1+pX\leftrightarrow X$, characters of
$K_0=\mathfrak{sl}_2(k)$ are indexed by $Z$ using
$\operatorname{Tr}_{k/\F_p}\operatorname{tr}(ZX)$ and a fixed
nontrivial additive character of $\F_p$.
The zero weight is precisely the old part, since $K_0$ acts
transitively on each pair fibre.

For a residual line $i$ put
$\mathfrak n_i=\{Z:\im Z\subset i\subset\ker Z\}$.
The lift stabilizer consists of the $X$ preserving $i$,
so its annihilator is $\mathfrak n_i$. For a pair $\{i,j\}$
the stabilizer preserves both lines and its annihilator is
$\mathfrak n_i+\mathfrak n_j$. These assertions follow by taking
$i,j$ as coordinate axes. Each eligible character occurs once
in the permutation representation on that fibre, by transitivity
and commutativity of $K_0$. In the pair basis the annihilator
consists of off-diagonal matrices. A nonzero nilpotent in it has
exactly one nonzero entry.

Thus a nonzero nilpotent $Z$ of kernel $i$ occurs on the $Q$
partner fibres with $j\ne i$. Its line-sheet weight space maps
to a single incidence line in this sum. Each component is nonzero
because on that rectangle the line character is pulled back from
the $i$ coordinate. The stabilizer of the weight is the inverse
image of the centralizer of $Z$ in $\PSL_2(k)$, the additive
unipotent group acting regularly on the partners. Take as basis
the partner components of a generator of the incidence line.
After division by the character on that line the stabilizer
permutes this basis regularly through its quotient. The fixed
line has multiplicity one. An endomorphism commuting with $G$
therefore preserves the incidence line. Nonzero semisimple
weights have no line component. This proves preservation of $U$.

The invariant-tensor comparison of
Lemma~\ref{lem:sheet-compact-square} gives preservation of
$\mathcal A$. Indeed the quotient by $U$ has only
constituents nontrivial on the last congruence kernel, detected by Lemma~\ref{lem:genuine-occurrence}.
The composite from $\mathcal A$ to $A$ is zero rationally and
hence zero as a homomorphism. Each coefficient-one cycle thus
acts on the quotient.

For the rank count, each nilpotent orbit contributes one
irreducible incidence summand. A submodule is a sum of weight
spaces on these one-dimensional lines and transitivity forces
all or none. The stabilizer multiplicity just proved excludes
another copy in $V/U$. The old constituents are disjoint from
$V/U$ by the zero-weight test. Hence by semisimplicity and
compact detection the sheet endomorphisms acting trivially on $A$ form,
rationally, the commutant on $U$. On the old part its dimension
is $r_1$, by the orbital basis. Conjugation scales a fixed
nilpotent direction by squares in $\PSL_2(k)$, giving two
nonzero orbits. Under $\PGL_2(k)$ all scalings occur, merging
them into one. Equivalently take the determinant invariants
of the commutant just computed. The ranks follow by rationalizing
the integral kernels.
\end{proof}
\begin{theorem}[The boundary and quotient congruence]\label{thm:boundary-congruence-square}
Under the hypotheses of Theorem~\ref{thm:E5}, for the full
normalized geometric orbital order at level $p^2$ one has
\[
 \epsilon(\ker\rho)=Q^2\Z,\qquad
 \mathscr R/J_\partial\simeq\Z/Q^2\Z,\qquad
 \mathscr T=\Z\times_{\Z/Q^2\Z}\mathscr R.
\]
The same identities hold for the joint and compact images of
each unital integral suborder containing
$P_{\rm old}=\pi^*\pi_*$. This includes the descended order
when the marked forgetful map and the indicated cycles descend. This is an optimality assertion in normalized orbital orders, not in their saturation inside an abstract endomorphism ring.
\end{theorem}
\begin{proof}
Write $i,j$ for distinct residual lines, $a,b$ for their respective lifts. An element of $U$ has coordinates
\[
 F_{ij}(a,b)=c_{ij}+u_i(a)+u_j(b),
\]
where $c_{ij}=c_{ji}$ and the function $u_i$ is independent of the residual partner $j$. Fix one reference lift $a_i$ at every line. By subtracting $u_i(a_i)$ from $u_i$ and absorbing constants into $c_{ij}$, normalize $u_i(a_i)=0$. If $F$ is integral then $c_{ij}=F_{ij}(a_i,a_j)$ is integral, and varying one lift at a time shows that each $u_i(a)$ is integral. Summing the coordinates gives
\[
 \sum_{i<j}\sum_{a,b} F_{ij}(a,b)
 =Q^2\left(\sum_{i<j}c_{ij}+\sum_i\sum_a u_i(a)\right),
\]
since each line has $Q$ possible partners, each with $Q$ lifts. Let $t$ be any integral linear combination of normalized orbitals in the stabilizer whose induced action on $A$ vanishes. By Lemma~\ref{lem:sheet-compact-square}, the columns of the combined matrix of $t$ belong to $U$. No such assertion is needed for the individual summands: their compact actions may cancel. The common column sum of the combined matrix is $\epsilon(t)$, and the calculation above makes it divisible by $Q^2$. The relation $P_{\rm old}$ attains this bound and is in every specified order. Equation~\eqref{eq:joint-fibre-product} now gives all the assertions.
\end{proof}

The characteristic-zero boundary and compact actions are separate: their common quotient is finite. Nevertheless their integral joint image is a proper fibre product. In particular the modulus $p^{2f}$ is larger than the order $p$ of the marked point. For both marked level-$121$ systems it is $121$, although the surviving point has order $11$. This computes a congruence quotient, not a conormal module or a congruence of arithmetic Hecke eigenvalues.

\begin{proposition}[One-coordinate correspondence and rational compact algebra]\label{prop:row-square}
Let $S_{\rm row}$ be the sum of the two relations that freely vary one upper lift and retain the residual pair and the other upper lift. It is an integral normalized orbital combination with diagonal counted twice, boundary valency $2Q$, preserving $\mathcal A$. Its compact action $s$ satisfies $s^2=Qs$, with both eigenvalues $0$ and $Q$ occurring; on sheets $S_{\rm row}^2=QS_{\rm row}+2P_{\rm old}$. Over a characteristic-zero splitting field the full geometric compact algebra is
\[
 \mathscr R_{\rm spl}\simeq\prod_{D_W\ne0}\End(D_W),\qquad
 D_W=\Hom_G(W,V/U),
\]
where scalar extension of $V/U$ is understood. In residue degree one the operator $s$ is central in this compact algebra (and hence in the integral compact order).
\end{proposition}
\begin{proof}
Interchanging the labels interchanges the two summands defining $S_{\rm row}$. Projective and semilinear changes preserving reduction preserve the prescription, so its cycle descends for compatible markings. The row operators are the coordinate norms: multiplying them gives the stated square relation. On old functions the scalar is $2Q$. On an incidence function $u_i(a)+u_j(b)$ it is $Q$ times that function plus an old function; hence it preserves $U$ and, by Lemma~\ref{lem:sheet-compact-square}, $\mathcal A$ and the saturated lattice.

On each fibre, Fourier coordinates diagonalize the row sum, with eigenvalues $2Q,Q,0$ for constants, exactly one nonzero Fourier coordinate, and two nonzero coordinates, respectively. After removing $U$ the first of these disappears. In the one-coordinate space at line $i$, the nonconstant line-lift characters are tensored with the $Q$ partner labels modulo constants on the partners. This is nonzero. Mixed coordinates also survive; summing either coordinate of their nontrivial characters kills the old and incidence functions. By compact occurrence, both nonzero spaces are detected in compact homology. This proves the minimal polynomial $X(X-Q)$; in particular $S_{\rm row}$ does not annihilate the quotient.

The rationalized orbital algebra is the full commutant on sheets. By semisimplicity its stabilizer of $U$ maps onto the commutant on $V/U$. Stabilization is a system of rational linear equations; clearing denominators justifies rationalizing the integral stabilizer. The compact detection lemma gives the displayed product. Over $\Q$ one groups the constituents by Galois orbit, with the appropriate endomorphism division algebras; for descent one retains the invariant combinations under the arithmetic action on orbitals. This description is not an integral product. For the centrality assertion, in a chart $0,\infty$ the weight is off-diagonal, with one nonzero entry giving a nilpotent weight and two giving nonzero determinant. On $V/U$, $s$ acts by $Q$ on the former and by zero on the latter. Every equivariant map preserves the last-kernel weights, hence commutes with $s$. Equality on the integral lattice follows from equality rationally. Centrality does not imply integrality of $s/Q$.
\end{proof}

\begin{proposition}[Residual boundary character on each adjoint orbit]\label{prop:residual-orbit-square}
After extension to a splitting discrete valuation ring above $p$, the residual boundary character occurs as a composition factor on the sum of compact isotypic components associated to every nonzero adjoint orbit of last-kernel weights. This includes both nilpotent orbits and every semisimple orbit. For a descended order one can restrict the action, or group the sums permuted by arithmetic conjugation. The result does not distinguish the individual irreducibles above an orbit.
\end{proposition}
\begin{proof}
Use the dual sheet model, so an orbital acts on column functions by transpose. The space $U^\perp$ models the dual of $V/U$ and is stable. A fibre Fourier vector has values in the $p$th roots of unity and reduces modulo a uniformizer to the indicator of its residual pair. Its weight is the sum of two multiples of the nilpotents dual to the two line translations under the trace pairing. In the $0,\infty$ chart these span the two off-diagonal matrices. Mixed nonzero coordinates realize every nonzero determinant. A semisimple trace-zero orbit is determined by that determinant in $\SL_2(k)$: one adjusts a GL conjugator by an element of the centralizer, whose determinant map is surjective (the norm in the nonsplit case). For a chosen semisimple orbit choose a mixed Fourier vector of that orbit in every residual pair by transport. It is orthogonal to old and line functions by summing a nontrivial character in either coordinate. The sum of the vectors reduces to the all-ones vector.

For a prescribed nilpotent orbit, at every residual line $i$ choose a nontrivial line-lift character in that orbit, transported from one line. Use the same character for all its partners, with coefficients $1,\ldots,1,1-Q$ on the $Q$ partners. Their sum is zero, and each reduces to one. Extend by zero off the pairs containing $i$. This kills old functions by the character sum, incidence from $i$ by the zero partner sum, and all other-line incidence by the character sum. Summing over $i$ reduces to twice the all-ones vector, nonzero since $p$ is odd. Both nilpotent orbits occur among the nontrivial line-lift characters. All these constructions use the field trace for arbitrary $f$.

Intersect the dual of each such sum with the integral permutation lattice over the splitting ring. This lattice is primitive by construction; its reduction injects into the sheet reduction. The constant vector just obtained spans the valency character for every transposed stabilizing orbital. Duality gives the residual character as a quotient of the reduction of the corresponding dual lattice. By Lemma~\ref{lem:genuine-occurrence} the same characteristic-zero simple modules for the correspondence algebra occur in compact homology, possibly with different multiplicities. To pass between integral realizations, full stable lattices in the same representation are commensurable, and their reductions have the same semisimplification: for an inclusion of lattices use the finite quotient, on which kernel and cokernel of multiplication by a uniformizer have the same composition classes by additivity. Splitting rational direct sums up to commensurability then transfers existence of a composition factor, not a particular submodule. This proves occurrence of the residual character for each weight orbit.
\end{proof}

This does not determine occurrence for individual irreducibles over a weight orbit: several distinct representations of the stabilizer of a weight may contribute. One may test each dual isotypic intersection lattice in $U^\perp$ and its composition series, but a common eigenvector in only its top or socle need not detect every composition factor. In particular the preceding result does not identify the individual characteristic-zero constituents supporting the marked cusp extension.

The compact images are studied in \cite[Theorems~1.1 and 3.1, \S3.4 and Proposition~3.2]{TiwPeriod}. At level $p^2$ their reductions modulo $p$ are local for the geometric and determinant-invariant orders. The radical has nilpotence index at most $f(p-1)$, exactly $p-1$ if $f=1$. In that case the rational determinant-invariant algebra is
\[
 (\Q(\zeta_p)^+)^2\times
 \prod_{a\mid(p-1)/2}\Q(\zeta_{pa})^+\times
 \prod_{a\mid(p+1)/2}\Q(\zeta_{pa})^+ .
\]
All the rational factors displayed above belong to the same block at $p$. Thus selecting the whole block gives $A$. A particular cuspidal class may still have nonzero image in a smaller quotient.

\subsection{The integral relative extension}\label{subsec:relative-depth}
Pull the integral relative homology of the upper curve back to the boundary line $\Z d_2$ and push its absolute part out along $H_1(Y_2,\Z)\to L_A$. The latter is surjective because the kernel $\mathcal A$ of $J(Y_2)\to A$ is connected; Theorem~\ref{thm:E5} identifies its kernel with the integral combined image. This gives the Betti realization of $[\Z\xrightarrow{1\mapsto\delta} A]$:
\begin{equation}\label{eq:relative-square}
 0\longrightarrow L_A\longrightarrow\mathcal H_A\longrightarrow\Z\longrightarrow0.
\end{equation}
In complex Betti coordinates this lattice consists of $(n,u)$ with $\exp_A(u)=n\delta$, where $u$ is in the Lie algebra of $A$ and the period lattice is $L_A$. Integration identifies the two realizations on the end terms and hence in the middle. The joint action is $(n,u)\mapsto(\epsilon(t)n,\rho(t)u)$, so no additional off-diagonal ambiguity remains after passage to $\mathscr T$. Choose an integral lift $\gamma=(1,w)$, with $w=v/p$, $v\in L_A\setminus pL_A$; it represents $\delta$ in the torus. Equivalently the period representative is the image of $\widetilde\gamma-E_{d_2}$ in the quotient, where $\widetilde\gamma$ is an integral upper relative lift mapping to $\gamma$, with the zero-period convention of Section~\ref{sec:analytic}. The period representative $w$ has denominator $p$ in $L_A$; the reduced-fibre difference upstairs has period denominator $p^2$.

In coordinates $(n,nw+l)$ the action on $l$ is $\rho(t)l+nc(t)$, where
\begin{equation}\label{eq:cocycle-square}
 c(t)=(\rho(t)-\epsilon(t))w\in L_A.
\end{equation}
Integrality follows from the identical action on the torus point. The formula satisfies $c(tt')=\rho(t)c(t')+c(t)\epsilon(t')$, and changing $w$ by an integral period adds the corresponding coboundary. The same formula shows the functoriality of the rational zero-period splitting.

\begin{theorem}[Integral extension and lifting criterion]\label{thm:relative-depth}
For any of the orders of Theorem~\ref{thm:boundary-congruence-square}, the extension~\eqref{eq:relative-square} has exact additive order $p$ as a $\mathscr T$-module extension. It is nonsplit modulo $Q^2=p^{2f}$. For $1\le a\le2f$ it splits modulo $p^a$ if and only if there exists $v'\equiv v\pmod{pL_A}$ with
\begin{equation}\label{eq:relative-lift-test}
 (\rho(t)-\epsilon(t))v'\in p^{a+1}L_A\quad\text{for every }t\in\mathscr T.
\end{equation}
In particular splitting modulo $p$ is equivalent to $\delta\in pA[J_\partial]$ on geometric points, where $A[J_\partial]$ is the common kernel of the compact ideal.
\end{theorem}
\begin{proof}
Multiplication of the cocycle by $p$ makes it the coboundary of $v$. An integral splitting would give an integral translate of $w$ on which every $\rho(t)-\epsilon(t)$ vanishes; applying $P_{\rm old}=(Q^2,0)$ forces this translate to be zero, impossible since $w\notin L_A$. The exact additive order is therefore $p$. Modulo $p^{2f}$ the value $c(P_{\rm old})=-p^{2f-1}v$ is nonzero, and every coboundary on $P_{\rm old}$ vanishes modulo $p^{2f}$. Dividing this value by $p^{2f-1}$ recovers the actual residual cusp line up to sign, not an identification of a rational constituent containing it.

A splitting modulo $p^a$ is precisely a lift with all corrections $c(t)+(\rho(t)-\epsilon(t))l$ zero modulo $p^a$. Multiplying by $p$ gives~\eqref{eq:relative-lift-test} for $v'=v+pl$, and freeness gives the converse. The image of $t-\epsilon(t)1$ is in $J_\partial$, and all of $J_\partial$ arises in this way. At $a=1$ the point represented by $v'/p^2$ is thus a $p$-division point of $\delta$ killed by $J_\partial$, and conversely all such division points are of this form. All points in $A[J_\partial]$ are $p$-primary since $Q^2 1\in J_\partial$. This is a statement about geometric points and the Betti correspondence module, not a Galois-equivariant splitting of an arithmetic torsion realization.
\end{proof}

There is a useful dual form of the last test. Put
\begin{equation}\label{eq:dual-coinvariant-square}
 D=\frac{L_{A,p}^\vee}{\sum_{j\in J_\partial}j^t L_{A,p}^\vee}.
\end{equation}
The superscript $t$ denotes algebraic transpose on the dual lattice, not an identification via a principal polarization. The perfect evaluation pairing between geometric $p$-power torsion and the integral dual with values in $\Q_p/\Z_p$ gives $A[J_\partial]\simeq\Hom(D,\Q_p/\Z_p)$. By cyclic decomposition of this finite group, a character is divisible by $p$ precisely when it kills $D[p]$. Thus the marked extension splits modulo $p$ if and only if the character $\lambda\mapsto\lambda(v)/p\bmod\Z_p$ annihilates $D[p]$. This is not a test of the mere occurrence of a residual character in a semisimplification, nor may $D$ be identified without proof with the primal coinvariants $L_{A,p}/J_\partial L_{A,p}$.

An operator acting trivially on $A$ of boundary valency $pu$ with $p\nmid u$ would give an immediate first-order obstruction, but Theorem~\ref{thm:boundary-congruence-square} excludes it. In the scalar suborder generated by $1,P_{\rm old}$ the extension splits modulo $p$ because both the boundary scalar and the correction on $P_{\rm old}$ vanish there. This scalar calculation alone does not decide splitting for the larger orders.

\subsection{Reduced lifts of cusp divisors over the prime field}\label{subsec:reduced-lifts}
For \(f=1\) keep \(A=J(Y_2)/\mathcal A\), and write \(S_1^{\rm cusp}\) for the lower split-pair cusps over the two parabolic values. For a single lower cusp, the reduced sum of the upper cusps omits the ramification multiplicity $p$ in pullback. If \(d\in\Div^0(S_1^{\rm cusp})\), replace each point by the \emph{reduced} sum of the upper cusps above it to obtain \(\widehat d\). Thus \(\pi^*d=p\widehat d\) and \([\widehat d]\) maps into \(A[p]\). In each of the two parabolic vertex blocks let \(q_{*,j}\) be the mixed lower-pair orbit, and \(q_{d,j}\) the lower affine-pair orbit of difference \(d\in\mathbf F_p^\times/\{\pm1\}\). Set
\[
 \sigma_j=q_{*,j}+2\sum_d q_{d,j}.
\]
The degree of \(\sigma_j\) is \(p\), so its reduction has degree zero. We identify the reduced degree-zero lattice with the kernel of degree on the reduced divisor module, since the integral degree map splits.

\begin{proposition}[Reduced lifts of prime-field cusp divisors]\label{prop:reduced-lifts}
The kernel of \(\Div^0(S_1^{\rm cusp})\otimes\mathbf F_p\to A[p]\) given by \(d\mapsto[\widehat d]\) is
\[
 \begin{cases}
 \mathbf F_p(\sigma_0-\sigma_1),& K_C=0,\\
 \mathbf F_p\sigma_0+\mathbf F_p\sigma_1,& K_C\ne0.
 \end{cases}
\]
The image has rank \(p-1\) or \(p-2\), respectively. The second case occurs exactly when the third inertia has nontrivial unipotent residue whose fixed residual line has no fixed lift.
\end{proposition}

\begin{proof}
A relative chain with lower boundary \(d\) supplies the pure lower-pair vertex class \((d,0)\) in \(\mathcal T\), with the conventions of \eqref{eq:compactcomplex}. Its signed transfer is the last arrow in \eqref{eq:E5exact}. A face with nonzero \(\theta\) has unequal coefficients on the fixed upper lines at the first vertex, even modulo the diagonal, by the first-vertex calculation. Such a face cannot equal a pure pair vertex class. The faces in \(\ker\theta=K_C\) therefore account for all possible extra relations on the pure pair classes.

At either parabolic vertex the lower Borel has one fixed and one moving orbit. Modulo \(p\), the diagonal sends the fixed vertex to the sum of upper fixed vertices with zero lower-pair component. It sends the moving vertex to \(-\sigma_j\), with zero upper-line part: transfer on the upper moving vertices is divisible by \(p\), and the two affine endpoints give coefficient two. Thus for a pure pair class to be a diagonal boundary, both fixed-vertex coefficients must be zero. The moving coefficients must sum to zero because the connected lower Borel graph has boundary space of total degree zero. This gives exactly the first line. When \(K_C\ne0\), \eqref{eq:I-12} contributes the entire diagonal vertex line supported at the second vertex, modulo boundaries. This line can be represented by a moving lower Borel vertex and has pure lower-pair component \(\pm\sigma_1\). It removes the sum-zero restriction and gives the second line. The fixed-lift test was proved in the cyclic analysis of \S\ref{which-cyclic-classes-are-possible}.

For the period-torus interpretation take relative chains \(\gamma(d),\widehat\gamma(d)\) with boundaries \(d,\widehat d\). Then \(p\widehat\gamma(d)-\pi^!\gamma(d)\) is absolute. A holomorphic differential from \(A\) has zero trace to \(Y_1\): the trace integrates to zero over every lower absolute cycle since the old abelian subvariety is killed. Thus its integral over \(\pi^!\gamma(d)\) is also zero. The image of \([\widehat d]\) is represented in the quotient by \(1/p\) times that absolute cycle, whose reduction is the signed transfer in \eqref{eq:E5exact}. The saturation already proved identifies its lattice with the actual quotient lattice, so the two kernels agree. There are \(p+1\) lower pair cusps over the two values, giving dimension \(p\) in the source and the stated ranks.
\end{proof}

The first rank includes the case where the upper third inertia has a \(p\)-part but \(K_C=0\). In the two marked \(r=5\) examples the third order is \(5\), so the rank is \(10\). This result concerns only the given reduced lifts in \(A\); it asserts neither their torsion before taking the quotient nor that they are all rational. The map on these divisors is Galois-equivariant when the markings and correspondences descend. No rank formula for all reduced lifts at higher residue degree is used here.

The prime-field augmentation \(\ell_0\) extends to the quotient homology modulo \(p\) by \eqref{eq:E5exact}. Saturation permits a lift \(c\) modulo \(p^2\) that kills the integral old and incidence images. For \(v_i=p^i\gamma_i-f_i^!\sigma\), one has \(v_2=pz+\pi^!v_1\). Hence for this normalization
\begin{equation}\label{eq:generalwitness}
 c(v_2)\equiv-p(p+1)/2\pmod{p^2}.
\end{equation}
This equals \(55\bmod121\) for \(p=11\). The value is a choice of normalization, not an invariant of every detecting cochain.

\subsection{\texorpdfstring{Splitting modulo \(p\) on a correspondence suborder}{Splitting modulo p on a correspondence suborder}}\label{subsec:first-layer-split}
We now return to $A,L_A,L_{A,p},\delta,w,v$ of Section~\ref{subsec:relative-depth}, and in this subsection alone assume $f=1$. Put $s=\rho(S_{\rm row})$. In compatible determinant-one projective charts, on each line-lift fibre take the matrix $D_i(a',a)=\eta(a'-a)$, where $\eta$ is the quadratic character of $\F_p$, extended by zero. On each residual pair fibre let $B_{\rm mix}$ act by $D_i\otimes D_j$, with zero entries between distinct residual pair fibres. The independence and descent of this construction will be checked in the proof.

\begin{theorem}[Splitting of the relative extension modulo $p$ on a suborder]\label{thm:prime-field-relative-split}
Under the hypotheses of Theorem~\ref{thm:E5}, with $f=1$, the marked numerator satisfies
\[
 \bar v\in\im(\bar s:L_A/pL_A\to L_A/pL_A).
\]
The rational projector $s/p$ is not integral on $L_{A,p}$, and the gluing of its two rational eigenspaces is measured by
\begin{equation}\label{eq:row-gluing}
 \frac{L_{A,p}}{(L_{A,p}\cap\ker s)+(L_{A,p}\cap\ker(s-p))}
 \simeq\im\bar s.
\end{equation}
The mixed operator $B_{\rm mix}$ is an integral normalized orbital combination of valency zero, killing the old and upper-line images; it satisfies $B_{\rm mix}S_{\rm row}=0$ on sheets. The relative extension~\eqref{eq:relative-square} splits modulo $p$ over the joint order generated by $1,P_{\rm old},S_{\rm row},B_{\rm mix}$. It is nonsplit modulo $p^2$ over that order. These assertions hold for both third-inertia alternatives in Proposition~\ref{prop:reduced-lifts}. For a compatible projective arithmetic marking the indicated cycles descend. The assertion is about the specified correspondence suborder on Betti lattices, not the full stabilizer or a Galois-equivariant splitting.
\end{theorem}
\begin{proof}
\emph{The condition imposed by $S_{\rm row}$.} By Proposition~\ref{prop:row-square}, $s^2=ps$ and the boundary scalar of $S_{\rm row}$ is $2p$. Hence
\begin{equation}\label{eq:row-inverse}
 (s-2p)(s+p)=-2p^2,
 \qquad (s-2p)^{-1}(p^2 L_{A,p})=(s+p)L_{A,p}.
\end{equation}
The inverse is taken rationally and the last equality uses $p\ge5$. A lift satisfying the row condition in~\eqref{eq:relative-lift-test} exists exactly when $\bar v\in\im\bar s$. Equivalently $c(S_{\rm row})\bmod p$ belongs to $\im\bar s$. The map $x\mapsto sx\bmod pL_{A,p}$ has kernel the sum of the integral eigenspace lattices, since $sx/p$ is integral precisely when both projector components $sx/p$ and $x-sx/p$ are integral. This proves~\eqref{eq:row-gluing}; it remains to locate the marked vector in this group.

\emph{An ordered path with prescribed first line.} Write $d_j$ in this proof for the sum of the reduced \emph{lower} cusps at branch $j=0,1$, and $m_j$ for the mixed cusp there (a pair containing the fixed residual line). In Proposition~\ref{prop:reduced-lifts} the relation is $\sigma_j=2d_j-m_j$. Both of its kernel alternatives contain $\sigma_0-\sigma_1$. The reduced lift of $m_0-m_1$ to the quotient $A$ therefore represents $2\delta$. This uses only the common relation, not the separate vanishing of both $\sigma_j$.

Consider the ordered lower complementary-pair cover. It is connected: an invertible change of basis sends any ordered pair of lines to any other, and rescaling one basis vector adjusts the determinant to one without changing either line. The graph over the base arc between the two parabolic branch values is connected, since filling its remaining face discs cannot connect components. At both ends choose the ordered mixed vertex with the fixed residual line \emph{first}. Choose an integral edge path with boundary the ordered mixed vertex at $0$ minus that at $1$, with coefficients $\alpha_{ij}$ on ordered lower edges. Its pushdown to unordered edges has coefficients $g_{\{i,j\}}=\alpha_{ij}+\alpha_{ji}$ and boundary $m_0-m_1$.

For every residual line $i$ fix one upper lift and let $h_i$ be its indicator function. On unordered upper edges define, modulo $p$,
\begin{equation}\label{eq:ordered-path-indicator}
 y_{\{i,j\}}(a,b)=\alpha_{ij}h_i(a)+\alpha_{ji}h_j(b).
\end{equation}
This is an absolute cycle. To verify closure, at an upper vertex sum the signed edge coefficients around its parabolic orbit. Its length is $p^2$ and it visits every residual edge of its lower orbit $p$ times. If the first line of the ordered term is moving, the $p$th power of the primitive inertia is a nonzero translation on its lifts, so its $p$ possible lifts are visited once each and the indicator contributes one. If the first line is fixed, the $p$th power fixes its lifts and the same lift occurs $p$ times, contributing zero modulo $p$. Consequently the only contributions are the signed lower orbit sums of $\alpha$ on ordered lower orbits whose first line moves. All those sums vanish by the specified ordered endpoints. If both lines move, there are two different ordered orbits above an unordered orbit, since cyclic odd-order inertia cannot swap the pair in its stabilizer. This proves closure at every vertex of both parabolic blocks. The argument requires $Q=p$; for larger residue degree the translation visits only an additive coset of a subgroup of order $p$.

Summation in the two lift coordinates gives $S_{\rm row}y=\pi^!g$ modulo $p$ on edges. The operator is a compact correspondence, so this identity passes to compact homology with the third-branch face boundaries imposed. In the convention of Proposition~\ref{prop:reduced-lifts}, the absolute period numerator for the reduced mixed difference is $p\widehat\gamma-\pi^!g$, where $\widehat\gamma$ has that reduced upper boundary. Its reduction represents $2\bar v$ in the quotient lattice. Indeed differentials on $A$ have zero trace on the lower curve, and Theorem~\ref{thm:E5} identifies the actual lattice quotient, not just a quotient by a rational subspace. We obtain
\[
 \bar s(-[y]/2)=\bar v\ne0\quad\text{in }L_A/pL_A.
\]
Division by two is legitimate in this characteristic; the factor arises from the mixed-cusp relation. The compact cycle lifts to integral homology because integral $H_0$ is free. Lift $-[y]/2$ on the quotient to $x\in L_{A,p}$. Then $v'=(s+p)x$ reduces to $\bar v$ and satisfies $(s-2p)v'\in p^2L_{A,p}$ by~\eqref{eq:row-inverse}. The condition for $P_{\rm old}$ is automatic. Since $\bar s\ne0$, the divided rational projector is nonintegral at $p$; its least positive integral denominator on the Betti lattice is $p$. No canonical integral path is asserted.

\emph{The mixed correspondence and the common lift.} The local lift fibres are affine tangent lines; differences do not depend on reference translations. Use compatible determinant-one charts (at infinity one can use $-1/x$). Under a common projective change of frame the tangent difference at a residual point is multiplied by $\det(g)/(cx+d)^2$ in the appropriate source and target charts. The two quadratic multipliers in $D_i\otimes D_j$ thus cancel even for nonsquare determinant. This argument uses coherent frames, not independent arbitrary nonsquare rescalings of the two coordinates. The product respects interchange of the two factors, gives an integer-valued invariant sheet matrix, and therefore an integral combination of normalized orbitals. It descends whenever the marked projective arithmetic action respects the construction. In the prime field there is no residual field automorphism to consider.

The row and column sums of each $D_i$ vanish. Hence $B_{\rm mix}$ has valency zero, kills old functions and both kinds of one-coordinate incidence functions, and $B_{\rm mix}S_{\rm row}=0$. On mixed Fourier lines its action is a product of two nonzero quadratic Gauss sums, with both signs as the nontrivial characters vary; on one-coordinate functions it is zero. The occurrence result in compact homology detects this additional compact action. In particular $B_{\rm mix}$ preserves the subvariety $\mathcal A$. Formula~\eqref{eq:ordered-path-indicator} is a sum of one-coordinate functions in every fibre, so $B_{\rm mix}y=0$ on edges. Writing $b=\rho(B_{\rm mix})$ yields $bx=0\bmod p$ and $bs=0$. Thus $bv'=p bx\in p^2L_{A,p}$. The same $v'$ satisfies the conditions for all the generators, hence for their unital algebra. This proves splitting modulo $p$ over the stated suborder. It is nonsplit modulo $p^2$ by Theorem~\ref{thm:relative-depth}, since it contains $P_{\rm old}$. Nothing in this argument shows that this suborder generates the full stabilizer.
\end{proof}

More generally, for a finite family of compact operators $b_i$ of boundary value zero with $b_i s=0$, the simultaneous criterion for splitting modulo $p$ for them and the row operator is precisely
\[
 \bar v\in\bar s\left(\bigcap_i\ker\bar b_i\right).
\]
This follows from~\eqref{eq:row-inverse}, because every numerator satisfying the condition for $S_{\rm row}$ has the form $(s+p)x$ and the remaining conditions are $p b_i x\in p^2 L_{A,p}$. It does not treat operators with a nonzero boundary value or arbitrary operators mixing residual pairs.

For the two marked systems at level $121$, the calculation in Appendix~\ref{app:reproducibility} verifies membership of the cusp numerator in $\im\bar s$ by identities on the $7986$ upper edges. The verification only concerns $S_{\rm row}$.

In residue degree one the geometric augmentation ideal kills the entire reduced-lift cusp module \cite[Theorem~4.3]{TiwPeriod}. The marked relative extension splits modulo $p$ over the full determinant-invariant order, for both alternatives of Proposition~\ref{prop:reduced-lifts}, and is nonsplit modulo $p^2$ \cite[Theorem~4.1]{TiwPeriod}. The invariant order is the descended one when the arithmetic marking gives that action. A lift in the geometric points of its kernel need not descend to the ground field.

\subsection{Evaluation on a relative class}\label{subsec:first-evaluation}
Return to arbitrary $f$. For any specified order of Theorem~\ref{thm:boundary-congruence-square}, write $I=I_\partial$, $J_\partial=\rho(I)$ as above. In the joint image $I\to J_\partial$ is an isomorphism of nonunital rings. Hence $I/I^2\simeq J_\partial/J_\partial^2$. Both left and right scalar actions factor through $\Z/Q^2\Z$: multiplying by $t-\epsilon(t)1$ is zero modulo the square, and $Q^2 J_\partial\subset J_\partial^2$. This observation does not compute the conormal group.

\begin{proposition}[First evaluation and lattice comparison]\label{prop:first-evaluation}
Let $L_A^+=L_A+\Z w\subset L_A\otimes\Q$, of index $[L_A^+:L_A]=p$, the period lattice after quotienting $A$ by $\langle\delta\rangle$. The map
\[
 \Phi:I/I^2\longrightarrow L_A/J_\partial L_A,\qquad
 [a]\longmapsto a\gamma\pmod{J_\partial L_A},
\]
is independent of the integral lift $\gamma$ of the marked generator. With the scalar bimodule structure it has image and kernel
\begin{align}
 E:=\im\Phi&=J_\partial L_A^+/J_\partial L_A\subset(L_A/J_\partial L_A)[p],\label{eq:first-eval-image}\\
 \ker\Phi&=\{j\in J_\partial:jv\in p J_\partial L_A\}/J_\partial^2.\label{eq:first-eval-kernel}
\end{align}
Moreover,
\begin{equation}\label{eq:first-eval-index}
 |E|=\frac{p[L_A:J_\partial L_A]}{[L_A^+:J_\partial L_A^+]}.
\end{equation}
If the relative extension splits modulo $p$, then $E\subseteq p(L_A/J_\partial L_A)$. Thus a nonzero image of $E$ modulo $p(L_A/J_\partial L_A)$ implies first-order nonsplitting; the converse is not asserted.
\end{proposition}
\begin{proof}
For $a=(0,j)$, evaluation on $\gamma=(1,w)$ is $jw\in L_A$. Changing $w$ by an integral period changes this by $jL_A$, and products of augmentation operators vanish in the coinvariants. Also $pjw=jv\in J_\partial L_A$. The action is scalar on both the conormal and the target; this verifies the module assertion also for a noncommutative compact order. Since $J_\partial L_A^+=J_\partial L_A+J_\partial w$ and $p w=v$, the formulas for image and kernel follow. The inclusions $J_\partial L_A\subset J_\partial L_A^+\subset L_A\subset L_A^+$ give an exact sequence of finite groups
\[
 0\longrightarrow E\longrightarrow L_A/J_\partial L_A
 \longrightarrow L_A^+/J_\partial L_A^+
 \longrightarrow L_A^+/L_A\longrightarrow0.
\]
The groups are finite because $Q^2 1\in J_\partial$, and the last one has order $p$. This proves~\eqref{eq:first-eval-index}. If a first-order splitting exists, choose the lift with every augmentation correction in $pL_A$. Its evaluation image is contained in $p(L_A/J_\partial L_A)$, giving the last assertion. The coinvariants do not retain the requirement of a \emph{single} correction of the lift for every operator.
\end{proof}

The formula compares two marked compact lattices across the degree-$p$ cuspidal isogeny. In particular $E=0$ exactly when the coinvariant index grows by a factor of $p$. The exponent bound on the coinvariants follows from $\mathscr R/J_\partial\simeq\Z/Q^2\Z$, but not their invariant factors. The class of $P_{\rm old}-Q^2 1$ evaluates to $-p^{2f-1}[v]$ in $L_A/J_\partial L_A$, nonzero precisely when $[v]$ there has order $p^{2f}$. This condition is not yet determined for the general full geometric order.

\begin{table}[htbp]
\centering\small
\caption{First evaluation and first-order splitting for the indicated orders. Each row uses its own compact ideal and coinvariants.}\label{tab:eval-controls}
\begin{tabularx}{\textwidth}{@{}>{\raggedright\arraybackslash}p{.24\textwidth}>{\raggedright\arraybackslash}X >{\raggedright\arraybackslash}p{.20\textwidth}@{}}
\toprule
Order & Integral evaluation & First-order extension\\
\midrule
$\Z[1,P_{\rm old}]$ & $J_\partial L_A=Q^2 L_A$; the image is generated by $p^{2f-1}[v]$, of order $p$. & Split modulo $p$.\\
$\Z[S_{\rm row}]$, $f=1$ & $J_\partial=(s-2p)\Z[s]$; evaluation of the generator has exact order $p$. & Split mod $p$.\\
Order generated by $\widetilde S$ on the cusp $1$-motive & Conormal $\Z/33\Z$; evaluation nonzero at $11$ on the branch $\rho\equiv6\bmod11$. & Nonsplit mod $11$.\\
\bottomrule
\end{tabularx}
\end{table}

For the scalar old-relation order the first row follows immediately from the cocycle on $P_{\rm old}$. In the second row $s-2p$ is rationally invertible by~\eqref{eq:row-inverse}, so $(s-2p)w$ has exact order $p$ modulo $(s-2p)L_A$; its multiples by the order act through the scalar augmentation on coinvariants. For the eight-dimensional variety $B$ of Section~\ref{subsec:boundary-order}, the generated joint order is $\Z[X]/((X-6)(X^2-3))$. With $u=X-6$, the relation is $u(33+12u+u^2)=0$, so the boundary ideal $(u)$ has conormal $\Z/33\Z$. The operator $X^2-3$, which acts trivially on $B$, has boundary value $33$; no change of lift cancels the first-order term modulo $11$ for the order-$11$ point. Equivalently the $+6$ branch has $v_{11}(X-6)=1$ because $X+6$ is a unit and $(X-6)(X+6)=-33$. This is not a claim of order-$33$ cuspidal torsion. The larger compatible-pair order in that section has common quotient $\F_{11}$ and is distinct from the generated one. Enlargement of an order can kill a nonzero evaluation value or obstruct a splitting, so none of these examples by itself determines the corresponding full-order invariants.

\subsection{A simultaneous splitting criterion for the chosen order}\label{subsec:finite-first-test}

The question is whether one change of relative lift corrects the action of every element of the order. The intrinsic obstruction records precisely that condition; the finite calculation below first chooses a row-compatible lift and then tests whether one of its possible corrections works for the remaining operators.

\phantomsection\label{prop:splitting-obstruction}
\begin{unnumberedprop}[Intrinsic first obstruction]
Put $R=\mathscr R\otimes\Z_p$, $J=J_\partial\otimes\Z_p$,
$L=L_{A,p}$ and $F_J=A[J]$ on geometric points.
Here $p^{2f}1\in J$, and we use the action on
$(L\otimes\Q_p)/L$. Write $\delta=w\bmod L$, $w=v/p$.
For left $R$-modules the map
\[
 J\longrightarrow L/pL,\qquad j\longmapsto jw\bmod pL
\]
defines a class $\mathfrak o_J(\delta)$ in
$\operatorname{Ext}^1_R(R/J,L/pL)$. It vanishes precisely when
$\delta\in pF_J$, equivalently when the marked relative extension
splits modulo $p$ over the corresponding joint order.
\end{unnumberedprop}
\begin{proof}
Since $Jw\subset L$, the map is defined and left linear.
Applying $\Hom_R(-,L/pL)$ to $0\to J\to R\to R/J\to0$
and using freeness of $R$ over itself identifies the Ext group
with the cokernel of
\[
 L/pL\longrightarrow\Hom_R(J,L/pL),\qquad
 \bar\ell\longmapsto (j\mapsto j\bar\ell).
\]
Changing $w$ by a period, equivalently $v$ by $p$ times a
period, adds such an evaluation. Vanishing means that a single
$\ell\in L$ satisfies $J(w+\ell)\subset pL$.
Then $(w+\ell)/p\bmod L$ is a division point in $F_J$,
and every such point has this form. On a lift of the boundary
generator the correction for $t$ is
$(\rho(t)-\epsilon(t)1)(w+\ell)$.
The differences run through $J$ after completion, by subtracting
$\epsilon(t)1$ in the joint order. Their simultaneous vanishing
modulo $pL$ is exactly the section condition.

More precisely an element acting trivially on $A$ has boundary value in
$p^{2f}\Z_p$, so its boundary action and its correction
$-\epsilon(t)w$ vanish modulo $p$ since $2f\ge2$.
The reduced extension therefore has an $R$-action. Pulling
it back along $R/J\to\F_p$ represents the displayed Ext class,
as evaluation of a lift of $1$ on $J$ gives exactly $jw$.
Conversely an annihilated lift in the reduced extension gives
a section over $\F_p$ because the reduced group is killed by $p$.
For a unital suborder $R'$ with $J'\subset J$ and $J'\subset R'$,
where $J'$ is the corresponding two-sided ideal, restrict scalars
and pull back along $R'/J'\to R/J$. The displayed representative
restricts to $J'$, proving compatibility.
\end{proof}

With $L^\vee=\Hom_{\Z_p}(L,\Z_p)$, evaluation identifies
$F_J$ with the $\Q_p/\Z_p$-dual of
$L^\vee/\sum_{j\in J}j^tL^\vee$ as in
\eqref{eq:dual-coinvariant-square}, since killing $j^tL^\vee$
is equivalent to being killed by $j$. In contrast,
Proposition~\ref{prop:first-evaluation} maps $J/J^2$ to $L/JL$
by $j\mapsto jw$. Indeed $J^2w\subset JL$ and $pJw\subset JL$.
For $L^+=L+\Z_pw$ the image is $JL^+/JL$ and its order is
$p[L:JL]/[L^+:JL^+]$ by \eqref{eq:first-eval-index}.
This measures the image alone. Projecting to $L/(JL+pL)$
forgets the common choice of $\ell$, so a nonzero evaluation
there obstructs splitting but zero there does not prove it.
In residue degree one, $s$ is central by Proposition~\ref{prop:row-square}. Put $M=L_{A,p}/(s-2p)L_{A,p}$, a finite compact-order module killed by $p^2$, and define $\beta:M\to L_A/pL_A$ by $[x]\mapsto sx\bmod p$, using $L_{A,p}/pL_{A,p}=L_A/pL_A$. This is well defined since $s(s-2p)=-ps$. The full-order splitting test becomes
\begin{equation}\label{eq:finite-first-test}
 \bar v\in\beta(M[J_\partial]).
\end{equation}
Indeed every numerator satisfying the condition for $S_{\rm row}$ is $v'=(s+p)x$ by~\eqref{eq:row-inverse}; centrality gives $jv'\in p^2L_{A,p}$ if and only if $jx\in(s-2p)L_{A,p}$ for all $j\in J_\partial$. Furthermore $\ker\beta=M[p]$: the condition $px\in(s-2p)L_{A,p}$ is equivalent, by the same identity, to $p(s+p)x\in p^2L_{A,p}$, i.e. $sx\equiv0\bmod p$. Thus $pM\simeq\im\bar s$, and the test requires a preimage in the whole fibre of $\beta$ annihilated by the chosen ideal. For the evaluation comparison one can likewise take the $J_\partial$-coinvariants of $L_{A,p}/(s-2p)L_{A,p}$ and of $L_{A,p}^+/(s-2p)L_{A,p}^+$ (centrality and $s-2p\in J_\partial$ justify this). Before taking coinvariants, the two groups have the same order by the determinant of $s-2p$, which does not force the coinvariant indices to agree. This reduction alone computes neither the full conormal nor its evaluation image.

The simultaneous test \eqref{eq:finite-first-test} depends on
the order. For the minus TTV marking $(11,\alpha-3)$ at level
$121$, write $F_{\rm d},F_{\rm g}$ for the descended and geometric
compact augmentation kernels. By \cite[Theorem~10.2]{TiwPeriod}, one has
$\delta\in11F_{\rm d}(\overline K)$,
$\delta\notin11F_{\rm g}(\overline K)$ and zero descended
evaluation in \eqref{eq:first-eval-image}. For the individual
mixed-cusp class $x$ of order $121$ in
\cite[Theorem~14.4(1) and \S20.2]{TiwPoints} (see also \cite[\S10.6]{TiwPeriod}), one has
$x\notin F_{\rm d}$ and
$\xi=11x\in F_{\rm d}(K)\setminus F_{\rm g}$ with
$\xi\notin11F_{\rm d}(\overline K)$ \cite[Theorem~10.6]{TiwPeriod}. Write $\eta$ for the reduced lift of $S_0-5C_0$,
where $S_0$ is the sum of the five cusps at level $11$ over the first marked value corresponding to pairs of affine lines. They are indexed by the difference of the affine coordinates up to sign. The remaining cusp $C_0$ corresponds to pairs containing the fixed line. Then $\delta,\eta\in F_{\rm g}(K)$
and $\delta,\eta,\xi$ are independent over $\F_{11}$.
Rational division of $\delta$ in $F_{\rm d}$ remains open.
For the signed module $U_0$ of dimension $324$ in \cite[\S11.8, Theorem~11.4 and Proposition~11.5]{TiwPeriod}, let $g$ be arithmetic Frobenius at a suitable good place (as in \cite[Theorem~11.4]{TiwPeriod}), $a$ its sign value and $q_0=q_\delta$ after choosing a basis of the sign line. A covector $b\in U_0^\vee$ with $b(g-a\,\mathrm{id})=q_0$ would obstruct rational division. No such computation is asserted. The full geometric test in general and the conormal beyond its first evaluation remain separate problems.

\addtocontents{toc}{\protect\setcounter{tocdepth}{1}}
\section{Zero-period relative classes and their denominators in congruence towers}
\label{sec:analytic}
\subsection{The distinguished cycle in a tower}
For the reduced-fibre difference $d_n$ of Theorem~\ref{thm:tower}, normalize the marked base values to $0,1$, write $f_n:X_n\to\mathbf P^1$ for the cover, and take an oriented path $\sigma$ from $1$ to $0$. Proposition~\ref{prop:reallift} and \eqref{eq:Fn} give a canonical real relative class $E_n$ of exact denominator $p^n$. The relative class for the complete-fibre difference has a simple description:
\begin{equation}\label{eq:Etransfer}
E_n=\frac1{p^n}f_n^!\sigma,
\qquad \partial E_n=d_n,
\qquad \int_{E_n}\omega=0
\quad(\omega\text{ holomorphic}).
\end{equation}
The transfer has zero periods because the trace of a holomorphic differential to $\PP^1$ is zero. Under level maps,
\begin{equation}\label{eq:Etransform}
\pi_n^!E_{n-1}=pE_n,\qquad \pi_{n*}E_n=(Q^j/p)E_{n-1},
\end{equation}
where $j=3$ for principal and $j=2$ for Cartan levels, as in \eqref{eq:T-2}. In the split-pair prime-field case the second multiplier is $p$. At prime-square level, Theorem~\ref{thm:E5} shows that the projected rational absolute period representative has exact denominator $p$ in the lattice modulo the images of transfer and transpose Borel incidence, for every compatible three-branch system under its hypotheses. In particular, both marked $r=5$ TTV families retain a denominator-$11$ class. The coordinates in Section~\ref{subsec:relative-depth} use this quotient period lattice, not the upper lattice of denominator $p^2$.

For compatible three-branch systems with the same unramified and primitive hypotheses and full geometric $\PSL_2(\mathcal O/p^n\mathcal O)$, $n\ge2$, under the compact occurrence and detection hypotheses of \cite[\S5.2]{TiwPeriod}, the normalized stabilizer of the rational image of transfer from level $n-1$ together with transpose incidence at level $n$ has local reduction when nonzero and exact modulus $Q^2$ \cite[Theorem~1.1 and \S\S5.1--5.3]{TiwPeriod}. Here the invariants of the last kernel are old and the constituents nontrivial on that kernel and their duals occur in compact homology. The modulus persists for unital suborders containing $\pi^*\pi_*$. This uses neither full stabilization above the square nor saturation of the sum of the integral images.

For $f=1$ let $c_n$ be the difference of the mixed cusps
containing the reductions of the fixed lines of the two integral parabolic generators, and let $y_n$ be its image in
$C_n=\Jac(Y_n)/M_n^t\Jac(B_n)$. For these compatible choices,
\cite[Proposition~9.6]{TiwPeriod} gives
\[
 \operatorname{ord}(y_n)=p^n,\qquad
 \nu y_{n+1}=y_n,\qquad
 \varprojlim_\nu\langle y_n\rangle\simeq\Z_p .
\]
The same geometric order formula occurs in \cite[Theorem~14.1]{TiwPoints}.
It allows wild third inertia. For the arithmetic action on the branches
and the rationality of the distinguished cusps when the two parabolic
values are individually rational under the marked descent hypotheses,
see \cite[Theorem~14.2 and \S16]{TiwPoints}. The complete reduced difference instead
has norm multiplier $p$ in this split prime-field tower.
The cyclic system varies with $C_n$. The norm composed with pullback is multiplication by $p^2$. Thus the norm need not induce a map between the quotients obtained at each level by dividing out the image of the preceding level. This assertion gives no Euler system with a fixed target.

Assume further that the third inertia group at level $p^3$ has order prime to $p$.
Write $S_3$ for the sum of the transfer and transpose incidence images in compact homology over
$\Z_p$, $N_3$ for its saturation and $x_3,\Delta_3$ for the
individual and complete classes on the quotient with lattice
$H_1(Y_3,\Z_p)/N_3$. The geometric calculation in \cite[Theorems~6.1 and 7.1 and Proposition~7.3]{TiwPeriod}, whose individual order assertion also appears in \cite[Theorem~14.4(2)]{TiwPoints}, gives
\[
 N_3/S_3\simeq(\Z/p)^{2p-3},\qquad
 H=\langle x_3\rangle\oplus\langle\Delta_3\rangle
       \simeq\Z/p^3\oplus\Z/p .
\]
For the compact augmentation kernels of the determinant-invariant
and geometric stabilizers on this quotient, respectively,
\[
 F_{\rm d}\cap H=H[p]=\langle p^2x_3,\Delta_3\rangle,\qquad
 F_{\rm g}\cap H=\langle\Delta_3\rangle .
\]
For the two intersections see \cite[Theorem~8.6 and \S8.4]{TiwPeriod}. These assertions apply to both minus TTV markings at $1331$.
An annihilation identity at a higher step by itself gives no
nonvanishing theorem there.

Suppose that the marked tower is defined over a number field $F$, the two parabolic values are individually rational, the normalized flag correspondences and degeneracy maps descend, and the inertia axes have the cyclotomic action of \cite[Theorem~14.2 and \S16]{TiwPoints}. Let $D_3^{\rm ab}$ be the $p$-primary kernel of the isogeny from the source modulo its connected kernel onto the sum of the transfer and transpose incidence images. By \cite[Theorem~9.1]{TiwPeriod}, as $G_F$-modules,
\[
 D_3^{\rm ab}(\overline F)\simeq \ker(\F_p[\mathcal H]\xrightarrow{\deg}\F_p),
\]
where $\mathcal H$ consists of the two sets of $p-1$ branches at level $p^2$ represented in coordinates centred at the fixed line by $[1:p y]$ with $y\in\F_p^\times$ (see \cite[Theorem~9.1]{TiwPeriod}). There is no Tate twist. For $h=|\operatorname{im}(\chi_p:G_F\to\F_p^\times)|$ the dimension of the invariants is $2(p-1)/h-1$. This kernel is on the source side of the construction in Section~\ref{sec:classification}.

The boundary of $E_n$ is the difference of the complete reduced fibres. Neither \eqref{eq:Etransfer} nor the calculation for the marked minus family provides a modular-symbol expansion or exact period formula for each individual cusp difference. For differences of cusps in a single fibre, the analytic approach of Banerjee--Merel and Burrin has a distinct role \cite{BMcycles,BMsymbols,Burrin}.

\contentspart{Individual cusp classes and integral correspondences}
\section{Analytic comparisons and individual cusp periods}\label{sec:individual-periods}
\subsection{Two uniformizations of a genus-five Hecke quotient}
Formula \eqref{eq:Etransfer} treats complete fibres. To study a difference of two points in a single fibre we use the normalized differential of the third kind and specify an absolute cycle with a punctured lift. The two uniformizations below have the same compact curve, so the normalized differential is intrinsic; the cusp coordinate comparison accounts for the finite parts of the Eisenstein series.

A complementary fixed-level example is the genus-five nonsplit Hecke quotient $Z_{ns}$ at level $11$. Its degree-$55$ Belyi passport is
\[
(11^5;\;1^7 2^{24};\;5^{11}).
\]
For the triangular uniformization only the five points over $s=0$ are parabolic cusps; the realization as a subgroup of $\overline\Gamma(2)$ punctures all three Belyi fibres and has $47$ cusps. The compact algebraic curve is the same, but the cusp coordinate normalizations differ.

Use width-one cusp coordinates \(q_y=e^{2\pi i z_y}\), and let \(C_{xy}\) be the finite part at \(u=1\) of the coefficient of \((\operatorname{Im}z_y)^{1-u}\) in the constant term of the cusp-\(x\) Eisenstein series at \(y\). For degree-zero divisors \(D=\sum m_xx\) and \(D'=\sum n_yy\) on the five parabolic cusps of the Hecke curve, the comparison is
\begin{equation}\label{eq:scatter}
\sum_{x,y}m_xn_y\bigl(C^{\triangle}_{xy}-C^{\mathrm{Belyi}}_{xy}\bigr)
=\frac{\log(16c_\Delta)}{22\pi}\sum_xm_xn_x,
\end{equation}
where \(\lambda_{10}=2\cos(\pi/5)\) and
\[
c_\Delta=\exp\!\left(-\frac{2\pi}{\lambda_{10}}
+\psi\!\left(1-\frac3{20}\right)
+\psi\!\left(1-\frac7{20}\right)-2\psi(1)\right),
\qquad \psi=\Gamma'/\Gamma.
\]
For the constant, use the Schwarz map of the base Hecke triangle group, with hypergeometric parameters \(a=3/20,b=7/20,c=1\) \cite{DGMS}. The logarithmic ratio \(L(s)=\log s+O(s)\) is obtained by differentiating the difference of the two solutions
\({}_2F_1(a,b;c;s)\) and \(s^{1-c}{}_2F_1(a+1-c,b+1-c;2-c;s)\) in \(c\) at \(1\), then dividing by \({}_2F_1(a,b;1;s)\). Gauss evaluation gives \(L(1)=2\psi(1)-\psi(1-a)-\psi(1-b)\). The positive translation by \(\lambda_{10}\) and the normalization \(z=i\) at \(s=1\) show that \(e^{2\pi i z/\lambda_{10}}=c_\Delta s+O(s^2)\). For the Belyi base the modular lambda expansion is \(s=16e^{\pi i z}+O(e^{2\pi i z})\). Both local coordinates then take an eleventh root at each parabolic cusp of \(Z_{ns}\). Thus the logarithm of the absolute ratio of the induced width-one coordinates tends to \(\log(16c_\Delta)/11\).

For the pairing, the degree-zero sum of Eisenstein series at \(u=1\) is harmonic, with expansion at the cusp \(y\) equal to \(-m_y\log|q_y|/(2\pi)+\sum_x m_xC_{xy}+o(1)\). The two harmonic functions have the same logarithmic singularities; their difference extends to the compact curve (also at the auxiliary punctures, given residue zero) and is constant. Pairing with \(D'\) removes the constant and proves \eqref{eq:scatter}. The differential and its punctured periods are intrinsic, so this correction to finite parts does not evaluate an individual period.

\subsection{An individual period: explicit marking and analytic theorem}
\label{subsec:individual}
Let $X=Z_{ns,\C}$ be the fixed genus-five nonsplit-normalizer Hecke curve \emph{on the $s$-line}, before the quadratic pullback $s=4T(1-T)$. Put $K=\Q(\sqrt5)$, $\alpha=(\sqrt5-1)/2$, $\mathfrak p=(11,\alpha-3)$, and choose the real embedding with $\sqrt5>0$. Model its degree-$55$ sheet set by conjugate pairs $a\pm b\sqrt2$ over $\mathbf F_{121}$, with $a\in\mathbf F_{11}$, $b\in\{1,\ldots,5\}$, and identify the marked Hecke sheet generators with $U:z\mapsto z+1$ and $V:z\mapsto2/z$. The five $U$-orbits are the parabolic cusps $x_b$; the Belyi realization as a subgroup of $\bar\Gamma(2)$ has a further $42$ auxiliary punctures with zero prescribed residue.

Take $D=x_1-x_2$. The specified compact homology class $\gamma$ is the five-edge dual dessin cycle, with edge order
\begin{equation}\label{eq:fiveedges}
(8,1),\quad(7,4),\quad(7,3),\quad(6,2),\quad(7,1),
\end{equation}
oriented from the $(VU)$-face of $U^{-1}e$ to the face of $e$, with the punctured lift defined by the turns $(3,1,2,3,0)$. A four-edge primal cycle meets it once, proving that the compact class is primitive. For $A:z\mapsto z+2$ and $B:z\mapsto z/(1-2z)$ the positive-trace holonomy of that lift is
\begin{equation}\label{eq:gP2}
G=\begin{pmatrix}5643&-17804\\-4882&15403\end{pmatrix}.
\end{equation}
Let $\eta_D$ be the unique differential of the third kind with residues $(+1,-1)$ at $(x_1,x_2)$ and purely imaginary periods, and retain the specified oriented lift rather than only the compact homology class.

\begin{theorem}[A normalized period of a differential of the third kind]\label{thm:individual-period}
For the above precise marking, the real normalized period
\begin{equation}\label{eq:periodP}
P_D(\gamma)=\frac1{2\pi i}\int_\gamma\eta_D
\end{equation}
admits the explicit absolutely convergent dyadic heat-kernel formula on the marked subgroup $H_B\subset\bar\Gamma(2)$, with effective separately bounded time, deck-translate, radial-kernel and quadrature errors as detailed in the analytic supplement. The Poisson boundary calculation gives
\begin{equation}\label{eq:P2bounds}
\boxed{-0.04867286\ \le\ P_D(\gamma)\ \le\ -0.04867269}.
\end{equation}
In particular, if $n[D]=0$ in $J(X)$, then $nP_D(\gamma)\in\Z$. The interval excludes every integer $1\le n\le15\,182$ as a possible annihilator of $[D]$.
\end{theorem}

\begin{proof}
The analytic supplement (Sections~\ref{a-technical-analytic-supplement}--\ref{arithmetic-consequences-and-scope}) identifies the primitive cycle and the punctured lift, normalizes the period, and derives the mean-zero Poisson equation and the flux identity. The heat-kernel expression uses the marked subgroup $H_B$ and combines the dyadic terms before integration in time. For the numerical enclosure we use the Poisson boundary equation instead. The cusp extensions, the uniform residual estimate and the contraction modulo constants in the supplement give \eqref{eq:appendix_interval}, hence \eqref{eq:P2bounds}, with the orientation of \eqref{eq:fiveedges}. See Subsection~\ref{reproducibility-and-exact-certificate} for the finite data and the correspondence between the checks and the estimates. If $nD$ is principal, uniqueness of the imaginary-period normalization gives $n\eta_D=d\log f$, so $nP_D(\gamma)$ is integral. The finite exclusion follows by testing integers against the rational endpoints in \eqref{eq:P2bounds}.
\end{proof}

\begin{remark}[Limits of the analytic result]
The enclosure uses the specified punctured lift: a loop about a residue cusp changes $P_D(\gamma)$ by an integer, and reversal changes its sign. The interval alone excludes torsion orders $\le15\,182$. If $[D]$ were torsion, the two reductions in the proof of Theorem~\ref{thm:fivecusps} would give $\ord([D])\mid225\,060$; the scaled interval \eqref{eq:torsion-contradiction} contains no integer, ruling out torsion. Nontorsion forces at least one irrational normalized period, but it does not decide the rationality of this particular period. The interval calculation uses 160-bit MPFI interval arithmetic on the fixed trial coefficients.
\end{remark}

\subsection{The individual period and the two uniformizations}
The normalized third-kind differential is intrinsic to $X$, although the Hecke and Belyi surfaces have different hyperbolic metrics and cusp sets. The scattering normalization comparison is a pairing of divisors: its coordinate-dependent constant disappears after differentiation and does not shift the period \eqref{eq:periodP}. The base Hecke curve has a single cusp; pulling back a differential directly from that curve yields equal residues at the five cusps of width $11$ over $s=0$, not the vector $(1,-1,0,0,0)$. Accordingly a Cohen--Wolfart modular embedding of the base Hecke group does not on its own furnish $\eta_D$; a successful ambient construction would require refined level data distinguishing individual cusps. This is independent of the fixed-level $A_5$ gluing and the prime-power and prime-square quotient results.

\section{Nontorsion of individual Hecke cusps}
\label{sec:C1C2}
\subsection{The arithmetic marking and cusp Galois orbit}
The fixed curve here is $Z=Z_{\mathrm{ns}}$ on the Hecke $s$-line of Subsection~\ref{subsec:individual}, not the pullback by $s=4T(1-T)$ and not the varying TTV genus-two surface. The five parabolic cusps of the Hecke curve are the $U$-orbits $x_b$ indexed by $b\in\mathbf F_{11}^{\times}/\{\pm1\}$. We retain the specified coefficient prime $\mf p=(11,\alpha-3)$ of $K=\Q(\sqrt5)$, $\alpha=(\sqrt5-1)/2$. The descended projective torsion system comes from
\begin{equation}\label{eq:C1family}
 C_v:\quad y^2=v^2x^5-5vx^3+5x+2,\qquad v=1-s,
\end{equation}
whose comparison with the minus TTV $T$-family requires $w^2=v$, not an identification of the two parameter curves. The auxiliary cyclic cover with the involution $z\mapsto(vz)^{-1}$ realizes the real multiplication operator $\alpha$ integrally; its $11$-torsion summand supplies the marked rank-two representation. These identifications are the arithmetic content needed to distinguish the actual $K$-form from an abstract Belyi permutation triple \cite{TTVms}; see Sections~\ref{sec:monodromy} and \ref{sec:covers}.

The geometric projective group is $G=\PSL_2(\mathbf F_{11})$, while the arithmetic projective image is $\PGL_2(\mathbf F_{11})$. The projective frame constant field $K'=K(\sqrt{-11})$ is distinct from the cusp field. Tame conjugation at $s=0$ gives, on cusp points,
\begin{equation}\label{eq:C1Galois}
 \tau(x_b)=x_{[\chi_{11}(\tau)b]},\qquad
 L=K(\zeta_{11}+\zeta_{11}^{-1}),\quad \GG(L/K)\simeq C_5.
\end{equation}
The action is regular on five cusps, and $[L:K]=5$. Both $x_1-x_2$ and its Jacobian class have minimal field $L$ over $K$; for the class this uses the nontorsion conclusion below. The degree-zero lattice of parabolic cusp divisors
\[
 \Lambda_S=\Div^0\{x_1,\ldots,x_5\}
\]
is the integral augmentation lattice of this regular $C_5$-set, of rank four. Its rationalization is the irreducible $\Q[C_5]$-module on which a generator acts with characteristic polynomial $\Phi_5$.

\subsection{The principal-series abelian surface}
Let $Y\to\PP^1_s$ be a labelled geometric projective frame cover, $H\le G$ the nonsplit pair stabilizer of order $12$, and $j:Y\to Z_{K'}=Y/H$. For $C=\langle U\rangle$, put $B_0=N_G(C)$ and select the two $12$-dimensional induced principal-series representations
\[
 V_i=\operatorname{Ind}_{B_0}^G\theta^i\quad(i=1,2),
 \qquad \theta(3)=\zeta_5.
\]
Let $e$ be the sum of the two conjugate central character idempotents, individually defined over their character field and rational only after taking this sum. The integer group-ring operator $55e$ has coefficients $24$ on the identity, $2$ on nontrivial unipotents, $-1$ on nontrivial split elements and zero on the others. Define
\begin{equation}\label{eq:Ecarrier}
 E_{\mathrm{char}}=j_*(55e)j^*,\qquad B_{\mathrm{pr}}=\im E_{\mathrm{char}}\subset J(Z),
 \qquad e_{\mathrm{pr}}=E_{\mathrm{char}}/660\in\operatorname{End}_K^0(J(Z)).
\end{equation}
The nonsquare arithmetic stabilizer exchanging the two geometric frame components fixes $55e$ under conjugation, so $E_{\mathrm{char}}$ descends to $K$. The principal-series multiplicity computation from the compact three-branch cellular complex gives $\dim B_{\mathrm{pr}}=2$. The degree-zero cusp divisors upstairs have no $H$-invariant Steinberg contribution; hence the character projector is the identity on their pulled-back rational divisor space. Multiplying by $55$ and pushing down gives the stronger \emph{integral divisor identity}
\begin{equation}\label{eq:oldE}
 E_{\mathrm{char}}(d)=660d\qquad(d\in\Lambda_S),\qquad E_{\mathrm{char}}^2=660E_{\mathrm{char}}.
\end{equation}
Here and below the equality $E_{\mathrm{char}}(d)=660d$ means equality of divisors before Abel--Jacobi. In particular the cusp image, after multiplication by $660$, lies in the $K$-defined surface $B_{\mathrm{pr}}$. The descent, character multiplicities and identification of this \emph{same} arithmetic factor at both reductions follow from the integral compactification and the independent Frobenius-graph argument in Appendix~\ref{app:C1}.

\subsection{Good reduction, Frobenius, and the nontorsion theorem}
The normalization of the integral pair scheme attached to \eqref{eq:C1family} extends smoothly at residue characteristics different from $2,5,11$. In particular, reduction at $3$ is permitted although $3\mid\#G$: the relevant finite torsion schemes are \emph{already étale on the integral three-punctured base}, and the horizontal ramification orders $11,2,5$ are units. Taking tame roots of the branch parameters, applying Abhyankar's lemma and purity, and descending the local charts yields smooth compact models and pairwise distinct specializations of the five parabolic cusps of the Hecke curve. The same procedure extends the marked correspondences. Merely knowing the generic passport would not suffice for this assertion; Appendix~\ref{app:C1} records the details.

For the places of $K$ of residue sizes $Q=9$ (above $3$) and $Q=31$ (the place $(31,\alpha-12)$), labelled character sums and an independent Frobenius-graph calculation give the \emph{same} abelian-surface factor's characteristic polynomials:
\begin{equation}\label{eq:C1Frob}
 \begin{aligned}
 p_9(X)&=X^4-3X^3+19X^2-27X+81,\\
 p_{31}(X)&=X^4+8X^3+58X^2+248X+961.
 \end{aligned}
\end{equation}
Both residue cardinalities are $9\bmod11$. The class of $9$ in $(\Z/11\Z)^\times/\{\pm1\}$ is nontrivial and hence generates this group of order five. Thus both places are unramified and inert in the cusp extension $L/K$, and their residue Frobenius operators cycle through all five Galois conjugates. The trace-zero point $b=660[D]\in B_{\mathrm{pr}}(L)$ therefore obeys $\Phi_5(F_Q)\bar b=0$ in either special fibre. Consequently the relevant finite kernel orders are
\begin{equation}\label{eq:C1norms}
 \left|\Res(p_9,\Phi_5)\right|=48\,672\,976,
 \qquad \left|\Res(p_{31},\Phi_5)\right|=642\,069\,330\,001.
\end{equation}
Suppose that $[D]$ is torsion. Prime-to-residue-characteristic
specialization at the two places bounds the part of
$\ord(b)$ away from $3$ and $31$ by the corresponding part of
the gcd $341=11\cdot31$. The place of norm $31$ excludes
$3$-primary torsion, and the place of norm $9$ bounds the
$31$-part by $31$. Thus $\ord(b)\mid341$. Since $b=660[D]$,
we obtain $225\,060[D]=0$ under the torsion hypothesis.

By Theorem~\ref{thm:individual-period}, this would make
$225\,060P_D(\gamma)$ an integer for the specified punctured
lift. But \eqref{eq:P2bounds} gives
\begin{equation}\label{eq:torsion-contradiction}
 10954.2756114\le-225060P_D(\gamma)\le10954.3138716 .
\end{equation}
The interval lies strictly between consecutive integers.

\begin{theorem}[Nontorsion of the Hecke cusp classes]\label{thm:fivecusps}
For the marked genus-five nonsplit Hecke curve $Z$ at the selected level-$11$ prime, the Abel--Jacobi map is injective on the entire degree-zero lattice of parabolic cusp divisors:
\[
 \AJ_S:\Lambda_S\hookrightarrow J(Z)(L),\qquad
 \AJ_S(\Lambda_S)\simeq\Z^4.
\]
Every nonzero degree-zero divisor supported on the five parabolic cusps of the Hecke curve has nontorsion class. The abelian surface in \eqref{eq:Ecarrier} satisfies $\operatorname{rank}B_{\mathrm{pr}}(L)\ge4$. No full Mordell--Weil rank is asserted for either $J(Z)$ or $B_{\mathrm{pr}}$.
\end{theorem}
\begin{proof}
The contradiction between the period enclosure and the specialization bound shows that $[x_1-x_2]$ is nontorsion. The $C_5$-equivariant map $\Lambda_S\otimes\Q\to J(Z)(L)\otimes\Q$ is nonzero. Because $\Q[C_5]$ acts irreducibly on the augmentation representation, its kernel is zero. Hence every nonzero integral cusp divisor has nontorsion image. The integral identity \eqref{eq:oldE} embeds the rank-four subgroup after multiplication by $660$ into $B_{\mathrm{pr}}(L)$. The arithmetic descent and a second trace calculation are proved in Appendix~\ref{app:C1}.
\end{proof}

\begin{remark}[Dependence on the analytic input]
The implication $\ord([D])\mid225\,060$ is conditional on torsion; the contradiction uses the period enclosure. The calculation with the graph of Frobenius verifies the arithmetic traces, not the period. The rationality of $P_D(\gamma)$ remains open; the correspondence of Section~\ref{sec:C3} sharpens the torsion bound without changing that question.
\end{remark}

\section{The integral algebra of double-coset correspondences}
\label{sec:C3}

We now hold fixed the principal-series factor used in the preceding argument and ask for the least integral multiple of its rational projector in the normalized correspondence order. This is a different question from detecting nontorsion.
\subsection{Nine geometric orbitals and arithmetic descent}
Continue with $Z=Y/H$ and write $\Sigma=G/H$, the $55$ complementary nonsplit pairs. The nine geometric double cosets $H\backslash G/H$ give orbitals $\mathcal O_i\subset\Sigma^2$ and normalized effective correspondences $A_i$ (closures of components of $Z\times_{\PP^1_s}Z$). Put $e_*=(8,1)$, so $H=\operatorname{Stab}_G(e_*)$, and let $O_i=\{z:(e_*,z)\in\mathcal O_i\}$. For a representative $g_i$ of the corresponding double coset, the valency is $d_i=\#O_i=[H:H\cap g_iHg_i^{-1}]$. If $R_i=j_*(g_i^{-1})_*j^*$ is an unnormalized push--pull, then
\begin{equation}\label{eq:C3raw}
 R_i=\frac{12}{d_i}A_i.
\end{equation}
This factor is geometric: the normalization of the component has intermediate stabilizer $H\cap g_iHg_i^{-1}$. There is no division of a Jacobian endomorphism by a possibly nonintegral number. The orbital degrees, transpose and arithmetic conjugation data are
\begin{center}\small
\begin{tabular}{@{}c c c c c c c c c c@{}}
\toprule
$i$ &0&1&2&3&4&5&6&7&8\\ \midrule
$d_i$&12&3&6&6&12&6&6&3&1\\
$A_i^{t}=A_{j}$&0&7&2&5&4&3&6&1&8\\
$\tau(A_i)=A_j$&0&7&6&5&4&3&2&1&8\\ \bottomrule
\end{tabular}
\end{center}
The arithmetic nonsquare stabilizer acts by the last line. The normalized $K$-defined correspondence lattice therefore has basis
\begin{equation}\label{eq:C3basis}
 (F_0,\ldots,F_5)=(A_0,A_1+A_7,A_2+A_6,A_3+A_5,A_4,A_8).
\end{equation}
It is commutative and Rosati-symmetric. The geometric normalized orbital order has rank nine, the $K$-defined one rank six. On the compact Jacobian the all-ones operator $J_\Sigma=\sum_{i=0}^8A_i$ is zero (it factors through $J(\PP^1)$), and generates the integral kernel of either normalized algebra's action. Thus the compact orders have ranks eight and five. On divisors supported on the parabolic cusps both projections are unramified at $s=0$; the orbital sheet counts therefore agree with the \emph{unweighted} divisor correspondences there. This is not true at arbitrary branch points without incorporating ramification multiplicities.

\subsection{Compact factors and the integral order}
The rational \emph{sheet} algebra before removing the trivial compact block has components
\begin{equation}\label{eq:C3blocks}
 \Q\times F\times\Q(\sqrt{-11})\times M_2(\Q),
 \qquad F=\Q(\vartheta)=\Q(\sqrt5),\quad \vartheta^2+\vartheta-1=0,
\end{equation}
where the first (trivial-sheet) factor acts as zero on compact homology. Removing this factor gives the compact quotient. The compact rational image of the descended algebra is
\begin{equation}\label{eq:C3Kblocks}
 \mathcal A_K^0\simeq F\times\Q\times\Q(\sqrt3).
\end{equation}
The dimensions of the corresponding compact rational cohomology constituents are $4,2,4$, respectively; hence they sum to $10=2g(Z)$. The cusp augmentation is detected only by the first field factor $F$; its action is the real suborder $\Z[\vartheta]$ in the commutant $\Q(\zeta_5)$ of the cyclic cusp Galois action. This $F$-action should not be confused with the RM coefficient action on a varying Frey surface, or the $\Q(\sqrt3)$-action on the different split-Cartan eight-dimensional abelian variety $B$.

In integral coordinates $(1,\vartheta;1;1,\sqrt3)$, the five-by-six matrix of the $F_i$-images is
\begin{equation}\label{eq:C3order}
 \begin{pmatrix}
 -1&2&-2&2&-2&1\\
 -1&2& 2&0&-3&0\\
 -4&-3&4&2&0&1\\
 2&0&1&-4&0&1\\
 2&-1&0&1&-2&0
 \end{pmatrix}.
\end{equation}
The six columns sum to zero as vectors, and the first five columns have determinant $-363$; the compact integral order therefore has index $363$ in $\Z[\vartheta]\times\Z\times\Z[\sqrt3]$. This numerical index concerns the \emph{image of the specified normalized orbital order}, not an assertion about the full endomorphism ring. The orbit and compact chain models, ramification conventions, Smith invariants and verification procedure are recorded in Appendix~\ref{app:C3}.

\subsection{The least integral multiple of the principal-series projector}
On the degree-zero cusp lattice let $\sigma:b\mapsto3b$ modulo sign, and $\vartheta=\sigma+\sigma^{-1}$. An integral calculation in the basis \eqref{eq:C3basis} yields two correspondences supported on the principal-series factor, i.e. vanishing on the other rational factors. We call such correspondences \emph{isolated}. They are
\begin{equation}\label{eq:C3PR}
 \begin{split}
 P&=(-1,2,0,0,-2,0,0,2,2),\qquad P|_{\Lambda_S}=11(1+\vartheta),\\
 R&=( 2,0,0,2, 3,2,0,0,4),\qquad R|_{\Lambda_S}=-11\vartheta.
 \end{split}
\end{equation}
The coefficient vectors refer to the geometric orbital order $A_0,\ldots,A_8$. Their sum is effective:
\begin{equation}\label{eq:C3D}
 \boxed{\mathcal D=P+R=(1,2,0,2,1,2,0,2,6)}.
\end{equation}
Its action on the \emph{full} five-cusp divisor group is $11I_5+11J_5$, where $J_5$ is the all-ones matrix. It follows that
\begin{equation}\label{eq:C3theorem}
 \mathcal D(d)=11d\quad(d\in\Lambda_S),\qquad
 \mathcal D=11e_{\mathrm{pr}}\text{ on }J(Z),\qquad
 \mathcal D^2=11\mathcal D\text{ on }J(Z).
\end{equation}
The character correspondence satisfies $E_{\mathrm{char}}=60\mathcal D-72J_\Sigma$ as an equality of normalized cycles, hence $E_{\mathrm{char}}=60\mathcal D$ on $J(Z)$. On the full sheet algebra one has $\mathcal D^2=11\mathcal D+66J_\Sigma$; the simpler quadratic relation in \eqref{eq:C3theorem} is an identity on the Jacobian and on degree-zero cusp divisors, not of horizontal cycles. Thus the factor $660$ in \eqref{eq:oldE} is integral but not minimal in the specified normalized correspondence lattice.

\begin{theorem}[Least integral multiple of the projector]\label{thm:C3detector}
Within the $K$-defined normalized integral double-coset correspondence algebra on the marked genus-five Hecke quotient, the scalar multipliers of correspondences whose rational Jacobian image is contained in $B_{\mathrm{pr}}$ form exactly $11\Z$. Their full cusp-action ideal is $11\Z[\vartheta]$. The minimum is attained by the effective $K$-defined correspondence $\mathcal D$ in \eqref{eq:C3D}. The same multiplier and cusp-action ideals result after extension to $K'$, and the unnormalized push--pull subalgebra already attains them.
\end{theorem}
\begin{proof}
Modulo $J_\Sigma$, write a descended orbital coefficient vector as $(a_0,u,0,a_3,a_4,a_3,0,u,v)$. Requiring its $\Q$ and $\Q(\sqrt3)$ compact components in \eqref{eq:C3order} to vanish gives
\[
 a_0=v/2-u,\quad a_3=(v-u)/2,\quad a_4=(3v-7u)/4.
\]
These are integers exactly for $u=2k$, $v=2k+4l$, with $k,l\in\Z$. The resulting isolated lattice is freely generated by $P,R$ in \eqref{eq:C3PR}; its cusp action is $11\Z[\vartheta]$. The rational-scalar condition is $k=l$, and its smallest positive scalar is $11$, attained by $P+R$. To represent this using only unnormalized push--pull operators, add $6J_\Sigma$: its coefficients before normalization are $(7,2,3,4,7,4,3,2,1)$, constant on arithmetic conjugate orbitals. For an arbitrary integral combination $kP+lR$, add $xJ_\Sigma$ with $x\equiv -2k-4l\pmod{12}$. The normalization factors $(1,4,2,2,1,2,2,4,12)$ then divide the respective orbital coefficients, proving that the unnormalized push--pull lattice also attains both generators of the non-scalar action ideal. Arithmetic descent fixes the isolated geometric subspace, so extension to $K'$ does not lower its scalar multiplier. Appendix~\ref{app:C3} specifies the independent calculation of the Smith invariants and compact cellular action.
\end{proof}

\begin{corollary}[Sharper bound on hypothetical torsion]\label{cor:C3-bound}
With the two good reductions used in Theorem~\ref{thm:fivecusps}, the least integral multiple of the projector yields the sharper implication
\[
 [D]\text{ torsion}\quad\Longrightarrow\quad\ord([D])\mid11\cdot341=3751.
\]
The enclosure \eqref{eq:P2bounds} excludes all these orders.
\end{corollary}
\begin{proof}
Because $\mathcal D[D]=11[D]$ lies in $B_{\mathrm{pr}}(L)$ and has trace zero to $K$, the same $\Phi_5(F_Q)$ reduction argument constrains its hypothetical torsion order to divide $341$. Multiplying by $11$ yields the displayed bound, which is below $15\,182$ and is excluded by Theorem~\ref{thm:individual-period}.
\end{proof}

\begin{remark}[An integral endomorphism is not automatically a normalized integral cycle]
The integral endomorphisms inside the \emph{rational image} of this correspondence algebra form a slightly larger order. Its isolated principal-series multiplier ideal is $(11,\vartheta-7)\subset\Z[\vartheta]$; its scalar intersection with $\Z$ is still $11\Z$. A further generator may be integral on $H_1(Z,\Z)$ without being realized by an integral normalized correspondence or satisfying an exact divisor identity without torsion error. In particular the index $363$ of the normalized orbital image in the displayed product of integral orders and the saturation index $11$ measure different integral inclusions. The ideal is not claimed to describe arbitrary endomorphisms of $J(Z)$ outside this rational algebra.
\end{remark}

\section{Compact homology and integral orbital correspondences}\label{compact-occurrence-and-integral-orbital-correspondences}

\label{sec:orbital-general}

\subsection{Occurrence in compact homology at prime levels}\label{compact-occurrence-at-prime-levels}

Write \(k=\mathbf F_Q\), \(Q=p^f\), \(p\ge5\), and assume a marked connected three-branch regular cover \(\Omega\to\mathbf P^1\) in characteristic zero with geometric group \(G=\mathrm{PSL}_2(k)\) or \(\mathrm{PGL}_2(k)\). In this section a parabolic is represented by a nonidentity unipotent \(u(b)\), \(b\in k^\times\); \(I=\langle u(b)\rangle\) is \(u(\mathbf F_p b)\). All other generators in the reduced signatures under consideration are nonidentity semisimple, of their specified reduced orders. For a triangular application we use the admissible geometric reduction, not a conclusion about the arithmetic image of a specialization. For the admissible geometric reduction see \cite[Theorem 9.1 and erratum (8)]{ClarkVoight}.

\subsubsection{Exact parabolic fixed spaces}\label{exact-parabolic-fixed-spaces}

For a nontrivial irreducible complex \(W\) let \(d_W=\dim W\). By the compact equivariant Euler characteristic, \begin{equation}
m(W)=[H^1(\Omega,\mathbf C):W]=d_W-\sum_{j=1}^3\dim W^{I_j}.       \label{eq:O-1}
\end{equation} The trivial character instead has multiplicity zero. For instance, the three branch vertices contribute \(\sum_j\mathbf C[G/I_j]\) and three free edges and two free faces contribute a net \(-\mathbf C[G]\) to the Euler characteristic. \(H^0\) and \(H^2\) are trivial; this explains both \eqref{eq:O-1} and the trivial-character correction.

The following table is for PSL; the ordinary rows also give the PGL character formulas and bounds on the indicated types. Let \(\eta\) be the quadratic character of \(k^\times\), let \(\epsilon=\eta(-1)\), and put \(s_b=\sum_{t\in\mathbf F_p^\times}\eta(tb)\). For PGL, both Steinberg twists have the same unipotent values, and there are no half-degree rows. Here \(U=u(k)\) is the full root group.

\begin{center}\small
\setlength{\tabcolsep}{4pt}
\begin{tabular}{@{}lccccc@{}}\toprule
Type & $d_W$ & $\chi(u(x))$ & $\dim W^I$ & $\dim W^U$ & bound \\\midrule
Steinberg & $Q$ & $0$ & $Q/p$ & $1$ & $1$\\
Principal & $Q+1$ & $1$ & $Q/p+1$ & $2$ & $2$\\
Discrete & $Q-1$ & $-1$ & $Q/p-1$ & $0$ & $2$\\
Half-degree & $(Q+\epsilon)/2$ & $a_\pm(x)$ & $b_\pm$ & $(1+\epsilon)/2$ & $1$\\\bottomrule
\end{tabular}
\end{center}
Here the last column bounds the character at nonidentity semisimple elements, $x\ne0$, and the exceptional entries for PSL are
\[
 a_\pm(x)=\frac{\epsilon\pm\eta(x)\sqrt{\epsilon Q}}2,\qquad
 b_\pm=\frac{Q/p+\epsilon}{2}\pm\frac{\sqrt{\epsilon Q}\,s_b}{2p}.
\]

The half-degree labels may be interchanged, which has no effect on the conclusions. The two split halves occur when \(Q\equiv1\pmod4\) and the two nonsplit halves when \(Q\equiv3\pmod4\). If \(f\) is odd then \(\eta|_{\mathbf F_p^\times}\) is the prime-field quadratic character, so \(s_b=0\). If \(f\) is even then \(\eta|_{\mathbf F_p^\times}=1\) and \(s_b=(p-1)\eta(b)\), with \(\epsilon=1\). Thus at even degree the two PSL unipotent classes can distinguish the exceptional fixed spaces. Averaging over all \(x\in k^\times\) gives the full-root column, since the quadratic-character sum vanishes there. The fixed dimensions in the table follow by averaging over the \emph{actual} group \(I\), whose order is \(p\).

The semisimple bounds follow from the ordinary character formulas: on a split projective torus the principal-series characters are the sum of a parameter and its inverse, and on a nonsplit torus the discrete-series characters are minus the analogous sum. They are zero off their torus type. The half-degree characters use the single quadratic parameter (with the same sign as the character before splitting on semisimple elements); the Steinberg value is \(+1\) on split and \(-1\) on nonsplit semisimple elements. In PGL use the central-character-one rows of the \(\mathrm{GL}_2(k)\) table. They consist of the two one-dimensional characters, both Steinberg twists, principal series with inverse split parameters, and discrete series with parameters trivial on \(k^\times\) in the nonsplit torus description. The ordinary formulas apply unchanged, including at projective involutions. See \cite{Bonnafe, DigneMichel} for the character tables.

\subsubsection{Uniform inequalities and ranges}\label{uniform-inequalities-and-ranges}

Let \(s\in\{1,2\}\) be the number of parabolic values, let \(a_j\) be the other reduced orders, and put \[
 D=1-\sum_j 1/a_j-s/p,\qquad A=\sum_j(1-1/a_j).
\] If \(g_j\) generates the corresponding semisimple inertia and \(c_j(W)=\max_{1\le i<a_j}|\chi_W(g_j^i)|\), then \eqref{eq:O-1} gives the class-sensitive estimate \begin{equation}
m(W)\ \ge\ d_W D-\sum_j(1-1/a_j)c_j(W)
             -\sum_{\mathrm{par}\ i}\bigl(\dim W^{I_i}-d_W/p\bigr).       \label{eq:O-2}
\end{equation} Both \eqref{eq:O-1} and \eqref{eq:O-2} may use the actual traces, not only the orders. Put \(e_W=1/2\) for the half-degree rows and \(e_W=1\) otherwise. The table gives \(d_W/e_W\ge Q-1\), \(c_j(W)/e_W\le2\), and an upper bound \(1-1/p\) for the last parenthesis divided by \(e_W\), except at even \(f\) for the split halves, where the upper bound is \((1-1/p)(1+\sqrt Q)\). As \(A=2-s+s/p+D\), the following is sufficient for \(m(W)>0\) simultaneously for every row of dimension greater than one: \begin{equation}
(Q-3)D>4-s+s/p+\mathbf 1_{2\mid f}\,s(1-1/p)\sqrt Q.              \label{eq:O-3}
\end{equation} For the ordinary rows one can drop the square-root term for \textbf{every} \(f\). One can also retain the signed \(s_b\) from the table separately for each parabolic in \eqref{eq:O-2}. In particular \eqref{eq:O-3} is not a necessary condition. At fixed \(p\) and fixed \(D>0\), its left side grows like \(Q\) and the correction is at most of order \(\sqrt Q\).

\begingroup\small\setlength{\tabcolsep}{4pt}
\begin{longtable}[]{@{}
  >{\raggedright\arraybackslash}p{(\columnwidth - 4\tabcolsep) * \real{0.2727}}
  >{\raggedleft\arraybackslash}p{(\columnwidth - 4\tabcolsep) * \real{0.3636}}
  >{\raggedleft\arraybackslash}p{(\columnwidth - 4\tabcolsep) * \real{0.3636}}@{}}
\toprule\noalign{}
\begin{minipage}[b]{\linewidth}\raggedright
Faithful signature and reduced orders at admissible primes
\end{minipage} & \begin{minipage}[b]{\linewidth}\raggedleft
Lower bound for \(D\)
\end{minipage} & \begin{minipage}[b]{\linewidth}\raggedleft
Simple sufficient range, every \(f\)
\end{minipage} \\
\midrule\noalign{}
\endhead
\bottomrule\noalign{}
\endlastfoot
\((r,\infty,\infty)\), reduced \((r,p,p)\), \(r\ge2\) & \(1/2-2/p\) & \(p\ge11\) \\
\((r,r,\infty)\), reduced \((r,r,p)\), \(r\ge3\) & \(1/3-1/p\) & \(p\ge17\) \\
\((a,b,\infty)\), reduced \((a,b,p)\), \(1/a+1/b<1\) & \(1/6-1/p\) & \(p\ge29\) \\
\end{longtable}
\endgroup

For odd \(f\), substitute \(Q\ge p\) in \eqref{eq:O-3}; at the left endpoints the three inequalities are already strict and improve as \(p\) increases. For even \(f\), set \(x=\sqrt Q\ge p\) and bound the correction by \(sx\). The quadratic \((x^2-3)D_{\min}-sx-(4-s+s/p)\) is positive and increasing for \(x\ge p\) at the indicated left endpoints, and increases with \(p\) for fixed \(x\); this proves the ranges. For prime-field levels the odd-\(f\) calculation is already the promised uniform estimate. No low-prime enumeration is used.

\textbf{PGL qualification.} The nontrivial determinant sign \(\varepsilon_G\) is \(+1\) on each unipotent. For a three-generator relation of product one with full PGL image, exactly two of the signs must be \(-1\). Thus full PGL cannot arise with two primitive unipotents in a three-branch marking. In the one-parabolic case \(\varepsilon_G\) has inertia fixed dimensions \(0,0,1\), hence \(m(\varepsilon_G)=0\) for every prime. The only other one-dimensional representation is trivial. Consequently \eqref{eq:O-3} proves occurrence of every nontrivial constituent of the usual Borel and both Cartan (ordered or unordered) sheet modules: their stabilizers contain a nonsquare determinant. It does not prove that the principal or the strict unipotent level contains the determinant character in compact cohomology; the sign occurs on those sheets and vanishes on compact cohomology.

\textbf{The Hecke signature \((2,5,\infty)\).} For \((2,5,\infty)\) and \(p=Q\equiv3\pmod4\), \(p\equiv\pm1\pmod5\), the involution is nonsplit. The geometric group is PSL, since the order-five and order-$p$ generators have square determinant class and together generate the image. For the rows Steinberg, principal, ordinary discrete, and half discrete, bounds for \((c_2,c_5)\) are \((1,1),(0,2),(2,2),(1,1)\). Using the exact parabolic column of the table in \eqref{eq:O-2} gives the four lower bounds \((3p-23)/10\), \((3p-33)/10\), \((3p-29)/10\), \((3p-29)/20\). The only zero lower bound in the eligible range is for the principal series at \(p=11\). There the order-five inertia is the entire split projective torus, and each nontrivial inducing parameter is nontrivial on it, giving fixed dimensions \(6,2,2\) and multiplicity \(2\). Thus the compact occurrence conclusion holds in this entire congruence class, including \(p=11\).

\subsection{The marked cusp module and the normalized algebra}\label{the-marked-cusp-module-and-the-normalized-algebra}

Let \(X=\Omega/H\), \(\Sigma=G/H\), and let \(S_I\) be the fibre above a specified parabolic. The natural integral divisor module is \[
 \mathbf Z[S_I]=\mathbf Z[I\backslash G/H]=\mathbf Z[\Sigma]_I.
\] It is a coinvariant module (each sheet maps to its orbit). Invariants use orbit sums instead; the natural map from invariants to coinvariants multiplies by orbit length. In characteristic zero both identify after normalization, and \begin{equation}
\mathbf C[S_I]\simeq\bigoplus_{W\in\widehat G} W^I\otimes(W^\vee)^H.       \label{eq:O-4}
\end{equation} For degree zero \textbf{within one fibre}, omit the single trivial summand. With several fibres, remove just one global degree direction and retain the differences between fibre degrees. Formula \eqref{eq:O-4} describes multiplicity spaces for geometric correspondences, not a \(G\)-action on the cusp set or a description of the arithmetic cusp field. There is a labelled geometric \(N_G(I)/I\)-action on the double cosets. The arithmetic Galois action additionally uses the marked cover, its descent and the action on decomposition and inertia at the branch value.

\begingroup\small\setlength{\tabcolsep}{4pt}
\begin{longtable}[]{@{}
  >{\raggedright\arraybackslash}p{(\columnwidth - 4\tabcolsep) * \real{0.3333}}
  >{\raggedright\arraybackslash}p{(\columnwidth - 4\tabcolsep) * \real{0.3333}}
  >{\raggedright\arraybackslash}p{(\columnwidth - 4\tabcolsep) * \real{0.3333}}@{}}
\toprule\noalign{}
\begin{minipage}[b]{\linewidth}\raggedright
Level
\end{minipage} & \begin{minipage}[b]{\linewidth}\raggedright
\(H\) in the projective group
\end{minipage} & \begin{minipage}[b]{\linewidth}\raggedright
Multiplicity space paired with \(W^I\) in \eqref{eq:O-4}
\end{minipage} \\
\midrule\noalign{}
\endhead
\bottomrule\noalign{}
\endlastfoot
Principal & Trivial & All of \(W^\vee\) \\
Borel & Full projective line stabilizer & Dimension one for the trivial character and the untwisted Steinberg, zero otherwise, by the doubly transitive line action \\
Strict projective unipotent & \(U\) & Full-root column in the fixed-space table (also the two one-dimensional rows in PGL) \\
Split or nonsplit Cartan & The appropriate projective torus intersected with \(G\) & The torus-fixed part of \(W^\vee\); equivalently the torus average of the character \\
Unordered Cartan pairs & Its normalizer intersected with \(G\) & The invariants of the exchanging involution on the ordered torus-fixed part; equivalently the average over the normalizer \\
\end{longtable}
\endgroup

In the last two rows, the orders of the ordered tori are \((Q-1)/2,(Q+1)/2\) in PSL and \(Q-1,Q+1\) in PGL. The unordered stabilizers double these orders. Therefore none has \(p\)-torsion; at parabolic points all correspondences between these pair levels and their same-level orbital components are unramified over the source quotient. From the fixed-space table, ordinary discrete series have \(Q/p-1>0\) cyclic invariants when \(f>1\), although they have no root-group invariants. For the nonsplit halves the same difference is \((Q/p-1)/2>0\) when \(f>1\) and \(Q\equiv3\pmod4\). The split halves have full-root invariant dimension one; their cyclic dimensions can be larger, and at even \(f\) they depend on the square class of \(b\). A contribution occurs only if the indicated \(H\)-multiplicity is also nonzero.

\textbf{Integral normalization.} A geometric orbital of \(G\) on \(\Sigma\times\Sigma\) gives a component of \(X\times_{\mathbf P^1}X\) over the unramified locus. Take its closure with multiplicity one and use the normalization to define push--pull. The matrix of this cycle has coefficients one on that orbital and zero off it. The unnormalized operator \(j_*g_*j^*\) for \(j:\Omega\to X\) is instead this normalized cycle multiplied by \(\lvert H\cap gHg^{-1}\rvert\) (up to direction of \(g\)). This follows by factoring the two projections through the normalization \(\Omega/(H\cap gHg^{-1})\). The integral algebra considered below is the span of the normalized orbitals with composition on sheets; on Jacobians take its induced action.

The action on divisor modules at a branch value is the induced map on coinvariants. In fact an orbit of flags of size \(l\) over a source orbit of size \(d\) has relative ramification index \(l/d\) there, and exactly \(l/d\) generic flags over a chosen representative source sheet. Pullback multiplies by that index and geometric pushforward carries each flag point once. This proves \eqref{eq:O-4}'s compatibility with normalized cycles on \textbf{divisors} as well as the Abel--Jacobi map. The all-ones sheet operator \(J_\Sigma\) acts by zero on the Jacobian because the base has genus zero, and also by zero on the augmentation within the selected pair fibre (all source widths are equal).

Over \(\mathbf C\), the orbital algebra acts on the factor \((W^\vee)^H\) in the sheet module and on \(m(W)\) copies of that factor on compact cohomology, up to dualizing the action convention. Thus, if every nontrivial sheet constituent occurs in compact homology, the kernel is exactly the constant block. This follows from semisimplicity over characteristic zero and \(H^1(X,\mathbf C)=H^1(\Omega,\mathbf C)^H\), or directly from the same equivariant cellular resolution. The integral orbital image need not be saturated in its rational span inside the endomorphism lattice.

\subsection{A correspondence on nonsplit pairs over \texorpdfstring{$\mathbf F_Q$}{FQ}}\label{subsec:nonsplit-correspondence}

Take \(H\) to be the normalizer of a nonsplit Cartan intersected with \(G\). The sheets are the unordered pairs \(\{a+b\omega,a-b\omega\}\) with \(a\in k\), \(b\in k^\times/\{\pm1\}\), and \(\omega^2=\nu\) for a fixed nonsquare \(\nu\). In particular \(\lvert\Sigma\rvert=Q(Q-1)/2\). For each rational line \(t\), let \(U_t\) be its full root group. On sheets set \begin{equation}
\mathcal{D}_Q=\tfrac12\sum_{t\in\mathbf P^1(k)}\sum_{u\in U_t}\rho_\Sigma(u).
                                                               \label{eq:C3unipotent}
\end{equation}

\subsubsection{Integrality and both actions}\label{integrality-and-both-actions}

\begin{theorem}[A correspondence on nonsplit pairs]\label{thm:detector-general}\label{thm:C3general}

For either geometric group and $Q=p^f$ as above, \eqref{eq:C3unipotent} is an effective normalized integral orbital cycle. On the degree-zero divisor lattice in the marked parabolic fibre, after rationalizing to display the projectors, it is exactly
\begin{equation}
Qe_{\rm pr}+\frac{Q+1}{2}\,e_{\rm st}.             \label{eq:O-6}
\end{equation}
Here $e_{\rm pr}$ is the projector to the ordinary and, if present, half-degree nontrivial principal series on the pair sheets. The projector $e_{\rm st}$ is zero if $Q\equiv3\pmod4$; if $Q\equiv1\pmod4$ it is the Steinberg projection for PSL and the projection to the sign twist of Steinberg for PGL. The same expression gives the induced Jacobian map in $\operatorname{End}^0$, with the compact images of the corresponding projectors. These are sums of rational character blocks (not a rationality assertion about each complex irreducible).

\end{theorem}

\begin{proof}

For integrality, fix distinct pairs $P=\{a\pm b\omega\}$ and $P'=\{c\pm d\omega\}$. A nonidentity unipotent fixes no such pair, so for each $t$ at most one element of $U_t$ carries $P$ to $P'$. Move $t$ to infinity to test whether the coefficients of $\omega$ agree up to sign. For finite $t$ use $z\mapsto -1/(z-t)$. With homogeneous $t=T/X$, the two conditions are
\[
b\bigl((cX-T)^2-\nu d^2 X^2\bigr)
  =\sigma d\bigl((aX-T)^2-\nu b^2 X^2\bigr),\qquad \sigma=\pm1.
\]
At infinity the same conditions say $b=\sigma d$. The discriminant is $4\sigma bd((a-c)^2-\nu(b-\sigma d)^2)$, nonzero because the two pairs are distinct and $\nu$ nonsquare. Each quadratic has zero or two projective $k$-roots, and the two sign conditions are disjoint. At a root there is exactly one translation, including at $t=\infty$. Thus the off-diagonal counts after dividing by two are $0,1,2$. The diagonal count before division is $Q+1$ (one identity for each $t$); afterward the diagonal entry is $A_Q=(Q+1)/2$. These integers are constant on orbitals, giving the cycle. The argument works in PSL and PGL because every $U_t$ lies in PSL.

By centrality and the trace of the projection onto $W^{U_t}$, the eigenvalue on an irreducible $W$ is $Q(Q+1)\dim W^U/(2d_W)$. This is $Q$ on principal series including the split half-degree representations, $A_Q$ on both versions of Steinberg, zero on discrete series, and $QA_Q$ on constants. The determinant sign is absent on these sheets. To specify which Steinberg version occurs and to see that discrete-series terms really occur on the cusp lattice, the following stabilizer calculation is useful. For PSL the torus of rotations has order $(Q+1)/2$, and the other coset consists of involutions, split if $Q\equiv1\pmod4$ and nonsplit otherwise. For PGL the rotation group has order $Q+1$, and the exchanging involutions are half split and half nonsplit, as their determinant signs take both values equally. Since untwisted Steinberg has semisimple values $+1$ and $-1$, its $H$-fixed dimension is $1$ for PSL when $Q\equiv1\pmod4$ and zero for PSL when $Q\equiv3\pmod4$. In PGL the untwisted fixed dimension is zero; for its twist the sum over rotations is $Q+1$ and each exchanging involution contributes $\eta(-1)$, giving $(1+\eta(-1))/2$. This proves the Steinberg assertion in \eqref{eq:O-6}.

For ordinary discrete series, let $\psi$ be the nontrivial torus parameter (not the exceptional quadratic parameter), and let $t_2$ denote the involution in the nonsplit torus when needed. Over the rotation group the sum over nonidentity elements is $+2$. The reflections contribute zero if split, and each nonsplit one contributes $-2\psi(t_2)$. Thus $\dim W^H$ is $1$ in PSL for $Q\equiv1\pmod4$, $1-\psi(t_2)$ in PSL for $Q\equiv3\pmod4$, and $(1-\psi(t_2))/2$ in PGL. These expressions are for ordinary discrete series; the analogous PSL nonsplit half-degree expression is $(1-\psi_{\rm quad}(t_2))/2$. In each group at $f>1$ an ordinary discrete series with $W^H\ne0$ exists: in the cases using $t_2$, one can take a parameter of odd exponent different from the quadratic parameter in the cyclic torus. For information on the principal series, $\dim W^H$ is $1$ in PSL when $Q\equiv3\pmod4$, $1+\chi(s_2)$ in PSL when $Q\equiv1\pmod4$, and $(1+\chi(-1))/2$ in PGL. Here $s_2$ is the split projective involution and $\chi$ the split parameter in the relevant torus. For either split half in PSL the expression is $(1+\chi_{\rm quad}(s_2))/2$. These averages follow from the same reflection counts, with rotations contributing zero away from the identity. They distinguish the principal constituents present on the sheets from those with no $H$-invariant.

On the cusp module \eqref{eq:O-4}, the eigenvalue on a constituent acts on its \textbf{entire} summand $W^I\otimes(W^\vee)^H$. It does not project $W^I$ onto $W^U$ inside that summand. This is why replacing the marked fibre by the set of full-root orbits would give a different statement. The divisor equality \eqref{eq:O-6} takes place before passage to divisor classes: it states the rational block decomposition of an integral operator on the divisor lattice, whose entries on cusps are the coinvariant counts. On the whole fibre the constants have eigenvalue $QA_Q$, so a cycle identity including constants must retain that eigenvalue. The analogous constant block vanishes on the compact Jacobian. The projectors in \eqref{eq:O-6} are rational because the character families, equivalently the corresponding eigenvalues distinguished on the sheets away from constants, are stable under character conjugation.

\end{proof}

When \(f=1\) and \(Q\equiv3\pmod4\), the principal series present on the sheets exhaust the augmentation, and \eqref{eq:O-6} is scalar \(Q\) there. When \(f=1\) and \(Q\equiv1\pmod4\), the augmentation consists of the principal and Steinberg directions; the two eigenvalues are different whenever both directions are present. When \(f>1\), ordinary discrete series contribute nonzero summands of the cusp module killed by \(\mathcal D_Q\) in both congruence classes of \(Q\). They also occur in compact homology under \eqref{eq:O-2} or \eqref{eq:O-3}, but this still says nothing about the Abel--Jacobi images of their cusp divisors. On a two-parabolic base the formulas concern the specified augmentation \textbf{in each fibre}, not the difference of the complete reduced fibres.

\subsubsection{Sharp scalar and the additional Steinberg case}\label{sharp-scalar-and-the-additional-steinberg-case}

Assume every nontrivial sheet constituent occurs in compact homology and that \(e_{\rm pr}\) is nonzero on sheets. Call \(c\in\mathbf Z\) a scalar for the principal-series summand if a normalized integral correspondence acts as \(ce_{\rm pr}\) on the compact Jacobian. Equivalently, it acts by $c$ on the principal-series summand and by zero on the complementary summand. Under the occurrence hypothesis it then also acts as \(ce_{\rm pr}\) on the cusp augmentation, since any difference on sheets is constant. The converse with the compact isolation condition holds as well, because each principal sheet constituent has nonzero \(I\)-invariant space.

\begin{theorem}[Least scalar for the principal-series projector]\label{thm:detector-optimal}

Assume every nontrivial sheet constituent occurs in compact homology and the principal-series summand of the sheet module is nonzero. If $Q\equiv3\pmod4$, the ideal of scalar multipliers is $Q\mathbf Z$.

\end{theorem}

\begin{proof}

 A matrix with compact action $ce_{\rm pr}$ must have sheet matrix $(c/Q)\mathcal{D}_Q+zJ_\Sigma$ for some $z\in\mathbf Q$, by compact faithfulness away from the constants. Comparing a diagonal and any off-diagonal entry gives $(c/Q)(A_Q-j)$ with $j\in\{0,1,2\}$. The integer $A_Q-j$ is a $p$-adic unit because its residue is one of $1/2,-1/2,-3/2$ and $p\ge5$. Thus $p^f\mid c$. Conversely \eqref{eq:C3unipotent} realizes $c=Q$. This proves the minimum for every such residue degree, with no iteration over primes. The same minimum holds in a descended normalized order when \eqref{eq:C3unipotent} descends: the lower bound was already geometric.

\end{proof}

\textbf{When \(Q\equiv1\pmod4\).} The Steinberg term cannot be ignored. Without any occurrence hypothesis the integral polynomial \(\mathcal D_Q(\mathcal D_Q-A_Q\,1)\) acts on the compact Jacobian by \(Q(Q-1)e_{\rm pr}/2\) and has exactly that scalar on the principal cusp summand and zero on its complement in the augmentation. Under compact faithfulness, there is also an exact denominator criterion: the minimum is the least common multiple of the denominators of all \begin{equation}
(e_{\rm pr})_{P,P}-(e_{\rm pr})_{P',P}
                     \qquad(P'\ne P),                          \label{eq:O-7}
\end{equation} using the sheet projector. Transitivity gives a common diagonal; adding a scalar multiple of \(J_\Sigma\) adjusts this diagonal integrally, and the differences then test all orbital coefficients. They can be computed without a compact basis. For \(P=\{a\pm b\omega\}\) put \[
 R_{t,P}=\eta\bigl(((T-aX)^2-\nu b^2 X^2)/b\bigr),
 \qquad t=[T:X]\in\mathbf P^1(k).
\] It is independent of the representative of \(t\) and of the sign of \(b\), since here \(\eta(-1)=1\). Under a projective transformation \(g\) it satisfies \(R_{gt,gP}=\varepsilon_G(g)R_{t,P}\) (the sign is trivial for PSL). Indeed the numerator is the norm of \(T-(a+b\omega)X\), and the new imaginary coefficient is \(\det(g)b/N(C(a+b\omega)+D)\) for lower row \((C,D)\). Each column sums to zero, since \(\sum_{x\in k}\eta(x^2-c)=-1\) for \(c\ne0\), and the infinity term cancels it. So \(R\) maps to the line augmentation with the appropriate Steinberg action. Its columns have squared norm \(Q+1\). Since that block occurs once on the pair sheets, the trace of \(R^\mathsf tR\) gives \(A_Q e_{\rm st}=R^\mathsf tR/(Q-1)\). Thus if \(j=(\mathcal D_Q)_{P',P}\) is the quadratic flag count, the difference in \eqref{eq:O-7} equals \[
 \frac{(Q-1)(A_Q-j)-(Q+1)+\sum_t R_{t,P'}R_{t,P}}
      {Q(Q-1)}.
\] The sum is a quadratic-character correlation of two explicit quadratic forms. The numerator of the displayed fraction is always even, in agreement with the polynomial bound. These formulas do not assert the same minimum as for \(Q\equiv3\pmod4\). The equivalences here concern normalized integral horizontal cycles; they give no lower bound for arbitrary Jacobian endomorphisms or even for the integral endomorphism saturation of this rational algebra without a further homology-lattice argument. The unnormalized push--pull lattice is generally smaller, with factors as in the coinvariant calculation.

\textbf{Descent.} Suppose the quotient and the marked base are defined over a number field and the arithmetic action on the regular cover respects the deck group and the conjugacy class of the pair stabilizer, so that it permutes the marked sheet orbitals. This includes the compatible projective marking in the fixed level-11 example and a compatible semilinear marking when given. Root groups are the Sylow \(p\)-subgroups of the finite deck group and are permuted by its automorphisms. Thus the normalized integer cycle in \eqref{eq:C3unipotent}, its polynomial, and the constant matrix are invariant under the indicated descent and define correspondences over the given field. This is a sufficient marking condition; these formulas do not identify an arbitrary Frey torsion model, determine cusp fields, or prove nontorsion.

\begin{corollary}[Descent for the Hecke triangle group $(2,5,\infty)$]\label{cor:hecke-detector-descent}
Let \(p\ge5\), \(p\equiv3\bmod4\) and \(p\equiv\pm1\bmod5\). For the Hecke triangle \((2,5,\infty)\) and either choice of prime above \(p\) in \(K=\Q(\sqrt5)\), the nonsplit-normalizer quotient of the associated regular level cover descends to \(K\) over the marked base, as does the normalized cycle \(\mathcal D_p\). Its least positive principal-series scalar in the descended normalized orbital order is \(p\).
\end{corollary}

\begin{proof}
The reduced signature is \((2,5,p)\) with geometric group \(G=\operatorname{PSL}_2(\mathbf F_p)\). These primes have \(p\ge11\), so the regular curve has genus at least two by Riemann--Hurwitz. In \cite[Theorem~B(b),(c)]{ClarkVoight} the prime-to-\(p\) trace fields \(D_{p'}\) and \(F_{p'}\) are \(K\), and the Frobenius order is one. The branch index two removes the quadratic ambiguity for the \emph{mere} regular Belyi cover. Its field of definition is \(K\); the \emph{deck-labelled} \(G\)-cover is defined over \(K(\sqrt{-p})\).

By \cite[\S7]{ClarkVoight}, every automorphism of \(G\) is induced by \(\operatorname{PGL}_2(\mathbf F_p)\); it preserves the nonsplit pair stabilizer \(H\) up to \(G\)-conjugacy. Here \(G\) is transitive on nonsplit pairs since the stabilizer in PGL contains elements of both determinant square classes (use the quadratic torus norm). The rotation subgroup of \(H\), cyclic of order \((p+1)/2>2\), is characteristic in \(H\) and determines its two eigenlines. Hence \(N_G(H)=H\). The conjugated copies of the quotient are isomorphic over the base and have no nonidentity automorphism over it, since this automorphism group is \(N_G(H)/H\). Their unique isomorphisms therefore satisfy the descent condition. Arithmetic conjugation permutes the full root groups, so it fixes the normalized cycle \(\mathcal D_p\) on the descended quotient. The compact-occurrence bound for \((2,5,p)\) above includes all nontrivial sheet constituents. At this prime-field level the principal-series summand is the nonzero degree-zero cusp summand. Theorem~\ref{thm:detector-optimal} gives the lower bound already geometrically, and the descended cycle gives the upper bound.
\end{proof}

This descent concerns the triangle-group cover and the given normalized correspondence, not a comparison with an arbitrary Frey torsion model over \(K\). The marked comparison at \(p=11\) is the one of \S\ref{sec:covers} and \S\ref{sec:C1C2}; at another prime such a comparison, the fields of individual cusps, and their torsion or nontorsion are separate questions.

\section{Quadratic comparison of cusp lattices and correspondence factors}\label{sec:quadratic-comparison}
\subsection{Coexistence of torsion and nontorsion}
On $Y_{ns}$ write $x_b^0,x_b^1$ for the two lifts of the five Hecke cusps $x_b$, over $T=0,1$. There is no quadratic ramification above $s=0$, and the two roots $w=\pm1$ distinguish the copies over the residue fields of the cusps. Thus
\[
 q_{ns}^*(x_b-x_c)=(x_b^0-x_c^0)+(x_b^1-x_c^1),\qquad
 \delta_{ns}=\left[\sum_bx_b^0-\sum_bx_b^1\right].
\]
\begin{corollary}[Invariant and anti-invariant cuspidal subgroups]\label{cor:coexistence}
Using the enclosure of Theorem~\ref{thm:individual-period}, the cuspidal subgroup of $J(Y_{ns})(L)$ contains a subgroup isomorphic to $\Z^4\oplus\Z/11\Z$. The free subgroup is invariant under $\iota_{ns}$, and the cyclic subgroup is generated by the $K$-rational class $\delta_{ns}$ in the connected norm kernel. The split curve $Y_s$ also contains a cuspidal subgroup isomorphic to $\Z^4\oplus\Z/11\Z$, using the descended transpose antipodal correspondence and the class $\delta_s$.
\end{corollary}
\begin{proof}
Theorem~\ref{thm:fivecusps} gives an injective free degree-zero cusp lattice on $Z_{ns}$. Since $q_{ns*}q_{ns}^*=[2]$, pullback preserves the free rank and is injective on that lattice. Proposition~\ref{prop:cusps} gives the order and the norm-zero property of $\delta_{ns}$; the involution negates the class and the ramification of the double cover gives a connected norm kernel. The sum is direct because the first subgroup is torsion-free. On the split side $R_H^t$ has finite kernel by Subsection~\ref{subsec:hecke-incidence}, and the normalized correspondence preserves the selected parabolic boundary. Its image of the free subgroup remains free of rank four; then $q_s^*$ preserves that rank and injectivity. The analogous cyclic class $\delta_s$ has order $11$.
\end{proof}
The geometric degree-zero divisor lattice upstairs is $\{(a,b)\in\Z^5\oplus\Z^5:\sum a+\sum b=0\}$. Over $\Q$ the diagonal augmentation has dimension four and the anti-diagonal space has dimension five. Their integral sum requires $a\equiv b\pmod2$ and is not the whole integral lattice. Similarly the Jacobian identities $q^*q_*=1+\iota$ and $q_*q^*=[2]$ give an isogeny splitting, not an integral splitting at $2$. Corollary~\ref{cor:coexistence} concerns specified subgroups, not the whole cuspidal subgroup on either Cartan curve.

\subsection{The invariant surface and the \texorpdfstring{$\Q(\sqrt{3})$}{Q(sqrt(3))}-factor}
Let $B^+=(1+\iota_s)B$ and let $A_3\subset J(Z_{ns})$ denote the image of the idempotent of the $\Q(\sqrt3)$ field factor of the descended compact orbital algebra \eqref{eq:C3Kblocks}. These are not the principal-series surface $B_{\mathrm{pr}}$.
\begin{proposition}[Rational comparison of the invariant factors]\label{prop:sqrt3bridge}
The restriction $\left.q_{ns*}R\right|_{B^+}:B^+\longrightarrow A_3$ is a $K$-isogeny with kernel of order prime to $11$. It intertwines the restriction of $S_B$ with a generator of square $3$ in the rational $\Q(\sqrt3)$ block, up to the sign of that generator. This is a comparison in the isogeny category, not an identification of polarized integral lattices.
\end{proposition}
\begin{proof}
Over the labelled regular Hecke cover at $K'$, take quotients $\bar W_i$ by the two subgroups $U_i\simeq A_5$ of Section~\ref{sec:covers}. The connected quadratic base change to the $T$-line has full geometric image, and the Hecke order-two generator $J_0=\left(\begin{smallmatrix}0&2\\1&0\end{smallmatrix}\right)$ has square determinant modulo $11$. The maps $f_i$ are the pullbacks of maps $\bar f_i:Z_{s,K'}\to\bar W_i$ for the corresponding fixed subgroups. On the eleven cosets $G/U_i$, an involution fixes three: its centralizer is the order-$12$ nonsplit pair stabilizer, and there are fifteen involutions in $U_i$, giving $12\cdot15/60=3$. The other two orbit partitions are $11$ and $5^2 1$ (the order-five generator and its square have the same orbit sizes). Riemann--Hurwitz applied to $(11;1^3 2^4;5^2 1)$ gives genus one. Put
\[
 \bar B=\bar f_1^*J(\bar W_1)+\bar f_2^*J(\bar W_2)\subset J(Z_s).
\]
Equivariant pullback and the finite intersection of the two embedded Jacobians in Theorem~\ref{thm:intersection} give $q_s^*\bar B=B^+$ and $\dim B^+=2$. The equality follows since on each $J(W_i)$ the image of $1+\iota$ is the pullback from $\bar W_i$. The sum of the two conjugate terms descends over $K$.

Write $U_H=\sum_i\bar f_i^*\bar f_{i*}$. This is a $K$-defined horizontal correspondence whose image is contained in $\bar B\subset\ker(M_H)^0$, by the fixed-level Borel orthogonality and the descent identities. On $\bar B$ the operator $U_H-[6]$ transports the restriction of $S_B$, so its square is $[3]$. Therefore $U_H$ has image $\bar B$ and is invertible there up to isogeny. Now form the rational endomorphism
\[
 V=R_HU_HR_H^t(R_HR_H^t)^{-1}\in\operatorname{End}_K^0(J(Z_{ns})).
\]
The inverse is a rational polynomial in $R_HR_H^t$ by the annihilator with constant term $80$ in the antipodal calculation. All the maps in this expression come from horizontal correspondences on the same regular Hecke cover, so $V$ lies in the rational image of the descended orbital algebra, not just an unspecified endomorphism algebra. The isogeny on the connected Borel kernel identifies this image with $R_H\bar B$. On the support of $V$, the operator $V-[6]$ squares to $[3]$. Of the fields $\Q(\sqrt5),\Q,\Q(\sqrt3)$ in \eqref{eq:C3Kblocks}, only the last has an element whose square is $3$. The support is nonempty, hence is exactly the $A_3$ block.

The isogeny $q_{ns*}R$ restricted to $B^+$ realizes the resulting comparison. On the connected Borel kernel the quasi-inverse for $R$ divides only by $80$, and the norm on the invariant factor has inverse up to $2$. Thus the kernel is killed by an integer prime to $11$. The intertwining follows from the expression for $S_B$ as the sum of the two pull--norm correspondences minus $[6]$ and the normalized descent above.
\end{proof}
The order-$11$ gluing class is anti-invariant and is killed by the norm after applying $R$. The free cusp subgroup of Theorem~\ref{thm:fivecusps} is detected, after an integral multiple, by $B_{\mathrm{pr}}$, not by $A_3$. The comparison does not identify the entire eight-dimensional variety with a surface. The least positive multiplier in the normalized $K$-defined orbital
order is determined by \eqref{eq:C3order}. Its columns sum to zero
and the first five form a matrix $B$ of determinant $-363$.
They therefore form a basis of the column lattice. With $e_5$
the last coordinate vector, direct multiplication gives
\[
 B^{-1}e_5=\tfrac1{11}(2,-2,0,1,-2)^t .
\]
Consequently $me_5$ is integral in this lattice precisely for
$11\mid m$. The cycle $2F_0-2F_1+F_3-2F_4$ has compact action
$(0,0,11\sqrt3)$. This minimum concerns the specified normalized
cycles. The integral polarized comparison of $B^+$ with $A_3$
remains open.
\subsection{Relative periods and the anti-invariant quotient}\label{subsec:anti-invariant-periods}

Here the curve is $Y_{ns}$ over the $T$-line, rather than the genus-five curve over the $s$-line used in the nontorsion argument. First take the quotient by the invariant image of the involution; the exceptional norms then give a smaller quotient for the specified complete-fibre cusp class.
\begin{corollary}[Annihilator in the involution algebra]\label{cor:involution-annihilator}
Let $Y=Y_{ns}$, $\iota=\iota_{ns}$, and $d=\sum_b x_b^0-\sum_b x_b^1$. For every integral relative lift $\gamma$ of $d$, let $w_\gamma=\gamma-E_d$ be its rational absolute period representative, with the zero-period convention of Section~\ref{sec:motives}. Then $(1-\iota)w_\gamma$ is nonzero, with annihilator in $\Q[\iota]\simeq\Q\times\Q$ equal to the ideal of the invariant idempotent. The associated quotient is $J(Y)/(1+\iota)J(Y)$ over $K$, of dimension $13$, isogenous to the anti-invariant Prym. The annihilator in this involution algebra is independent of the lift.
\end{corollary}
\begin{proof}
By Proposition~\ref{prop:cusps}, $[d]$ has order $11$, and $\iota[d]=-[d]$. The torus class of $(1-\iota)w_\gamma$ is therefore $2[d]\ne0$. Its rational vector lies in the minus space, so its annihilator in the two-factor involution algebra consists precisely of the plus ideal. Both eigenspaces are nonzero, since $g(Y)=18$ and $g(Y/\iota)=5$. The corresponding quotient has dimension $18-5=13$ and is isogenous to the connected norm kernel; descent follows from the marked involution over $K$. This does not assert an identification of integral polarizations.
\end{proof}
Changing $\gamma$ adds $(1-\iota)H_1(Y,\Z)$ to the vector. This lattice spans the entire minus eigenspace over $\Q$. The annihilator in the involution algebra is thus independent of $\gamma$, but this construction neither singles out one vector nor selects a proper subspace of the Prym homology. The exceptional norms give a smaller quotient for the marked point.
\phantomsection\label{prop:exceptional-norm-quotient}
\begin{unnumberedprop}[A six-dimensional quotient defined by exceptional norms]
For the minus marking $(11,\alpha-3)$ over $K=\Q(\sqrt5)$ there is a six-dimensional quotient of $\Jac(Y_{ns})$ over $K$ with connected kernel, factoring through the anti-invariant quotient and retaining $\delta_{ns}$ with exact order eleven.
\end{unnumberedprop}
\begin{proof}
Over $K'=K(\sqrt{-11})$ take the conjugate degree-six maps
$f_i:Y_s\to W_i$ of Section~\ref{sec:intersection}.
Put $\mathcal W=\Res_{K'/K}J_1$ and
$\mathcal N=(f_{1*},f_{2*})$ after base change.
Corollary~\ref{cor:Q} gives joint surjectivity and
$\mathcal N M^t=0$. By Proposition~\ref{prop:cartan} the
transpose of $(M,R)$ is an isogeny, so
$\im M^t+\im R^t=\Jac(Y_s)$. In particular
$\mathcal N R^t$ is surjective. Moreover $MR^t=0$
and the dimension of $\im R^t$ is $18$, the dimension
of the connected Borel complement.

The incidence correspondence is preserved by simultaneous
transport of the two marked sheet sets. The $f_i$ are base
changes of the maps on the $s$-line as in the proof of
Proposition~\ref{prop:sqrt3bridge}. Thus the involutions above
$T\mapsto1-T$ intertwine $R^t$ and the two norms.
The pair of involutions on the $W_i$ descends to
$\iota_{\mathcal W}$ by conjugacy. Hence
\[
 h=(1-\iota_{\mathcal W})\mathcal N R^t:
 \Jac(Y_{ns})\longrightarrow(1-\iota_{\mathcal W})\mathcal W
\]
is defined over $K$, is onto and kills
$(1+\iota_{ns})\Jac(Y_{ns})$. Each $W_i$ has genus four and
its involution quotient has genus one, so the target has
dimension $2(4-1)=6$.

Proposition~\ref{prop:cusps} gives $R^t\delta_{ns}=5\delta_s$
and \eqref{eq:cusppull} gives $f_{i*}\delta_s=6c_i$.
The involution exchanges the two marked points of $W_i$ and
negates $c_i$. Thus $h(\delta_{ns})=(60c_1,60c_2)$ over $K'$.
This has order eleven since the $c_i$ have that order and
$11\nmid60$. The connected image of $1+\iota_{ns}$ lies in
$(\ker h)^0$. The quotient by $(\ker h)^0$ maps by an isogeny
to the displayed target, so the class in that quotient also has
exact order eleven.
\end{proof}
The map $h$ is the norm map of \cite[(15.1)]{TiwPeriod}. The calculation above proves that the point survives in dimension six. The stronger assertion that the marked period coset has least support on the exceptional factor is proved in \cite[Theorem~15.1]{TiwPeriod}. See also Section~\ref{sec:limits}.

\section{Cuspidal lattices and Eisenstein-type ideals}
\label{sec:classification}
For a smooth marked triangular congruence curve $X/k$, let $S$ be the finite Galois-stable set of parabolic cusps, not an auxiliary set of Belyi punctures. Define
\begin{equation}\label{eq:cusp-lattices}
 \begin{gathered}
 \Lambda_S=\Div^0(S),\quad P_S=\ker(\AJ_S),\\
 \Lambda_S^{\mathrm{tor}}=\AJ_S^{-1}\bigl(J(X)(\bar k)_{\mathrm{tors}}\bigr),
 \qquad C_S=\AJ_S(\Lambda_S).
 \end{gathered}
\end{equation}
The torsion preimage is saturated. The torsion subgroup and torsion-free quotient are
\begin{equation}\label{eq:cusp-exact}
 (C_S)_{\mathrm{tors}}\simeq\Lambda_S^{\mathrm{tor}}/P_S,
 \qquad C_S/(C_S)_{\mathrm{tors}}\simeq\Lambda_S/\Lambda_S^{\mathrm{tor}}.
\end{equation}
Thus rational representation theory determines the free-rank part only when it determines the kernel of $\AJ_S\otimes\Q$; exact finite orders require the \emph{integral} principal sublattice $P_S$. The associated $1$-motive $[\Lambda_S\xrightarrow{\AJ_S}J(X)]$ records both, as well as correspondence actions preserving its marked boundary.

\phantomsection\label{prop:finite-kernel}
\begin{unnumberedprop}[Finite kernel and integral image]
Let $f:P\to A$ be a homomorphism of abelian varieties over
a field $k$ of characteristic zero. Set $P'=P/(\ker f)^0$,
$B=\im f$ and $D_f=\ker(\bar f:P'\to B)$.
For every prime $\ell$ there is a natural Galois isomorphism
\[
 D_f[\ell^\infty](\bar k)
   \simeq T_\ell B/\bar f_*T_\ell P'
   = (T_\ell A\cap f_*V_\ell P)/f_*T_\ell P ,
 \qquad V_\ell P=T_\ell P\otimes\Q_\ell .
\]
\end{unnumberedprop}
\begin{proof}
The connected quotient induces a surjection on Tate lattices
and $T_\ell B$ is saturated in $T_\ell A$, by exactness for
abelian subvarieties and their quotients. Identify the rational
Tate spaces of $P'$ and $B$ by the isogeny $\bar f$.
In $V_\ell P'/T_\ell P'=P'[\ell^\infty](\bar k)$ the classes
killed by $\bar f$ are exactly those represented by vectors
mapping into $T_\ell B$. This gives the formula equivariantly.
\end{proof}

For addition of two abelian subvarieties the connected kernel
is the anti-diagonal of the connected intersection. The finite
part is the intersection modulo its identity component via
$z\mapsto(z,-z)$. This identification is equivariant for an
ordered pair. If the pair descends with the factors exchanged,
the identification with the intersection carries the extra
exchange sign, since swapping the coordinates sends this pair
to $(-z,z)$. The kernel of the dual isogeny is the Cartier dual
$D_f^D$, whose geometric points are
$\Hom(D_f(\bar k),\bar k^\times)$ with the natural Galois action.
On the $\ell$-primary part the target is
$\Q_\ell/\Z_\ell(1)$.

For the sum of old transfer and incidence the lattice quotient
is the saturation defect of the source image. It belongs to the
isogeny onto the sum of the two images. By contrast the congruence
modulus compares two actions, and rational divisibility in an
ideal kernel is a Kummer question. For instance the exact
sequence of the isogeny identifies $B(k)/\bar f P'(k)$ with
$\ker(H^1(k,D_f)\to H^1(k,P'))$.
\begin{proposition}[Integral correspondences acting by scalars on a cusp lattice]\label{prop:detection}
Let $V\subset\Lambda_S\otimes\Q$ be an irreducible rational $\GG(\bar k/k)$-constituent and $\Lambda_V=V\cap\Lambda_S$. Let $\mathcal A$ be an integral algebra of $k$-defined correspondences preserving $S$ in both projections and preserving the chosen copy of $V$. Suppose a rational projector $e_V\in\operatorname{End}_k^0(J(X))$ has image $A_V$. The scalar values on $\Lambda_V$ of operators $T\in\mathcal A$ satisfying $(1-e_V)T=0$ form a subgroup $m_V\Z$ (possibly zero), calculable by integral linear equations in any fixed basis of $\mathcal A$. If $m_V\ne0$ and $T$ is such an operator acting as $m_V$ on all of $\Lambda_V$, then $m_V[d]\in A_V$ for every $d\in\Lambda_V$. This conclusion alone does not decide torsion. If the induced rational Abel--Jacobi map on $V$ is nonzero, it is injective, and every nonzero element of $\Lambda_V$ has nontorsion image.
\end{proposition}
\begin{proof}
The rational kernel of the complementary compact-block action is defined by linear equations. Impose also the linear condition that the action on the chosen cusp lattice be scalar. Intersect with the integral correspondence lattice and take the image of the integral scalar-action map; this is an additive subgroup of $\Z$. The identity $(1-e_V)T=0$ holds in $\operatorname{End}_k^0(J(X))$, so the composition of $T$ with the quotient map $J(X)\to J(X)/A_V$ is zero rationally. Since homomorphism groups of abelian varieties are torsion-free, this composite vanishes integrally. Thus $T$ has image in $A_V$, without assuming that $T$ commutes with $e_V$. The rational Abel--Jacobi kernel is Galois-stable, hence zero or all of the irreducible constituent $V$. Nothing about a nonzero compact factor by itself rules out the latter case.
\end{proof}

In the split-pair tower, the complete reduced-fibre difference satisfies $\operatorname{div}(T/(T-1))=p^n d_n$. The inertia argument gives the exact order, and the calculation with integral homology gives order $p$ in the quotient by old homology and Borel incidence at level $p^2$. In contrast, on the genus-five Hecke curve the differences of the five points \emph{within one parabolic fibre} give an injective Abel--Jacobi map on the rational $C_5$-augmentation module. The principal-series projector identifies the abelian surface containing the images after multiplication, while the period and the two good reductions prove nontorsion. Banerjee and Merel \cite[Theorem 2]{BMHeis} give a nontorsion cusp divisor on a Heisenberg covering of a Fermat curve. The theorem here identifies the image of the entire marked degree-zero lattice.

For the faithful Darmon--Gassner $\Delta(5,5,\infty)$ representation, the genus-two degree-$12$ Borel curve has two parabolic cusps in the \emph{same} parabolic fibre, of widths $1$ and $11$. Each occurs uniquely and is rational over the marked base. Its rational-line sheet representation is $\mathbf1+\mathrm{St}$, and its normalized Borel self-correspondences contribute only the identity and all-ones, the latter vanishing on compact homology. Hence the proper principal-series abelian surface is absent. Since the two cusps are individually rational, the trace argument of \S18, which uses a single Galois orbit of five cusps, does not apply. Instead we use the norm to the elliptic quotient.
For the marked Borel cover at $(11,\alpha-3)$ let $q_X:X\to E$ be the quadratic map of \cite[\S3.1, (3.1)--(3.2)]{TiwPoints}, with $E(K)=\Z G$ as there. The cusps $P_1,P_{11}$ of widths $1,11$ lie above $8G,O$, respectively. By \cite[Theorem~3.3]{TiwPoints}, $[P_1-P_{11}]=q_X^*(4G)$, so its norm is $8G$ and the difference has infinite order.

At level $p^2$ the boundary character and the action on the quotient Jacobian give the exact congruence of Theorem~\ref{thm:boundary-congruence-square}. The prime-level calculation addresses a different question: the integral multiples of the principal-series projector, including the denominator criterion for the additional Steinberg term when $Q\equiv1\pmod4$. For the finite orbitals, compare the conic association schemes of Hollmann and Xiang \cite{HollmannXiang}. Their realization on compact Jacobians uses the actual cover and its inertia; neither this realization nor descent determines the Abel--Jacobi image of every cusp constituent.

For comparison, Lecouturier and Merel \cite[Theorem~2 and \S4.3]{LMrefined} give a compact refined Eisenstein quotient of order $N-1$ at odd prime level $N$ and identify the refined relative conormal with $(\Z/N\Z)^\times$ when $N\not\equiv1\pmod8$. Their relative evaluation uses Lewis relations and arithmetic Hecke operators. The isomorphism $\mathscr R/J_\partial\simeq\Z/Q^2\Z$ concerns the common quotient of the boundary and compact actions; it does not determine $J_\partial/J_\partial^2$. The higher Eisenstein elements of \cite{LecHigher} involve further recursions for Hecke operators.

Jaswal's signed-line correspondence \cite[Proposition 6.2 and Remark 6.4]{Jaswal357} refines a single line. For classical nonsplit Cartan curves, \cite{Jaswal25,Jaswal121} use correspondences in the deformation fibres to study rational points. The split construction here varies two complementary lifts and uses the quotient by old homology and upper-line incidence. For $Q\equiv1\pmod4$, the occurrence of common exceptional principal-series constituents does not identify the integral lattices or the polarized arithmetic factors. For $Q\equiv3\pmod4$, the odd signed-line module has negative central character for $-1$ and cannot occur in a projective pair module. In the proof of Theorem~\ref{thm:prime-field-relative-split}, ordered pairs specify the first line at the endpoints of a path; the signed-line projector is not used.

\section{Scope and open questions}
\label{sec:limits}
The following table specifies the levels and the scope of the cuspidal results.

\begin{table}[htbp]
\centering\small
\caption{Cuspidal classes and correspondence actions.}
\begin{tabularx}{\textwidth}{@{}p{.42\textwidth}X@{}}
\toprule
Question or structure & Result and hypotheses\\
\midrule
Frey families and triangle groups & The geometric identifications use the specified real constituents and the labelled arithmetic realizations. They do not classify all arithmetic levels.\\
Distinguished cusp class in principal and Cartan towers & Exact order $p^n$ and geometric non-descent under the unramified, full-image and primitive-parabolic hypotheses.\\
Survival after old and Borel incidence &
At level $p^2$, Theorem B gives exact order $p$. At level $p^3$ with tame third inertia and $f=1$,
survival with a nonzero source defect \cite[Theorems~6.1 and 7.1]{TiwPeriod}.\\
Individual cusps & On the marked genus-five nonsplit Hecke curve the degree-zero lattice on the five parabolic cusps injects into the Jacobian, with image $\Z^4$ (Theorem~\ref{thm:fivecusps}).\\
Borel cover with one parabolic value &
The marked width-one minus width-eleven difference has infinite
order \cite[Theorem~3.3]{TiwPoints}.\\
Individual normalized periods & The enclosure and two good reductions together exclude torsion. The exact value and rationality of the specified period are open.\\
Integral nonsplit correspondences & The least principal-series scalar is $Q$ for $Q\equiv3\pmod4$ under the occurrence and nonvanishing hypotheses. The Steinberg term for $Q\equiv1\pmod4$ is treated separately. The projector alone does not decide cusp torsion.\\
Congruence at split level $p^2$ &
Exact $\Z/Q^2\Z$ for the normalized geometric order and
the suborders in C. Local compact reductions and higher
stabilizers in \cite[Theorem~1.1 and \S5]{TiwPeriod}.\\
Relative extension and evaluation &
Order $p$, nonsplit modulo $Q^2$. For $f=1$, splitting modulo
$p$ on the suborder in D, extended to the determinant-invariant
order in \cite[Theorem~4.1]{TiwPeriod}. Rational division is separate.\\
Involution and exceptional norms &
The involution gives a quotient of dimension $13$. The exceptional norms give a quotient of dimension six in which the class still has order $11$. Least support and a local torsion-image test in
\cite[Theorems~1.6 and 1.8]{TiwPeriod}.\\
Classical arithmetic Eisenstein or winding theory & No compatible prime-indexed Hecke action, eigenform-congruence theorem or rank-zero quotient established.\\
Uniform exceptional-image or generalized Fermat theorem & Not implied by fixed-level cuspidal arithmetic; needs separate uniform Galois and Diophantine input.\\
\bottomrule
\end{tabularx}
\end{table}

\subsection{Finite correspondences and the comparison with winding quotients}
The correspondence order $\Z[S_B]\simeq\Z[\sqrt3]$ on $B$ has rationalization $\Q(\sqrt3)$, a field. Thus a nonzero rational absolute period vector has no nonzero annihilator within that algebra. The maximal ideal killing the mod-$11$ cusp point is not, merely by that fact, a Mazur Eisenstein maximal ideal. Nor does the fixed-level finite double-coset algebra automatically extend to an arithmetic Hecke algebra along a prime tower. For the nonarithmetic groups the commensurator is discrete, which limits the classical double-coset construction. Other algebraic correspondences may still exist.

Darmon and Merel \cite[\S7, Proposition~7.1 and its proof]{DarmonMerel} use Hecke annihilators of specified winding classes, period nonvanishing and a separate formal-immersion argument. Corollary~\ref{cor:involution-annihilator} uses only the
involution. The norm argument of Subsection~\ref{subsec:anti-invariant-periods}
retains the point in dimension six. The stronger least-support
statement in \cite[Theorems~1.5--1.6 and 13.1--13.2 and Proposition~13.3]{TiwPeriod} uses a specified
rational decomposition $V=\bigoplus_i V_i$ with projectors $e_i$
and a full lattice $\Lambda$. Write $V_I=\bigoplus_{i\in I}V_i$,
$\Lambda_I=V_I\cap\Lambda$ and $T_I=V_{I,\R}/\Lambda_I$
inside $V_{\R}/\Lambda$, where the subscript $\R$ denotes
extension of scalars. A support of $v+\Lambda$ is a set $I$ for which $(v+\Lambda)\cap V_{I,\R}\ne\varnothing$. A least support is contained in every support. The intersection obstruction is
\[
 (T_I\cap T_J)/T_{I\cap J}
   \simeq \Lambda_{I\cup J}/(\Lambda_I+\Lambda_J).
\]
All geometric $p$-primary cosets have a least support precisely
when every $e_i$ preserves $\Lambda\otimes\Z_p$. For a given
$v+\Lambda$ put $S=\{i:e_iv\notin e_i\Lambda\}$. A least
support exists precisely when a single $\lambda\in\Lambda$
satisfies $e_{S^c}\lambda=e_{S^c}v$, and is then $S$.

On the marked nonsplit minus space the three central factors have abelian dimensions $4,3,6$. For every nonempty proper subset of the three factors, the gluing group with its complement has nonzero $11$-primary part. Integral central splitting alone thus retains dimension thirteen. Nevertheless the specified antisymmetrized period coset, with ambiguity $(1-\iota_{ns})H_1(Y_{ns},\Z)$, has least support the exceptional central factor of dimension six \cite[Theorem~1.6 and \S\S14--15]{TiwPeriod}. On the split curve the algebra selecting the sum of the two Prym images against its polar complement gives their sum as least support. For the algebra separating the two Prym images over $K'$ the same split class has no least support.

Let $q_6:\operatorname{Jac}(Y_{ns})\to Q_6$ be the quotient by the connected kernel of the norm map $h$ in Subsection~\ref{subsec:anti-invariant-periods}. The quotient $Q_6$ is $K$-simple with $\End^0_K(Q_6)=\Q(\sqrt3)$. Its comparison isogeny to $\Res_{K'/K}P_1$, for the exceptional Prym threefold $P_1$, has degree $2^{26}\cdot11$. The complementary Prym maps have degree $27$ each and compose to $[3]$ in either order. The rational $11$-primary torsion of $Q_6$ is generated by the marked order-eleven image \cite[Theorem~1.7 and \S\S16--17]{TiwPeriod}. With the marked point $P_*$ above
$T=1/2$, the map $P\mapsto q_6([P-P_*])$ is a formal immersion
at the reduction of $P_*$ at $v\mid3$. Only $P_*$ in its $K_v$-residue
disc has torsion image \cite[Theorems~1.8 and 18.1]{TiwPeriod}. The Mordell--Weil rank of $Q_6$ and a global
point theorem for the nonsplit curve do not follow.

 Mixed modular symbols can be formed after Belyi uniformization \cite{Lecouturier}, but classical Hecke operators need not preserve the parabolic boundary or the marked quotient of a triangular curve. Even with a modular embedding one must show that a proposed arithmetic correspondence restricts to a finite correspondence on the curve and preserves these data.

\subsection{Questions on cuspidal classes and the relative extension}
For $f>1$, what subgroup of $A[p]$ is generated by reduced lifts of degree-zero divisors on the two lower parabolic fibres? The remaining issue is the intersection with the diagonal and compact-face relations. Proposition~\ref{prop:reduced-lifts} treats $f=1$. A separate question concerns the least principal-series scalar in the presence of the Steinberg term at $Q\equiv1\pmod4$.

The first-obstruction and conormal questions are described in Section~\ref{subsec:finite-first-test}. The full geometric splitting question in general and the arithmetic division problem remain distinct. The higher-level results cited in Section~\ref{sec:analytic} do not determine the full saturation defect at arbitrary level or in wild third inertia. For the remaining rank and rational-point questions on the selected six-dimensional quotient see the preceding subsection.

\section{Arithmetic specialization and cuspidal constructions}\label{sec:arithmetic}
The cusp and polarization calculations concern fixed Jacobians over $K$. Their role in Darmon's programme comes from the moduli interpretation of the parameter covers, not from an identification with the moving Frey surfaces. In this section we describe this interpretation and compare the integral structures with their classical counterparts.

\subsection{Specialized Galois representations}
Fix a number field $F/K$ and $T_0\in U(F)$. The points over $F$ in the Borel fibre correspond to $G_F$-stable lines in $J(C_5^-(T_0))[\mathfrak p](\ol F)$. For the Cartan covers the corresponding criterion is
\[
 (Y_\bullet)_{T_0}(F)\ne\varnothing
 \ \Longleftrightarrow\
 \mathbb P\bar\rho_{T_0,\mathfrak p}(G_F)
 \subseteq gN_\bullet g^{-1}
 \quad\text{for some }g.
\]
In this formula $\bullet=s,ns$ and $g\in\PGL_2(\F_{11})$. Here $\bar\rho_{T_0,\mathfrak p}$ is the rank-two torsion representation, and $N_\bullet$ is the stabilizer of the indicated kind of pair in $\PGL_2(\F_{11})$. This follows by taking fixed points in the finite Galois sets. A rational unordered pair need not have individually rational members, and a rational line need not contain a rational nonzero torsion vector. Scalar quadratic twists preserve these projective conditions.

For example $T_0=\tfrac12$ gives a point on the nonsplit curve. The automorphism $(X,Y)\mapsto(-X,iY)$ of this smooth fibre commutes with RM, has square $-1$ on its Jacobian and is conjugated by Galois to itself or its negative. Its minimal polynomial on the selected component modulo $11$ is $x^2+1$, so its two eigenlines over $\F_{121}$ form a Galois-stable nonsplit pair. More generally, the RM action and the order-four automorphism furnish an action of $K_r(i)$ on the corresponding minus fibre at $T=\tfrac12$ \cite[\S3.2]{TTVorig}. This does not identify the full geometric endomorphism algebra or imply absolute simplicity. This is one reason to exclude exceptional fibres in interpreting the all-parameter formulation of \cite[Conj.~4.3]{D00}.

There is also a local obstruction at this fixed level. For this assertion take $T_0\in U(K)$ and let $v$ be a place of $K$ of residue characteristic outside $\{2,5,11\}$ and either $v(T_0)>0$ or $v(1-T_0)>0$, with the indicated valuation prime to $11$. The tame specialization of the primitive reduced unipotent at the corresponding cusp is its power by this valuation. It still has projective order $11$, which does not divide either normalizer order $20$ or $24$. Neither Cartan fibre has a $K$-point. For example $T_0=3$ has this property at the prime over $3$. The obstruction does not rule out a Borel image. In a primitive specialization with $T_0=a^\ell/c^r$ and $v(a)>0=v(b)=v(c)$, the relevant valuation is $\ell v(a)$. If one reduces at the varying prime above $\ell$, such a power may kill the unipotent. Thus the fixed-level argument does not give a uniform big-image result.

We recall also the good-reduction trace interpretation. At a good place with residue field $\F_q$, $2r\mid q-1$, a character $\chi$ of order $2r$ gives the trace on the $m$-component of \eqref{eq:glc}, with inverse deck convention, as
\[
 -\sum_{x\in\F_q}\chi^{-m}\bigl(x(1-x)^{2r-1}(1-T_0x)\bigr).
\]
Characters are extended by zero. The odd primitive and even nonzero indices give the minus and plus systems, with the multiplicities described in \S\ref{sec:frey-families}. A scalar twist multiplies the corresponding linear trace by its quadratic character. A sum over an extension field instead gives a trace of a power of Frobenius; equality of projective periods cannot determine that missing sign or arithmetic normalization. See \cite{TTVms,GP,GPRV} for the trace comparisons. At bad places, the branch permutations of a geometric cover do not specify wild inertia or the conductor of an arithmetic specialization \cite{BCDF1,BCDF2,CVconductor}. Those data, and modularity and level lowering at the varying Fermat exponent, are separate from the fixed auxiliary prime over $11$.

\subsection{Cusps, integral periods and arithmetic quotients}
The arithmetic applications below use the cusp classes and finite correspondences already described. For the distinction between these actions and classical arithmetic Hecke and winding constructions, see Section~\ref{sec:limits}. The line--pair composition on relative homology and the signed addition kernel of the exceptional factors are computed in Sections~\ref{sec:incidence}--\ref{sec:pol}; neither calculation gives a rank bound for the involution quotient.

The norm quotient $Q_{\rm norm}=\Res_{K'/K}J_1$ is explicit as an abelian variety, and $Q_{\rm norm}(K)=J_1(K')$. Surjectivity of the morphism $J_s\to Q_{\rm norm}$ is not surjectivity on rational points. Even control of the Mordell--Weil group of a suitable quotient would require further local and differential arguments before a formal-immersion method could be applied. Likewise the lower-genus Hecke quotients do not bypass the normalized lifting condition for \eqref{eq:squarelift}: at a zero or pole of $1-\beta$ of even order one must test the square class of its local unit, not the value of $1-\beta$. These arithmetic questions are distinct from the polarization theorem.

Over $K$, the marked Darmon--Gassner Borel curve $X$ at $(11,\alpha-3)$ has six rational points and the minus TTV Borel curve at $(11,\alpha-7)$ has exactly four parabolic cusps as its rational point set. Both Borel Jacobians have Mordell--Weil group $\Z^2$. At level eleven the TTV split normalizer has four rational points, two cusps and two branches over infinity of indices $1$ and $5$ \cite[Theorems~3.1--3.3]{TiwPoints}. At the other coefficient places use the conjugate models. For both minus TTV markings there are exactly four Borel points at every level and exactly three split-normalizer points from level two on, the two distinguished mixed cusps and the width-one branch at infinity \cite[Theorem~14.3]{TiwPoints}. The level-one width-five branch has no rational lift to level two. These results do not transfer a Borel rank to the quotient removing incidence.

Let $F=\Q(\lambda)$, $\lambda=2\cos(\pi/7)$, and take the prime $(13,\lambda-3)$. Let $H$ be the genus-two line curve and $R$ the genus-twelve unordered-pair curve of \cite[(23.1)--(23.4)]{TiwPoints}. Then $\operatorname{rank}J(H)(F)=3$. If $\mathcal D$ is the union of the product residue discs of $R_0,R_1,R_\infty$ at the three places above $43$, then, under the diagonal embedding, $R(F)\cap\mathcal D=\{R_0,R_1,R_\infty\}$ \cite[Theorems~23.2, 23.4 and 23.5]{TiwPoints}.

\subsection{Unit descent and symmetric correspondence directions}\label{subsec:unit-limits}
Let $D_S=\Div^0(S)$ be the lattice of degree-zero divisors on the marked parabolic cusps over a splitting field and $P_S$ its principal sublattice. For any $m>0$ one has the elementary isomorphism
\[
 (P_S\cap mD_S)/mP_S\simeq(D_S/P_S)[m],\qquad md\longmapsto[d].
\]
Via the divisor map, the left side consists of boundary units with divisor divisible by $m$, modulo constants and $m$th powers of boundary units. A Galois-invariant principal divisor on a geometrically connected curve admits a defining function over the base field up to constant, by multiplicative Hilbert~90; rationality of a class alone is weaker, and taking Galois invariants of a quotient of lattices is not in general the quotient of the invariant lattices. Over a field of definition with regular proper models and irreducible special fibres at good primes, evaluation ratios of such units at points off the support have valuations divisible by $m$ outside the excluded set: horizontal orders are divisible by $m$, and the vertical contribution cancels on the irreducible fibre. This is the elementary valuation mechanism behind unit descent; compare the explicit classical Cartan construction in \cite[Theorem 1.3]{Jaswal25}. It is not an effective sieve without a suitable unit family, reference evaluations, fields and local data.

On the two-parabolic towers the known function with divisor $p^n d_n$ is pulled back from the base parameter $T/(T-1)$. Its evaluation ratios cannot distinguish two sheets with the same parameter. Incidence and antipodal maps on the fixed level give multiples of complete reduced fibres or full base fibres, not a second independent supported unit. The survival of a point of order $p$ on the prime-square quotient does not give a function on the upper curve with divisor $p d_2$, since its upper class has order $p^2$. On the five parabolic cusps of the Hecke uniformization the injective lattice of Theorem~\ref{thm:fivecusps} has $P_S=0$, so no nonconstant unit is supported on just these five points. This is not a calculation of all units on the larger pullbacks. A principal relation independent of those pulled back from the parameter line or a separately evaluable torsor would be needed for a new arithmetic sieve.

The symmetric correspondences also give classes for height pairings. The row correspondence $S_{\rm row}$ is self-transpose and preserves $\mathcal A$; for the principal polarization on $J(Y_2)$ its orthogonal complement is stable. Transporting the induced rational polarization by the isogeny to $A$ gives a Rosati-symmetric operator $s$ with two distinct eigenvalues on compact homology. Via the polarization, a rational symmetric endomorphism defines a rational N\'eron--Severi class; subtracting its scalar trace part yields a nonzero trace-zero direction. The symmetric $\sqrt3$-action on the eight-dimensional variety $B$ and the descended projector on $J(Z)$ with its scalar trace part removed likewise give nonscalar symmetric directions. None supplies Mordell--Weil ranks, independent local height functions or the required rational base divisor and residue discs. For example the degree-zero divisors on the five parabolic cusps generate a free subgroup of rank four over the cusp field. This gives no such rank bound over the marked base. The classical Cartan computations in \cite{Jaswal121,Balakrishnan27} illustrate that explicit rank, CM, model and local height inputs are essential in addition to correspondences. A further application of formal immersion would additionally require cotangent surjectivity at the specified reduction point and control of the candidate rational points in the corresponding discs. No rank-zero or Diophantine theorem follows from the congruence modulus alone.

\subsection{Further directions}\label{subsec:outlook}
At prime square the congruence compares the boundary action
with the action on the quotient by old transfer and Borel
incidence. The relative extension tests whether the actions
agree on a lift of the marked cusp. For the minus system at
$121$, arithmetic
division in the descended augmentation kernel is the question
left in Subsection~\ref{subsec:finite-first-test}. At prime level
the exceptional norms retain the nonsplit cusp class in the
six-dimensional quotient of
Subsection~\ref{subsec:anti-invariant-periods}. Determining the rank
of that quotient and using it to study global rational points
require additional arithmetic input.

For other Frey families the arithmetic comparison starts with
the integral lattice, the ordered branch marking and descent.
The width calculation at a ramified coefficient prime leaves
the full-image question separate. The one-parabolic case has
its own individual-divisor problem. The correspondence
congruence here comes from one finite level at a time, and
constructing compatible operators at auxiliary primes remains
a further question.
A fixed-level norm identity alone supplies neither a Heegner system nor an eigenvalue reciprocity law.

\appendix
\phantomsection
\addcontentsline{toc}{section}{Appendices A--E: trace bounds (\S3), incidence lattices (\S\S6--9), level-121 computations (\S\S13--15), and arithmetic and orbital calculations (\S\S18--20).}
\addtocontents{toc}{\protect\setcounter{tocdepth}{0}}
\section{Rational bounds for the trace test}\label{app:intervals}
Here is an algebraic way to read the test in Table~\ref{tab:traces}. If $\zeta$ is a primitive $r$th root of unity, the plus parameters are $c=2-\zeta^k-\zeta^{-k}$. Eliminating $\zeta^k$ by the equations $\Phi_r(Z)=0$ and $Z^2-(2-c)Z+1=0$ gives a square resultant, with square root the monic polynomial $p_r(c)$. Its degree is $(r-1)/2$; its roots are indexed in increasing order by $k$. The numerator $a$ in the last column below denotes the open interval $(a/1000,(a+1)/1000)$.
\begin{center}\small
\begin{tabular}{@{}cl@{}}\toprule
$r$ & $p_r(c)$ and root intervals in increasing index\\\midrule
$3$ & $c-3$; the root is $3$\\
$5$ & $c^2-5c+5$; $1381,\ 3618$\\
$7$ & $c^3-7c^2+14c-7$; $753,\ 2445,\ 3801$\\
$11$ & $c^5-11c^4+44c^3-77c^2+55c-11$;\\
 & $317,\ 1169,\ 2284,\ 3309,\ 3918$\\\bottomrule
\end{tabular}
\end{center}
For $r=3$ the root is given exactly. In the remaining rows the polynomial changes sign across each displayed interval. Since the disjoint intervals are as numerous as the degree, each isolates the indicated root. For the minus system take the intervals $4-I_k$ in the same index order. To check any entry of Table~\ref{tab:traces}, evaluate the appropriate polynomial $F_j$ in Horner order on its interval; products of intervals use the least and greatest of the four endpoint products. The resulting interval lies in $(-2,2)$, while evaluating the same $F_j$ at the distinguished interval ($m=1$ or $k=d$) gives a bound outside $[-2,2]$. This uses the conjugate value of the same trace, not the absolute value of a different monodromy generator. The ramified pullbacks in the main text use the groups obtained from this test.

\section{Incidence matrices and the integral lattice}\label{app:integral}
We describe the finite matrices used in the body and the integral cohomology calculation for the polarization. These calculations need only the marked permutations, not equations of the parameter curves.

\subsection{The sheet actions}
For the exceptional quotients, act on the left cosets $G/U_i$ with the matrices in \eqref{eq:monodromy} and the indicated generators for $U_i$. The map from the sixty-six sheets is $gH\mapsto gU_i$. Counting one for each pair of cosets reached this way gives the matrix $N$ in Lemma~\ref{lem:n}; its entries are zero or one because $U_1\cap U_2=H$. Equivalently these rows and columns are the complements of the blocks and points of the eleven-point biplane. Each row has six entries equal to one, and any two distinct rows meet in three places, yielding the Gram identity. These numbers can be read directly from the two quotient actions by enumerating the normalized projective matrices and assigning each to its left coset.

For the antipodal relation, write a nonsplit point as $a+bi$ in $\F_{121}$ with $i^2=-1$, taking $b=1,2,3,4,5$ up to sign. The rational-line involution is
\[
 x\longmapsto a-\frac{b^2}{x-a},
\]
interchanging $a$ and $\infty$. Thus the row of $R_0$ indexed by $(a,b)$ has a one in the column $\{x,y\}$ precisely when $y$ is the image of $x$ under this involution. This gives the polynomial \eqref{eq:rrpoly} by taking the characteristic polynomial of $R_0R_0^{\mathsf T}$. It also gives the row sum $6$ and column sum $5$ of $R_0$. Counting the pair containing a fixed rational line in each row proves $R_0M_0^{\mathsf T}=\boldsymbol 1$. In passing from sheet matrices to Jacobians we always factor the all-ones terms through the base curve.

\subsection{Compact integral cohomology}
There is a separate verification of the lattice index and polarization types using only the compact branched coverings. Choose two oppositely oriented triangles on $\PP^1$ with the three branch values as vertices. Lift both to each sheet; in vertex order $(0,1,\infty)$ the edges $01,12,02$ are glued from the positive to the negative triangles by $1,(A')^{-1},A$, respectively. The branch vertices are included. This yields compact surfaces of genera $21,4,4$ and compatible maps given by the coset projections.

On each cover one computes $H^1$ by setting a cocycle to zero on a primal spanning tree, then solving the face equations on the edges of a dual spanning tree. The remaining edges give integral coordinates, since the tree pivots are units in $\Z$. The cup product is the sum of $u(01)v(12)$ on positive triangles minus the corresponding sum on negative ones. Copying edge values along the quotient map and restoring the primal-tree normalization gives the integral pullback. Under the exponential sequence for $\Pic^0$ this computes the Jacobian lattice and its canonical form.

Let $X$ be the $42\times16$ matrix of the combined pullback, let $E_s$ be the integral cup form of the split cover, and let $Y$ have columns a basis of the saturation of the columns of $X$. Concretely, if $P$ is the column Hermite form of $X^{\mathsf T}$, then $Y=X(P^{\mathsf T})^{-1}$: its rows span $\Z^{16}$, so its columns span the saturated lattice. With exponents denoting repetitions, the integral invariants are
\begin{center}\small
\begin{tabular}{@{}ll@{}}\toprule
Object & Invariants\\\midrule
Absolute ranks of the three compact surfaces & $42,8,8$\\
Smith entries of $n$ & $1^4,3^4$\\
Index of $\operatorname{im}X$ in the lattice of $B$ & $11$\\
Smith entries of $X^{\mathsf T}E_sX$ & $1^8,33^8$\\
Smith entries of $Y^{\mathsf T}E_sY$ & $1^8,3^2,33^6$\\\bottomrule
\end{tabular}
\end{center}
The product and the saturated lattice therefore give different restricted forms. The computation checks the geometric integral index, not the Galois action on its kernel; that action is determined by the conjugate cusp divisors in the proof of Theorem~\ref{thm:intersection}.

The calculation uses the same coset and tree order for the pullback basis,
the intersection forms and the Hermite and Smith reductions.

\section{Exact computations and reproducibility}\label{app:reproducibility}
The checks below concern the compact cellular presentations.
The period enclosure has separate inputs, described in
Subsection~\ref{reproducibility-and-exact-certificate}.
The labelled reduction calculations are described in
Appendix~\ref{app:C1}.

\begin{remark}[Computational data]
The computational data and verification scripts used in this article,
including the coefficients for the period calculation, are available
from the author upon request.
\end{remark}

The exact prime-square calculation establishes $|\PSL_2(\Z/121)|=878460$, the split-pair degree $7986$, the genus $3129$ and the marked inertia passports \eqref{eq:passports}. For the minus family the program checks the compact graph relation, the old and incidence transfer maps, the rank-$118$ unit minor over $\mathbf F_{11}$ and the closed cochain with evaluation $55\pmod{121}$. These checks require only integer arithmetic and the Python standard library. They do not compute the full $6258\times6258$ homology representation of the upper curve.

Use the orientation from $1$ to $0$. List affine lines first,
then $[1:11j]$, and list unordered complementary pairs in
lexicographic index order. Use zero-based indices in the programs.
For the minus marking $u(1),\ell(83)$ take the compact coordinates
left by the primal and dual trees in the induced edge order. Pull the
first $211$ dual coordinates back by both sheet maps and reduce
their period rows modulo $11$, pivoting on the first remaining
nonzero column. The $118$ pivots attain the rational bound
$42+82-6$. The separate sparse cochain is checked
against every compact face and for exact restrictions modulo
$121$. The upper rank is $6258$ and the quotient rank is $6140$.

For the plus marking $u(1),\ell(34)$ we compute the compact
coordinates independently. The restriction
rank and augmented rank are $118$ and $119$. With compatible
paths, put $z=11\gamma_2-\pi^!\gamma_1$. Then
$v_2=\pi^!v_1+11z$. Exact restriction therefore gives
$c(v_2)=11c(z)$ modulo $121$.

Checking the compact marked faces for this second pair of generators gives rational and residue rank $118$, augmented residue rank $119$, a unit minor of determinant $87\bmod121$, and a lifted closed cochain with numerator evaluation $55\bmod121$. The general obstruction calculation explains these two numerical cases by the residue-degree-one specialization of \eqref{eq:Winvar}, the local projection \eqref{eq:faceproject}, and the cusp boundary pairing \eqref{eq:ell0}. For a third inertia with a $p$-part, the proof uses cyclic cohomology of \eqref{eq:thetaker}, not a numerical prime-square certificate.

The two computations use distinct marked monodromy representations. Theorem~\ref{thm:E5} also covers third inertia of order divisible by $p$; the reduced-lift statement of Proposition~\ref{prop:reduced-lifts} requires its own kernel computation.

For the two marked systems with lower-left entries $83,34\bmod121$, we verify membership in the image of the one-coordinate correspondence as follows. We check on every one of the $7986$ upper edges modulo $11$ an identity involving the chain $z=11\gamma_2-\pi^!\gamma_1$, compact face boundaries $(1-a_0)$ on the $a_1a_0$-orbits, old and upper-line incidence images of closed chains, and the two coordinate sums $S_{\rm row}x$ of a closed upper chain. We verify closure and the marginal conditions on the source chains. In the saturated quotient this gives $\bar v=\bar s(-[x])$ for both markings. This tests exactly the row-image assertion of Theorem~\ref{thm:prime-field-relative-split}; neither the mixed operator nor full-stabilizer splitting is tested by this certificate. The identity is checked without constructing a matrix for the action on all of upper homology.

\section{Arithmetic and geometric verification for the five-cusp theorem}
\label{app:C1}
\subsection{Tame integral compactification, including residue characteristic three}
The integral model underlying Theorem~\ref{thm:fivecusps} is not inferred just from a complex dessin. Over the punctured $s$-line with $2,5,11$ inverted, the odd-degree polynomial in \eqref{eq:C1family} is separable in each geometric fibre: in coordinates $X=wx$ the Dickson polynomial $X^5-5X^3+5X$ has critical values $\pm2$, and its translated critical-value discriminant is a unit when $s\notin\{0,1,\infty\}$. The auxiliary cyclic cover may be written
\[
 \widetilde C_v:\quad y^2=v^2z^5+2+v^{-3}z^{-5},\qquad
 \sigma(z,y)=((vz)^{-1},y),\quad r(z,y)=(\zeta_5z,y).
\]
Its quadratic in $z^5$ has discriminant $4(1-v^{-1})$, a unit on the same base. The quotient by $\sigma$ is \eqref{eq:C1family}, via $x=z+(vz)^{-1}$. The integral RM operator is the push--pull induced by $r$, invariant under $r\leftrightarrow r^{-1}$ and descended over $K$; at the selected prime it singles out the rank-two $11$-adic summand with cyclotomic determinant. The projective torsion, frame and nonsplit pair covers are consequently finite étale over the \emph{integral open base}, including residue characteristic three.

At any geometric closed point of a branch section of a completed valuation ring $R$, let $t$ be a horizontal local parameter and $e\in\{11,2,5\}$ its generic tame inertia order. After strict henselization, adjoin $u$ with $u^e=t$. The regular root ring is unramified in codimension one in the normalized covering: horizontal tame inertia is killed by Abhyankar's lemma, while all other codimension-one points lie in the already étale open model (including the generic point of the special fibre). Purity makes the normalized cover finite étale there, hence split after strict henselization. Descending its components under $\mu_e$ yields charts $t=z^d$, $d\mid e$, smooth over $R$; their reduced cusp sections remain distinct. This argument also applies to the labelled frame components after splitting their constants, and extends the finite maps and push--pull correspondences between relative Jacobians. It does not require $3\nmid|G|$. The required good-reduction hypotheses and the descent argument are included above and in the marked Frey models.

\subsection{Character multiplicity and the two Frobenius traces}
Use $q$ for the residue cardinality in this subsection. We use the
$q$-power map on points and the corresponding Frobenius endomorphism
in the trace and characteristic polynomial formulas. Thus geometric
Frobenius on cohomology gives the point-count convention. Inverting
the permutation representative would give the same characters below.
At $3$ the residue field is $\mathbf F_3[\alpha]/(\alpha^2+\alpha-1)$
with $q=9$. At $(31,\alpha-12)$ use $q=31$ and $\alpha=12$ in the
residue field. In both cases the coefficient prime is
$(11,\alpha-3)$, with conjugate root $7$ modulo $11$.

\smallskip\noindent
\emph{Identification of the factor.}
Use the frame of the projective torsion of \eqref{eq:C1family}
on the $s$-line, before any quadratic pullback to the $T$-line.
The integral construction in the preceding subsection extends this
frame and the quotient maps at both places. In particular, at $3$
the open torsion scheme is étale and the horizontal ramification
indices $11,2,5$ are units. Killing the horizontal inertia and
applying purity uses no invertibility of the full group order.
Both residue sizes are $9$ modulo $11$, a square. Thus the constants
$K'=K(\sqrt{-11})$ split locally and the labelled geometric deck
action commutes with Frobenius. A change of component conjugates
the marking by the arithmetic normalizer, which preserves the sum
$e$ in \eqref{eq:Ecarrier}. Since $j_*j^*=[12]$ and $e$ is central,
$E_{\mathrm{char}}/660$ induces the projector onto that sum on
$H$-invariants. It specializes from the same rational projector at
both places. Equivalently one can work on rational $\ell$-adic
cohomology for an auxiliary $\ell$ different from the residue
characteristic. The selected factor is $B_{\mathrm{pr}}$.

For $V_i=\operatorname{Ind}_{B_0}^G\theta^i$ as in \S18.2,
$H$ acts regularly on $G/B_0$ since $|B_0|=55$ and $|H|=12$
are coprime and the index is $12$. Thus $\dim V_i^H=1$.
The dimensions fixed by inertia at $0,1,\infty$ are $2,6,2$.
Indeed a nonidentity translation has character $1$, the nonsplit
involution has character zero, and the four nonidentity split
order-five elements have character sum $-2$. Averaging gives
the three dimensions. The nontrivial local system has no global
invariants or dual invariants, so the compact multiplicity is
$12-2-6-2=2$ by the three-point Euler formula. Each multiplicity
space contributes once on the quotient. There is no further
Frobenius character from $V_i^H$ since the frame action commutes
with Frobenius and the multiplicity space carries the Frobenius
operator. The two character projectors are separately fixed by
inversion over the splitting field and are self-adjoint for the
polarization pairing. Their orthogonal rank-two summands therefore
carry nondegenerate alternating pairings with multiplier $q$.
Each determinant is $q$.

The trace on the first multiplicity space is the negative of the
sum of stalk traces on the projective line, since only degree one
contributes. The unbranched value is $\chi_1(g_s)$, and at a branch
one takes the trace on inertia invariants, namely
\begin{equation}\label{eq:branchtrace}
 \frac{1}{|I_s|}\sum_{h\in I_s}\chi_1(g_s h).
\end{equation}
The second set of traces is conjugate. Write $\alpha'=-1-\alpha$.
By the induced character formula, a split regular element with
eigenvalue ratio $3$ or $4$ contributes $\alpha$, one with ratio
$9$ or $5$ contributes $\alpha'$, a nonsplit regular element
contributes zero, a nonidentity unipotent contributes $1$, and a
projective identity contributes $12$. Here $\theta(3)=\zeta_5$,
with $\zeta_5+\zeta_5^{-1}=\alpha$.

\smallskip\noindent
\emph{Unbranched fibres.}
For each $v=1-s\ne0,1$ write $f_v(X)=v^2X^5-5vX^3+5X+2$.
Let $t=q+1-\#C_v(\mathbf F_q)$ and let $t_\alpha$ be the trace
weighted by the RM endomorphism. If the RM trace is $a+b\alpha$,
then $t=2a-b$ and $t_\alpha=-a+3b$. Hence
\[
 a=(3t+t_\alpha)/5,\quad b=(t+2t_\alpha)/5,\qquad
 T\equiv(t_\alpha-7t)/(3-7)\pmod {11}.
\]
The last formula projects onto the eigenvalue $3$ of RM.
To work modulo $121$ use $T=a+36b$ since $36$ lifts $3$.
The RM summands are orthogonal for the polarization, so the
varying rank-two Frobenius also has determinant $q$. Classify by
$X^2-TX+q$ modulo $11$ and take the ratio in either order.

Here is an independent procedure for the weighted trace.
The two projections of the RM correspondence have the same $y$
and satisfy
\begin{equation}\label{eq:C2correq}
 x'^2+x^2-\alpha xx'=v^{-1}(4-\alpha^2).
\end{equation}
This follows by replacing $z$ by $\zeta_5 z$ in the auxiliary
cover. Set $P=X^{2q}+X^2-\alpha X^{q+1}-v^{-1}(4-\alpha^2)$.
The graph intersection requires $P(x)=0$ and $y^q=y$.
Put $d_0=\deg\gcd(P,f_v)$ and
$d_\pm=\deg\gcd(P,f_v^{(q-1)/2}\mp1)$.
Check squarefreeness of $P$ and $d_0+d_++d_-=2q$.
The finite count is $d_0+2d_+$. At $y\ne0$ simplicity follows
from $P$, and at $y=0$ the equation $y^q-y=0$ is simple in the
local parameter $y$. The two points over $z=0,\infty$ both map
to infinity in both projections. The quotient involution exchanges
them, so the projections there are unramified and the Frobenius
graph contributes one at each. The two projections have degree
two. The intersection formula therefore gives
\[
 t_\alpha=2+2q-(d_0+2d_++2)=d_--d_+ .
\]
Perform this calculation over the residue field, including
the twisted torus case at $q=9$.

For a repeated root, a scalar reduction would force
$T^2-4q\equiv0\bmod121$ by writing the matrix as a scalar plus
$11$ times an integral matrix. The only undecided ordinary entries
are at $q=31$, with $(v,a,b)=(8,4,4),(14,-4,-4)$.
Provisionally count these as nonidentity unipotents.

\smallskip\noindent
\emph{Branch terms.}
At $0$ tame conjugation has multiplier $q\equiv9\bmod11$.
Every representative in the translation coset thus contributes
$\alpha'$. At infinity the split inertia group has order five
and is the full split torus in $G$. For $q=9$ its normalizer
element inverts it, giving a coset of nonsplit involutions.
For $q=31$ it centralizes it, giving the torus itself, with
average $(12-2)/5=2$.

At $1$ put $w^2=v$, $X=wx$. Multiplying the equation by $w$
gives, up to scalar twist, $Y^2=X^5-5X^3+5X+2w$.
The smooth central fibre has the inertia lift
$J:(X,Y)\mapsto(-X,iY)$, $J^2=-1$ on the Jacobian.
Indeed the change $w\mapsto-w$ changes the sign of $X$ and
multiplies a square root of $w$ by $\pm i$. The sign disappears
projectively. This action preserves the chosen RM summand by
the descended RM correspondence.
At $9$ Frobenius commutes with $J$ and the same trace procedure
with $v=1$ and constant term zero gives $(a,b)=(-4,0)$.
Thus $\operatorname{tr}^2/\det=16/9=3$ in $\mathbf F_{11}$.
This excludes both a scalar and a scalar multiple of $J$.
Since $-1$ is nonsquare, the centralizer of $J$ is a nonsplit
torus in the linear group, so both projective coset elements
are nonidentity nonsplit. At $31$ Frobenius anticommutes with
$J$. Both $g$ and $gJ$ then have trace zero, by conjugation by
$J$, and determinant of square class $q$. Their discriminants
are nonsquares. Both branch averages at $1$ are therefore zero.

\[
\begin{array}{c|rrrr|ccc|c}
 q&\alpha&\alpha'&\mathrm{ns}&\mathrm{rep}
 &0&1&\infty&\mathrm{Tr}_1\\ \hline
 9 &2&2&2&1&\alpha'&0&0&2+\alpha\\
 31&9&4&7&9&\alpha'&0&2&-6-4\alpha
\end{array}
\]
The first four columns after $q$ count ordinary parameters.
The next three are averages. For example the first trace at $31$
is $-(9\alpha+4\alpha'+9+\alpha'+2)$.
The provisional total trace at $31$ is $-8$.
Each scalar substitution would lower it by $22$, violating
$|\operatorname{Tr}|\le4\sqrt{31}$ even for one substitution.
Thus all entries in the repeated column are nonidentity unipotents.
Taking the product of $X^2-\mathrm{Tr}_1 X+q$ and its conjugate
gives exactly \eqref{eq:C1Frob}. We computed the ordinary counts
both from the cyclic model and from the graph of Frobenius using
\eqref{eq:C2correq}. The marking, branch calculation and
identification of the descended factor precede those checks.
\subsection{The trace-zero condition and the rank-four subgroup}
For $D=x_1-x_2$, $b=660[D]$, the five-element regular Galois orbit gives $\operatorname{Tr}_{L/K}b=0$. Both selected places of $K$ have $Q\equiv9\pmod{11}$; as explained above, the $Q$-power Frobenius of the residue field extension acts as a generator of the orbit. Therefore $\Phi_5(F_Q)\bar b=0$. The isogeny $\Phi_5(F_Q)$ is separable (its differential is the identity), and its kernel order is the resultant \eqref{eq:C1norms}. The prime-to-$3$ and prime-to-$31$ torsion parts inject under the corresponding good reductions. The two results constrain an assumed order of $b$ to divide $341=11\cdot31$, and hence an assumed order of $[D]$ to divide $660\cdot341=225060$.

For the normalized third-kind differential, $nD$ principal implies $n\eta_D=d\log f$, so every $nP_D(\gamma)$ is integral. With the interval bounds verified, equation~\eqref{eq:torsion-contradiction} rules out $n\mid225060$ and proves that $[D]$ has infinite order. Since $\Phi_5$ is irreducible over $\Q$, the degree-zero rational cusp permutation constituent is irreducible; the $C_5$-equivariant Abel--Jacobi map is consequently injective after tensoring with $\Q$. Integral injectivity on $\Lambda_S$ follows, and the exact divisor identity $E_{\mathrm{char}}(d)=660d$ gives $\operatorname{rank}B_{\mathrm{pr}}(L)\ge4$.

\section{The integral orbital order at level eleven}
\label{app:C3}
\subsection{Integral cusp action and compact cellular complex}
Write the marked sheet space as $\Sigma=\{(a,b):a\in\mathbf F_{11},\, b\in\mathbf F_{11}^{\times}/\{\pm1\}\}$. With $e_*=(8,1)$ and $H=\operatorname{Stab}_G(e_*)$, the sets $O_i$ of Section~\ref{sec:C3} have lexicographic representatives
\[
 (0,1),(0,3),(0,4),(1,1),(1,2),(1,4),(2,2),(5,3),(8,1),
\]
with orbital degrees shown in Section~\ref{sec:C3}. The multiplication rule is the integer intersection count
\[
 A_iA_j=\sum_k p_{ij}^{k}A_k,\qquad
 p_{ij}^{k}=\#\{z\in O_j:g_z^{-1}r_k\in O_i\},
\]
where $g_z e_*=z$ and $r_k$ is the indicated representative of $O_k$. It is computed on reduced fibre-product components, rather than inferred from a possibly nonintegral normalization of $j_*g j^*$. On cusp divisors the first columns, in the cusp-label order $b=1,2,3,4,5$, are
\[
 C_{\mathrm{cusp}}=
 \begin{pmatrix}
 2&1&0&2&2&2&0&1&1\\
 3&0&1&1&4&1&1&0&0\\
 2&1&2&1&1&1&2&1&0\\
 2&1&2&1&1&1&2&1&0\\
 3&0&1&1&4&1&1&0&0
 \end{pmatrix}.
\]
Each column determines the complete cusp matrix by cyclic translation. For a vector with first column $(b_0,b_1,b_2,b_2,b_1)$ in the cyclic order $1,3,2,5,4$ induced by $b\mapsto3b$ modulo sign, its action on the degree-zero cusp module is $b_0-b_2+(b_1-b_2)\vartheta$. This verifies that the realized integral cusp-action ring is $\Z[\vartheta]$, not the entire field $\Q(\zeta_5)$.

The compact chain complex has $55$ edges, five vertices over $0$, $31$ over $1$ and $11$ faces. With a sheet $x$ and $U,V$ its marked monodromies,
\[
 \partial_1e_x=v_1(x)-v_0(x),\qquad
 \partial_2[O]=\sum_{x\in O}(e_x-e_{Ux}),
\]
for $O$ a $VU$-orbit. The edge cycle rank is $20$ and face-boundary rank $10$, yielding $H_1(Z,\Z)$ of rank $10$. These compact faces are essential: a sheet incidence calculation alone does not certify the integral endomorphism action. The integral correspondence calculation uses a spanning tree and a unimodular face minor to calculate a compact homology lattice and Smith forms. The all-ones operator $J_\Sigma=\sum A_i$ acts as zero on that homology and generates the integral kernel of the correspondence action; the descended compact image is a rank-five order.

\subsection{Integral isolation and the optimal coefficient eleven}
The descended integral image matrix \eqref{eq:C3order}, for its five nontrivial compact coordinates, has index $363$ in the stated product order. Solving its last three coordinates to isolate the principal-series field gives the congruences $u=2k$, $v=2k+4l$ and basis $P,R$ in \eqref{eq:C3PR}. Their $\Lambda_S$-actions are $11(1+\vartheta)$ and $-11\vartheta$. Thus the full isolated integral action ideal is $11\Z[\vartheta]$ and its scalar ideal $11\Z$, with minimum attained by the effective $\mathcal D=P+R$. Since $\mathcal D$ acts on all cusp divisors as $11I_5+11J_5$, the degree-zero identity is exact over $\Z$. Adding $6J_\Sigma$ yields a sum of unnormalized push--pull maps with coefficients $(7,2,3,4,7,4,3,2,1)$, making the descent and the absence of denominators explicit. The original operator $E_{\mathrm{char}}=60\mathcal D-72J_\Sigma$ therefore has a redundant factor $60$ on compact Jacobian homology.

As a separate integral notion, the saturation inside the endomorphism lattice of the rational image has isolated principal-series ideal $(11,\vartheta-7)$. The Smith entries of $\mathcal D_*$ are $1,1,11,11$ on its nonzero image, while those for the geometric and descended orbital images are respectively $(1,1,1,1,1,1,1,11)$ and $(1,1,1,1,11)$. These indices detect an enlargement of the compact integral order, not a new degree-zero cusp divisor identity for its extra generator. We check these assertions by reconstructing the orbitals from the $G$-action and computing their compact cellular matrices.

We use the nine
geometric orbitals in first-occurrence order and the six sums of
\eqref{eq:C3basis}. The non-tree edge labels retained after
eliminating the compact faces are
$40,41,43,46,47,48,49,50,51,54$, indexed from zero.
The five character rows give the coordinates of
\eqref{eq:C3order}. To compute the Smith form, write each matrix as a vector using the same order of entries. This calculation concerns the
integral matrix image in this basis, separately from the
determinant of the rational-factor coordinates.

\clearpage
\begingroup
\setcounter{section}{0}
\setcounter{subsection}{0}
\renewcommand{\thesection}{S.\arabic{section}}
\renewcommand{\theHsection}{supplement.\arabic{section}}
\renewcommand{\theHequation}{supplement.\arabic{section}.\arabic{equation}}
\makeatletter\let\sectionname\@empty\makeatother
\phantomsection
\addtocontents{toc}{\protect\setcounter{tocdepth}{1}}
\addcontentsline{toc}{section}{Analytic supplement: normalized cusp period and Poisson boundary calculation for \S\S17--18.}
\addtocontents{toc}{\protect\setcounter{tocdepth}{0}}
\markboth{Analytic supplement}{Analytic supplement}
\begin{center}
{\Large\bfseries Analytic supplement\par}
\medskip
{\large\bfseries Heat-Kernel Representation and Poisson Bounds of a Hecke Cusp Period\par}
\end{center}
\noindent\textbf{Summary.} For a specified degree-zero divisor supported on two of the five parabolic cusps of a genus-five nonsplit Hecke curve, we develop a convergent hyperbolic heat-kernel representation of its normalized third-kind period, with four independent error estimates. The Poisson method, treating the cusp ends exactly, gives the following enclosure:
$-0.04867286\le (2\pi i)^{-1}\int_\gamma\eta_D\le-0.04867269$.
The interval excludes torsion orders up to $15\,182$. Together with the arithmetic argument of Theorem~\ref{thm:fivecusps}, it proves that every nonzero degree-zero divisor on the five parabolic cusps has infinite-order class. The exact value and rationality of this particular period remain undetermined. Subsection~\ref{reproducibility-and-exact-certificate} describes the input data and the two interval calculations.

\section{Analytic scope and normalization}\label{a-technical-analytic-supplement}
We first derive an effective heat-kernel formula for one individual normalized cusp period, and then derive a separate Poisson boundary estimate for its value. The finite-dimensional collocation procedure is used only to construct trial coefficients: the proof consists of uniform residual bounds, a stability estimate modulo constants and interval arithmetic with outward rounding. The calculation uses the marked genus-five curve and the oriented punctured lift of Section~\ref{subsec:individual}.

\section{Marked curve, cusps and oriented lift}\label{marked-curve-cusps-and-oriented-lift}

The curve, integral Hecke generators and positive branch marking are those of the hypergeometric RM-surface and Frey-Jacobian constructions. We work with \emph{individual cusps within one Hecke fibre}, rather than the difference between two complete reduced parabolic fibres in the split-pair tower. The latter principal-divisor relation does not determine the order of a single cusp difference on this quotient.

Fix \(K=\mathbf Q(\sqrt5)\), its real embedding \(\sqrt5>0\) in \(\mathbf C\), \(\alpha=(\sqrt5-1)/2\), \(\mathfrak p=(11,\alpha-3)\), and \(\lambda_5=(1+\sqrt5)/2\). Write \(X=Z_{ns,\mathbf C}\) for the compact curve of the nonsplit normalizer quotient on the marked Hecke \(s\)-line. This is the quotient \emph{before} \(s=4T(1-T)\). In the scaled Hecke variable \(w=\tau/\lambda_5\) the base triangle group is \(\Delta(2,5,\infty)\) with determinant-one representatives \[
A_\triangle=\begin{pmatrix}1&1\\0&1\end{pmatrix},
\qquad
B_\triangle=\begin{pmatrix}0&-1/\lambda_5\\ \lambda_5&0\end{pmatrix}.
\] The cusp at infinity of the upper half-plane maps to \(s=0\), the order-two point to \(s=1\), the order-five point to \(s=\infty\). The designated residue embedding sends \(\lambda_5^2=2+\alpha\) to \(5\). The two generators on the sheet \(\{a+b\sqrt2,a-b\sqrt2\}\) therefore act by \(U:z\mapsto z+1\) and \(V:z\mapsto 2/z\), respectively. Here \(\sqrt2\in\mathbf F_{121}\) and \(b\) is taken modulo \(\pm1\) with representatives \(1,\ldots,5\).

Let \(e_*=(8,1)\) and let \(H_\triangle\) be the inverse image of its stabilizer under this projective reduction. The stabilizer is the nonsplit Cartan normalizer in the geometric \(\mathrm{PSL}_2(\mathbf F_{11})\); \(H_\triangle\backslash\mathbb H\) is the \emph{subgroup} orbifold, not the base triangle orbifold. This implements the triangular congruence comparison in the specified integral realization (Clark--Voight \cite[\S\S5 and 9, and errata]{ClarkVoight}); no general surjectivity statement from the literature is needed. Indeed the upper translation and its conjugate by \(V\) generate the two elementary root groups modulo 11. The action is transitive and the marked permutations have passport \[
(11^5;\;1^7\,2^{24};\;5^{11}).
\] There are \(5+31+11=47\) points on \(X\) in the three fibres; \(2-2g=5+31+11-55=-8\), so \(g=5\). Exactly the five points \(x_b\) in the \(U\)-orbits at \(s=0\) are parabolic cusps of the Hecke uniformization. Take \(D=x_1-x_2\). The labels are geometric; neither cusp is assumed individually \(K\)-rational.

For the Belyi realization use \(s=\lambda_{\rm mod}(z)\), the classical modular lambda function. Its cusps \(\infty,0,\pm1\) on the upper-half-plane boundary correspond to \(s=0,1,\infty\), with \(1\) and \(-1\) equivalent. Use the positive generators of \(\bar\Gamma(2)\) \[
A_B=\begin{pmatrix}1&2\\0&1\end{pmatrix},\qquad
B_B=\begin{pmatrix}1&0\\-2&1\end{pmatrix}.
\] The map \(A_B\mapsto U,\ B_B\mapsto V\) specifies a homomorphism from the free group \(\bar\Gamma(2)\). Let \(H_B\) be the stabilizer of \(e_*\) in this action. The two realizations give the same marked topological cover of the complement of \(0,1,\infty\). The specified base coordinates give a conformal isomorphism on that complement, which extends to \(X\) at the filled points. In the Belyi realization the open surface \(X_B^\circ=H_B\backslash\mathbb H\) omits all 47 points. The extra 42 have coefficient zero in \(D\). By the congruence-quotient test, \(H_B\) is not classical congruence: its permutation quotient is the faithful simple group \(\mathrm{PSL}_2(\mathbf F_{11})\); a congruence quotient of this type of \(\bar\Gamma(2)\) would factor through reduction at 11, by the prime-power composition factors and the Chinese remainder theorem. But \(B_B\) would then have image of order 11, instead of 2. The construction below uses only the explicit subgroup of \(\bar\Gamma(2)\).

\textbf{Closure and orientation.} Write \(t=VU\) on sheets. The five prescribed edges are \(e_0,\ldots,e_4=(8,1),(7,4),(7,3),(6,2),(7,1)\). With the chosen orientation, the dual goes from the \(t\)-face of \(U^{-1}e_j\) to that of \(e_j\). For representatives of faces take the lexicographically first sheets. In order the directed arcs are \[
(0,3)\to(2,2)\to(3,4)\to(2,3)\to(0,2)\to(0,3).
\] The primal cycle with signed edges \(+(8,1),-(7,5),+(4,5),-(3,1)\) closes with the primal orientation specified here, from \(s=0\) to \(s=1\). It intersects the dual cycle just at the midpoint of \((8,1)\), transversely. Thus \(\gamma\) is primitive in compact homology. The face cycles give the closure, the passport and the rotations \[
t^{k_j}e_j=U^{-1}e_{j+1},
\qquad (k_0,\ldots,k_4)=(3,1,2,3,0),\quad e_5=e_0.          \tag{H.1}
\]

\textbf{From the loop to its group word.} For each base group put \(t_*=B_* A_*\), with \(*=\triangle,B\). Take the fundamental polygon with the edge of the primal graph on the imaginary axis. The two face centres there are \(\omega\) on the left and \(A_*\omega\) on the right, where \[
\omega_\triangle=-\tfrac12+i\sqrt{\lambda_5^{-2}-\tfrac14},
\qquad \omega_B=-1 .
\] For Belyi these are ideal vertices. A tile \(h\) is labelled by \(h^{-1}e_*\). The stabilizer of the left vertex is generated projectively by \(t_*\); hence the left face is the orbit of that tile's label, and the right face is the orbit of \(U^{-1}\) applied to it. To check the convention, follow the upward seam toward the cusp: the face is on its left and the continuation back down the next seam follows the tile \(h A_*^{-1}\), labelled \(Ue\) if \(h\) is labelled \(e\). This gives the \(e-Ue\) boundary contribution used below. The dual segment travels \textbf{right to left} across the seam. Start \(h_0=1\), and set \(h_{j+1}=h_j t_*^{-k_j} A_*^{-1}\) so the next right endpoint agrees with the preceding left endpoint. This gives a lift with terminal deck transformation \[
g_*=\prod_{j=0}^4\bigl(t_*^{-k_j}A_*^{-1}\bigr)
\quad\text{in the displayed order}.                            \tag{H.2}
\] In the triangle the arcs can pass through the ordinary points over \(s=\infty\); in the Belyi surface one joins the truncated arcs by horocyclic detours at those same points, using the integers \(k_j\) in (H.1). Different detours at these auxiliary cusps differ by loops of residue zero. No loop about either residue cusp is inserted. For example the Belyi dual segment on the identity tile is the arc from \(1\) to \(-1\) across \(i\). On the compactifications these choices realize the precise punctured lift specified above (punctured at the parabolic cusps); the additional Belyi detours change nothing in that punctured homology. In particular (H.2) gives the word, not its inverse, for the specified orientation.

For clarity, the positive-trace determinant-one representatives are \[
g_\triangle=
\begin{pmatrix}
4+5\lambda_5 & -5-6\lambda_5\\
-14-21\lambda_5 & 18+25\lambda_5
\end{pmatrix},
\qquad
G:=g_B=\begin{pmatrix}5643&-17804\\-4882&15403\end{pmatrix}.       \tag{H.3}
\] In the Belyi case the product in (H.2) gives \(-G\) in \(\mathrm{SL}_2\). These matrices have traces \(37+15\sqrt5\) and \(21046\); they are hyperbolic. The Belyi word is an auxiliary representative to compute the same period on the same compact curve.

\textbf{Scaling and residues.} At \(x_1\) use the cusp representative \(\infty\). At \(x_2\) use \(h^{(2)}_*\infty\), where \(h^{(2)}_*=A_*^{-2}B_*^{-1}\); indeed \(VU^2e_*=(2,2)\). Put \(h^{(1)}_*=1\). With \(w_\triangle=11,\ w_B=22\), set \[
\sigma_{*,b}=h^{(b)}_*\operatorname{diag}(\sqrt{w_*},1/\sqrt{w_*})
\quad (b=1,2).
\] The positive stabilizer generators are \(h^{(b)}_* A_*^{11}(h^{(b)}_*)^{-1}\); \(\sigma_{*,b}\) conjugates the translation by 1 to this generator. The residue convention is \(\eta_D=m_b\,dq_b/q_b+\text{holomorphic}\), \(m_1=+1,\ m_2=-1\), \(q_b=\exp(2\pi i\,\sigma_{*,b}^{-1}z)\) (use \(w\) for the triangle). A small positive loop contributes \(m_b\) to the normalized period. All other residues are zero. The oriented lift just fixed defines \(P\) as a real number; if one retains only the compact homology class, it defines \(P\) modulo \(\mathbf Z\).

\section{The Rademacher and modular-symbol descriptions}\label{the-rademacher-and-modular-symbol-descriptions}

In the convention of Burrin \cite[Thm.~1.1 and Prop.~3.2]{Burrin}, the weight-two difference for the two width-one Eisenstein series, multiplied by \(2\pi i\,dz\), is the differential with residue divisor \(D\) and purely imaginary closed periods. Thus \[
P=\Psi^{H_\triangle}_{x_1}(g_\triangle)-\Psi^{H_\triangle}_{x_2}(g_\triangle). \tag{H.4}
\] Here one may take the full SL\(_2\) inverse image of the uniformizing subgroup and the positive-trace lift (H.3). The symbols are those of \(H_\triangle\). Neither the symbol of the base triangle group (which has one cusp) nor its restriction distinguishes the two width-eleven orbits. Formula (H.4) alone does not evaluate \(P\).

For Belyi put \(S_+=\beta^{-1}(\{0,1\})\), \(S_-=\beta^{-1}(\infty)\), where \(\beta:X\to\mathbf P^1_s\). The divisor lies in \(\operatorname{Div}^0 S_+\). In the mixed relative homology \(H_1(X\setminus S_+,S_-)\), the dual symbol for tile \(h\) is \(\{h(1),h(-1)\}\), crossed only by its corresponding primal symbol \(\{h(0),h(\infty)\}\) in \(H_1(X\setminus S_-,S_+)\). The five dual arcs of (H.1) form an absolute cycle after filling \(S_-\); \(\eta_D\) is holomorphic at all of \(S_-\). In particular \[
P=\sum_{j=0}^{4}\operatorname{Re}\left(
\frac{1}{2\pi i}\int_{h_j(1)}^{h_j(-1)} \eta_D\right)             \tag{H.5}
\] on the Belyi tiles. The real parts are a convenient way to use separate arcs (whose unnormalized integrals need not be imaginary); the sum is real even without taking real parts. This is a five-coefficient modular-symbol expression: in Banerjee and Merel \cite[\S\S6--7, Prop.~10, Thms.~1--2]{BMcycles}, the integrals of the canonical weight-two differential over these same dual symbols are computed by boundary values of regularized subgroup Eisenstein primitives, with the ordinary Jacobian criterion obtained on passing to compact relative homology. Formula (H.5) fixes the orientation and residue normalization directly by the integrals, without identifying real and imaginary parts of their mixed scattering formula.

Equivalently, on the surface punctured at the parabolic cusps, \(P\) is the intersection \(\gamma\cdot E_D\), with the tangent to \(\gamma\) taken first and \(E_D\) the real relative class of boundary \(D\) and zero holomorphic periods. Indeed the real one-form \(\vartheta_D=\operatorname{Re}(\eta_D/(2\pi i))\) pairs with a positive cusp loop by the residue, so its intersection-dual relative class has boundary \(D\). Writing \(\eta_D=2\partial F\) with \(F\) the real single-valued logarithmic potential, the pairing of that class with a holomorphic form reduces to \(\int *dF\wedge\omega=i\int d(F\omega)=0\); a cusp boundary term is \(O(\epsilon|\log\epsilon|)\) in a local coordinate. This is the same zero-period class in either compactification. This does not determine the five coefficients. The congruence-level modular-symbol formulas of \cite{BMsymbols} do not give the coefficients of this noncongruence subgroup. Evaluating five regularized boundary values with their differences is less convenient for certification here than using the single interior word (H.3). In particular convergence of an Eisenstein series for \(\Re(s)>1\) supplies no uniform truncation estimate at \(s=1\) by itself.

\textbf{What the scattering comparison changes.} Write \(E_D^{\mathcal U}(z)=\lim_{u\to1}\sum m_a E_a^{\mathcal U}(z,u)\) for the two degree-zero Eisenstein combinations; the common pole cancels. At a cusp \(y\) the expansion is \[
-\frac{m_y}{2\pi}\log|q_{\mathcal U,y}|
        +\sum_a m_a C_{ay}^{\mathcal U}+o(1).
\] At each parabolic cusp, the two width-one coordinates satisfy \(\lim|q_{\triangle,y}/q_{B,y}|=(16c_\Delta)^{1/11}\). In fact the normalized Schwarz ratio for \((a,b;c)=(3/20,7/20;1)\) has logarithm \(\log s+O(s)\) and value \(2\psi(1)-\psi(1-a)-\psi(1-b)\) at \(s=1\); the latter follows by differentiating the two Gauss evaluations there. Imposing \(\tau=i\) at \(s=1\) gives \[
q_{\text{base},\triangle}=c_\Delta s+O(s^2),
\qquad c_\Delta=\exp\bigl[-2\pi/\lambda_5+
     \psi(1-a)+\psi(1-b)-2\psi(1)\bigr].
\] The Belyi base satisfies \(s=16q_{\text{base},B}+O(q_{\text{base},B}^2)\); both cusp maps above it have width 11 relative to the respective base. This is the normalization of the scattering comparison (compare the triangle Schwarz-map and cusp expansions in \cite{DGMS}).

On \(X\), the difference \(E_D^\triangle-E_D^B\) extends harmonically and hence is constant: its logarithms agree up to finite constants and there is no logarithmic singularity at any auxiliary cusp. Pairing the constants against a second degree-zero divisor \(D'=\sum_y n_y[y]\) yields the coordinate correction \(\log(16c_\Delta)\sum_y m_y n_y/(22\pi)\), equal to \(\log(16c_\Delta)/(11\pi)\) for \(D'=D\). But differentiation kills the constant difference, and \(\eta_D=-4\pi\partial E_D^{\mathcal U}\) in either model. Therefore \textbf{no scattering constant correction is added to (H.4) or (H.5)}. Both integrate the same differential over the same lift after filling the zero-residue punctures. The only ambiguity if that lift is forgotten is the integer residue ambiguity already described.

\section{An explicit Poisson problem and flux}\label{an-explicit-poisson-problem-and-flux}

Hereafter work on \(X_B^\circ\) with hyperbolic metric, volume \(A_X=110\pi\), area element \(d\mu=dx\,dy/y^2\) and nonnegative Laplacian \(\Delta=-y^2(\partial_x^2+\partial_y^2)\). Use the following explicit functions: \[
B(s)=
\begin{cases}
0&s\le0,\\
10s^3-15s^4+6s^5&0\le s\le1,\\
1&s\ge1,
\end{cases}
\qquad Y=4000,\qquad \phi(y)=-2\pi y B(y-Y).
\] The standard upper horoball \(\{\operatorname{Im}z>1\}\) is disjoint from all its distinct translates by \(\mathrm{PSL}_2(\mathbf Z)\): if \(c\ne0\), the translated height is at most \(1/y\). Our height \(Y\) is in the \textbf{width-one} coordinates, so the two cusp ends at these heights are embedded and disjoint. Define \(H\) to be \(m_b\phi(y)\) on the end \(\sigma_{B,b}([0,1]\times[Y,\infty))\) modulo sides for \(b=1,2\), and zero elsewhere. Then \[
 f=-\Delta H=m_b y^2\phi''(y) \quad\text{on }\ 
       \sigma_{B,b}([0,1]\times[Y,Y+1]),
 \qquad \int f\,d\mu=\sum_b m_b\,(-2\pi)=0.                    \tag{H.6}
\] The function \(f\) vanishes off these strips. It is bounded and in \(L^1\cap L^2\). Adding the Poisson correction cancels the Laplacian of the cutoff logarithm. Using \(H\) alone would miss the period.

Use the unique mean-zero \(L^2\) solution \(u=\Delta^{-1}f\); an explicit gap for \(\Delta\) on mean-zero functions is proved in Section~\ref{certified-series-on-the-actual-belyi-subgroup}. The function \(F=H+u\) is harmonic on the open surface. The \(L^2\) condition forces \(u\) in each cusp to have a constant term and decaying Fourier modes only, since a linear term or growing mode is not \(L^2(y^{-2}dxdy)\). Thus it extends harmonically in the \(q\) discs. With \(*dx=dy,\ *dy=-dx\), the complex differential \(dF+i*dF=2\partial F\) has the prescribed residues and purely imaginary periods because its real part is \(dF\). Uniqueness of this normalization identifies it with \(\eta_D\).

The following averaging identity turns the line integral into an \(L^2\) pairing. Put \(a_g=\operatorname{tr}G/2\), \(\ell=\operatorname{arcosh}a_g\), and \[
L=\frac{\ell}{\sqrt{a_g^2-1}}(G-a_g I),\qquad
G_r=\cosh(r\ell)I+\frac{\sinh(r\ell)}{\sqrt{a_g^2-1}}(G-a_g I).
\] Then \(G_0=I,\ G_1=G\), and \(L\) generates the flow. Write \(L=\begin{psmallmatrix}a&b\\c&-a\end{psmallmatrix}\) and let \(X_L(z)=b+2az-cz^2\) be its complex velocity. Choose a normalized real bump on \(\mathcal R=[-1/4,1/4]\times[3/4,5/4]\): \[
\chi(x+iy)=\frac{(1-16x^2)^2(1-16(y-1)^2)^2}
{\displaystyle\int_{\mathcal R}(1-16x^2)^2(1-16(y-1)^2)^2\,d\mu},
\] extended by zero. Set \(\xi=\operatorname{div}_\mu(\chi J X_L)\), where \(JX_L\) is rotation of the velocity by \(+\pi/2\). Explicitly, \[
\xi=y^2\left[\partial_x\left(-\frac{\chi\,\operatorname{Im}X_L}{y^2}\right)
 +\partial_y\left(\frac{\chi\,\operatorname{Re}X_L}{y^2}\right)\right].
\] The bump is \(C^1\) across the edges; the divergence is continuous there and vanishes outside \(\mathcal R\).

On \(\mathbb H\) the integral of \(\eta_D\) from \(z'\) to \(Gz'\) is independent of \(z'\) (there is a holomorphic primitive on \(\mathbb H\), and the form is invariant under \(G\)). Take \(z'=G_{-1/2}z\), integrate along \(G_r z\) for \(-1/2\le r\le1/2\), and average over \(\chi(z)d\mu(z)\). Since \(*dF(X_L)=-dF(JX_L)\), integration by parts gives \[
 P=\frac{1}{2\pi}\int_{-1/2}^{1/2}\int_{\mathcal R}
                  \xi(z) F(G_r z)\,d\mu(z)\,dr.                \tag{H.7}
\] There is no factor of \(i\) on the right. The sign agrees with the positive residue period of \(F=-2\pi y\) under a unit translation. Also \(H\) is zero on the compact support of (H.7). To check this quantitatively, write \[
D_0=1+\operatorname{arcosh}\!\left(
  \frac{\|G+I\|_F^2}{2(\operatorname{tr}G+2)}\right)
\] with Frobenius norm \(\|\cdot\|_F\). We have \(d(i,z)<1\) on \(\mathcal R\), \(G_{1/2}=(G+I)/\sqrt{\operatorname{tr}G+2}\), and \(2\cosh d(i,G_r i)=\|G_r\|_F^2\). This squared norm is even and increases with \(|r|\) (the other summand in the expression for \(G_r\) is traceless). Thus \(d(i,G_r z)<D_0\). The exact integer comparison \(\|G+I\|_F^2=609954292<29000(\operatorname{tr}G+2)\) gives \(e^{D_0}<87000<22Y\). For any \(g\in H_B\), \(b=1,2\), the matrix \((h^{(b)}_B)^{-1}g\) is integral. Hence \(\operatorname{Im}(\sigma_{B,b}^{-1}g G_r z)\le\max(\operatorname{Im}G_r z,\,1/\operatorname{Im}G_r z)/22<Y\). The high starting height chosen in (H.6) is only to obtain this simple support check; it is not an arithmetic parameter. Equation (H.7) now uses just \(u\).

\section{Heat-kernel series on the Belyi subgroup}\label{certified-series-on-the-actual-belyi-subgroup}

\textbf{An elementary gap bound.} All matrices of \(\bar\Gamma(2)\) have trace \(2\bmod4\) in either lift: \(bc\equiv0\bmod4\) and \(ad\equiv1\bmod4\) with \(a,d\) odd. A hyperbolic element therefore has absolute trace at least 6 and translation length at least \(l_*=2\operatorname{arcosh}3\). This works for the subgroup \(H_B\), regardless of its congruence status.

For a cut by finitely many smooth simple closed curves, if one component is noncontractible and nonperipheral, its length is at least \(l_*\). Otherwise each boundary component cuts off an embedded disk or one-cusp cap. The length of the cut-off boundary is at least the area of its disk or cap: lift the disk to \(\mathbb H\), or the cusp cap to the parabolic cylinder, and apply Stokes to \(dx/y\), which has norm 1 and exterior derivative \(d\mu\). In the cusp case the horocyclic boundary term tends to zero. The caps are nested or disjoint. The complement of the maximal caps is connected, since removing disjoint disks and cusp collars does not disconnect the remaining surface. The side of the cut not containing this component therefore lies inside the union of the maximal caps. It follows that \(h_{\rm Ch}\ge\min(1,2l_*/A_X)=2l_*/A_X\), for the boundary-length to smaller-area ratio. The coarea inequality applied to the squares of the positive and negative parts about a median gives \(\|\nabla v\|_2^2\ge(h_{\rm Ch}^2/4)\|v\|_2^2\) for mean-zero \(v\). One can first apply it to smooth functions constant outside a compact set and then take limits in the energy norm. Thus the entire spectrum away from constants is bounded below by \[
\kappa=(l_*/A_X)^2=\left(\frac{2\operatorname{arcosh}3}{110\pi}\right)^2>0 .
\] This bound does not require a list of small eigenvalues or a Ramanujan estimate.

\textbf{Pairing and series.} Define \(h\) on \(X_B^\circ\) by periodizing \(\xi(G_{-r}\,\cdot)\) under \(H_B\) and then integrating \(r\) over \([-1/2,1/2]\). Its pairing with \(u\) is exactly \(2\pi P\) in (H.7). It is a compactly supported \(L^2\) function: a quantitative bound is given below. The spectral theorem gives \(u=\int_0^\infty e^{-t\Delta}f\,dt\) in \(L^2\), since \(f\) has mean zero and the gap is positive. In dimension two the plane heat kernel \(k(t,d)\), with the Laplacian sign used here, is \[
k(t,d)=\frac{\sqrt2\,e^{-t/4}}{(4\pi t)^{3/2}}
              \int_d^\infty
                 \frac{v e^{-v^2/(4t)}}{\sqrt{\cosh v-\cosh d}}\,dv.
\] The quotient kernel is its sum over deck transformations (see \cite[\S1, pp.~638--639]{JorgensonLundelius}). It is applicable to the complete, torsion-free Belyi surface. In cusp strip coordinates the \(y^2\) from (H.6) cancels the area density. Consequently the signed pairing is \[
\boxed{\begin{aligned}
P&=\frac{1}{2\pi}\sum_{j\in\mathbf Z}
             \int_{2^j}^{2^{j+1}} \mathcal P(t)\,dt,\\
\mathcal P(t)&=
\int_{-1/2}^{1/2}\int_{\mathcal R}\int_0^1\int_Y^{Y+1}
\xi(z)\phi''(y)\!
  \sum_{b=1}^2 m_b\!
    \sum_{g\in H_B} k\big(t,d(G_r z,g\,\sigma_{B,b}(x+iy))\big)
\,dy\,dx\,d\mu(z)\,dr .
\end{aligned}}                                                   \tag{H.8}
\] All occurrences of \(H_B\) in (H.8) mean the marked stabilizer of \(e_*\), not the whole \(\bar\Gamma(2)\). The prescription is to sum the group kernel at each \(t>0\), take the difference of the cusp sources, and integrate on the indicated time blocks. The block series is absolutely convergent by the \(L^2\) bounds below. One must not integrate each group term on \(0<t<\infty\) before taking the mean-zero combination. No limiting value at an unknown subgroup scattering pole occurs in (H.8).

\section{Truncation bound and evaluation algorithm}\label{truncation-bound-and-evaluation-algorithm}

Here are explicit constants and a procedure to approximate (H.8) with an explicit error bound. The Poisson boundary method below gives the signed interval for \(P\).

\textbf{Norms and group count.} Let \[
 F_1=2\int_Y^{Y+1}|\phi''|\,dy,\qquad
 F_2^2=2\int_Y^{Y+1}y^2|\phi''|^2\,dy,\qquad
 X_j=\|\xi\|_{L^j(\mathcal R,d\mu)}\ (j=1,2).
\] These finite one- and two-variable integrals may be replaced by certified upper bounds; \(F_1,F_2\) are the norms of \(f\). If \(o(g)=d(i,g i)\) then \(2\cosh o(g)=a^2+b^2+c^2+d^2\) for an integral representative \(g\). For distinct elements of \(\bar\Gamma(2)\), their images of \(i\) are separated by more than 1: for a nonidentity element the Frobenius norm squared is at least \(1+1+4=6\). Disks of radius \(1/2\) about these orbit points are disjoint. Comparing areas in the disk of radius \(R+1/2\) gives \[
 \#\{g\in H_B:o(g)<R\}\le 8e^R
 \quad(R\ge0).
\] In particular the number of lifts of a single point in the radius-\(D_0\) ball is at most \(M=8e^{2D_0+1}\): if a lift is in the ball, every other such lift is related to it by an element with \(o(g)\le 2D_0\). By Cauchy--Schwarz on the finite periodization sum, unfolding the squared summands, and averaging over \(r\), \(\|h\|_2\le\sqrt M\,X_2\). The same unfolding bounds its \(L^1\) norm by \(X_1\). Put \(C=F_2\sqrt M X_2\). For time truncated to \([\varepsilon,T]\), \(\varepsilon>0\), the omitted integral in (H.8) is bounded, before division by \(2\pi\), by \[
 C\big(\varepsilon+\kappa^{-1}e^{-\kappa T}\big).               \tag{H.9}
\] Indeed \(\mathcal P(t)=\langle h,e^{-t\Delta}f\rangle\), so \(|\mathcal P(t)|\le C e^{-\kappa t}\). This also proves absolute summability in the block order of (H.8).

\textbf{Truncating the sum over deck transformations.} An explicit upper bound for \(d(i,G_r z)+d(i,\sigma_{B,b}(x+iy))\) on the integration boxes is \[
D_* = D_0+\operatorname{arcosh}(35)
       +\operatorname{arcosh}\!\left(\frac{22^2[1+(Y+1)^2]+1}{44Y}\right).
\] Here \(h_B^{(2)}=\begin{psmallmatrix}-7&-4\\2&1\end{psmallmatrix}\) has norm squared 70 and \(\sigma_{B,b}(w)=h_B^{(b)}(22w)\). The triangle inequality for hyperbolic distance gives this bound. From \(\cosh v-\cosh d\ge(v^2-d^2)/2\) and a Gaussian integral, \[
0\le k(t,d)\le \frac{e^{-t/4-d^2/(4t)}}{4\pi t}.
\] If \(o(g)\) lies in \([j,j+1)\), the distance in (H.8) is at least \(j-D_*\) when \(j\ge D_*\). For integer \(N\ge D_*+4T\) retain all determinant-one integer matrices congruent to \(I\bmod2\) of squared Frobenius norm at most \(3^{N+1}\), up to central sign, \textbf{filtered by membership in \(H_B\)}. This finite set includes every \(g\) with \(o(g)<N\). On \(\varepsilon\le t\le T\) the omitted kernel sum for each cusp is bounded uniformly by \[
 E_{\rm group}=
 \frac{8e}{4\pi\varepsilon(1-e^{-1})}
      \exp\!\left(N-\frac{(N-D_*)^2}{4T}\right).                \tag{H.10}
\] In fact the \(j\)-th omitted annulus is bounded by \(8e^{j+1} (4\pi\varepsilon)^{-1} \exp[-(j-D_*)^2/(4T)]\), and the ratio after \(N\) is at most \(e^{-1}\). With an integer radius the cutoff can be tested by integer comparison.

To test membership, decompose the matrix into \(A_B,B_B\) by even Euclidean elimination on its first column \((a,c)\). For \(|a|>|c|>0\) left multiply by \(A_B^{-q}\) with \(q\) a nearest integer to \(a/(2c)\). For \(|c|>|a|\) left multiply by \(B_B^q\) with \(q\) nearest to \(c/(2a)\). The new absolute value is strictly smaller than the other one (opposite parities), so this terminates at \(c=0\) and a matrix \(\pm A_B^k\). Undo the operations and apply the resulting word in \(U,V\) to \(e_*\). This is also an exact enumeration algorithm for the finite terms in (H.8).

\textbf{The one-dimensional kernel integral.} To eliminate the square-root singularity at the lower endpoint set \(v=\sqrt{d^2+s^2}\) there. Put \[
 \mathcal A(d,s)=\frac{\cosh\sqrt{d^2+s^2}-\cosh d}{s^2}
 =\sum_{n\ge1}\frac{\displaystyle\sum_{j=1}^n\binom{n}{j}
              d^{2(n-j)}s^{2(j-1)}}{(2n)!}.
\] Use the series also at \(s=0\). Now \[
 k(t,d)=\frac{\sqrt2\,e^{-t/4-d^2/(4t)}}{(4\pi t)^{3/2}}
          \int_0^\infty \frac{e^{-s^2/(4t)}}{\sqrt{\mathcal A(d,s)}}\,ds.
\] Since \(\mathcal A\ge\frac12\), on the truncated time range the error from stopping this integral at \(W>0\) is at most \[
 E_{\rm ker}=\frac{4T}{(4\pi\varepsilon)^{3/2}W}
                      e^{-W^2/(4T)} .
\] Use \(m_N\) equal to the number of retained matrices, or any certified upper bound. Let \(P_{\rm fin}\) be (H.8) with the time, matrix and \(s\) truncations, and let a finite quadrature return \(\widetilde P\) with \(|P_{\rm fin}-\widetilde P|\le E_{\rm quad}\). The total enclosure is \[
\boxed{\displaystyle
 |P-\widetilde P|\le
 E_{\rm quad}
 +\frac{C}{2\pi}\big(\varepsilon+\kappa^{-1}e^{-\kappa T}\big)
 +\frac{(T-\varepsilon)F_1 X_1}{2\pi}
               \big(E_{\rm group}+m_N E_{\rm ker}\big).}       \tag{H.11}
\] In the last term use the absolute \(L^1\) norms of both signed sources together.

\textbf{Choosing the truncations.} For a desired tolerance split it between the time tails, the group tail, the radial tail, and the finite quadrature. First decrease \(\varepsilon\) and increase \(T\) using (H.9); then increase \(N\) using (H.10); then increase \(W\) for the resulting finite sum. Each estimate tends to zero in that order. The remaining domain is a product of compact rectangles. Distances can be enclosed by \(\cosh d(z,w)=1+|z-w|^2/(2\,\operatorname{Im}z\,\operatorname{Im}w)\); evaluate the continuous \(d^2\) by \(\operatorname{arcosh}^2\) on \([1,\infty)\). For the series defining \(\mathcal A\), on a box with \(d^2+s^2\le Q\) the \(n\)-th term is bounded by \(nQ^{n-1}/(2n)!\). The ratio of successive such bounds is \(Q/[2n(2n+1)]\); once below \(1/2\), twice the first omitted bound encloses the remaining terms. This avoids division by \(s^2\) even at zero. Use outward interval evaluation of the remaining elementary functions and Riemann boxes, including the area density and the normalization integral for \(\chi\). Subdivide the boxes and refine the arithmetic and elementary-series precision until the sum of lower/upper bounds has the requested width. All denominators are separated from zero on the retained compact domain, and the desingularized integrands are continuous, so this step converges. This procedure also bounds \(F_j,X_j\) if they are not integrated exactly. It proves that (H.11) is an effective error bound, without an unproved small-eigenvalue assumption or numerical recognition of a special value. The area count and gap bound are deliberately coarse; direct matrix enumeration is a certification method, not a claim about practical running time at high precision.

\section{A Poisson boundary calculation}\label{sec:poisson-boundary}

\subsection{Normalization and convergence}\label{subsec:poisson-normalization}

The curve is the nonsplit normalizer quotient on the Hecke \textbf{\(s\)-line}, before \(s=4T(1-T)\), with \(K=\mathbf Q(\sqrt5)\), \(\sqrt5>0\), and coefficient prime \((11,(\sqrt5-1)/2-3)\). In the Belyi presentation \(H_B\backslash\mathbb H\), \(H_B\) is the stabilizer of \(e_*=(8,1)\) in the specified 55-sheet action of \(\bar\Gamma(2)\). The positive generators of the base group \(\bar\Gamma(2)\), here denoted \(A=A_B:z\mapsto z+2\), \(B=B_B:z\mapsto z/(1-2z)\), act as \(U:x\mapsto x+1\), \(V:x\mapsto2/x\) on unordered conjugates \(a\pm b\sqrt2\) over \(\mathbf F_{11}\). The five \(U\)-orbits are the parabolic cusps. Only \(b=1,2\) have nonzero residues, respectively \(+1,-1\); the 42 other Belyi punctures outside the parabolic cusp set have zero residue.

In order, the five crossed edges are \((8,1),(7,4),(7,3),(6,2),(7,1)\), from the \(VU\)-face of \(U^{-1}e\) to the face of \(e\). The turn exponents are \(3,1,2,3,0\); the group word is \(\prod_j((BA)^{-k_j}A^{-1})\), in this order. Its positive-trace lift is \[
G=\begin{pmatrix}5643&-17804\\-4882&15403\end{pmatrix}.
\] The calculation below checks the endpoint matrix and the return to the starting sheet. It retains this word in the punctured surface: replacing it by its inverse changes the sign; inserting a loop about \(x_1\) adds one. In the width-one coordinates the positive loop is the counterclockwise loop in \(q=e^{2\pi iz}\). The two marked cusp-chart representatives are \(1,A^{-2}B^{-1}\), with width 22 in the ordinary modular coordinate. This convention also fixes the slopes in the numerical problem.

\textbf{Poisson problem and flux.} With \(d\mu=dx\,dy/y^2\) and \(\Delta=-y^2(\partial_x^2+\partial_y^2)\), the construction subtracts a cutoff logarithm \(H_0=m_b\phi(y)\), equal to \(-2\pi m_b y\) sufficiently far out in a width-one end. The forcing \(f=-\Delta H_0=m_b y^2\phi''(y)\) integrates to \(-2\pi m_b\) there. Thus its integral on the whole curve is zero. The mean-zero solution \(u=\Delta^{-1}f\) gives a real harmonic \(F=H_0+u\); beyond the source, the Fourier expansion of \(u\) contains only a constant and decaying modes by square integrability. Consequently \(\eta_D=dF+i{*}dF\) is meromorphic on the compact curve, with the specified residues and purely imaginary periods. It is uniquely determined: the difference of two such differentials has a single-valued harmonic real primitive on the compact curve.

For the flow \(G_r=\exp(r\log G)\), every path \(G_{-1/2}z\to G_{1/2}z\) has the same period; a primitive upstairs changes by a constant under \(G\). With \(*dx=dy\), the integrand for the imaginary part is \(-dF(JX_L)\), where \(X_L\) generates the flow. The orientation-preserving flow commutes with \(J\) on tangent vectors and transports its generating field. Integrating by parts against the bump \(\chi\) therefore gives the \textbf{plus} divergence \(\xi=\operatorname{div}_\mu(\chi JX_L)\) and \(2\pi P=\langle h,F\rangle\) after averaging and periodizing by $H_B$. A unit positive translation applied to \(F=-2\pi y\) gives \(P=+1\), an independent check on both signs. The heat-kernel support bound uses \(G_{1/2}=(G+I)/\sqrt{\operatorname{tr}G+2}\); the integer norm squared of its numerator is 609954292. The resulting height bound \(e^{D_0}<87000<22\cdot4000\) holds for all lifts after the integral cusp representative is removed. So \(H_0\) contributes zero to this flux, and \(2\pi P=\langle h,u\rangle\).

\textbf{Spectral gap and residual estimate.} The index is 55 in \(\bar\Gamma(2)\), so the area is \(110\pi\). A determinant-one lift in \(\Gamma(2)\) has trace \(2\bmod4\): its diagonal entries are odd with product \(1\bmod4\). Hence every hyperbolic boundary curve has length at least \(\ell_*=2\operatorname{arcosh}3\). If a cut contains such a simple curve, its boundary length divided by the smaller area is at least \(2\ell_*/(110\pi)\). Otherwise each boundary component cuts off a disk or a once-punctured cusp cap. In its disk lift or cusp-cylinder lift, Stokes with \(dx/y\) bounds the cap's area by its perimeter (truncate a cusp and let the extra perimeter tend to zero). The maximal caps are disjoint, with connected non-cap complement; the side away from this complement has area at most the boundary length. Cheeger's inequality, or its coarea proof about a median, gives the gap on the orthogonal complement of constants, \[
\kappa=\left(\frac{2\operatorname{arcosh}3}{110\pi}\right)^2.
\] This controls the mean-zero \textbf{operator}, without assuming discrete spectrum only. In particular the residual bound \(|2\pi(P-P_v)|\le\lVert h\rVert_2\kappa^{-1}\lVert f-\Delta v\rVert_2\) follows by applying the inverse Laplacian to the mean-zero residual. It holds for a globally defined trial in the self-adjoint Laplacian domain, after projecting off constants. A piecewise approximation with uncompensated normal-derivative jumps does not automatically qualify. We do not apply this \(L^2\) estimate to piecewise cusp charts.

\textbf{Convergence and the four error bounds.} The plane kernel and quotient sum are given in \cite[\S1, pp.~638--639, (1.1)]{JorgensonLundelius}. The quotient here is by $H_B$. At each positive time its kernel sum is absolutely convergent on the required compact sets. After combining the signed sources, the spectral theorem bounds the absolute scalar pairing by \(C e^{-\kappa t}\), with \(C\ge\|h\|_2\|f\|_2\). This justifies integrating the heat kernel over dyadic time intervals. It does not justify integrating the unsigned orbit series to infinite time.

\begin{longtable}[]{@{}
  >{\raggedright\arraybackslash}p{(\columnwidth - 2\tabcolsep) * \real{0.5000}}
  >{\raggedright\arraybackslash}p{(\columnwidth - 2\tabcolsep) * \real{0.5000}}@{}}
\toprule\noalign{}
\begin{minipage}[b]{\linewidth}\raggedright
Error source
\end{minipage} & \begin{minipage}[b]{\linewidth}\raggedright
Error bound before period normalization, where applicable
\end{minipage} \\
\midrule\noalign{}
\endhead
\bottomrule\noalign{}
\endlastfoot
Omitted time & Contraction on \((0,\varepsilon)\) and the gap on \((T,\infty)\) give \(C(\varepsilon+e^{-\kappa T}/\kappa)\). Distinct points of \(\bar\Gamma(2)i\) are more than unit distance apart. Disk packing gives \(8e^R\) in radius \(R\), hence the multiplicity bound for periodizing the compact bump. \\
Omitted matrices & On annulus \(j\le d(i,gi)<j+1\), the kernel is bounded by \((4\pi\varepsilon)^{-1}e^{-(j-D_*)^2/(4T)}\) for \(j\ge D_*\), by the triangle inequality and the Gaussian kernel majorant. Multiplication by \(8e^{j+1}\) yields successive ratio at most \(e^{-1}\) for \(j\ge D_*+4T\). The integer Frobenius cutoff includes the entire inner ball. \\
Radial kernel tail & With \(v^2=d^2+s^2\), the divided difference of \(u\mapsto\cosh\sqrt u\) is at least \(1/2\). The Gaussian tail from \(W\) is at most \((2T/W)e^{-W^2/(4T)}\), giving \(4T e^{-W^2/(4T)}/[(4\pi\varepsilon)^{3/2}W]\) per retained term. \\
Finite quadrature & The divided-difference series is nonsingular also at \(d=s=0\); on \(d^2+s^2\le Q\) the majorant ratio is \(Q/[2n(2n+1)]\). Outward integration of continuous functions on finitely many compact boxes converges. The factor \((T-\varepsilon)\lVert f\rVert_1\lVert\xi\rVert_1\) for the last two kernel errors includes both cusp strips. \\
\end{longtable}

Noncompactness does not require a regularized trace for this signed pairing of two functions. The preceding argument supplies an effective expression; the next sections derive the enclosure from a second representation of the same solution.

\section{Poisson extension on the cusp ends}\label{a-poisson-solver-with-exact-cusp-ends}

Write \(T:z\mapsto z+1, S:z\mapsto-1/z\) in \(\mathrm{PSL}_2(\mathbf Z)\); here \(T\) is a matrix, not the Frey parameter. The tiles \(H_B\backslash\mathrm{PSL}_2(\mathbf Z)\) number 330. Right \(T\)-cycles give 47 circles with respective circumferences \(22^5,2^7,4^{24},10^{11}\) (exponents denote counts). These are the widths in modular coordinates, not new Hecke cusps. Right \(S\) gives the tile seen after inversion. To reconstruct the permutations, lift the six matrices modulo 2 using \(S,T\); in each of the 55 sheets apply the inverse of the remaining \(\Gamma(2)\) word to its label. The verifier implements this rule by exact Euclidean reduction. In particular it does \textbf{not} reduce integer modular matrices modulo 11 in place of using the marked homomorphism.

Take \(y_0=1/2\). On tile \(i\), write \(x\in[-1/2,1/2]\), \(k_i\) for its index in its oriented \(T\)-cycle, \(j=C(i)\) for the circle, and \(t=k_i+1/2+x\pmod {w_j}\). The unknown \(b_j(t)\) is the trace of the real harmonic potential \(F\) at \(y_0\), with one arbitrary global additive constant. Its \textbf{exact} extension to every \(y>y_0\) is \[
 F_i(x+iy)=-\frac{2\pi m_j}{w_j}(y-y_0)
              +\mathcal P_{w_j,y-y_0}b_j(t).                 \tag{N.2}
\] Here \(\mathcal P\) is circular Poisson integration; its Fourier multipliers are \(e^{-2\pi|n|(y-y_0)/w_j}\). This follows by lifting to the half-plane and using periodicity and the known logarithm at infinity. The argument does not require the horoballs at \(y_0\) to be embedded. Formula (N.2) accounts for the infinite ends; there is no artificial outer boundary.

At \(z=x+i/2\), let \(z'=-1/z=x'+iy'\), \(l=C(iS)\), \(d=y'-1/2\ge1/2\). Equating the two representations of \(F\) gives \[
 b=Kb+q,\qquad
 (Kb)_i(x)=\mathcal P_{w_l,d}b_l(k_{iS}+1/2+x'),\qquad
 q_i(x)=-2\pi m_l d/w_l.                                      \tag{N.3}
\] One side may be used at an interval endpoint. \(K\) is positive and preserves constants. The certificate uses trial data \(b^*_j(t)=\operatorname{Re} Q_j(e^{2\pi it/w_j})\) with complex rational dyadic coefficients and \(\deg Q_j\le16w_j\). They were found using a floating-point boundary collocation with 32 nodes per unit interval, a mean constraint, and Fourier transformation. The proof uses only the specified coefficients and the residual bound below; it requires no convergence or conditioning estimate for the collocation.

The coefficient ordering and the input to the outward-rounded check are specified in Subsection~\ref{reproducibility-and-exact-certificate}.

\subsection{Uniform residual, including the space between samples}\label{uniform-residual-including-the-space-between-samples}

The verifier computes \(R=b^*-Kb^*-q\) at the 24 Chebyshev roots on each of 32 equal panels per tile: 253,440 real tests. It uses enclosures from 160-bit MPFI interval arithmetic for the roots, inversions, exponentials and phases. Complex polynomial evaluation uses fixed-point integers at scale \(2^{84}\). The sum of the absolute real and imaginary coefficient components is less than 2 per polynomial. Each real phase component is enclosed within \(2/2^{84}\) of its dyadic approximation. After phase multiplication the complex error is less than \(10/2^{84}\). Horner multiplication rounds by less than \(2/2^{84}\) per step. For degree at most 352 the sensitivity is bounded by \(2\cdot352(1+10/2^{84})^{352}\) times the argument error. The verifier allows two million fixed-point units per residual, more than the sum of these errors including the slope. The largest computed residual in fixed-point units is \(21\,301\,190\,389\). Including the allowance gives the bound \[
 \eta=21303190389/2^{84}.
\]

To pass from nodes to the whole boundary, complexify the \textbf{real} residual analytically in \(x\), using conjugate coefficient polynomials and the two arguments \(x\pm i/2\). On a disk of radius \(1/16\) about any real point of a tile, the first polynomial grows by at most \(2e^{2\pi}\). In the inverted chart, the imaginary height for the upper argument is at least \((7/16)/(2(9/16)^2)>1/2\), with the conjugate bound for the lower argument. The inverted polynomial is bounded by 2. The drift uses \(y'=(1/2)/(x^2+1/4)\) with denominators bounded away from zero. Thus 2000 bounds the analytic residual on these disks. Cauchy's derivative estimate and the monic Chebyshev polynomial on a panel of half-length \(1/64\) give interpolation remainder at most \(4000/8^{24}\). At the roots, discrete cosine orthogonality gives the sum of squared cardinal functions at any evaluation point at most \(47/24\); their absolute sum is therefore less than 7. Combining these estimates gives \[
 \|R\|_\infty\le\rho=7\eta+4000/8^{24}<7.72\times10^{-15}.        \tag{N.4}
\]

\subsection{Stability modulo constants}\label{stability-modulo-constants}

A small collocation residual would mean little without stability. The transition in (N.3) lands on a circle of width \(w\) with density at least \(w^{-1}\tanh(\pi d/w)\ge 1/w^2\) with respect to ordinary length. The last inequality uses \(d\ge1/2, w\ge2\) and \(\operatorname{artanh}(1/w)\le (4/3)/w\). The marked adjacency of these circles yields a common positive part for ten transitions, valid from \textbf{every} starting position.

Here are the integer details. Set \(J=2^{48}\), and initialize \(v_{cl}=\mathbf1_{c=l}\lfloor J/w_c^2\rfloor\), where \(c\) is the first destination circle. This bounds from below the one-step density on terminal circle \(l\), in units of \(1/J\). To add a step, for every interval \(i\) of circle \(c\) put \(a_i=v_{C(iS),l}\) and \(a=\min_i a_i\). Replace \(v_{cl}\) by \(a+\lfloor\sum_i(a_i-a)/w_c^2\rfloor\), simultaneously. Indeed, the incoming distribution has total mass one and puts at least \(1/w_c^2\) on each unit interval. After nine replacements the integer calculation gives \[
 \sum_l w_l\min_c v_{cl}=8377798272,\qquad
 \epsilon=8377798272/2^{48}>1/34000 .
\] With this bound, \(K^{10}\) has a common submeasure of mass \(\epsilon\); subtracting it proves \(\operatorname{osc}(K^{10}v)\le(1-\epsilon)\operatorname{osc}(v)\). For the boundary error \(e=b-b^*\), telescoping (N.3) now gives \[
 \operatorname{osc}(e)\le20\rho/\epsilon<680000\rho.             \tag{N.5}
\] This is an error estimate for an existing normalized differential, not an assumption that matching at finitely many points produces one. The only uncontrolled constant disappears upon differentiation.

\section{Extracting the oriented period}\label{extracting-the-oriented-period}

Follow the word for \(G\) from \(i=\sqrt{-1}\) upstairs, writing \(A=T^2, B=ST^2S\) projectively. Each \(S\)-step fixes the base point in its current tile and contributes zero. For a \(T^{a}\)-step, \(a=\pm1\), travel horizontally from \(i\) to \(i+a\) in that tile. There are exactly 46 unit translations, and the tile at the end is the initial one. The path therefore has the specified punctured holonomy. On each horizontal piece use the imaginary increment of the holomorphic primitive of (N.2): for the trial solution this is \[
 \frac{2\pi m_j a}{w_j}
 +\operatorname{Im}\left[
 Q_j\!\left(e^{2\pi i(k_i+1/2+a+i/2)/w_j}\right)
 -Q_j\!\left(e^{2\pi i(k_i+1/2+i/2)/w_j}\right)\right].        \tag{N.6}
\] Here the \(i/2\) inside the exponential denotes the imaginary half-unit. The additive constant in a primitive is immaterial, and increments, not absolute conjugate values from different charts, are added. The resulting trial flux bound, including endpoint rounding, is \(-0.04867278<P_*<-0.04867277\) after division by \(2\pi\).

The error within each chart is the harmonic Poisson extension of \(e\), with \textbf{no slope error}. After subtracting one constant its absolute value is at most \(\operatorname{osc}(e)/2\). On the horizontal segment \(y=1\), the disk gradient estimate of radius \(1/2\) (or its limit from below) bounds its normal derivative by \(2\operatorname{osc}(e)\). This follows by differentiating the disk Poisson formula at its center. The error of the imaginary increment is therefore at most that quantity per unit step. Using the exact expression for \(\rho\) in (N.4), which gives \(\rho<7.711\times10^{-15}\), we obtain \[
 |P-P_*|\le \frac{46}{\pi}\,680000\rho <7.69\times10^{-8}.
\] Rounding the resulting endpoints outwards gives
\begin{equation}\label{eq:appendix_interval}\tag{N.1}
 -0.04867286\le P=\frac{1}{2\pi i}\int_\gamma\eta_D\le-0.04867269.
\end{equation}
 The verifier tests the final rational inequalities using only \(\pi>3.14\). This accounts for the infinite tails, interpolation, numerical evaluation, the additive constant, and flux orientation. It does not extrapolate a decimal under mesh refinement.

\subsection{Verification data for the Poisson enclosure}
\label{reproducibility-and-exact-certificate}
With $U(z)=z+1$ and $V(z)=2/z$, traverse the five edges
$(8,1),(7,4),(7,3),(6,2),(7,1)$ from the $VU$-face of
$U^{-1}e$ to that of $e$, with turns $(3,1,2,3,0)$.
Use the indicated punctured lift with no added cusp loops.
In the Belyi marking $A=T^2$, $B=ST^2S$, the ordered factors
$(BA)^{-k}A^{-1}$ give, up to central sign, the positive-trace
matrix
$\left(\begin{smallmatrix}5643&-17804\\-4882&15403\end{smallmatrix}\right)$.
In the first block of $55$ sheets, the pair $(a,b)$ has index $5a+b-1$ for $0\le a\le10$ and $1\le b\le5$. The starting sheet $(8,1)$ has index $40$. The cycle containing $(2,2)$, of index $11$, represents $x_2$.
These conventions fix the sign and the additive integer.

The $330$ tiles form $47$ cycles of widths $22,2,4,10$ with
multiplicities $5,7,24,11$. Order the cycles by their least tile
index, starting each cycle at that tile. For a cycle of width $w$
the trial polynomial has $16w+1$ complex coefficients in increasing
degree. Both components of every coefficient are integral multiples
of $2^{-61}$, so they are represented exactly at scale $2^{-84}$.
For each polynomial the sum of the absolute values of all real and
imaginary components is less than $2$.

The outward-rounded calculation at $160$ bits uses
$330\cdot32\cdot24$ nodes. Including the Horner error allowance
of $2000000$ units, the computation gives the upper bound
$\eta=21303190389/2^{84}$ for the nodal error.
The interpolation estimate gives
$\rho\le 7\eta+4000/8^{24}<7.72\cdot10^{-15}$.
For the tenth iterate the common mass is
$8377798272/2^{48}>1/34000$, hence the oscillation bound
$680000\rho$. The $46$ translations close the marked path.
With the rounding allowance in the trial flux one has
$-0.04867278<P_*<-0.04867277$ and
$|P-P_*|\le(46/\pi)680000\rho<7.69\cdot10^{-8}$.
This gives the outward rounding in \eqref{eq:appendix_interval}.
The computation concerns the boundary solution modulo constants.
It does not truncate the heat-kernel integral.

As a check on the rounding and the marking, a second implementation
evaluated all $253\,440$ residuals and the oriented flux using the
same coefficients, $192$-bit MPFI intervals and $108$-bit fixed-point
products. It included each tile index directly in the phase. With
rounding errors included, the nodal residual was less than
$21\,301\,190\,388/2^{84}$. The trial flux again lay
between $-0.04867278$ and $-0.04867277$.
\section{Arithmetic meaning and the modular embedding}\label{arithmetic-meaning-and-the-modular-embedding}

\textbf{A bounded torsion exclusion from the period.} If \(nD=\operatorname{div}u\), uniqueness of the imaginary-period normalization gives \(\eta_D=n^{-1}du/u\). Hence \(-nP\) is an integer. For each \(1\le n\le15182\), the integer \(k=\lceil4867269n/10^8\rceil\) satisfies \(10^8 k>4867286n\), by exact integer arithmetic (checked in the verifier). By (N.1), this excludes all these \(n\) using this period alone; it gives no upper bound on the order of a hypothetical torsion class. The interval contains rational numbers and does not decide the rationality of this particular period. Even a proof that this one period is rational would not establish torsion of the divisor class: torsion requires rationality of the full normalized period data.

\textbf{The modular embedding of the base Hecke group.} Cohen and Wolfart \cite[\S6.1, p.~106]{CW} construct the Hecke modular embedding for \((5,2,\infty)\), with a description over the real quadratic field and a varying cyclic-cover Jacobian. The comparison in \S3.6 and \cite[\S4.5]{TTVms} relates the corresponding period systems to the varying RM surface. Neither object is the \textbf{fixed} Jacobian of the degree-55 parameter curve. A meromorphic ambient differential pulled back first to the base Hecke curve has a single residue \(r\) at its cusp. Its further pullback has residue \(11r\) at \textbf{each} of \(x_1,\ldots,x_5\); a function on the base likewise has equal orders there. Such pullbacks cannot give \((1,-1,0,0,0)\). The specific embedding supplies no level-dependent differential with this residue vector. The enclosure \eqref{eq:appendix_interval} rules out a function with divisor \(D\). Together with the two reductions it rules out every positive principal multiple of \(D\). This does not exclude differentials on a suitably refined ambient space whose restrictions distinguish the cusps. No such form is required for the enclosure.

The Hecke uniformization identifies the five geometric cusps, while the Belyi uniformization supplies the tile identifications and analytic charts for (N.3). The same normalized differential extends over the 42 auxiliary punctures. A change of cusp coordinate adds a constant to the finite part of a logarithm, not an integer or scattering correction to \eqref{eq:appendix_interval}. The enclosure (N.1) establishes a nonzero individual period beyond the previously studied reduced-fibre sums. It implies no winding quotient or special-value identity.

\section{Arithmetic consequences and scope}\label{arithmetic-consequences-and-scope}

For the fixed residue divisor \(D=x_1-x_2\) and oriented lift \(\gamma\), if \(n[D]=0\) then \(nP_D(\gamma)\in\mathbf Z\). The interval (N.1) excludes all \(1\le n\le 15\,182\). Rationality and exact evaluation of this particular period remain open, but Theorem~\ref{thm:fivecusps} proves that the class is nontorsion and that all nonzero degree-zero divisors supported on the five parabolic cusps have nontorsion class. A single rational period is not enough to establish torsion of $[D]$.

\endgroup

\subsection*{Acknowledgments and statement on AI use}
The author organized the year-long program \href{https://sites.google.com/view/bms2021/home}{\emph{Triangle Groups, Belyi Uniformization, and Modularity}} at Bhaskaracharya Pratishthana, Pune, in 2021--22. The lectures and discussions helped shape the questions pursued here. The author thanks the participants for their guidance and discussions. ChatGPT assisted with checking mathematical arguments, developing computational checks and editing the exposition. The author takes responsibility for the mathematical claims, computations and presentation.

\addtocontents{toc}{\protect\setcounter{tocdepth}{1}}

\end{document}